\documentclass[reqno,11pt]{amsart}
\AtBeginDocument{%
   \def\MR#1{}
}

\AtBeginDocument{%
   \def\DOI#1{}	
}
\AtBeginDocument{%
   \def\URL#1{}
   \def\ISBN#1{}
}

\usepackage[table]{xcolor}
\usepackage[T1]{fontenc}
\usepackage[utf8]{inputenc}
\usepackage[margin=1.92cm]{geometry}

\usepackage{lmodern}
\usepackage{silence}
\usepackage{microtype}

\usepackage[all]{xy}
\usepackage{amssymb, amsmath, amsfonts, amsthm, amsbsy, amscd, amsxtra, stmaryrd}
\usepackage{mathabx}
\usepackage[bbgreekl]{mathbbol}
\usepackage[vcentermath]{youngtab}
\usepackage{pgf,interval}
\usepackage{ytableau}
\usepackage[mathscr]{euscript}
\usepackage{upgreek}
\usepackage{mathtools}
\usepackage[inline]{enumitem}

\definecolor{etonblue}{rgb}{0.59, 0.78, 0.64}
\definecolor{fluorescentorange}{rgb}{1.0, 0.75, 0.0}
\definecolor{inchworm}{rgb}{0.7, 0.93, 0.36}
\definecolor{internationalkleinblue}{rgb}{0.0, 0.18, 0.65}
\definecolor{aqua}{rgb}{0.0, 1.0, 1.0}
\definecolor{azure}{rgb}{0.0, 0.5, 1.0}
\definecolor{bittersweet}{rgb}{1.0, 0.44, 0.37}
\definecolor{azure(web)(azuremist)}{rgb}{0.94, 1.0, 1.0}
\definecolor{cadmiumorange}{rgb}{0.93, 0.53, 0.18}
\definecolor{amethyst}{rgb}{0.6, 0.4, 0.8}

\DeclareMathSymbol{\shortminus}{\mathbin}{AMSa}{"39}

\usepackage{tikz}
\usetikzlibrary{positioning}
\usetikzlibrary{automata}
\usetikzlibrary{calc}
\usetikzlibrary{arrows.meta}

\usetikzlibrary{arrows}
\usepackage{subcaption}
\usepackage{array,tabularx,booktabs}

\usepackage{url}
\usepackage{hyperref}
\hypersetup{
 	colorlinks=true, linktocpage=true, hidelinks, hypertexnames=false
 }

\usepackage{etoolbox}
\apptocmd{\sloppy}{\hbadness 10000\relax}{}{}

\newtheorem{theorem}{Theorem}[section]
\newtheorem{corollary}[theorem]{Corollary}
\newtheorem{lemma}[theorem]{Lemma}
\newtheorem{definition}[theorem]{Definition}

\newtheorem{mainthm}{Theorem}

\newtheoremstyle{examplestyle2}%
  {}%
  {}%
  {\normalfont}%
  {}%
  {\normalfont\bfseries}%
  {.}%
  { }%
  {}%
\theoremstyle{examplestyle2}
\newtheorem{examplebase}[theorem]{Example}
\newtheorem{remarkbase}[theorem]{Remark}
\theoremstyle{plain}
\NewDocumentEnvironment{example}{o}
  {\pushQED{\qed}%
   \IfValueTF{#1}{\examplebase[#1]}{\examplebase}}
  {\popQED\endexamplebase}
\NewDocumentEnvironment{remark}{o}
  {\pushQED{\qed}%
   \IfValueTF{#1}{\remarkbase[#1]}{\remarkbase}}
  {\popQED\endremarkbase}
\numberwithin{equation}{section}

\makeatletter
\def\l@subsection{\@tocline{2}{0pt}{1pc}{4.6em}{}}
\renewcommand{\tocsubsection}[3]{%
  \indentlabel{\@ifnotempty{#2}{\hspace*{2.3em}\makebox[2.3em][l]{%
    \ignorespaces#1 #2.\hfill}}}#3}
\makeatother

\newcommand{\pq}{\mathbb{PQ}}
\newcommand{\hur}{\mathbb{F}}

\newcommand{\jalg}{\mathbb{J}}
\newcommand{\eperp}{\lb e \ra^{\perp}}

\newcommand{\herm}{\mathbb{Herm}}

\newcommand{\mat}{\mathbb{M}}

\newcommand{\minop}{\mathscr{M}}

\newcommand{\szero}{\mathbb{Nil}_{2}}

\newcommand{\idem}{\mathbb{Idem}}

\newcommand{\valg}{\mathbb{V}}

\newcommand{\salg}{\mathbb{F}}

\newcommand{\sphere}{\mathbb{S}}

\newcommand{\fie}{\mathbb{k}}
\newcommand{\sfie}{\mathbb{l}}
\newcommand{\fiel}{\mathbb{l}}

\newcommand{\chr}{\operatorname{char}}

\newcommand{\scalh}[2]{\lb #1,#2\ra}

\usepackage{stackengine} 
\usepackage{graphicx}

\newcommand{\cent}{\mathscr{C}}

\renewcommand{\div}{\operatorname{div}}

\newcommand{\cone}{\mathbb{C}}

\newcommand{\jmlt}{\bullet}

\newcommand{\alg}{\mathbb{A}}
\newcommand{\halg}{\hat{\mathbb{A}}}
\newcommand{\balg}{\mathbb{B}}

\newcommand{\om}{\omega}

\newcommand{\mlt}{\circ}
\newcommand{\hmlt}{\hat{\circ}}

\newcommand{\hess}{\operatorname{Hess}}

\newcommand{\adj}{\operatorname{adj}}

\newcommand{\lalg}{\mathbb{L}}

\newcommand{\Om}{\Omega}

\renewcommand{\part}{\vdash}

\newcommand{\Id}{\operatorname{Id}}

\newcommand{\dum}{\,\cdot\,\,}

\newcommand{\id}{\operatorname{Id}}

\newcommand{\lap}{\Delta}

\newcommand{\la}{\lambda}
\newcommand{\ep}{\epsilon}

\newcommand{\zmodtwo}{\mathbb{Z}/2\mathbb{Z}}
\newcommand{\fiet}{\dot{\fie}}

\newcommand{\eno}{\operatorname{End}}

\newcommand{\si}{\sigma}

\newcommand{\integer}{\mathbb{Z}}

\newcommand{\re}{\operatorname{Re}}
\newcommand{\im}{\operatorname{im}}

\newcommand{\lb}{\langle}
\newcommand{\ra}{\rangle}

\newcommand{\ste}{\mathbb{V}}

\newcommand{\al}{\alpha}
\newcommand{\be}{\beta}
\newcommand{\ga}{\gamma}

\newcommand{\Aut}{\operatorname{Aut}}

\newcommand{\tensor}{\otimes}

\newcommand{\Rea}{\mathbb R}
\newcommand{\rea}{\mathbb R}
\newcommand{\com}{\mathbb C}

\newcommand{\tr}{\operatorname{tr}}

\newcommand{\der}{\operatorname{Der}}

\newcommand{\jprod}{\circ}
\newcommand{\adjm}{\square}
\newcommand{\trl}{\ell}

\newcommand{\gtr}{\mathrm{t}}

\newcommand{\subalgebra}[1]{{\langle\!\langle {#1}\rangle\!\rangle}_{\alg}}

\let\oldtocsection=\tocsection
\let\oldtocsubsection=\tocsubsection
\renewcommand{\tocsection}[2]{\hspace{0em}\oldtocsection{#1}{#2}}
\renewcommand{\tocsubsection}[2]{\hspace{1em}\oldtocsubsection{#1}{#2}}

\newenvironment{changed}{}{}
\providecommand{\PC}{\operatorname{PC}}

\newtheorem{maincor}[mainthm]{Corollary}
\usepackage{array}

\begin{document}
\title{Radial $\infty$-Hsiang algebras of submaximal Peirce complexity}

\author{Daniel J.~F. Fox}
\address{Departamento de Matemática Aplicada\\ Escuela Técnica Superior de Arquitectura\\ Universidad Politécnica de Madrid\\Av. Juan de Herrera 4 \\ 28040 Madrid España}
\email{daniel.fox@upm.es}

\author{Vladimir G. Tkachev}
\address{Department of Mathematics\\ Linköping University\\ 581 83 Linköping\\ Sweden}
\email{vladimir.tkatjev@liu.se}

\date{\today}

\begin{abstract}
The classification of cubic minimal cones can be recast as a
classification problem for certain real commutative nonassociative
algebras called Hsiang algebras. The more general class of radial
$\infty$-Hsiang algebras, whose defining identity is inherited by
subalgebras, is studied over fields of characteristic not dividing
$30$. The Peirce complexity of an idempotent is the number of
distinct eigenvalues of its multiplication endomorphism. The
principal result is a local-to-global principle. If a single
nonzero idempotent over some field extension has submaximal Peirce
complexity, then so does every nonzero idempotent over every field
extension. For algebras admitting a nonzero idempotent over an
algebraic closure, submaximality is equivalent to being projectively
Jordan, that is, admitting a Jordan unitalization. This
characterization unifies the classes of radial pseudocomposition
and radial admissible cubic algebras. The proof exploits a hidden
Jordan algebra of degree at most three associated with every
nonzero idempotent. Every radial $\infty$-Hsiang algebra admitting an idempotent of maximal Peirce complexity over some field extension is
already an exact Hsiang algebra.
\end{abstract}

\maketitle

\setcounter{tocdepth}{1}
\begin{footnotesize}
\tableofcontents
\end{footnotesize}

\section{Introduction}\label{sec:intro}

In \cite{Hsiang}, W.-y. Hsiang posed the problem of classifying, up to orthogonal equivalence, the mean curvature zero real algebraic hypersurfaces in spheres, and he gave examples of mean curvature zero cubic hypersurfaces that are not homogeneous. The second named author observed that for cubic hypersurfaces this problem is equivalent to the classification of certain commutative nonassociative algebras equipped with an invariant metric and satisfying a quartic identity involving the quadratic form of this metric. These algebras are called \emph{Hsiang algebras} (in \cite{Nadirashvili-Tkachev-Vladuts} they were called radial eigencubic algebras). In \cite{Nadirashvili-Tkachev-Vladuts-nonclassical, Tkachev-extremal, Tkachev-spectral, Tkachev-jordan, Tkachev-generalization, Tkachev-isoparametric, Tkachev-laplace} and the book \cite{Nadirashvili-Tkachev-Vladuts} the Euclidean Hsiang algebras over $\rea$ were studied and the general contours of their classification were identified. There is a single infinite family, constructed from symmetric Clifford systems, and there are finitely many \emph{exceptional} algebras, occurring in dimensions at most $72$. These results use the real field, the positivity of the metric and occasionally analytic arguments, and the classification of the exceptional algebras remains incomplete.

The present paper, continuing \cite{Fox-Tkachev}, reconsiders the problem over an arbitrary field $\fie$ of characteristic not dividing $30$. The defining identities are polynomial, so they make sense over any field and for metrics of any signature. Working in this generality makes it possible to separate what is forced by the algebraic structure from what is a consequence of positivity or of real analytic arguments, and it brings into play the theory of Jordan algebras and its relatives over general fields.

A commutative algebra $(\alg, \mlt)$ with a nondegenerate symmetric bilinear form $\lb\dum,\dum\ra$ satisfying $\lb xy, z\ra = \lb x, yz\ra$ is \emph{metrized}. It is a \emph{radial $\infty$-Hsiang algebra} if its multiplication is not identically zero and there is $\theta\in\fiet$, the \emph{Hsiang constant}, such that
\begin{align}\label{eq:introinftyhsiang}
\lb x^{2}, x^{3}\ra = \theta\lb x, x\ra\lb x, x^{2}\ra \qquad \text{for all}\,\, x\in\alg,\tag{H}
\end{align}
and it is \emph{exact} if $\tr L(x) = 0$ for all $x$, where $L(x)y = xy$. The exact radial $\infty$-Hsiang algebras coincide with the exact radial Hsiang algebras (Section \ref{sec:hsiang}). Over $\rea$ with a Euclidean metric, \eqref{eq:introinftyhsiang} expresses that the $\infty$-Laplacian $\lb\nabla u, D^{2}u\,\nabla u\ra$ of the cubic form $u(x) = \lb x, x^{2}\ra$ is a constant multiple of $\lb x, x\ra u(x)$, so that $u$ solves the $\infty$-Laplace equation on its zero locus, and \eqref{eq:introinftyhsiang} has an analytic meaning of its own. Algebraically, the class of radial $\infty$-Hsiang algebras has the advantage of being closed under passing to metrically nondegenerate subalgebras having nontrivial multiplication, which the class of exact algebras is not, and subalgebras play an essential role in the arguments.

Let $e$ be an idempotent of a commutative algebra $\alg$ such that $L(e)$ is diagonalizable. The \emph{Peirce spectrum} of $e$ is the set of eigenvalues of $L(e)$, their multiplicities are the \emph{Peirce numbers} of $e$, and the number of distinct eigenvalues is the \emph{Peirce complexity} $\PC(e)$ of $e$. In a Jordan algebra the Peirce spectrum is contained in $\{0, \tfrac12, 1\}$, and the corresponding Peirce decomposition is the basic tool of the structure theory. In a radial $\infty$-Hsiang algebra, by Corollary \ref{inftyhidemcorollary}, every nonzero idempotent satisfies $\theta\lb e, e\ra = 1$, and $L(e)$ is diagonalizable with
\begin{align}\label{eq:spectrumintro}
\operatorname{Spec}L(e)\subset\{1, -1, -\tfrac12, \tfrac12\}, \qquad \alg_{e}(1) = \fie\{e\},
\end{align}
where $\alg_{e}(\al) = \ker(L(e) - \al\id_{\alg})$, so that there is an orthogonal \emph{Peirce decomposition}
\begin{align}\label{eq:peirceintro}
\alg = \fie\{e\}\oplus\alg_{e}(-1)\oplus\alg_{e}(-\tfrac12)\oplus\alg_{e}(\tfrac12),
\end{align}
and $\PC(e) \leq 4$. Write $n_{\al}(e) = \dim\alg_{e}(\al)$. The idempotent $e$ has \emph{maximal} Peirce complexity if $n_{\shortminus1}(e)$, $n_{\shortminus1/2}(e)$ and $n_{1/2}(e)$ are all positive, and \emph{submaximal} Peirce complexity otherwise.

A priori Peirce complexity is a property of an idempotent,
not of the algebra, and indeed different idempotents of the
same algebra can have different Peirce complexities.
For instance, the $(-1)$-spectral extension of an
$m$-dimensional metrized vector space, $m \geq 2$, has an
idempotent with Peirce numbers
$(n_{\shortminus1}, n_{\shortminus1/2}, n_{1/2})=(m,0,0)$
and has an idempotent with Peirce numbers $(1,0,m-1)$ if
and only if the metric represents $\tfrac34$
(Lemma \ref{nohalveslemma}).

Both maximal and submaximal Peirce complexity occur among
the classical examples. The algebra of Cartan's isoparametric cubic on the trace-free Hermitian $3\times3$ matrices over a Hurwitz algebra of dimension $d$ has idempotents with Peirce numbers $(d+1, 0, 2d)$, whereas the $4$-dimensional algebra of Lawson's cubic has Peirce numbers $(1, 1, 1)$ and the $21$-dimensional algebra of \cite{Fox-Tkachev} has Peirce numbers $(4, 5, 11)$ (Section \ref{sec:examples}). 

This raises the question of how much of the structure
of a radial $\infty$-Hsiang algebra is determined by the
Peirce decomposition of a single idempotent. Although the
Peirce numbers and even the Peirce complexity can depend
on the choice of idempotent, the main results of this paper
show that the distinction between maximal and submaximal
Peirce complexity is a property of the algebra, that it is
stable under scalar extension, and that it is detected by
an intrinsic property of the algebra, namely projective
Jordanness.

There are many ways to extend a commutative algebra by a unit. For a symmetric bilinear form $c$ on $\alg$, the \emph{$c$-unitalization} of $\alg$ is $\alg\oplus\fie$ with the product
\begin{align}\label{eq:cunitalizationintro}
(x, r)(y, s) = (xy + ry + sx, rs + c(x, y)).
\end{align}
Following \cite{Fox-simplicial}, $\alg$ is \emph{projectively Jordan}, respectively \emph{projectively power associative}, if some $c$-unitalization of $\alg$ is a Jordan algebra, respectively a power associative algebra. A projectively Jordan algebra need not be Jordan, nor even power associative. For example, a radial $\infty$-Hsiang algebra of dimension greater than one that contains a nonzero idempotent is never Jordan, because the multiplication by the idempotent has an eigenvalue in $\{-1, -\tfrac12\}$, or else has $\tfrac12$ as its only eigenvalue different from $1$, which is excluded by Theorem \ref{peircecomplexity2theorem}. Being projectively Jordan or projectively power associative is a precise sense in which a commutative algebra can be nearly Jordan or nearly power associative.

The principal result is a rigidity theorem for the Peirce complexity, namely that submaximality of the Peirce complexity of a single idempotent is a property of the whole algebra, and that this property is projective Jordanness.

\begin{mainthm}\label{thmA}
Suppose $\chr\fie\notdivides 30$. Let $\alg$ be a radial $\infty$-Hsiang $\fie$-algebra with Hsiang constant $\theta$ such that $\alg\tensor_{\fie}\bar{\fie}$ contains a nonzero idempotent. The following are equivalent.
\begin{enumerate}[label=$(\arabic*)$, ref=(\arabic*)]
\item\label{thmA1} For some field extension $\fiel/\fie$, $\alg\tensor_{\fie}\fiel$ contains a nonzero idempotent of submaximal Peirce complexity.
\item\label{thmA2} For every field extension $\fiel/\fie$, every nonzero idempotent of $\alg\tensor_{\fie}\fiel$ has submaximal Peirce complexity.
\item\label{thmA3} $\alg$ is projectively power associative.
\item\label{thmA4} $\alg$ is projectively Jordan.
\end{enumerate}
When these conditions hold, precisely one of the following occurs, unless $\dim\alg = 1$.
\begin{enumerate}[label=$(\alph*)$, ref=(\alph*)]
\item\label{thmAa} Every nonzero idempotent $f$ of every $\alg\tensor_{\fie}\fiel$ satisfies $n_{\shortminus1/2}(f) = 0$, and $\alg$ is a radial pseudocomposition algebra, that is, $x^{3} = \theta\lb x, x\ra x$ for all $x \in \alg$.
\item\label{thmAb} Every nonzero idempotent $f$ of every $\alg\tensor_{\fie}\fiel$ satisfies $n_{\shortminus1}(f) = 0$, and $\alg$ is a radial admissible cubic algebra, that is, $(x^{2})^{2} = \theta\lb x, x^{2}\ra x$ for all $x \in \alg$.
\end{enumerate}
In case \ref{thmAa} the $c$-unitalization with $c = 2\theta\lb\dum,\dum\ra$, and in case \ref{thmAb} that with $c = \tfrac34\theta\lb\dum,\dum\ra$, is a semisimple Jordan algebra.
\end{mainthm}

The hypothesis that $\alg\tensor_{\fie}\bar{\fie}$ contains a nonzero idempotent is satisfied, for example, over $\rea$ when the metric is Euclidean, by considering a critical point of the cubic form $\lb x, x^{2}\ra$ on the unit sphere.

Euclidean radial $\infty$-Hsiang algebras were studied
in \cite{Fox-Tkachev-flows} from the point of view of the
quadratic flows associated with their cubic forms. An independent dynamical proof of the pseudocomposition
conclusion of Theorem \ref{thmA} in the Euclidean case is
given in \cite[Theorem~7.2]{Fox-Tkachev-flows}, and a
special case of the admissible cubic conclusion is obtained
in \cite[Corollary~8.2]{Fox-Tkachev-flows}. (The terminology differs slightly from that of
\cite[Definition~1.2]{Fox-Tkachev-flows}, where submaximal
Peirce complexity means Peirce complexity three.)

Theorem \ref{thmA} is proved in Section \ref{sec:submaximalproofs} (see Section \ref{sec:proofB}). In particular, the radial $\infty$-Hsiang algebras of submaximal Peirce complexity are deunitalized Jordan algebras of degree at most four. The first part of Theorem \ref{thmA} is a local-to-global principle. Although the Peirce complexity may vary among the nonzero idempotents of an algebra, the distinction between maximal and submaximal Peirce complexity does not. Moreover, in dimension greater than one, the same negative Peirce eigenvalue is absent at every nonzero idempotent in the submaximal case. The second part identifies this distinction with an intrinsic property of $\alg$ that makes no reference to idempotents, and it explains a posteriori why pseudocomposition algebras and admissible cubic algebras appear.

The link between projective power associativity and the Peirce spectrum is simple. If the $c$-unitalization of $\alg$ is power associative and $e$ is a nonzero idempotent, then every eigenvalue $\la \notin \{1, \tfrac12\}$ of $L(e)$ satisfies
\begin{align}\label{eq:ceeintro}
c(e, e) = \la^{2} - \la
\end{align}
(Lemma \ref{ppaspectrumlemma}). For $\la = -1$ and $\la = -\tfrac12$ the right-hand side equals $2$ and $\tfrac34$, respectively, so these eigenvalues cannot both occur, because $\chr\fie \neq 5$. Thus a projectively power associative radial $\infty$-Hsiang algebra has no idempotent of maximal Peirce complexity. The converse is where the work lies. When $n_{\shortminus1/2}(e) = 0$ or $n_{\shortminus1}(e) = 0$, the Peirce decomposition of $e$ is $\zmodtwo$-graded by an involutive automorphism, and with respect to this grading the polarizations of \eqref{eq:introinftyhsiang} reduce to the pseudocomposition identity, respectively the admissible cubic identity.

The two classes of algebras appearing in Theorem \ref{thmA} were classified long before Hsiang algebras were defined. The pseudocomposition algebras were classified by Meyberg and Osborn \cite{Meyberg-Osborn} (see also \cite{Rohrl-Walcher}) and the admissible cubic algebras by Elduque and Okubo \cite{Elduque-Okubo-nx}, in both cases in terms of Jordan algebras of degree at most four.

There are also characterizations of the two cases that refer neither to idempotents nor to unitalizations. If $\alg$ contains a nonzero idempotent, then $\alg$ is radial pseudocomposition if and only if no scalar extension of $\alg$ contains an anisotropic $2$-nilpotent (Theorem \ref{noanisotropicsquarezerotheorem}), and $\alg$ is radial admissible cubic if and only if it contains no proper preidempotent (Theorem \ref{raccharacterizationtheorem}). Combined with the classifications of pseudocomposition algebras by Meyberg and Osborn \cite{Meyberg-Osborn} and of admissible cubic algebras by Elduque and Okubo \cite{Elduque-Okubo-nx}, Theorem \ref{thmA} yields a complete description of the radial $\infty$-Hsiang algebras of submaximal Peirce complexity (Corollary \ref{cor:classification} and Table \ref{tab:classification}). In this way two classes of nonassociative algebras that have been studied separately find a common context in the problem of Hsiang.

The second result concerns an arbitrary nonzero idempotent, with no assumption on its Peirce complexity.

\begin{mainthm}\label{thmB}
Suppose $\chr\fie\notdivides 30$. Let $\alg$ be a radial $\infty$-Hsiang $\fie$-algebra with Hsiang constant $\theta$ and let $e$ be a nonzero idempotent. Then $\balg_{e} = \fie\{e\}\oplus\alg_{e}(-\tfrac12)$ is a subalgebra and a radial admissible cubic algebra with constant $\theta$, that is,
\begin{align}\label{eq:introhiddenac}
(x^{2})^{2} = \theta\lb x, x^{2}\ra x \qquad \text{for all}\,\, x\in\balg_{e}.
\end{align}
Consequently, the product
\begin{align}\label{eq:hiddenjordanintro}
u\jmlt v = uv + \tfrac32\theta\bigl(\lb u, e\ra v + \lb v, e\ra u - 2\lb uv, e\ra e\bigr)
\end{align}
makes $\balg_{e}$ a separable Jordan algebra with unit $e$, of generic degree $1$, $2$, or $3$ according as $n_{\shortminus1/2}(e) = 0$, $n_{\shortminus1/2}(e) = 1$, or $n_{\shortminus1/2}(e)\geq2$.
\end{mainthm}

Theorem \ref{thmB} is proved in Section \ref{sec:hiddenjordan}. Its point is that every idempotent of every radial $\infty$-Hsiang algebra carries the same structure, whatever its Peirce complexity. The new assertion is \eqref{eq:introhiddenac} (Theorem \ref{prejordantheorem}); the passage from \eqref{eq:introhiddenac} to the Jordan algebra $\jalg_{e} = (\balg_{e}, \jmlt)$ is a construction of Elduque and Okubo \cite[Proposition $11$ and Remark $3$ after Theorem $5$]{Elduque-Okubo-nx}. When $\alg$ has maximal Peirce complexity it is not projectively Jordan, by Theorem \ref{thmA}, and yet every idempotent of $\alg$ has its \emph{hidden Jordan algebra} $\jalg_{e}$. The unitalization of Theorem \ref{thmA}, which exists only in the submaximal case and concerns all of $\alg$, and the hidden Jordan algebra, which exists always and concerns a subalgebra attached to $e$, should not be confused.

The third result shows that enlarging the class of exact Hsiang algebras to that of radial $\infty$-Hsiang algebras, which is essential for the arguments, produces no new algebras of maximal Peirce complexity.

\begin{mainthm}\label{thmC}
Suppose $\chr\fie\notdivides 30$ and $\fie$ is algebraically closed. If a radial $\infty$-Hsiang $\fie$-algebra contains a nonzero idempotent and every nonzero idempotent $e$ satisfies $n_{\shortminus1}(e)\geq1$ and $n_{\shortminus1/2}(e)\geq1$, then it is exact.
\end{mainthm}

Theorem \ref{thmC} is Theorem \ref{maxcomplexityexacttheorem}. Its proof compares the trace vector, defined by $\lb\trl, x\ra = \tr L(x)$, with idempotents of the two subalgebras $\fie\{e\}\oplus\alg_{e}(-1)$ and $\balg_{e}$, whose inner products with $e$ take the distinct values $-\tfrac12\theta^{-1}$ and $-\tfrac13\theta^{-1}$. Combined with Theorem \ref{thmA} it gives the following dichotomy.

\begin{maincor}\label{corD}
Suppose $\chr\fie\notdivides 30$ and let $\alg$ be a radial $\infty$-Hsiang $\fie$-algebra such that $\alg\tensor_{\fie}\bar{\fie}$ contains a nonzero idempotent. Then precisely one of the following holds.
\begin{enumerate}[label=$(\alph*)$]
\item Every nonzero idempotent of $\alg\tensor_{\fie}\bar{\fie}$ has submaximal Peirce complexity, and $\alg$ is projectively Jordan.
\item Every nonzero idempotent of $\alg\tensor_{\fie}\bar{\fie}$ has maximal Peirce complexity, and $\alg$ is exact, so is a radial Hsiang algebra.
\end{enumerate}
\end{maincor}

Over $\rea$ with a Euclidean metric, the characterization of pseudocomposition algebras among exact Hsiang algebras in Theorem \ref{noanisotropicsquarezerotheorem} recovers \cite[Theorem $6.11.1$]{Nadirashvili-Tkachev-Vladuts}, whose proof uses positivity. Over general fields the arguments are different, and they rely on the theory of pseudocomposition and admissible cubic algebras of \cite{Meyberg-Osborn, Rohrl-Walcher, Elduque-Okubo-nx} and on the projective unitalizations of \cite{Fox-simplicial}. It should be noted that \cite[Proposition A.$8$]{Chayet-Garibaldi} shows that, under mild hypotheses, a metrized commutative algebra satisfying a polynomial identity of degree at most four is Jordan. The identity \eqref{eq:introinftyhsiang}, written as an identity in the algebra \eqref{erh2}, involves the metric, so it is not of the kind considered there.

The paper is organized as follows. Sections \ref{sec:hsiang} and \ref{sec:examples} contain the basic identities and the examples, and Section \ref{sec:generalclasses} the background on pseudocomposition, admissible cubic and projectively Jordan algebras. Sections \ref{sec:fusion}--\ref{sec:hiddenjordan} develop the Peirce decomposition and prove Theorem \ref{thmB}, Section \ref{sec:submaximalproofs} proves Theorem \ref{thmA} and the classification, Section \ref{sec:pj} describes derivations and idempotents of the submaximal algebras, and Section \ref{sec:nonexact} proves Theorem \ref{thmC}. The algebras of maximal Peirce complexity require different methods and will be considered elsewhere \cite{Fox-Tkachev-maximal}.

\subsection*{Notation and standing assumptions}\label{sec:not}
{\small
Throughout, all algebras are finite-dimensional and $\chr\fie\notin\{2, 3\}$, which is necessary for unproblematic polarization of forms of degree at most $4$. Most of the main results require moreover $\chr\fie\neq5$, and the operative assumptions on $\chr\fie$ are stated in each result. Although the small characteristic cases are interesting, their treatment would require substantially more space at the cost of obscuring the general structure of the arguments. Dimensions and Peirce numbers are integers. When they occur in identities in $\fie$, for instance through traces of multiplication operators, their images under the canonical map $\integer\to\fie$ are meant, so that an identity between them obtained from a trace is in general only a congruence modulo $\chr\fie$.
\begin{tabbing}
\hspace{32mm}\=\hspace*{120mm}\kill
$\fiet$\> the multiplicative group of invertible elements of $\fie$\\
$L(x)$\> the multiplication operator $L(x)y = xy$\\
$\alg_{x}(\al)$\> the $\al$-eigenspace $\ker (L(x) - \al \id_{\alg})$ of $L(x)$\\
$x^{k}$\> the power defined inductively by $x^{k} = xx^{k-1}$ (parentheses are omitted where possible)\\
$[x, y, z]$\> the associator $(xy)z - x(yz)$\\
$\idem(\alg)$, $\szero(\alg)$\> the sets of nonzero idempotents and of nonzero $2$-nilpotents of $\alg$\\
$\Aut(\alg)$, $\der(\alg)$\> the automorphism group and the Lie algebra of derivations of $\alg$\\
$\subalgebra{S}$\> the subalgebra of $\alg$ generated by a subset $S$\\
$\hur$\> a Hurwitz algebra, that is, a unital composition $\fie$-algebra\\
$\tau(x, y)$\> the Killing form $\tr L(x)L(y)$
\end{tabbing}
A metrized commutative algebra is \emph{Killing metrized} if its Killing form is a nonzero multiple of its metric; the Killing form does not change when the metric is rescaled, so this is the same as requiring that the metric can be normalized to equal the Killing form.
}

\section{Hsiang and \texorpdfstring{$\infty$}{infinity}-Hsiang algebras}\label{sec:hsiang}
This section recalls the passage from cubic minimal cones to Hsiang algebras and collects the identities used throughout.

\subsection{Metrized commutative algebras}
An \emph{algebra} means a finite-dimensional $\fie$-vector space $\alg$ equipped with a bilinear map $\mlt:\alg \times \alg \to \alg$. (In \cite{Loday-Vallette} this is called a \emph{magmatic algebra}.) The left and right \emph{multiplication endomorphisms} $L, R:\alg \to \eno_{\fie}(\alg)$ are defined by $L(x)y = x\mlt y= R(y)x$. A $\fie$-algebra is \emph{trivial} if its multiplication $\mlt$ is identically zero as a tensor, meaning that $L(x)= 0$ for all $x \in \alg$. If $\chr \fie \neq 2$ a commutative $\fie$-algebra is trivial if and only if $x^{2} = 0$ for all $x \in \alg$.
Throughout the paper, when the relevant product $\mlt$ is clear from context, the notation indicating it is omitted and the product of elements $x, y\in \alg$ is indicated by juxtaposition, $xy$, instead of $x\mlt y$. The notation $\mlt$ is used when it helps distinguish various different products under consideration. The iterated powers of $x$ are defined by $x^{k+1} = x(x^{k}) = L(x)x^{k}$ where $L(x)y = xy$.

A commutative algebra $(\alg, \mlt)$ is \emph{metrized} if it is equipped with a nondegenerate symmetric bilinear form (a \emph{metric}) $h \in S^{2}\alg^{\ast}$ that is \emph{invariant}, meaning that the trilinear form $h(x\mlt y, z)$ satisfies
\begin{align}\label{eq:u1}
h(x\mlt y, z) = h(x, y\mlt z)
\end{align}
so is completely symmetric.

Over a field of characteristic relatively prime to $6$, polarization yields a bijective correspondence between metrized commutative algebras $(\alg, \mlt, h)$ and metrized cubic spaces $(\alg, h, P)$, where the cubic form $P$ associated with $(\alg, \mlt, h)$ is defined by $P(x) = h(x\mlt x, x)$. The condition that a level set of $P$ have mean curvature zero is a partial differential equation involving the first three derivatives of $P$, and so expressible entirely in terms of the data $(\alg, h, \mlt)$. A \emph{metrized cubic $\fie$-space} is a triple $(\alg, h, P)$ comprising a finite-dimensional $\fie$-vector space $\alg$, a nondegenerate symmetric bilinear form $h$ on $\alg$, and a cubic form $P$ on $\alg$. A morphism of metrized cubic $\fie$-spaces $\phi:(\alg, h, P) \to (\bar{\alg}, \bar{h}, \bar{P})$ is a $\fie$-linear map $\phi:\alg \to \bar{\alg}$ such that $\phi^{\ast}(\bar{h}) = h$ and $\phi^{\ast}(\bar{P}) = P$. In particular, an isomorphism of metrized cubic $\fie$-spaces is a linear isomorphism preserving both the metric and the cubic form. A metrized commutative $\fie$-algebra $(\alg, \mlt, h)$ determines the metrized cubic $\fie$-space $(\alg, \mlt, P)$ where $P(x) = h(x\mlt x, x)$ is the cubic form associated with the trilinear form $h(x\mlt y, z)$, called the \emph{cubic form} of $(\alg, \mlt, h)$. A metrized cubic $\fie$-space $(\alg, h, P)$ determines the metrized commutative algebra $(\alg, \mlt, h)$ with $\mlt$ defined by $h(x, y\mlt z)  = t_{P}(x, y, z)$, where the associated trilinear form $b_{P}:\ste \times \ste \times \ste \to \fie$ is defined by
\begin{align}\label{eq:u2}
b_{P}(x, y, z) = P(x + y + z) - P(x + y) - P(y + z) - P(z + x) + P(x) + P(y) + P(z).
\end{align}
These constructions are inverse up to a factor of $6$, so when $\chr \fie \notdivides 6$, establish a bijection between metrized commutative $\fie$-algebras and metrized cubic $\fie$-spaces. Moreover, this correspondence respects isomorphisms, so isometric algebra isomorphism classes of metrized commutative $\fie$-algebras correspond to isomorphism classes of metrized cubic $\fie$-spaces. In simpler terms, the $O(h)$-orbit of $P$ determines the associated $(\alg, \mlt, h)$ up to isometric isomorphism. When $\fie$ is the real field $\rea$, metrized commutative $\rea$-algebras can be studied by applying techniques from analysis and invariant theory to the associated cubic form \cite{Fox-cubicpoly, Nadirashvili-Tkachev-Vladuts, Tkachev-jordan}.

Many of the structural features of the metrized commutative algebra are encoded by properties of its cubic form. For example:
\begin{itemize}
\item The endomorphism determined by the Hessian of $P$ and the metric $h$ is the multiplication endomorphism of the algebra.
\item The critical points of the restriction of $P$ to a nonzero level set of the quadratic form determined by the metric generate $1$-dimensional subalgebras.
\item Among the zeros of $P$ are $2$-nilpotents and elements $x$ whose square $x^{2}$ generates a one-dimensional subalgebra transverse to the span of $x$.
\end{itemize}

\subsection{From cubic mean curvature zero hypersurfaces to Hsiang algebras}\label{sec:cubicmeancurvature}
An $n$-dimensional Euclidean space means an $n$-dimensional real vector space $\alg$ equipped with a Euclidean (positive definite) metric. An $(n-1)$-dimensional Euclidean sphere $\sphere^{n-1}$ means the set of unit vectors in an $n$-dimensional Euclidean vector space. A smoothly immersed submanifold $M$ of $\sphere^{n-1}$ has mean curvature zero if and only if for the cone over it $\cone(M) = \{tp: (p, t) \in M \times [0, \infty)\}$ the subset $\cone(M) \setminus \{0\}$ has mean curvature zero \cite{Simons}. A subset of Euclidean space is real algebraic if it is the zero set of a homogeneous polynomial $F$. The nonsingular locus of a real algebraic set comprises the points where the differential $dF$ is not zero. A subset of a Euclidean sphere is real algebraic of degree $k$ if the cone over it is contained in the zero set of a degree $k$ homogeneous polynomial $F$. A real algebraic subset of a sphere has mean curvature zero if its nonsingular locus does. In particular, a cubic real algebraic mean curvature zero hypersurface in a Euclidean sphere is completely determined by the purely algebraic data comprising a real vector space $\alg$, a Euclidean inner product $h$, and a homogeneous cubic form $P$. The polarization of $P$ determines a trilinear form and via the nondegeneracy of the metric $h$ this determines a commutative multiplication $\mlt$ such that the trilinear form is $h(x\mlt y, z)$ and $P(x) = h(x\mlt x, x)$. Conversely the triple $(\alg, h, \mlt)$ determines $P$ and so a mean curvature zero hypersurface in the $h$-unit sphere. Because $dP$ vanishes exactly when $x \mlt x = 0$, the singular locus of $P$ comprises the $2$-nilpotents of the associated algebra.

For a smooth function $F:\alg \to \rea$ define
\begin{align}\label{eq:u3}
\begin{aligned}
\minop(F) &= |D F|^{2}\lap F - \tfrac{1}{2}\lb D F, D|D F|^{2}\ra.
\end{aligned}
\end{align}
where $D$ is the Levi-Civita connection of the constant metric $h$ and the norm and the Laplacian are those determined by $h$. At regular points of $F^{-1}(r)$, its mean curvature is $\tfrac{1}{n-1}|DF|^{-3}\minop(F)$. It follows \cite[Lemma $2.2$]{Perdomo-algebraiccmc} from an appropriate variant of the real nullstellensatz that if $F$ is an irreducible polynomial and $F^{-1}(0)$ has mean curvature zero then there is a polynomial $B:\alg \to \rea$ such that
\begin{align}\label{minimal}
\minop(F) = BF.
\end{align}
If $F$ is moreover homogeneous of degree $k > 1$ then $B$ is homogeneous of degree $2k - 4$. When $k = 1$ solutions are simply cones over equatorial spheres, while when $k = 2$ and solution is orthogonally equivalent to a cone over a product of spheres of dimensions $p-1$ and $q -1 = n-p-1$ having respective radii $\sqrt{p-1}$ and $\sqrt{q-1}$ \cite[Observation $4$]{Hsiang}.

A special case of \eqref{minimal} is to require $B$ to have some prespecified form, for example that it be an orthogonally invariant polynomial.
The cubic case $k = 3$ is special because in this case the auxiliary polynomial $B$ is quadratic and in this case the \emph{radial} special case of $\minop(F) = BF$  is distinguished by requiring that $B$ be a nonzero multiple $-\theta h(x, x)$, $\theta\in \fiet$, of the quadratic form associated with the metric $h$. For a cubic homogeneous polynomial $P$, expressing the equations $\minop(P) = BP$ and $\minop(P) = -\theta h(x, x) P$ in terms of the metrized commutative algebra $(\alg, \mlt, h)$ corresponding with the metrized cubic space $(\alg, h, P)$ yields the non-radial and radial Hsiang equations of Definition \ref{hsiangdefined} below. These algebraic equations however make sense with no conditions on the ground field and no supposition that the metric be anisotropic.

\begin{definition}\label{hsiangdefined}
A \emph{non-radial Hsiang algebra} is a nontrivial metrized commutative $\fie$-algebra $(\alg, \lb\dum, \dum \ra)$ for which there is a symmetric bilinear form $b \in S^{2}\alg^{\ast}$ such that
\begin{align}\label{nrh1}
&0  = \lb x^{2}, x^{3}\ra - b(x, x)\lb x, x^{2}\ra  - \lb x^{2}, x^{2}\ra\tr L(x), && \text{for all}\,\, x \in \alg.
\end{align}
A \emph{(radial) Hsiang} algebra is a nontrivial metrized commutative $\fie$-algebra $(\alg, \lb\dum, \dum \ra)$ that is Hsiang with $b = \theta \lb\dum, \dum \ra$ for some $\theta \in \fiet$, so that
\begin{align}\label{radialhsiang}
&0  = \lb x^{2}, x^{3}\ra - \theta \lb x, x \ra\lb x, x^{2}\ra  - \lb x^{2}, x^{2}\ra\tr L(x), && \text{for all}\,\, x \in \alg.
\end{align}
In this case $\theta$ is called the \emph{Hsiang constant}.
\end{definition}
The radial case arises by imposing the natural restriction that the bilinear form $b$ be invariant under the orthogonal group of the metric $h$.

The convention in what follows is that \emph{Hsiang algebra} refers to a radial Hsiang algebra, while the qualifier \emph{non-radial} is used when such generality is intended.

Because of the nondegeneracy and invariance of the metric (and because $\chr\fie \notdivides 5$, which is needed to recover \eqref{radialhsiang} from its polarization by Euler's identity), the radial Hsiang identity \eqref{radialhsiang} is equivalent to the quartic identity
\begin{align}\label{radialhsiangb}
\begin{aligned}
0 & =  (x^{2})^{2} + 4x^{4}- 2\theta \lb x, x^{2}\ra x - 3\theta\lb x, x \ra x^{2} - 4\tr L(x)  x^{3} - \lb x^{2}, x^{2}\ra \ell,
\end{aligned}
\end{align}
where the \emph{trace vector} $\trl\in\alg$ is defined by
\begin{align}\label{tracevectordefined}
\lb \trl, x\ra = \tr L(x) \qquad\text{for all}\,\, x \in \alg.
\end{align}
Were it simply postulated, the meaning of \eqref{radialhsiangb} would be quite opaque.

\begin{definition}
A commutative algebra is \emph{exact} if its multiplication endomorphisms are trace-free, $\tr L(x) = 0$ for all $x \in \alg$ (this condition is called \emph{harmonic} in \cite{Nadirashvili-Tkachev-Vladuts}).
\end{definition}
A metrized commutative algebra is exact if and only if the trace vector $\trl$ of \eqref{tracevectordefined} vanishes.

\subsection{\texorpdfstring{$\infty$}{infinity}-Hsiang algebras}\label{sec:inftyhsiang}
A subalgebra of a Hsiang algebra need not be Hsiang. The issue is that the restriction of $\tr L$ to a subalgebra need not equal the trace of the multiplication endomorphism in the subalgebra. In particular, a subalgebra of an exact Hsiang algebra need not be exact.

The main technical reason for considering the
$\infty$-Hsiang algebras of Definition
\ref{inftyhsiangdefined} is that their defining identity
is inherited by subalgebras. In particular, it is
satisfied by exact Hsiang algebras and all their subalgebras.

\begin{definition}\label{inftyhsiangdefined}
A \emph{non-radial $\infty$-Hsiang algebra} is a nontrivial metrized commutative $\fie$-algebra $(\alg, \lb\dum, \dum \ra)$ for which there is a symmetric bilinear form $b \in S^{2}\alg^{\ast}$ such that
\begin{align}\label{nrhi1}
&0  = \lb x^{2}, x^{3}\ra - b(x, x)\lb x, x^{2}\ra, && \text{for all}\,\, x \in \alg.
\end{align}
A \emph{(radial) $\infty$-Hsiang algebra} is a nontrivial metrized commutative $\fie$-algebra that is $\infty$-Hsiang with $b = \theta \lb\dum, \dum \ra$ for some $\theta \in \fiet$, so that
\begin{align}\label{radialinftyhsiang}
&0  = \lb x^{2}, x^{3}\ra - \theta \lb x, x\ra\lb x, x^{2}\ra, && \text{for all}\,\, x \in \alg. \tag{H}
\end{align}
In this case $\theta$ is called the \emph{Hsiang constant}.
\end{definition}

By definition, an exact Hsiang algebra is an $\infty$-Hsiang algebra. However, there exist $\infty$-Hsiang algebras that are not Hsiang (because they are not exact). 
The identity \eqref{radialinftyhsiang} is inherited by
arbitrary subalgebras. Consequently, a metrically
nondegenerate subalgebra of a radial $\infty$-Hsiang
algebra is either trivial or is itself a radial
$\infty$-Hsiang algebra. Both possibilities occur.
In particular, every
metrically nondegenerate nontrivial subalgebra of an exact Hsiang algebra
is a radial $\infty$-Hsiang algebra, although such a subalgebra need not be a Hsiang algebra
(see \ref{6su6} of Section \ref{sec:twisted3}).

Hsiang algebras arise in connection with finding polynomial solutions to the mean curvature zero equation for hypersurfaces in spheres. This is a nonlinear partial differential equation whose top order part is given in terms of the Laplacian. The $\infty$-Hsiang algebras arise in a corresponding manner from the search for polynomial solutions of the $\infty$-Laplacian equation.

For $p > 0$ the $p$-Laplacian is defined by
\begin{align}\label{plaplacian}
\lap_{p}(F) = \div(|dF|^{p-2}dF) = |dF|^{p-4}\left(|dF|^{2}\lap F + (p-2)\hess F(\nabla F, \nabla F)\right),
\end{align}
where $\div$ is the divergence operator determined by the
metric $h$ \cite{Evans}. The operator $\minop$ can be written
in terms of the $1$-Laplacian as
$\minop(F)=|dF|^{3}\lap_{1}(F)$.
Dividing \eqref{plaplacian} by $(p-2)|dF|^{p-4}$ and
letting $p\to\infty$ yields the $\infty$-Laplacian
\begin{align}\label{infplaplacian}
\lap_{\infty}F
  = \hess F(\nabla F,\nabla F),
\end{align}
where $\lb\nabla F,\dum\ra=dF$.
Unlike the normalized $\infty$-Laplacian
$|dF|^{-2}\lap_{\infty}F$, the operator
\eqref{infplaplacian} is defined also at critical points.

For a homogeneous cubic polynomial $P$, the requirement
that $\lap_{\infty}P$ be a quadratic multiple of $P$ (so vanishes along $P^{-1}(0)$)
yields the $\infty$-Hsiang equations of Definition
\ref{inftyhsiangdefined}. In particular, a solution of
these equations yields a cubic form $P$ such that
$\lap_{\infty}P$ vanishes along $P^{-1}(0)$, although
$P$ itself need not be $\infty$-harmonic.
The analogous divisibility condition for
$|dP|^{4-p}\lap_{p}(P)$, for $p\in(1,\infty)$,
$p\neq2$, yields the more general $\be$-Hsiang equations
of Definition \ref{betahsiangdefined} in
Section \ref{app:beta}, where $\be=1/(2-p)$.
This provides an analytic motivation for studying these equations that is independent of their appearance in relation to subalgebras of Hsiang algebras.

\begin{lemma}\label{basechangelemma}
Suppose $\chr\fie\notdivides 30$. Let $\alg$ be a radial $\infty$-Hsiang $\fie$-algebra with Hsiang constant $\theta$ and trace vector $\trl$, and let $\fiel/\fie$ be a field extension. Then $\bar{\alg} = \alg\tensor_{\fie}\fiel$, equipped with the $\fiel$-bilinear extensions of the multiplication and the metric, is a radial $\infty$-Hsiang $\fiel$-algebra with Hsiang constant $\theta$ and trace vector $1\tensor \trl$. If $e \in \idem(\alg)$, then $1\tensor e\in \idem(\bar{\alg})$ and $\bar{\alg}_{1\tensor e}(\la) = \fiel\tensor_{\fie}\alg_{e}(\la)$ for all $\la$.
\end{lemma}
\begin{proof}
Because $2$, $3$, and $5$ are invertible in $\fie$, the identity \eqref{radialinftyhsiang} is equivalent to the vanishing of its full polarization, which is a multilinear identity, and so holds in $\bar{\alg}$. For $x \in \alg$ there holds $\tr L_{\bar{\alg}}(1\tensor x) = \tr L(x) = \lb 1 \tensor \trl, 1\tensor x\ra$, and both sides are $\fiel$-linear, so $1\tensor \trl$ is the trace vector of $\bar{\alg}$. The last claim follows from $L_{\bar{\alg}}(1\tensor e) = \id\tensor L(e)$.
\end{proof}

In what follows the linear form $x\mapsto\lb\trl, x\ra = \tr L(x)$ determined by the trace vector $\trl$ of \eqref{tracevectordefined} is denoted by the same letter, $\trl(x) = \lb\trl, x\ra = \tr L(x)$.

\subsection{Basic identities}\label{sec:identit}
Throughout this subsection $\alg$ is a radial $\infty$-Hsiang algebra over a field satisfying $\chr \fie \notdivides 30$ and having Hsiang constant $\theta \in \fiet$. This includes as a special case the exact radial Hsiang algebras. Polarizing \eqref{radialinftyhsiang} successively and using the nondegeneracy of the metric yields the identities \eqref{erh2}--\eqref{erh5} below, valid for all $x, y, z, w \in \alg$, together with their operator forms \eqref{erh3b} and \eqref{erh4b}. They are used constantly and are referred to by these names. The same identities for the more general $\be$-parametric Hsiang algebras are derived in Section \ref{app:beta} below.
\begin{align}
&\begin{aligned}\label{erh2}
0 &=   (x^{2})^{2} + 4 x^{4}- 2\theta \lb x, x^{2}\ra x - 3\theta\lb x, x \ra x^{2},
\end{aligned}\tag{H1}\\
&\begin{aligned}\label{erh3}
0 &=  2x^{2}(xy) + 2x^{3}y + 2x(x^{2}y) + 4x(x(xy)) \\
&\quad - 3\theta \scalh{x^{2}}{y} x - \theta \scalh{x}{x^{2}} y - 3\theta
\scalh{x}{y} x^{2} - 3\theta \scalh{x}{x} xy.
\end{aligned}\tag{H2}
\\
&\begin{aligned}\label{erh4}
0 &=  2x^{2}(yz) + 4(xy)(xz)
+ 2(x^{2}z)y + 2z(x^{2}y) + 4y(x(xz)) + 4z(x(xy)) \\
&\quad + 4x(y(xz)) + 4x((xy)z) + 4x(x(yz))
- 6\theta \lb xz, y\ra x \\
&\quad - 3\theta \lb x^{2}, y\ra z
- 3\theta \lb z, x^{2}\ra y
- 3\theta \lb y,z \ra x^{2} - 6\theta \lb x, y\ra xz
-6\theta \lb x, z \ra xy - 3\theta \lb x, x \ra yz.
\end{aligned}\tag{H3}
\\
&
\begin{aligned}\label{erh5}
0 &=   (xy)(zw) +  (yz)(xw) +  (zx)(yw) \\
&\quad +  x(y(zw)) +  y(x(zw)) +  x(z(wy)) +  z(x(yw)) +  x(w(yz))+  w(x(yz))\\
&\quad +  y(z(wx))+  z(y(wx)) +  y(w(xz)) +  w(y(zx)) +  z(w(xy)) +  w(z(xy))\\
&\quad - \tfrac{3}{2}\theta \left(\lb wz, y\ra  x + \lb xz, y\ra  w
+ \lb xw, y\ra  z
+ \lb z, xw\ra  y\right)
\\&\quad - \tfrac{3}{2}\theta\left(
\lb y, z \ra xw + \lb x, y\ra zw + \lb x, z \ra yw
+ \lb y, w \ra xz + \lb z, w \ra xy + \lb x, w \ra yz\right).
\end{aligned}\tag{H4}
\end{align}
Taking $z = x$ and $w = y$ in \eqref{erh5} yields
\begin{align}\label{erh5contracted}
\begin{aligned}
0 & =  2(xy)^{2} + x^{2}y^{2} + 4x(y(xy)) + 4y(x(yx)) + 2x(xy^{2}) + 2y(yx^{2})\\
&\quad - 3\theta \left(\lb x, y^{2}\ra  x + \lb y, x^{2}\ra  y \right)- \tfrac{3}{2}\theta\left(
\lb x, x \ra y^{2} + \lb y, y\ra x^{2} + 4\lb x, y \ra xy\right).
\end{aligned}
\end{align}

The identity \eqref{erh4} is equivalent to
\begin{align}\label{erh4b}
\begin{aligned}
0 & = 2L(x^{2})L(y)  + 2L(y)L(x^{2}) + 4L(xy)L(x) + 4L(x)L(xy)  \\
&\quad  + 4L(y)L(x)^{2} + 4L(x)L(y)L(x)+ 4L(x)^{2}L(y) + 2L((x^{2})y) + 4L(x(xy))\\
&\quad - 6\theta \lb x, y \ra L(x) - 3\theta \lb x, x \ra L(y)  - 3\theta \lb x^{2}, y\ra \id_{\alg} \\
&\quad - 6\theta x\tensor \lb xy, \dum \ra - 3\theta y \tensor \lb x^{2}, \dum \ra
-3\theta x^{2}\tensor \lb y, \dum \ra  - 6\theta xy \tensor \lb x, \dum \ra.
\end{aligned}\tag{H3$'$}
\end{align}
\begin{lemma}\label{Linjectivelemma}
Suppose $\chr \fie \!\notdivides\! 6$. For a radial $\infty$-Hsiang algebra, $L:\alg \to \eno(\alg)$ is injective.
\end{lemma}

\begin{proof}
Suppose $L(x) = 0$. By \eqref{erh4b}, $0 = -3\theta \lb x, x \ra L(y)$ for all $y \in \alg$. Because by definition the multiplication of an $\infty$-Hsiang algebra is nontrivial, there is $y \in \alg$ such that $L(y) \neq 0$, so it must be that $\lb x, x \ra =0$.
By the nondegeneracy of the metric, there is $y \in \alg$ such that $\lb x, y \ra \neq 0$. In \eqref{erh3} with the roles of $x$ and $y$ interchanged this yields
\begin{align}\label{erh3Lx}
\begin{aligned}
0
&=  - \theta \lb y, y^{2}\ra x - 3\theta \lb x, y\ra y^{2},
\end{aligned}
\end{align}
so that $y^{2} = \la x$ where $\la = -\tfrac{1}{3}\tfrac{\lb y, y^{2}\ra}{\lb x, y\ra}$. When $y^{2} = \la x$ is substituted into \eqref{erh3Lx}, because $\lb x, y \ra \neq 0$ there results $0 = 4\theta \la x$, so $\la = 0$ and hence $y^{2} = 0$. In \eqref{erh4b} with the roles of $x$ and $y$ interchanged this yields $0 =  -6\theta \lb x, y\ra L(y)$, so that $L(y) = 0$. In \eqref{erh5} this yields $0 = -\theta\lb x, y\ra zw$ for all $z, w \in \alg$, and, again because $\lb x, y \ra \neq 0$, this implies the multiplication on $\alg$ is trivial, contrary to hypothesis.
\end{proof}

\begin{lemma}
Suppose $\chr \fie \!\notdivides\! 30$. In an $n$-dimensional radial $\infty$-Hsiang $\fie$-algebra any element $x$ satisfies:
\begin{align}\label{erh3b}
\begin{aligned}
0 & =4L(x)^{3} + 2L(x)L(x^{2}) + 2L(x^{2})L(x) + 2L(x^{3}) - 3\theta \lb x, x \ra L(x)- \theta \lb x, x^{2}\ra \Id_{\alg}\\
&\quad - 3\theta\left( x\tensor \lb x^{2}, \dum\ra + x^{2}\tensor \lb x, \dum \ra \right),
\end{aligned}\tag{H2$'$}
\end{align}
\begin{align}
\label{tracederh3b}
0 & = 4\tr L(x)^{3} + 4\tr L(x^{2})L(x) + 2\tr L(x^{3}) - (n+ 6)\theta \lb x, x^{2}\ra   - 3\theta \lb x, x \ra\tr L(x),\\
\label{hsiangcommutatoridentity}
0 &= [L(x), L(x^{3})] + [L(x)^{2}, L(x^{2})] + \tfrac{3}{2}\theta\left(x\tensor \lb x^{3}, \dum \ra - x^{3}\tensor \lb x, \dum \ra\right).
\end{align}
\end{lemma}
\begin{proof}
The identity \eqref{erh3} is equivalent to \eqref{erh3b}. Tracing \eqref{erh3b} yields  \eqref{tracederh3b}.
The commutator of \eqref{erh3b} with $L(x)$ simplifies to yield \eqref{hsiangcommutatoridentity}.
\end{proof}

For an exact radial Hsiang algebra \eqref{tracederh3b} becomes
\begin{align}\label{tracedexacterh3b}
\begin{aligned}
(n+ 6)\theta \lb x, x^{2}\ra  & = 4\tr L(x)^{3} + 4\tr L(x^{2})L(x),
\end{aligned}
\end{align}
so that the cubic form is a trace-form if $\chr \fie \notdivides n+6$.
This exhibits a special feature of exact radial Hsiang algebras among all radial $\infty$-Hsiang algebras.

\subsection{Idempotents}\label{sec:idempotents}
The conclusions of Corollary \ref{inftyhidemcorollary} on the Peirce decomposition are basic to all that follows that in the rest of the text and they often are used without comment.

\begin{corollary}\label{inftyhidemcorollary}
Suppose $\chr \fie \notdivides 30$. Let $\alg$ be a radial $\infty$-Hsiang algebra with Hsiang constant $\theta \in \fiet$. For any $e \in \idem(\alg)$ there holds
\begin{align}\label{inftyhidem}
\begin{aligned}
0 & = 4L(e)^{3} + 4L(e)^{2} - L(e) - \id_{\alg} - 6\theta e\tensor \lb e, \dum\ra \\
& = (2L(e) - \id_{\alg})(2L(e) + \id_{\alg})(L(e) + \id_{\alg}) - 6\theta e\tensor \lb e, \dum\ra,
\end{aligned}
\end{align}
and:
\begin{enumerate}[label=\textnormal{(Pr\arabic*)}]
\item $\theta \lb e, e \ra = 1$.
\item $L(e)$ is invertible and diagonalizable with eigenvalues contained in $\{1, -1, -\tfrac12, \tfrac12\}$.
\item The eigenvalue $1$ of $L(e)$ has multiplicity $1$.
\item The metric is nondegenerate on each of the eigenspaces $\alg_{e}(\al) = \ker(L(e) - \al \id_{\alg})$ for $\al \in \{1, -1, -\tfrac12, \tfrac12\}$ and these eigenspaces are pairwise orthogonal.
\end{enumerate}
\end{corollary}
\begin{proof}
Taking $x = e$ in \eqref{erh2} yields $5(1 - \theta\lb e, e\ra)e = 0$, so $\theta\lb e, e\ra = 1$ because $\chr\fie \neq 5$. Taking $x = e$ in \eqref{erh3b} and using $\theta\lb e, e\ra = 1$ yields \eqref{inftyhidem}. Because $\theta \lb e, e \ra = 1$, $\lb e, e \ra \neq 0$, so the orthocomplement $\eperp$ of $\fie\{e\}$ is transverse to $\fie\{e\}$. By the invariance of $\lb\dum, \dum \ra$, $L(e)$ preserves $\eperp$. By \eqref{inftyhidem} the minimal polynomial of the restriction to $\eperp$ divides $(2t + 1)(2t - 1)(t + 1)$, so is diagonalizable with eigenvalues contained in $\{-1,-\tfrac12, \tfrac12\}$. If $\al$ and $\be$ are distinct and $x \in \alg_{e}(\al)$ and $y \in \alg_{e}(\be)$, then $\al \lb x, y \ra = \lb ex, y\ra = \lb x, ey \ra = \be \lb x, y\ra$ implies $\lb x, y \ra = 0$. If $0 \neq x \in \alg_{e}(\al)$ then, by the nondegeneracy of the metric there is $y \in \alg$ such that $\lb x, y \ra = 1$ and by the preceding remark $y$ can be replaced by its projection on $\alg_{e}(\al)$, so the metric is nondegenerate on $\alg_{e}(\al)$.
\end{proof}

\begin{corollary}\label{anisotropicelementcorollary}
Suppose $\chr \fie \notdivides 30$ and let $e \in \idem(\alg)$ in a radial $\infty$-Hsiang algebra $\alg$. If $\dim \alg_{e}(\al) > 0$ then there is $x \in \alg_{e}(\al)$ such that $\lb x, x \ra \neq 0$.
\end{corollary}

\begin{proof}
By Corollary \ref{inftyhidemcorollary} the restriction of the metric to $\alg_{e}(\al)$ is nondegenerate. The claim follows.
\end{proof}

\begin{lemma}
Suppose $\chr \fie \!\notdivides\! 30$. In radial $\infty$-Hsiang $\fie$-algebra any $e \in \idem(\alg)$ satisfies
\begin{align}\label{idempotenttracederh3b}
\begin{aligned}
0 & = 4\tr L(e)^{3} + 4\tr L(e)^{2} -\tr L(e)  - (n+ 6) .
\end{aligned}
\end{align}
\end{lemma}
\begin{proof}
By Corollary \ref{inftyhidemcorollary}, \eqref{tracederh3b} becomes \eqref{idempotenttracederh3b}.
\end{proof}

Although very simple, Lemma \ref{radialpeircecomplexityonelemma} can be understood as characterizing radial $\infty$-Hsiang algebras containing an idempotent having Peirce complexity having the minimal value $1$.
\begin{lemma}\label{radialpeircecomplexityonelemma}
Suppose $\chr \fie \!\notdivides\! 30$. A radial $\infty$-Hsiang $\fie$-algebra that contains a unit is $1$-dimensional and isomorphic with $\fie$ metrized by $\lb x, x \ra = \theta^{-1} x^{2}$ for some $\theta \in \fiet$.
\end{lemma}

\begin{proof}
If $e$ is a unit, $L(e)$ is the identity, so $\alg = \alg_{e}(1)$, and $\alg_{e}(1) = \fie\{e\}$ by Corollary \ref{inftyhidemcorollary}. Hence $\alg = \fie\{e\}$, and $\theta\lb e, e\ra = 1$ by the same corollary.
\end{proof}

If $\alg$ contains a nonzero idempotent $e$ and $\chr \fie \notdivides 30$, then $L(e)$ is invertible by Corollary \ref{inftyhidemcorollary}, so were $L(x)$ identically zero then $x \in \ker L(e)$ and hence $x = 0$. Lemma \ref{Linjectivelemma} obtains the same conclusion without supposing the existence of a nonzero idempotent. The hypothesis on $\chr \fie$ is weaker as well, because it uses only the identities \eqref{erh3}, \eqref{erh5}, and \eqref{erh4b}, which are valid if $\chr \fie \!\notdivides\! 6$.

Theorem \ref{thm:simplegeneral} is a sharpening of \cite[Lemma $3.7$]{Fox-stsalgebra}, which obtains the same conclusion for an algebra spanned by anisotropic idempotents $a$ such that $L(a)$ is diagonalizable with $1$ an eigenvalue of multiplicity one. Here a single such idempotent suffices, its anisotropy is automatic, and there is no restriction on the characteristic.

For a metrized commutative algebra $(\alg, \lb \dum, \dum \ra)$, a subspace $S \subset \alg$ is \emph{metrically nondegenerate} if $S \cap S^{\perp} = \{0\}$.

\begin{theorem}\label{thm:simplegeneral}
Let $(\alg, \lb \dum, \dum \ra)$ be a metrized commutative $\fie$-algebra and let $e \in \alg$ be a nonzero idempotent such that $L(e)$ is diagonalizable and $\alg_{e}(1) = \fie\{e\}$. Then:
\begin{enumerate}[label=$(\arabic*)$, ref=(\arabic*)]
\item\label{simplegeneral1} $e$ is anisotropic, $\lb e, e \ra \neq 0$.
\item\label{simplegeneral2} Every ideal $I$ of $\alg$ either contains $e$ or is contained in $\ker L(e)$.
\item\label{simplegeneral3} If $L(e)$ is invertible, then every nonzero ideal of $\alg$ contains $e$. Consequently $\alg$ is simple, $\alg$ is indecomposable, and every ideal of $\alg$ is metrically nondegenerate; in particular $\alg$ contains no nonzero ideal $J$ with $J^{2} = \{0\}$.
\end{enumerate}
\end{theorem}

\begin{proof}
Because $L(e)$ is self-adjoint and diagonalizable, $\alg = \bigoplus_{\al}\alg_{e}(\al)$ is an orthogonal direct sum of the eigenspaces of $L(e)$, so the restriction of $\lb \dum, \dum \ra$ to each eigenspace is nondegenerate. Applied to $\alg_{e}(1) = \fie\{e\}$ this gives \ref{simplegeneral1}.

Let $I \subset \alg$ be an ideal. Suppose first $I \subset \fie\{e\}^{\perp}$. For $x \in I$ and $y \in \alg$, $xy \in I$, so by the invariance of the metric
\begin{align}\label{simplegeneralkey}
\lb L(e)x, y \ra = \lb x, ey \ra = \lb xy, e \ra = 0 .
\end{align}
Since $y$ is arbitrary, $L(e)x = 0$; hence $I \subset \ker L(e)$. Suppose instead there is $x \in I$ with $\lb x, e \ra \neq 0$. Let $\al_{1}, \dots, \al_{k}$ be the eigenvalues of $L(e)$ different from $1$ and let $Q = \prod_{i}(L(e) - \al_{i}\id)$. Then $(L(e) - \id)Q = 0$, so $Qx \in \alg_{e}(1) = \fie\{e\}$, say $Qx = \rho e$. As $Q$ is self-adjoint,
\begin{align}\label{eq:u4}
\rho \lb e, e \ra = \lb Qx, e \ra = \lb x, Qe \ra = \prod_{i}(1 - \al_{i})\lb x, e \ra \neq 0 ,
\end{align}
so $\rho \neq 0$ and $e = \rho^{-1}Qx \in I$. This proves \ref{simplegeneral2}.

If $L(e)$ is invertible, then $\ker L(e) = \{0\}$, so by \ref{simplegeneral2} every nonzero ideal $I$ contains $e$, and then $\alg = L(e)\alg \subset I$. Hence the only ideals are $\{0\}$ and $\alg$, and $\alg^{2} \ni e^{2} = e$ is nonzero, so $\alg$ is simple and a fortiori indecomposable; the ideals $\{0\}$ and $\alg$ are metrically nondegenerate. This proves \ref{simplegeneral3}.
\end{proof}

\begin{corollary}\label{thm:simple}
Suppose $\chr \fie \notdivides 30$. Let $\alg$ be a radial $\infty$-Hsiang $\fie$-algebra. If there is a field extension $\fiel/\fie$ such that $\alg\tensor_{\fie}\fiel$ contains a nonzero idempotent, then every nonzero ideal of $\alg \tensor_{\fie}\fiel$ contains every nonzero idempotent of $\alg\tensor_{\fie}\fiel$, every ideal of $\alg$ is metrically nondegenerate, and $\alg$ is simple.
\end{corollary}

\begin{proof}
The identity \eqref{radialinftyhsiang} is polynomial in $x$ and the $\fiel$-bilinear extension of the metric is nondegenerate, so $\alg\tensor_{\fie}\fiel$ is a radial $\infty$-Hsiang $\fiel$-algebra. Let $e \in \idem(\alg\tensor_{\fie}\fiel)$. By Corollary \ref{inftyhidemcorollary}, $L(e)$ is diagonalizable with spectrum contained in $\{1, -1, -\tfrac12, \tfrac12\}$ and $\alg_{e}(1) = \fiel\{e\}$; since $\chr \fie \notdivides 30$ these eigenvalues are nonzero, so $L(e)$ is invertible. Theorem \ref{thm:simplegeneral}\ref{simplegeneral3} shows that every nonzero ideal of $\alg\tensor_{\fie}\fiel$ contains $e$ and that $\alg\tensor_{\fie}\fiel$ is simple. If $I$ is an ideal of $\alg$ then $I\tensor_{\fie}\fiel$ is an ideal of $\alg\tensor_{\fie}\fiel$, and $(I \cap I^{\perp})\tensor_{\fie}\fiel \subset (I\tensor_{\fie}\fiel) \cap (I\tensor_{\fie}\fiel)^{\perp}$, so $I \cap I^{\perp} = \{0\}$ and $I \in \{\{0\}, \alg\}$.
\end{proof}

The trace vector \eqref{tracevectordefined} is constrained by every idempotent. Lemma \ref{tauhalflemma} is used in Section \ref{sec:nonexact} to show that non-exact radial $\infty$-Hsiang algebras have submaximal Peirce complexity.

\begin{lemma}\label{tauhalflemma}
Suppose $\chr\fie\notdivides 30$. For every $e \in \idem(\alg)$, $\trl$ is orthogonal to $\alg_{e}(\tfrac12)$.
\end{lemma}
\begin{proof}
Let $y \in \alg_{e}(\la)$ with $\la \in \{-1, -\tfrac12, \tfrac12\}$. Because $\theta\lb e, e\ra = 1$ and $\lb e, y\ra = 0$, taking $x = e$ in \eqref{erh4b} yields
\begin{align}\label{tauhalf1}
\begin{aligned}
0 & = (2 + 4\la)\left(L(e)L(y) + L(y)L(e)\right) + 4\left(L(y)L(e)^{2} + L(e)L(y)L(e) + L(e)^{2}L(y)\right)\\
&\quad + (4\la^{2} + 2\la - 3)L(y) - (6\la + 3)\theta\left( e\tensor \lb y, \dum \ra + y\tensor \lb e, \dum \ra\right).
\end{aligned}
\end{align}
For $\mu \in \{-1, -\tfrac12, \tfrac12\}$ let $P_{\mu}$ be the orthogonal projection onto $\alg_{e}(\mu)$. Then $P_{\mu}L(e) = L(e)P_{\mu} = \mu P_{\mu}$, while $P_{\mu}e = 0$ and $\lb e, P_{\mu}(\dum)\ra = 0$, so composing \eqref{tauhalf1} on both sides with $P_{\mu}$ yields
\begin{align}\label{tauhalf2}
0 = \left(12\mu^{2} + 4(1 + 2\la)\mu + 4\la^{2} + 2\la - 3\right)P_{\mu}L(y)P_{\mu}.
\end{align}
When $\la = \tfrac12$ the coefficient in \eqref{tauhalf2} equals $12\mu^{2} + 8\mu - 1$, which takes the values $3$, $-2$, and $6$ for $\mu = -1$, $\mu = -\tfrac12$, and $\mu = \tfrac12$. Hence $P_{\mu}L(y)P_{\mu} = 0$ for these $\mu$. As also $\lb ye, e \ra = \tfrac12\lb y, e\ra = 0$, it follows that $\lb \trl, y \ra = \tr L(y) = \theta\lb ye, e\ra + \sum_{\mu\in\{-1, -1/2, 1/2\}}\tr P_{\mu}L(y)P_{\mu} = 0$.
\end{proof}

\subsection{\texorpdfstring{$\be$}{beta}-parametric Hsiang algebras}\label{app:beta}\label{sec:basics}
Hsiang and $\infty$-Hsiang algebras can be treated simultaneously by introducing an auxiliary parameter $\be \in \fie$.

\begin{definition}\label{betahsiangdefined}
For $\be \in \fie$, a \emph{non-radial $\be$-parametric Hsiang algebra} is a nontrivial metrized commutative $\fie$-algebra $(\alg, \lb\dum, \dum \ra)$ for which there is a symmetric bilinear form $b \in S^{2}\alg^{\ast}$ such that
\begin{align}\label{nrhib1}
&0  = \lb x^{2}, x^{3}\ra - b(x, x)\lb x, x^{2}\ra  - \be \lb x^{2}, x^{2} \ra\tr L(x), && \text{for all}\,\, x \in \alg.
\end{align}
A \emph{(radial) $\be$-parametric Hsiang algebra} is a nontrivial metrized commutative $\fie$-algebra $(\alg, \lb\dum, \dum \ra)$ that is $\be$-parametric Hsiang with $b = \theta \lb\dum, \dum \ra$ for some $\theta \in \fiet$, so that
\begin{align}\label{rhib1}
&0  = \lb x^{2}, x^{3}\ra - \theta \lb x, x \ra\lb x, x^{2}\ra  - \be\lb x^{2}, x^{2} \ra\tr L(x), && \text{for all}\,\, x \in \alg.
\end{align}
\end{definition}
The case $\be = 0$ yields the $\infty$-Hsiang equations of Definition \ref{inftyhsiangdefined} and the case $\be = 1$ yields the Hsiang equations of Definition \ref{hsiangdefined}. The word \emph{radial} appears in parentheses because it habitually will be omitted so that \emph{$\be$-parametric Hsiang} means \emph{radial $\be$-parametric Hsiang} when not qualified by \emph{non-radial}.

One thinks of $\be$ as $1/(2-p)$, so that $\be = 1$ corresponds with $p = 1$ and $\be = 0$ corresponds with $p = \infty$. This reflects the relation between the $\be$-parametric Hsiang equations and the $p$-Laplacian described in the introduction.

Because the identity \eqref{rhib1} is not homogeneous in the metric, after rescaling the metric the Hsiang constant can be normalized to take any convenient value, for example $1$. Precisely, if $(\alg, \lb \dum, \dum \ra)$ is radial $\be$-parametric Hsiang with constant $\theta$, then, for $c \in \fiet$, $(\alg, c\lb \dum, \dum \ra)$ is radial $\be$-parametric Hsiang with constant $c^{-1}\theta$. However, because different values of $\theta$ arise naturally in examples it is convenient \emph{not} to make such a normalization and to retain $\theta$ as a parameter.

Because it is sometimes helpful to argue by extending scalars, it is useful to note that extending scalars preserves the $\be$-parametric Hsiang condition. Precisely, let $(\alg, \lb \dum, \dum \ra)$ be a $\be$-parametric Hsiang $\fie$-algebra with associated bilinear form $b \in S^{2}\alg^{\ast}$. For a field extension $\fiel$ of $\fie$ define $\bar{\alg} = \alg\tensor_{\fie}\fiel$ and extend the product on $\alg$ and the bilinear forms $\lb \dum, \dum \ra$ and $b$ to $\bar{\alg}$ $\fiel$-bilinearly. Because the $\fiel$-linear extension of a trace-form such as $\tr L(x)$ is the trace-form of $\bar{\alg}$ with the extended product, and because, when $\chr\fie\notdivides 30$, the identity \eqref{nrhib1}, which is homogeneous of degree $5$ in $x$, is equivalent to the vanishing of its full polarization (as in the proof of Lemma \ref{basechangelemma}), $\bar{\alg}$ equipped with the extended metric satisfies \eqref{nrhib1}, so is a $\be$-parametric Hsiang $\fiel$-algebra with associated bilinear form the extension of $b$. The original $\fie$-algebra $\alg$ is regarded as a $\fie$-subalgebra of $\bar{\alg}$ via the $\fie$-linear embedding $a \to a\tensor 1_{\fiel}$ where $1_{\fiel}$ is the unit in $\fiel$.

The non-radial and radial $\be$-parametric Hsiang equations become, respectively,
\begin{align}\label{nrhig1}
\begin{aligned}
0 & = \lb x^{2}, x^{3}\ra - b(x, x)\lb x, x^{2}\ra - \lb x^{2}, x^{2} \ra\be\trl(x), &&\text{for all}\,\, x \in \alg,\\
0 & = \lb x^{2}, x^{3}\ra - \theta \lb x, x \ra\lb x, x^{2}\ra - \lb x^{2}, x^{2} \ra\be\trl(x), &&\text{for all}\,\, x \in \alg.
\end{aligned}
\end{align}
Next, basic identities for $\be$-parametric Hsiang algebras are obtained via polarization. In such arguments $\chr \fie \notdivides 6$ is supposed. Polarizing \eqref{nrhig1} yields
\begin{align}\label{nrh2a}
\begin{aligned}
0 & = \lb y, (x^{2})^{2}\ra + 4 \lb y, x^{4}\ra - 2b(x, y) \lb x, x^{2}\ra - 3b(x, x)\lb x^{2}, y\ra - 4 \be\trl(x)\lb y, x^{3}\ra - \lb x^{2}, x^{2} \ra\be\trl(y).
\end{aligned}
\end{align}
By the nondegeneracy of the metric, \eqref{nrh2a} yields
\begin{align}\label{nrh2}
\begin{aligned}
0 & =  (x^{2})^{2} + 4 x^{4}- 2 \lb x, x^{2}\ra b^{\sharp}x - 3b(x, x)x^{2} - 4\be\trl(x)x^{3} - \lb x^{2}, x^{2} \ra\be\trl,
\end{aligned}
\end{align}
in which $b^{\sharp} \in \eno(\alg)$ is defined by $\lb b^{\sharp}x, y \ra = b(x, y)$ and $\trl$ is the trace vector \eqref{tracevectordefined}. (Note that $\be\trl$ vanishes when $\be = 0$ or when $\alg$ is exact.)
Polarizing \eqref{nrh2} and dividing the result by $2$ yields
\begin{align}\label{nrh3}
\begin{aligned}
0  &= 2x^{2}(xy) + 2x^{3}y + 2x(x^{2}y) + 4x(x(xy))
 - 3\lb x^{2}, y\ra b^{\sharp}x - \lb x, x^{2}\ra b^{\sharp}y \\
 &\quad - 3 b(x, y)x^{2} - 3b(x, x)xy
 - 2\be\trl(y)x^{3} - 2\be\trl(x) (x^{2})y - 4\be\trl(x)x(xy) - 2\lb x^{3}, y\ra \be\trl.
\end{aligned}
\end{align}
Equivalently,
\begin{align}\label{nrh3ba}
\begin{aligned}
0  &= 4L(x)^{3} + 2L(x)L(x^{2}) + 2L(x^{2})L(x) + 2L(x^{3})
- 3(b^{\sharp}x)\tensor \lb x^{2}, \dum\ra- \lb x, x^{2}\ra b^{\sharp} \\
&\quad - 3x^{2}\tensor b(x, \dum) - 3b(x, x)L(x)
 - 2x^{3}\tensor \be\trl(\dum) - 2\be\trl(x)L(x^{2}) - 4\be\trl(x)L(x)^{2} - 2\be\trl \tensor \lb x^{3}, \dum \ra.
\end{aligned}
\end{align}
Polarizing \eqref{nrh3}  yields
\begin{align}\label{nrh4}
\begin{aligned}
0  &= 2x^{2}(yz) + 4(xy)(xz)
+ 2(x^{2}z)y + 2z(x^{2}y)
+ 4((xz)x)y + 4((xz)y)x\\
&\quad + 4x(x(yz)) + 4x(z(xy)) + 4z(x(xy))
- 6\lb xz, y\ra b^{\sharp}x - 3\lb x^{2}, y\ra b^{\sharp}z
- 3\lb z, x^{2}\ra b^{\sharp}y
\\
&\quad - 3b(y, z)x^{2} - 6b(x, y)xz
-6b(x, z)xy - 3b(x, x)yz
-2\be\trl(y)x^{2}z - 4\be\trl(y) (xz)x\\
&\quad - 2\be\trl(z) x^{2}y- 4\be\trl(x) (xz)y
- 4\be\trl(z)x(xy)- 4\be\trl(x)z(xy)\\
&\quad - 4\be\trl(x)x(yz)
- 2\lb x^{2}, yz\ra \be\trl
- 4\lb xy, xz\ra \be\trl.
\end{aligned}
\end{align}
Taking $z = y$ in \eqref{nrh4} yields
\begin{align}\label{nrh4b}
\begin{aligned}
0 & = 2x^{2}y^{2} + 4(xy)^{2}
+ 4y(yx^{2}) + 4x(xy^{2})
+ 8((xy)x)y
+ 8x(y(xy)) \\
&\quad - 6\lb x, y^{2}\ra b^{\sharp}x - 6\lb x^{2}, y\ra b^{\sharp}y
- 3b(y, y)x^{2} - 12b(x, y)xy - 3b(x, x)y^{2}\\
&\quad -4\be\trl(y)x^{2}y - 4\be\trl(x)xy^{2}- 8\be\trl(y)x(xy) - 8\be\trl(x)y(xy)
- 2\lb x^{2}, y^{2}\ra \be\trl
- 4\lb xy, xy \ra \be\trl.
\end{aligned}
\end{align}
Finally, polarizing \eqref{nrh4}  yields
\begin{align}\label{nrh5}
\begin{aligned}
0 & =  (xy)(zw) +  (yz)(xw) +  (zx)(yw) \\
&\quad +  x(y(zw))+  x(z(wy)) +  x(w(yz))
+  y(z(wx))+  y(w(xz)) +  y(x(zw))\\
&\quad +  z(w(xy))+  z(x(yw)) +  z(y(wx))
+  w(x(yz))+  w(y(zx)) +  w(z(xy))\\
&\quad - \tfrac{3}{2}\left(\lb wz, y\ra b^{\sharp}x + \lb xz, y\ra b^{\sharp}w
+ \lb xw, y\ra b^{\sharp}z
+ \lb z, xw\ra b^{\sharp}y\right)
\\&\quad - \tfrac{3}{2}\left(b(y, z)xw
+ b(w, y)xz + b(x, y)zw
 + b(w, z)xy + b(x, z)yw
 + b(x, w)yz\right)\\
&\quad -\left( \be\trl(y)(xw)z
+ \be\trl(y) (wz)x+ \be\trl(y) (xz)w
+ \be\trl(z) (xw)y
+ \be\trl(w) (xz)y  + \be\trl(x) (wz)y  \right)
\\&\quad - \left(\be\trl(z)w(xy)+ \be\trl(z)x(wy)
+ \be\trl(w)z(xy)+ \be\trl(x)z(wy)
+ \be\trl(w)x(yz)+ \be\trl(x)w(yz)\right)\\
&\quad - \left(\lb yz, xw\ra  + \lb zx, yw\ra + \lb xy, zw\ra\right) \be\trl.
\end{aligned}
\end{align}

\begin{lemma}\label{behidemalternativelemma}
Suppose $\chr \fie \notdivides 30$. Let $\alg$ be a non-radial $\be$-parametric Hsiang algebra. If $e \in \idem(\alg)$, then there occurs one of the following mutually exclusive alternatives:
\begin{enumerate}[label=\textnormal{(\arabic*)}]
\item $\lb e, e \ra \neq 0$ and $b(e, e) +\be\trl(e) = 1$. In this case,
\begin{align}\label{behidemarel}
(2-\be\trl(e))e  = (1+b(e, e))e = \lb e, e \ra(2b^{\sharp}e + \be\trl).
\end{align}
and
\begin{align}\label{behidem0a}
\begin{aligned}
0 & = 4L(e)^{3} + 4(1 - \be\trl(e))L(e)^{2} - (1-\be\trl(e))L(e) - \lb e, e \ra b^{\sharp}\\
&\quad  - 3(b^{\sharp}e)\tensor \lb e, \dum\ra  - 2\be\trl \tensor \lb e, \dum\ra - 3e\tensor b(e, \dum) - 2e\tensor \be\trl  .
\end{aligned}
\end{align}

\item $\lb e, e \ra = 0$ and $3b(e, e) + 4 \be\trl(e) = 5$. In this case,
\begin{align}\label{behidem0b}
\begin{aligned}
0  &=  \bigl(2L(e) - \id_{\alg}\bigr)\bigl(2L(e) -(2\be\trl(e)-3)\id_{\alg}\bigr)L(e)   \\
&\quad - 3(b^{\sharp}e)\tensor \lb e, \dum\ra  - 2\be\trl \tensor \lb e, \dum\ra - 3e\tensor b(e, \dum) - 2e\tensor \be\trl .
\end{aligned}
\end{align}
\end{enumerate}
\end{lemma}
\begin{proof}
If $e \in \idem(\alg)$, taking $x = e$ in \eqref{nrh3ba} yields
\begin{align}\label{behidem0}
\begin{aligned}
0 & = 4L(e)^{3} + 4(1 - \be\trl(e))L(e)^{2} + (2 - 3b(e, e) - 2\be\trl(e))L(e) - \lb e, e \ra b^{\sharp}\\
&\quad  - 3(b^{\sharp}e)\tensor \lb e, \dum\ra  - 2\be\trl \tensor \lb e, \dum\ra - 3e\tensor b(e, \dum) - 2e\tensor \be\trl  .
\end{aligned}
\end{align}
Taking $x = e$ in \eqref{nrh2} yields
\begin{align}\label{53bee0}
(5 - 3b(e, e) - 4\be\trl(e))e = \lb e, e \ra(2b^{\sharp}e + \be\trl).
\end{align}
Pairing \eqref{53bee0} with $e$ yields
\begin{align}\label{53bee1}
5\lb e, e \ra(1 - b(e, e) - \be\trl(e)) = 0.
\end{align}
Because $\chr \fie \neq 5$, this implies $b(e, e) + \be\trl(e) = 1$ or $\lb e, e \ra = 0$ (or both).

If $\lb e, e \ra \neq 0$, then \eqref{53bee1} implies $b(e, e) + \be\trl(e) = 1$ and \eqref{behidem0} becomes \eqref{behidem0a}.

If $\lb e, e \ra = 0$, then \eqref{53bee0}, together with $e \neq 0$, implies $3b(e, e) + 4 \be\trl(e)= 5$ and \eqref{behidem0} becomes \eqref{behidem0b}.
\end{proof}

\begin{lemma}\label{idemtrichotomylemma}
Suppose $\chr \fie \notdivides 30$. Let $\alg$ be a radial $\be$-parametric Hsiang algebra with Hsiang constant $\theta \in \fiet$.
If $\alg$ contains a nonzero idempotent then there holds one of the following mutually exclusive possibilities:
\begin{enumerate}[label=\textnormal{(\arabic*)}]
\item $\be\trl =0$, that is, the algebra is exact or $\be = 0$ (or both). In this case any nonzero idempotent $e$ satisfies $\lb e, e \ra = \theta^{-1}$ and
\begin{align}\label{inftyhidembeta}
\begin{aligned}
0 & = 4L(e)^{3} + 4L(e)^{2} - L(e) - \id_{\alg} - 6\theta e\tensor \lb e, \dum\ra \\
& = (2L(e) - \id_{\alg})(2L(e) + \id_{\alg})(L(e) + \id_{\alg}) - 6\theta e\tensor \lb e, \dum\ra.
\end{aligned}
\end{align}
\item $\be\trl \neq 0$, that is, the algebra is not exact and $\be \neq 0$. In this case there is at most one nonzero anisotropic idempotent $e$, which must be a multiple of $\trl$ and satisfy $\lb e, e \ra \notin\{0, \theta^{-1}\}$ and
\begin{align}\label{behidem0a3}
\begin{aligned}
0 & = 4L(e)^{3} + 4(1 - \be\trl(e))L(e)^{2} - (1-\be\trl(e))L(e) - \theta\lb e, e \ra \id_{\alg}\\
&\quad  - 6\theta e \tensor \lb e, \dum\ra  - 2\be\trl \tensor \lb e, \dum\ra  - 2e\tensor \be\trl ,
\end{aligned}
\end{align}
while for any nonzero isotropic idempotent $e$ there holds $5= 4\be\trl(e)$ and
\begin{align}\label{behidem0b2}
\begin{aligned}
0& = (2L(e) - \id_{\alg})(2L(e) + \tfrac{1}{2}\id_{\alg})L(e)   - 6\theta e\tensor \lb e, \dum\ra  - 2\be\trl \tensor \lb e, \dum\ra - 2e\tensor \be\trl .
\end{aligned}
\end{align}
\end{enumerate}
\end{lemma}

\begin{proof}
let $e \in \idem(\alg)$.
Taking $b  = \theta \lb \dum, \dum \ra$ in \eqref{53bee0} yields
\begin{align}\label{53bee0b}
(5 - 5\theta \lb e, e \ra - 4\be\trl(e))e = \lb e, e \ra\be\trl.
\end{align}
If there is a nonzero idempotent $e$ such that $\lb e, e \ra = 0$, then \eqref{53bee0b} implies $5 = 4\be\trl(e)$, which in turn implies both that the algebra is not exact and $\be \neq 0$. In this case \eqref{behidem0b} becomes \eqref{behidem0b2}.

If there is a nonzero idempotent $e$ such that $\lb e, e \ra \neq 0$, then $1 = \be\trl(e) + \theta \lb e, e \ra$ and \eqref{53bee0b} yields
\begin{align}\label{radhidem}
\be\trl(e)e = (1 - \theta \lb e, e \ra)e = \lb e, e \ra\be\trl.
\end{align}
If $1 = \theta \lb e, e \ra$ then $\lb e, e \ra \neq 0$ and \eqref{radhidem} implies $\be\trl = 0$. By the preceding this implies that the algebra contains no isotropic nonzero idempotent and it then follows from \eqref{radhidem} that every nonzero idempotent satisfies $1 = \theta \lb e, e \ra$. Because $\be\trl = 0$, either the algebra is exact or $\be = 0$. In this case, \eqref{behidem0a} becomes \eqref{inftyhidembeta}.

If there is a nonzero anisotropic idempotent $e$, $\theta \lb e, e \ra \neq 1$, then \eqref{radhidem} implies that $e = \lb e, e \ra(1 - \theta \lb e, e \ra)^{-1}\be\trl$ and $\be\trl \neq 0$, so that the algebra is not exact and $\be \neq 0$. Since this means $\be\trl \neq 0$, by the preceding it implies there is no nonzero idempotent such that $\theta \lb e, e \ra = 1$. Consequently, any nonzero anisotropic idempotent satisfies $\theta \lb e, e \ra \neq 1$, so equals $\lb e, e \ra(1 - \theta \lb e, e \ra)^{-1}\be\trl$. In this case, \eqref{behidem0a} becomes \eqref{behidem0a3}.
\end{proof}

For $\be = 0$ and $b = \theta\lb\dum,\dum\ra$ the identities \eqref{nrh2}--\eqref{nrh5} become \eqref{erh2}--\eqref{erh5}, and Lemma \ref{idemtrichotomylemma} recovers Corollary \ref{inftyhidemcorollary}.

\subsection{Derivations of \texorpdfstring{$\infty$}{infinity}-Hsiang algebras}
\begin{lemma}
Suppose $\chr \fie \!\notdivides\! 6$ and $\alg$ is a radial $\infty$-Hsiang algebra with Hsiang constant $\theta \in \fiet$. If $D$ is a derivation of $\alg$ then for all $x, y, z \in \alg$:
\begin{align}
\label{erhdera}&\lb x^{2}, Dx\ra = 0
,\\
\label{erhderb}&\lb x, Dx\ra x^{2} = 0
,\\
\label{erhderc}&\lb xy, Dz\ra + \lb yz, Dx\ra + \lb zx, Dy\ra =0
,\\
\label{erhderd}&\lb xy, Dz\ra + \lb D(xy), z\ra = 0.
\end{align}
\end{lemma}

\begin{proof}
Applying $D$ to \eqref{erh2} yields
\begin{align}\label{eq:u5}
\begin{aligned}
0 & = 2\left(4L(x)^{3} + 2L(x)L(x^{2}) + 2L(x^{2})L(x) + 2L(x^{3}) - 3\theta \lb x, x \ra L(x)- \theta \lb x, x^{2}\ra \Id_{\alg}\right)Dx\\
& = 6\theta\left(\lb x^{2}, Dx\ra x + \lb x, Dx\ra x^{2}\right)
\end{aligned}
\end{align}
the second equality by \eqref{erh3b}. Consequently,
\begin{align}\label{erhder1}
0 = \lb x^{2}, Dx\ra x + \lb x, Dx\ra x^{2},
\end{align}
for all $x \in \alg$. Pairing \eqref{erhder1} with $Dx$ shows
\begin{align}\label{erhder2}
0 = \lb x^{2}, Dx\ra  \lb x, Dx\ra
\end{align}
for all $x \in \alg$. Multiplying \eqref{erhder1} by $\lb x^{2}, Dx\ra$ and $\lb x, Dx\ra$ and using \eqref{erhder2} yields $\lb x^{2}, Dx\ra x = 0$ and $\lb x, Dx\ra x^{2} = 0$ for all $x \in \alg$. If $x \neq 0$, the former equality implies $\lb x^{2}, Dx\ra = 0$. This shows \eqref{erhdera} and \eqref{erhderb}. Polarizing \eqref{erhdera} shows \eqref{erhderc}. Rewriting \eqref{erhderc} using the invariance of $\lb\dum,\dum \ra$ and that $D$ is a derivation yields \eqref{erhderd}.
\end{proof}

\begin{corollary}\label{cor:derivationskew}
Suppose $\chr \fie \notdivides 6$ and $\alg$ is a radial $\infty$-Hsiang algebra. 
Any derivation $D$ of $\alg$ satisfies $\lb Dx, y\ra = - \lb x, Dy\ra$ for all $x, y \in \alg$.
\end{corollary}

\begin{proof}
By invariance and nondegeneracy of the metric, $(\alg^{2})^{\perp}
=\{z\in\alg:L(z)=0\}$, while by Lemma \ref{Linjectivelemma}, $\{z\in\alg:L(z)=0\} =\{0\}$. Hence $\alg^{2}=\alg$, and the
claim follows from \eqref{erhderd}.
\end{proof}

\begin{remark}
Theorem \ref{thm:simplegeneral} applies to any metrized commutative algebra having an idempotent whose multiplication endomorphism is semisimple with spectrum contained in a set of nonzero scalars in which $1$ occurs with multiplicity one; besides radial $\infty$-Hsiang algebras this includes exact Hsiang algebras. In the setting of \cite[Lemma $3.7$]{Fox-stsalgebra} the spanning hypothesis on the set $\mathcal{A}$ of idempotents can be weakened to $\bigcap_{a \in \mathcal{A}}\ker L(a) = \{0\}$: by \ref{simplegeneral2} an ideal containing no element of $\mathcal{A}$ lies in this intersection. Note also that, for the radial $\infty$-Hsiang algebras of Corollary \ref{thm:simple}, the nondegeneracy of ideals in \ref{simplegeneral3} is not visible on the lines through $e$ in the direction of an ideal. If $J$ is a totally isotropic ideal with $J^{2} = \{0\}$ and $j\in J$, then $ej\in J$, $j(ej) = 0$, and $\lb e, ej\ra = \lb e, e(ej)\ra = \lb e, j\ra$, so for $x = e + tj$ one finds $x^{2} = e + 2t\,ej$, $x^{3} = e + t(2e(ej) + ej)$, and
\begin{align}\label{simplelinecomputation}
\lb x^{2}, x^{3}\ra - \theta\lb x, x\ra\lb x, x^{2}\ra = -6\theta\lb e, j\ra^{2}t^{2}.
\end{align}
Thus on this line the radial $\infty$-Hsiang identity \eqref{radialinftyhsiang} yields only $\lb e, j\ra = 0$, that is, $J\perp e$; the conclusion $j = 0$ comes from the invariance of the metric, via \eqref{simplegeneralkey}, which gives $L(e)j = 0$.
\end{remark}

\section{Examples}\label{sec:examples}
This section illustrates the main definitions with some of the simplest concrete interesting examples. These examples help understand the scope of the results and their utility for organizing what at first appears a chaotic zoo. The examples presented are sometimes not described in maximal generality because the aim is to give an idea of the scope. Many claims are presented without proof but in general can be checked by elementary methods or by referring to general results proved later in the paper.

The examples described in this section, together with others that appear throughout the main text, are summarized in Table \ref{tab:examples} at the end of this section. The doubles of twisted adjugate algebras and the triples of cross-product algebras listed there have maximal Peirce complexity. The background on pseudocomposition and admissible cubic algebras used in some of the verifications is recalled in Section \ref{sec:generalclasses}.

\subsection{Polar algebras}
An abundance of radial $\infty$-Hsiang algebras is provided by the polar algebras defined next.

\begin{definition}\label{polaralgebradefined}
A \emph{polar algebra} is a metrized commutative $\fie$-algebra $(\alg, \lb \dum, \dum \ra)$ equipped with a orthogonal direct sum decomposition $\alg = \alg_{0} \oplus \alg_{1}$ such that $\dim \alg_{0} \geq 1$ and $\dim \alg_{1}\geq 1$ and satisfying
\begin{enumerate}[label=\textnormal{(PA\arabic*)}, ref=(PA\arabic*),leftmargin=2\parindent,
align=left,
labelwidth = \parindent]
\item\label{polaralgebra1} $\alg_{0}\alg_{0} = \{0\}$.
\item\label{polaralgebra2} $\alg_{1}\alg_{1} \subset \alg_{0}$.
\item\label{polaralgebra3} $\lb xy, xy \ra = \lb x, x \ra \lb y, y \ra$ for all $x \in \alg_{0}$ and $y \in \alg_{1}$.
\end{enumerate}
\end{definition}
\begin{lemma}\label{polarbasiclemma}
Suppose $\chr\fie\notdivides 6$ and let $(\alg, \lb\dum,\dum\ra)$ be a polar algebra with decomposition $\alg = \alg_{0}\oplus\alg_{1}$. Then $\alg_{0}\alg_{1}\subset\alg_{1}$, so that the decomposition is a $\zmodtwo$-grading. For $x_{0}, y_{0}\in\alg_{0}$ the restrictions to $\alg_{1}$ satisfy
\begin{align}\label{polarclifford}
L(x_{0})L(y_{0}) + L(y_{0})L(x_{0}) = 2\lb x_{0}, y_{0}\ra\Id_{\alg_{1}}.
\end{align}
Moreover, $(\alg, \lb\dum,\dum\ra)$ is a radial $\infty$-Hsiang algebra with Hsiang constant $\theta = \tfrac43$, and, for $x = x_{0} + x_{1}$ with $x_{i}\in\alg_{i}$,
\begin{align}\label{polarcubic}
&\lb x, x^{2}\ra = 3\lb x_{0}, x_{1}^{2}\ra,& &\lb x^{2}, x^{3}\ra = 4\lb x, x\ra\lb x_{0}, x_{1}^{2}\ra.&
\end{align}
\end{lemma}

Over $\rea$ with a Euclidean metric, \eqref{polarclifford} says that the operators $L(x_{0})|_{\alg_{1}}$, $x_{0}\in\alg_{0}$, constitute a symmetric Clifford system on $\alg_{1}$, and $\lb x, x^{2}\ra$ is the Clifford type cubic form of \cite[Theorem $3.2$]{Tkachev-clifford}; see also \cite[Chapter $6$]{Nadirashvili-Tkachev-Vladuts}. The following proof works over any field and covers the non-exact case $\dim\alg_{0} = 1$.
\begin{proof}
For $x_{0}, y_{0}\in\alg_{0}$ and $y_{1}\in\alg_{1}$, $\lb x_{0}y_{1}, y_{0}\ra = \lb y_{1}, x_{0}y_{0}\ra = 0$, so $\alg_{0}\alg_{1}\subset\alg_{1}$. Since $L(x_{0})|_{\alg_{1}}$ is self-adjoint, \ref{polaralgebra3} gives $L(x_{0})^{2} = \lb x_{0}, x_{0}\ra\Id_{\alg_{1}}$ after polarizing in $y_{1}$, and polarizing in $x_{0}$ gives \eqref{polarclifford}. Let $x = x_{0} + x_{1}$ and $a = x_{1}^{2}\in\alg_{0}$. By the grading, $x^{2} = 2x_{0}x_{1} + a$ and $x^{3} = 2\lb x_{0}, x_{0}\ra x_{1} + x_{1}a + 2x_{1}(x_{0}x_{1})$, so $\lb x, x^{2}\ra = 3\lb x_{0}, a\ra$, and, by invariance and \eqref{polarclifford},
\begin{align}\label{polarx2x3}
\begin{aligned}
\lb x^{2}, x^{3}\ra & = 4\lb x_{0}, x_{0}\ra\lb x_{0}, a\ra + 4\lb L(a)L(x_{0})x_{1}, x_{1}\ra = 4\lb x_{0}, x_{0}\ra\lb x_{0}, a\ra + 4\lb x_{1}, x_{1}\ra\lb x_{0}, a\ra.
\end{aligned}
\end{align}
This is \eqref{polarcubic}. The multiplication is nontrivial because $L(x_{0})^{2}\neq0$ for anisotropic $x_{0}\in\alg_{0}$.
\end{proof}

By Lemma \ref{polarbasiclemma} and Corollary \ref{inftyhidemcorollary}, if $\chr\fie\notdivides 30$ a nonzero idempotent in a polar algebra is anisotropic. A further computation, which will be presented elsewhere \cite{Fox-Tkachev-maximal}, shows that its Peirce numbers satisfy
$n_{-1}(e) = 0$, $n_{-1/2}(e) + n_{1/2}(e) = \dim \alg_{1} = \dim \alg - 1$, if $\dim \alg_{0} = 1$, while if $\dim \alg_{0} \geq 2$ they satisfy
\begin{align}\label{polarPeirce}
\begin{aligned}
n_{-1}(e) &= \dim \alg_{0} - 1, \\
n_{-1/2}(e) &= \tfrac{1}{2}\dim \alg_{1} - \dim \alg_{0} + 2,\\
n_{1/2}(e) &= \tfrac{1}{2}\dim \alg_{1} + \dim \alg_{0} - 2,
\end{aligned}
\end{align}
and in the latter case $\dim \alg_{1}$ is even.
By \eqref{polarPeirce} and Theorem \ref{n10theorem}, a polar algebra containing a nonzero idempotent and satisfying $\dim \alg_{0} = 1$ is a radial admissible cubic algebra.
By Theorem \ref{noanisotropicsquarezerotheorem}, no polar algebra is a radial pseudocomposition algebra, because every nonzero element of $\alg_{0}$ is a $2$-nilpotent and $\alg_{0}$ contains anisotropic elements; by \eqref{polarPeirce} and the anisotropy of idempotents, a polar algebra with $\dim\alg_{0}\geq2$ containing a nonzero idempotent $e$ therefore satisfies $n_{-1/2}(e)\geq1$, that is, $\dim\alg_{1}\neq 2\dim\alg_{0} - 4$.

The following two features of polar algebras are interesting in the context of radial $\infty$-Hsiang algebras:
\begin{itemize}
\item The cubic form of a polar algebra satisfies $\lb x, x^{2} \ra = 3\lb x_{0}, x_{1}^{2}\ra$ so its zero locus contains the linear subspaces $\alg_{0}$ and $\alg_{1}$.
\item For any $x_{1} \in \alg_{1}$ there holds $(x_{1}^{2})^{2}=0$, because $x_{1}^{2}\in\alg_{0}$; $x_{1}^{2}$ can vanish for nonzero $x_{1}$ (in the special polar algebra \eqref{3dpolar1} with $\al = 0$, $\be = -1$, the element $f_{1} + f_{2}$ is an anisotropic $2$-nilpotent in $\alg_{1}$).
\end{itemize}

\begin{example}[\textbf{Spectral extension}]
A polar algebra with $\dim \alg_{0} \geq 2$ is exact provided $\chr \fie \notdivides 6$ \cite{Fox-Tkachev-maximal}. The following example shows that a polar algebra such that $\dim \alg_{0} = 1$ need not be exact. Let $(\ste, g)$ be an $n$-dimensional metrized $\fie$-vector space and equip $\alg = \fie \oplus \ste$ with the product and metric
\begin{align}\label{polarnonexact}
\begin{aligned}
&(r, x)(s, y) = (g(x, y), ry + sx),& & &
& \lb (r, x), (s, y) \ra = rs + g(x, y),&
\end{aligned}
\end{align}
It is straightforward to check that $\alg_{0} = \fie \oplus \{0\}$ and $\alg_{1} = \{0\}\oplus \ste$ is a polar decomposition that defines a polar algebra for which $\tr L((x_0,x_1)) = n x_0$, so which is not exact provided $\chr \fie \notdivides n$.
Furthermore, any nonzero idempotent $e \in \alg$ has the form $(\tfrac12, x)$ where $g(x, x) = \tfrac12$ and has nonzero Peirce numbers $n_{-1/2}(e) = 1$
and $n_{1/2}(e) = n-1$.
\end{example}

\begin{example}[\textbf{Lawson cubic}]
Let $\hur$ be a quadratic étale $\fie$-algebra, so there is $\al \in \fie$ such that $\hur$ is isomorphic with $\fie[t]/(t^{2} -\al)$, and will be supposed equal with $\fie[t]/(t^{2} -\al)$. Let $x \to \bar{x}$ be the canonical involution on $\hur$ corresponding with the $\fie$-linear map fixing $1$ and sending $t \to -t$. The vector space $\alg = \hur \times \hur$ equipped with the commutative product

\begin{align}\label{eq:u7}
(x_{0}, x_{1})(y_{0}, y_{1}) = (x_{1}y_{1}, x_{0}\bar{y}_{1} + y_{0}\bar{x}_{1}),
\end{align}
the direct sum metric, and the decomposition $\alg_{0} = \hur \times \{0\}$ and $\alg_{1} = \{0\}\times \hur$ is a polar algebra. Writing $x_{0} = \xi_{0} + \xi_{1}t$ and $x_{1} = \xi_{2} + \xi_{3}t$ with $\xi_{i} \in \fie$, its cubic form is
\begin{align}\label{lawsoneigencubic}
\lb x^{2}, x\ra = 3\left(\xi_{0}(\xi_{2}^{2} + \al \xi_{3}^{2}) - 2\al \xi_{1}\xi_{2}\xi_{3}\right).
\end{align}
In \cite[Theorem $3$]{Lawson-completeminimal}, Lawson showed, for relatively prime positive integers $p$ and $q$, the intersection of the Euclidean sphere $\sphere^{3}$ in $\com^{2}$ and the $0$ level set of the real polynomial $\re((\xi_{0} + i\xi_{1})^{p}(\xi_{2} - i\xi_{3})^{q})$ is a degree $p+q$ algebraic mean curvature zero hypersurface in $\sphere^{3}$. When $p = 1$ and $q = 2$, the cubic cone in the family is given by the vanishing of \eqref{lawsoneigencubic} with $\al = -1$. In \cite{Perdomo-nonexistence, Perdomo-lawson}, Perdomo showed:

\begin{enumerate}[label=$\mathrm{(MC\arabic*)}$,
leftmargin=2\parindent,
align=left,
labelwidth = \parindent,
]
\item\label{perdomo1} If $\phi:M \to \sphere^{3}$ is a smooth immersion such that $\phi(M) = P^{-1}(0)\cap \sphere^{3}$ for some irreducible cubic homogeneous polynomial $P(x)$ such that $|DP(x)| \neq 0$ for $x \in \phi(M)$, then $\phi(M)$ does not have mean curvature zero.
\item\label{perdomo2} If $P(x)$ is an irreducible cubic homogeneous polynomial on $\rea^{4}$ such that there is a mean curvature zero smooth immersion $\phi:M \to \sphere^{3}$ for which $\phi(M) = P^{-1}(0)\cap \sphere^{3}$, then $P(x)$ is a multiple of \eqref{lawsoneigencubic}.
\end{enumerate}

In algebraic terms the condition on $P$ in \ref{perdomo1} means that the metrized algebra determined by the cubic form $P$ contains no nonzero $2$-nilpotent, something which is generally not the case for the cubic forms of radial $\infty$-Hsiang algebras (see Lemma \ref{preidempotentlemma}). Theorem \ref{noanisotropicsquarezerotheorem} shows that the radial $\infty$-Hsiang algebras having no anisotropic $2$-nilpotents are exactly the pseudocomposition algebras. The corresponding cubic forms include the cubic isoparametric polynomials of Cartan described in Section \ref{isoparametricexample} below.
\end{example}

\begin{example}[\textbf{Special polar algebra}]
This example gives a family of $3$-dimensional exact polar algebras. Let $\al, \be \in \fie$ and suppose $\be \neq 0$ and $\be \neq \al^{2}$. Define $\alg$ to be the commutative $\fie$-algebra spanned by $f_{0}$, $f_{1}$, and $f_{2}$ satisfying the relations
\begin{align}\label{3dpolar1}
\begin{alignedat}{3}
&f_{0}^{2} = 0,\qquad&& f_{0}f_{1} = f_{2},\qquad&& f_{0}f_{2} = \be f_{1},\\
&f_{1}^{2} = f_{0},\qquad&&  f_{1}f_{2} = \al f_{0},\qquad&& f_{2}^{2} = \be f_{0},
\end{alignedat}
\end{align}
so that, writing $x = x_{0}f_{0} + x_{1}f_{1} + x_{2}f_{2}$,
\begin{align}\label{3dpolar2}
xy = (x_{1}y_{1} + \al(x_{1}y_{2} + x_{2}y_{1}) + \be x_{2}y_{2})f_{0} + \be(x_{0}y_{2} + x_{2}y_{0})f_{1} + (x_{0}y_{1} + x_{1}y_{0})f_{2}.
\end{align}
The bilinear form
\begin{align}\label{3dpolar3}
\lb x, y \ra = \be (x_{0}y_{0} + x_{1}y_{2} + x_{2}y_{1}) + \al x_{1}y_{1} + \al \be x_{2}y_{2}
\end{align}
is invariant and is nondegenerate provided $\be \neq 0$ and $\be \neq \al^{2}$. It is straightforward to check that the orthogonal subspaces $\alg_{0} = \fie\{f_{0}\}$ and $\alg_{1} = \fie\{f_{1}, f_{2}\}$ constitute a decomposition making $(\alg, \lb \dum, \dum \ra)$ a polar algebra. In this case even though $\dim \alg_{0} = 1$, it is the case that $\alg$ is exact, so it is a radial Hsiang algebra.

This example illustrates that an exact radial Hsiang algebra can contain an element $z$ such that $z^{2} \neq 0$ and $z^{2}$ is a $2$-nilpotent, namely $z = f_{1}$.
As noted above, this algebra must be radial admissible cubic. Indeed, straightforward calculations using \eqref{3dpolar2} and \eqref{3dpolar3} show  that, for all $x \in \alg$,
\begin{align}\label{eq:u8}
(x^{2})^{2} & = 4\be x_{0}(x_{1}^{2} + 2\al x_{1}x_{2} + \be x_{2}^{2})x = \tfrac{4}{3}\lb x, x^{2}\ra x,
\end{align}
Note that for this algebra the cubic form $\lb x, x^{2}\ra = 3\be x_{0}(x_{1}^{2} + 2\al x_{1}x_{2} + \be x_{2}^{2})$ is \emph{reducible}.
\end{example}

\subsection{Trace-free \texorpdfstring{$3\times 3$}{3 x 3} Jordan algebras over Hurwitz algebras}\label{isoparametricexample}
A \emph{Hurwitz} algebra $\hur$ over a field $\fie$ means a unital composition $\fie$-algebra.
By the Hurwitz theorem \cite[Theorem $(33.17)$]{Knus-Merkurjev-Rost-Tignol}, a Hurwitz $\fie$-algebra has dimension $d \in \{1, 2, 4, 8\}$ and is one of:

\begin{enumerate}[label=$\mathrm{(Hw\arabic*)}$
,leftmargin=2\parindent,align=left,labelwidth = \parindent
]
\item
the ground field $\fie$,
\item
a quadratic étale $\fie$-algebra,
\item
a quaternion algebra over $\fie$, or
\item
an octonion algebra over $\fie$.
\end{enumerate}
A Hurwitz algebra $\hur$ over $\fie$ has a canonical involution (which is trivial when $\hur$ equals $\fie$) denoted $x \to \bar{x}$ and a metric defined by $\lb x, y \ra = \tfrac{1}{2}(\bar{x}y + \bar{y}x)$.
The canonical involution of $\hur$ extends to the matrix algebras over the Hurwitz algebra. The space $\mathbb{Herm}_{0}(3,\hur)$ of $3\times 3$ trace-free Hermitian matrices with entries in $\hur$ equipped with the trace-free Jordan product is a pseudocomposition algebra and an exact radial Hsiang algebra having Peirce number $n_{-1/2}(e) = 0$ for any nonzero idempotent $e$.
This yields examples of exact radial Hsiang algebras having dimensions $3d + 2 \in \{5, 8, 14, 26\}$. To this list there should be added the $2$-dimensional algebras corresponding with the case $d = 0$ of the empty Hurwitz algebra. The corresponding $2$-dimensional exact radial Hsiang algebras are the \emph{para-quadratic} algebras $\pq_{\al}(\fie)$ defined for $\al \in \fiet$ as $\fie[t]/(t^{2} - \al)$ equipped with the isotopic multiplication $xy =\bar{x}\mlt\bar{y}$. These algebras are pseudocomposition algebras as in Definition \ref{pseudocompositiondefined}.

When $\fie = \rea$ and $\hur$ is a real division Hurwitz
algebra, the cubic forms $P_d(x)=\scalh{x}{x^2}$ of these algebras are the \emph{cubic isoparametric polynomials} and $\herm_{0}(3,\hur)$ has a remarkable geometric realization. 
A  hypersurface of the unit sphere $\sphere^{n-1}\subset \Rea^{n}$ is called isoparametric if it has constant principal curvatures. Isoparametric hypersurfaces have been shown to be useful in various areas of mathematics, see \cite{cecil2015geometry} for a modern account of the isoparametric theory. In
\cite{Cartan-cubic}
Cartan characterized all isoparametric hypersurfaces with $g=3$ distinct principal curvatures and proved that any such hypersurface is orthogonally equivalent to a regular level set of one of the homogeneous cubic polynomials $P_d$. Furthermore, the zero level set $\{x\in \Rea^n\setminus 0:P_d(x)=0\}$ is a regular  minimal cone satisfying \eqref{minimal} with $B=c\scalh{x}{x}$ for an appropriate $c\in \fiet$.

\subsection{Twisted adjugate algebras}\label{sec:twisted3}
Let $\balg:=\mat_{3\times 3}(\fie)$ be the vector spaces of $3\times 3$ matrices with entries in a field $\fie$ satisfying $\chr \fie \notdivides 6$, regarded as a $\fie$-algebra with the usual associative matrix product, which is indicated by juxtaposition, and having unit the identity matrix $I$. The transpose of $x \in \balg$ is written $x^t$. Define the Jordan product on $\balg$ by $x\jprod y =\tfrac12(xy + yx)$ and the bilinear metric
\begin{align}\label{eq:u9}
\lb x, y\ra = \tfrac{1}{2}\tr({x}^{t}y + {y}^{t}x)=\tr({x}^{t}y).
\end{align}
By the Cayley-Hamilton theorem, $x^{3} - \tr(x)x^{2} +  \si(x) x- \det(x)I = 0$, where $\si(x) = \tfrac{1}{2}\left((\tr x)^{2} - \tr(x^{2})\right)$, and many of the verifications of claims to be presented follow from this. The adjugate map $\adj:\balg\to \balg$ is defined by $\adj(x) = x^{2} - \tr(x)x + \si(x)I$, and satisfies $\adj(x)x = x\adj(x) = \det(x)I$, $\adj(x^{t}) = \adj(x)^{t}$, and $\adj(xy)=\adj(y)\adj(x)$.

The adjugate map is quadratic, and its polarization is given by
\begin{align}\label{eq:u10}
\adj(x, y)  = x\jprod y - \tfrac{1}{2}(\tr(x)y + \tr(y)x) + \tfrac{1}{2}(\tr(x)\tr(y) - \tr(xy))I.
\end{align}
On $\balg$ define a new multiplication $\adjm$ on $\balg$ by
\begin{align}\label{Esharpdefined}
\begin{aligned}
x\adjm  y &= \adj( {x},  {y})^{t} =( {x}\jprod  {y})^{t} - \tfrac{1}{2}(\tr( {x}) {y}^{t} + \tr( {y}) {x}^{t}) + \tfrac{1}{2}(\tr( {x})\tr( {y}) - \tr( {x} {y}))I.
\end{aligned}
\end{align}
Then
\begin{align}\label{eq:u11}
\begin{aligned}
\scalh{x\adjm  y}{z} &=\tfrac12\bigl(\tr(xyz+yxz)- (\tr(x)\tr(yz)+\tr(y)\tr(zx)+\tr(z)\tr(xy))+\tr(x)\tr(y)\tr(z)\bigr) \\
&= \scalh{x }{z\adjm  y}
\end{aligned}
\end{align}
hence $(\balg, \adjm, \scalh{\dum}{\dum})$ is a metrized algebra. Also, by definition, $x\adjm  x = \adj( {x})^{t}$, so
\begin{align}\label{EldOkmetric}
\scalh{x\adjm  x}{x} &=\scalh{\adj( {x})^{t}}{x}=\tr(\adj( {x}) x)=3\det(x)
\end{align}
and
\begin{align}\label{EldOk}
\begin{aligned}
(x\adjm  x)\adjm  (x \adjm  x)   &= \adj(x)^{t}\adjm  \adj(x)^{t} = \adj(\adj(x)^{t})^{t} = \adj(\adj(x))
\\&= \det(x)x
=\tfrac{1}{3}\scalh{x\adjm  x}{x}x,
\end{aligned}
\end{align}
therefore
$\scalh{(x\adjm  x)}{x\adjm  (x \adjm  x)}= \tfrac{1}{3}\scalh{x\adjm  x}{x}\scalh{x}{x}$, hence $(\balg,\adjm)$ is a radial $\infty$-Hsiang algebra with $\theta=\tfrac{1}{3}$.

The ordinary matrix transpose is an order $2$ automorphism of $(\balg, \adjm)$ and it follows from \eqref{EldOkmetric} and \eqref{EldOk} that $\balg$ with the isotopic product defined by $x \bar{\adjm} y = x^{t} \adjm y^{t} = \adj(x, y)$ and the twisted metric $h(x, y)= \tfrac{1}{2}(\scalh{x^{t}}{y} + \scalh{x}{y^{t}}) = \tr(xy)$ also constitutes a radial $\infty$-Hsiang algebra.

Furthermore, the following statements are true:
\begin{enumerate}[label=$\mathrm{(\roman*)}$]
\item \label{6su1}
In the terminology of \cite{Elduque-Okubo-nx} (see also  Definition~\ref{admissiblecubicdefinition} below), the identity \eqref{EldOk} implies that both $(\balg, \adjm, \scalh{}{})$ and $(\balg, \bar{\adjm}, h)$ are nonisomorphic ($9$-dimensional) \emph{admissible cubic algebras} having the same cubic form $N(x)=\det(x)$.
\item \label{6su10}
$\scalh{x}{y} = \tr L_{\adjm}(x)L_{\adjm}(y)$, so that $(\balg,\adjm)$ is \emph{Killing metrized} \cite{Fox-stsalgebra}.
\item  \label{6su2}
Because $\adj(x) =0$ if and only if $x$ has rank at most $1$, the sets of nonzero $2$-nilpotents $\szero(\balg, \adjm)$ and $\szero(\balg, \bar{\adjm})$ are both exactly the rank $1$ matrices.
It follows that in $(\balg,\adjm, \scalh{}{})$ there is an orthogonal basis consisting of 2-nilpotents, from which it follows that $\tr L_{\adjm}(x)=0$ for any $x\in \balg$, so that $(\balg,\adjm, \scalh{}{})$ is an \emph{exact} radial Hsiang algebra. Note, however, that the isotope $(\balg, \bar{\adjm}, h)$ is not exact; for example, for the identity matrix $I$ there holds $\tr L_{\bar{\adjm}}(I) = -3$.

\item  \label{6su2b}
Because $\adj(x)$ has rank $1$ if and only if $x$ has rank $2$, nonzero elements in $(\balg, \adjm)$ and in $(\balg, \bar{\adjm})$ satisfying that $x\adjm x$ is a nonzero $2$-nilpotent are exactly the rank $2$ matrices.

\item \label{6su3}
Nonzero idempotents of $(\balg,\adjm)$ are exactly the special orthogonal matrices and the nonzero idempotents of $(\balg, \bar{\adjm})$ are exactly the matrices of determinant $1$ whose ordinary matrix square is the identity.

\item\label{6su4}
The set of nonzero idempotents of $(\balg,\adjm)$ is a single orbit of the automorphism group $\Aut(\balg,\adjm)$. Given a pair of nonzero idempotents $\pi=(p_1,p_2)$ define $x^{\pi} =p_1 x p_2$. As, for any $x\in \balg$,
\begin{align}\label{eq:u12}
p_1\adj(x)^tp_2&=\adj(p_1)^t\adj(x)^t\adj(p_2)^t=(\adj(p_2)\adj(x)\adj(p_1))^t=(\adj(p_1 xp_2))^t
\end{align}
there holds $(x\adjm x)^\pi=x^\pi\adjm x^\pi$, showing that $x\to x^\pi$ is an algebra automorphism. For a nonzero idempotent $p$ and $\pi = (p, I)$, there holds $I^{\pi} = p$, so every nonzero idempotent is in the orbit of $I$.

Although the set of idempotents is identified with the special orthogonal group, it does not have a canonical group structure and is better viewed as a torsor for the group (a homogeneous space with trivial isotropy) or as a homogeneous space of the automorphism group (which is a larger group).

\item \label{6su5}
The transpose $x\to x^t$ is an order $2$ algebra automorphism not having the form of those in \ref{6su4}. The transpose together with the automorphisms in \ref{6su4} generate the automorphism group $\Aut(\balg,\adjm)$. (The involution $\si_{I}$ associated by Lemma \ref{cainvolutionlemma} with the idempotent $I$ is the transpose.)
\end{enumerate}
The fixed-point space $\balg_f$ of an algebra
automorphism $f$ is a subalgebra. Consequently,
provided the restriction of the metric is nondegenerate
and the induced multiplication is nontrivial, it is
a radial $\infty$-Hsiang algebra. This yields further
examples:

\begin{enumerate}[label=$\mathrm{(\roman*)}$]\setcounter{enumi}{7}
\item
\label{6su6}
Because the matrix transpose is an order $2$ automorphism it determines a $\zmodtwo$-grading, and its $+1$ eigenspace, the subspace of symmetric $3 \times 3$ matrices $\balg_t$, is a subalgebra. Consequently, $(\balg_t,\adjm, \scalh{}{})$ is a $6$-dimensional radial $\infty$-Hsiang algebra. Because $L_{\adjm}(I)$ acts by multiplication by $-1/2$ on trace-free elements of $\balg_{t}$ and by $1/2$ on the antisymmetric matrices, this subalgebra $(\balg_t,\adjm)$ is \emph{not} exact. It is an admissible cubic algebra that is not exact, so is not Hsiang, although it is $\infty$-Hsiang. Indeed it is not even nonradial Hsiang, for $x=\operatorname{diag}(1,1,0)$ there holds
$\det(x)=0$, whereas
$\scalh{x\adjm x}{x\adjm x}=1$ and
$\tr(L_{\adjm}(x)|_{\balg_t})=-1$, contradicting
\eqref{nrh1}.

\item \label{6su7}
For $a \in \balg$ let
\begin{align}\label{eq:u13}
\cent(a) = \{x\in \balg: xa = ax\}
\end{align}
be the \emph{centralizer} of $a$ with respect to the ordinary matrix product. It follows from \eqref{Esharpdefined} that, for any $a \in \balg$, $\cent(a)\cap \cent(a^{t})$ is a subalgebra of $(\balg, \adjm)$ containing the identity matrix $I$, so is a radial $\infty$-Hsiang algebra having positive dimension whenever the
restriction of the metric is nondegenerate. If $a$ is \emph{nonderogatory} (i.e. its minimal polynomial equals its characteristic polynomial), then $\cent(a) = \fie[a] = \fie\{I, a, a^{2}\}$ (the second equality by the Cayley-Hamilton theorem) \cite{Dolinar-Guterman-Kuzma-Oblak}, so $\cent(a)\cap \cent(a^{t})$ is often just the span $\fie\{I\}$. Interesting subalgebras occur when $a$ is nonderogatory and $a^{t} \in \cent(a)$, in which case $\cent(a)\cap \cent(a^{t}) = \cent(a)= \fie\{I, a, a^{2}\}$ is a $3$-dimensional subalgebra, which is a radial
$\infty$-Hsiang algebra whenever the restriction of
the metric is nondegenerate.

In this case the restriction of the metric is
nondegenerate if and only if the characteristic
polynomial of $a$ is separable. Indeed, since $a$ is
nonderogatory, the ordinary matrix trace on $\fie[a]$
is its algebra trace, and the transpose restricts to
an automorphism of $\fie[a]$. Hence the assertion
follows from the characterization of finite \'etale
algebras by nondegeneracy of their trace pairing.

\item \label{6su9}
If $a$ is orthogonal, then $\cent(a)\cap \cent(a^{t})$ is the fixed point set of the automorphism $x \to a^{t}xa$.
If $\rho \in \balg$ is such that
\begin{align}\label{eq:u14}
\rho^3=I, \qquad \rho^t=\rho^2\ne I,
\end{align}
then $\rho$ has characteristic polynomial $t^3-1$.
Indeed, over an algebraic closure, its eigenvalues
are cube roots of unity and are invariant under
inversion, with multiplicities, since $\rho$ is
orthogonal. As $\rho\neq I$, all three cube roots
occur. Consequently, $\tr(\rho)=\tr(\rho^2)=0$, and
$I,\rho,\rho^2$ are pairwise orthogonal with squared
norm $3$. The $3$-dimensional subspace
$\balg_{\rho}=\cent(\rho)=\fie\{I,\rho,\rho^2\}$
of $\rho$-circulant matrices is simultaneously a
nonexact radial $\infty$-Hsiang algebra and a nonexact
nonradial Hsiang algebra.
Using \eqref{EldOk} and the identities $3\det(x) = (\scalh{x}{x} - \scalh{x}{\rho x})\tr L_{\adjm}(x)$ and $3\scalh{x\adjm x}{x\adjm x} = \scalh{x}{x}^{2} - \scalh{x}{\rho x}^{2}$ it can be checked that
 $(\balg_\rho,\adjm, \scalh{}{})$ also satisfies
\begin{align}\label{eq:u15}
\begin{aligned}
 \scalh{(x\adjm  x)}{x\adjm  (x \adjm  x)}-\scalh{x\adjm  x}{x \adjm  x}\tr L_{\adjm}(x)
  &=\scalh{x}{x}\det(x)-\scalh{x\adjm  x}{x \adjm  x}\tr L_{\adjm}(x)\\
 &=b(x,x)\scalh{x\adjm  x}{x}
 \end{aligned}
\end{align}
in which $b(x,x)=-\tfrac13\scalh{x}{\rho x}$ is not a multiple of $\scalh{x}{x}$, thus providing an example of a (nonexact) nonradial Hsiang algebra.
\end{enumerate}

Lemma \ref{twistedadjugateh4lemma} identifies the twisted adjugate algebra with the admissible cubic algebra \ref{EO6} attached to $\herm(4, \fie)$ (see Section \ref{summaryclassificationsection} and Remark \ref{rem:EOvvi}).

\begin{lemma}\label{twistedadjugateh4lemma}
Suppose $\chr\fie \neq 2$. Let $\herm_{0}(4, \fie)$ be the space of trace-free symmetric $4\times 4$ matrices with the product $x\diamond y=x\jprod y-\tfrac14\tr(x\jprod y)I$, where $x \jprod y = \tfrac12(xy + yx)$. Let $\mathsf{Q}$ be the quaternion algebra over $\fie$ with basis $1,u_1,u_2,u_3$, $u_1^2=u_2^2=-1$, $u_1u_2=-u_2u_1=u_3$, and identify $\fie^4$ with $\mathsf{Q}$ through $e_1,e_2,e_3,e_4\mapsto 1,u_1,u_2,u_3$. The map $\Om:\balg = \mat_{3\times 3}(\fie)\to \herm_{0}(4, \fie)$ given by
\begin{align}\label{Omegatwisted}
\Om(x)(w)=-\tfrac12\sum_{p=1}^{3}\sum_{q=1}^3x_{pq}\,u_p\,w\,u_q,\qquad w\in \mathsf{Q},
\end{align}
is an isomorphism of algebras from the twisted adjugate algebra $(\balg, \adjm)$ onto $(\herm_{0}(4, \fie), \diamond)$.
\end{lemma}
For $x=I$, \eqref{Omegatwisted} gives $\Om(I)=\operatorname{diag}(\tfrac32,-\tfrac12,-\tfrac12,-\tfrac12)=2E_{11}-\tfrac12 I$, in accordance with \cite[Lemma $9$]{Elduque-Okubo-nx}. Over $\rea$ the existence of such an isomorphism was established in \cite{Fox-Tkachev} using the Hodge star and the irreducibility of $\herm_{0}(4, \rea)$ as an $\mathfrak{so}(4)$-module. The first proof below keeps the Hodge star, replaces the representation-theoretic steps by the identification of self-dual and anti-self-dual forms with left and right quaternion multiplications, and replaces irreducibility by a Gram matrix computation. The second proof, valid when moreover $\chr \fie \neq 3$, places the result in the framework of Theorem \ref{thm:EOgraded}.

\begin{proof}[First proof]
\emph{Step 1: $(\balg,\adjm)$ as a tensor square of the cross product.} Write $\operatorname{cof}(x)=\adj(x)^t$, so that $x\adjm y=\operatorname{cof}(x,y)$ is the polarization of $\operatorname{cof}$. The identity $\operatorname{cof}(M)(v\times v')=(Mv)\times(Mv')$, valid for $M\in\balg$ and $v,v'\in\fie^3$, polarizes to
\begin{align}\label{cofpol}
\operatorname{cof}(M,N)(v\times v')=\tfrac12\bigl((Mv)\times(Nv')+(Nv)\times(Mv')\bigr).
\end{align}
For $M=ab^t$ and $N=cd^t$, with $a,b,c,d\in\fie^3$, the right side of \eqref{cofpol} equals $\tfrac12\bigl((b\cdot v)(d\cdot v')-(d\cdot v)(b\cdot v')\bigr)a\times c=\tfrac12\bigl((b\times d)\cdot(v\times v')\bigr)a\times c$, by the Lagrange identity. Since the vectors $v\times v'$ span $\fie^3$, this gives $(ab^t)\adjm(cd^t)=\tfrac12(a\times c)(b\times d)^t$. Hence the linear isomorphism $\Theta:\fie^3\tensor\fie^3\to\balg$, $\Theta(a\tensor b)=2ab^t$, satisfies
\begin{align}\label{Thetatensor}
\Theta(a\tensor b)\adjm\Theta(c\tensor d)=\Theta\bigl((a\times c)\tensor(b\times d)\bigr),
\end{align}
that is, $\Theta$ is an isomorphism from the tensor square of $(\fie^3,\times)$ onto $(\balg,\adjm)$.

\emph{Step 2: the Hodge star.} Let $\Lambda$ be the space of skew-symmetric $4\times4$ matrices, with basis $S_{ij}=E_{ij}-E_{ji}$, $i<j$, and let $\ast\colon\Lambda\to\Lambda$ be given by $(\ast A)_{ij}=\tfrac12\sum_{p=1}^{4}\sum_{q=1}^{4}\ep_{ijpq}A_{pq}$, with $\ep$ the Levi-Civita symbol, $\ep_{1234}=1$. If $\{i,j,k,l\}=\{1,2,3,4\}$ with $i<j$ and $k<l$, then
\begin{align}\label{starbasis}
\ast S_{ij}=\ep_{ijkl}S_{kl},
\end{align}
and $\ast^2=\id$. Since $\chr\fie\neq2$, $\Lambda=\Lambda_+\oplus\Lambda_-$, with $\Lambda_\pm$ the $(\pm1)$-eigenspaces of $\ast$. By \eqref{starbasis}, $\ast$ is an isometry of the bilinear form $(X,Y)\mapsto\tr(XY)$, for which $\tr(S_{ij}S_{kl})=-2$ if $(i,j)=(k,l)$ and $0$ otherwise. For $X\in\Lambda_+$ and $Y\in\Lambda_-$ this gives $\tr(XY)=\tr(\ast X\ast Y)=-\tr(XY)$, so
\begin{align}\label{trorth}
\tr(XY)=0\qquad\text{for } X\in\Lambda_+,\ Y\in\Lambda_-.
\end{align}

\emph{Step 3: self-dual and anti-self-dual forms as quaternion multiplications.} For $z\in \mathsf{Q}$ let $L_z$ and $R_z$ denote left and right multiplication by $z$ on $\mathsf{Q}=\fie^4$. Evaluating on $1,u_1,u_2,u_3$ shows that $L_{u_p}\in\Lambda_+$ and $R_{u_p}\in\Lambda_-$ for $p = 1, 2, 3$, and that $\{L_{u_{p}}\}$ and $\{R_{u_{p}}\}$ are bases of $\Lambda_{+}$ and $\Lambda_{-}$. For $a\in\fie^3$ write $\iota(a)=a_1u_1+a_2u_2+a_3u_3$, and put
\begin{align}\label{ABdefined}
\mathsf{A}(a)=\tfrac12L_{\iota(a)}\in\Lambda_+,\qquad \mathsf{B}(a)=-\tfrac12R_{\iota(a)}\in\Lambda_-.
\end{align}
The quaternion identity $\iota(a)\iota(c)=-(a\cdot c)1+\iota(a\times c)$, together with $L_zL_{z'}=L_{zz'}$, $R_zR_{z'}=R_{z'z}$, and $L_zR_{z'}=R_{z'}L_z$, gives
\begin{align}\label{ABrel}
&\mathsf{A}(a)\mathsf{A}(c)=\tfrac12\mathsf{A}(a\times c)-\tfrac14(a\cdot c)I,&
&\mathsf{B}(b)\mathsf{B}(d)=\tfrac12\mathsf{B}(b\times d)-\tfrac14(b\cdot d)I,&
&\mathsf{A}(a)\mathsf{B}(b)=\mathsf{B}(b)\mathsf{A}(a),
\end{align}
for $a,b,c,d\in\fie^3$.

\emph{Step 4: the isomorphism.} Let $\psi:\fie^3\tensor\fie^3\to\eno(\fie^4)$ be the linear map with $\psi(a\tensor b)=4\mathsf{A}(a)\mathsf{B}(b)=-L_{\iota(a)}R_{\iota(b)}$. Since $\mathsf{A}(a)$ and $\mathsf{B}(b)$ are commuting skew-symmetric matrices, $\psi(a\tensor b)$ is symmetric, and its trace vanishes by \eqref{trorth}; thus $\psi$ takes values in $\herm_{0}(4, \fie)$. Let $X=\mathsf{A}(a)\mathsf{B}(b)$ and $Y=\mathsf{A}(c)\mathsf{B}(d)$. By \eqref{ABrel},
\begin{align}\label{XYsym}
\tfrac12(XY+YX)=\tfrac14\mathsf{A}(a\times c)\mathsf{B}(b\times d)+\tfrac1{16}(a\cdot c)(b\cdot d)I.
\end{align}
Elements of $\Lambda$ are trace-free, $\tr\bigl(\mathsf{A}(a\times c)\mathsf{B}(b\times d)\bigr)=0$ by \eqref{trorth}, and $\tr I=4$, so $\tr(XY)=\tfrac14(a\cdot c)(b\cdot d)$ and $X\diamond Y=\tfrac14\mathsf{A}(a\times c)\mathsf{B}(b\times d)$. Multiplying by $16$ gives
\begin{align}\label{psihom}
\psi(a\tensor b)\diamond\psi(c\tensor d)=\psi\bigl((a\times c)\tensor(b\times d)\bigr),
\end{align}
so $\psi$ is a homomorphism from the tensor square of $(\fie^3,\times)$ into $(\herm_{0}(4, \fie),\diamond)$. Moreover, $\tr\bigl(\psi(a\tensor b)\psi(c\tensor d)\bigr)=4(a\cdot c)(b\cdot d)$, so the images of the basis vectors $e_p\tensor e_q$ have Gram matrix $4$ times the identity, which is invertible because $\chr\fie\neq2$. Hence $\psi$ is injective, and it is bijective because $\dim \herm_{0}(4, \fie)=9=\dim\fie^3\tensor\fie^3$. By \eqref{Thetatensor} and \eqref{psihom}, $\Om=\psi\circ\Theta^{-1}$ is an isomorphism from $(\balg,\adjm)$ onto $(\herm_{0}(4, \fie),\diamond)$, and $\Om(ab^t)=\tfrac12\psi(a\tensor b)=-\tfrac12L_{\iota(a)}R_{\iota(b)}$, which is \eqref{Omegatwisted}.
\end{proof}

\begin{proof}[Second proof, for $\chr\fie\notdivides 6$]
By Theorem \ref{thm:EOgraded} below, it suffices to find an isomorphism of $\zmodtwo$-graded pseudocomposition algebras between the algebras attached to $((\balg,\adjm),I)$ and to $((\herm_{0}(4, \fie),\diamond),e)$, with $e=\operatorname{diag}(-\tfrac12,-\tfrac12,-\tfrac12,\tfrac32)=2E_{44}-\tfrac12 I$. By Remark \ref{rem:EOvvi}, the first is the algebra of trace-free $3\times 3$ matrices with $x\ast y = x\jprod y - \tfrac13\tr(x\jprod y)I$, graded by the transpose.

For the second, $V=e^\perp$ is the space of trace-free symmetric $4\times4$ matrices $b=(b_{ij})$ with $b_{44}=0$, with the product \eqref{EOstarsummary} and grading automorphism $\varphi(b)=-2e\diamond b$. As shown in \cite[Section $6$, Remark $2$]{Elduque-Okubo-nx}, $\varphi$ fixes the entries $b_{ij}$ with $i,j\leq3$ and changes the sign of the entries $b_{k4}=b_{4k}$. Let $C=\fie\times\fie$ be the Cayley--Dickson double of $\fie$, with multiplication $(b_0,b_1)(c_0,c_1)=(b_0c_0+b_1c_1,\,b_0c_1+b_1c_0)$ and standard involution $\overline{(b_0,b_1)}=(b_0,-b_1)$. By \cite[Theorem $15$]{Elduque-Okubo-nx}, the linear map $\Psi$ given by $\Psi(e)=1$ and, for $b\in V$, $\Psi(b)=(x_{ij})$ with $x_{ij}=\bigl(b_{ij},\,\ep_{ijk}b_{k4}\bigr)\in C$ for $1\leq i,j\leq3$, where the index $k$ is the one with $\{i, j, k\} = \{1, 2, 3\}$ when $i \neq j$ (and the second entry is $0$ when $i = j$), is an isomorphism from the Jordan algebra $\mathbb{J}(V)$ onto $\herm(3, C)$. Hence $\Psi$ restricts to an isomorphism of pseudocomposition algebras from $V$ onto the trace zero part of $\herm(3, C)$, and $\Psi\circ\varphi=\kappa\circ\Psi$, where $\kappa$ is the entrywise standard involution of $C$.

The elements $u_\pm=\tfrac12(1,\pm1)$ are orthogonal idempotents of $C$ with $u_++u_-=1$ and $\overline{u_\pm}=u_\mp$. A matrix $x\in \herm(3, C)$ can be written uniquely as $x=Xu_++Yu_-$ with $X,Y\in \mat_{3\times 3}(\fie)$, and the condition $x_{ji}=\overline{x_{ij}}$ reads $Y=X^t$. Since $u_+u_-=0$, the map $Xu_++X^tu_-\mapsto X$ is a trace preserving isomorphism of Jordan algebras $\herm(3, C)\to \mat_{3\times 3}(\fie)^+$, under which $\kappa$ corresponds to $X\mapsto X^t$. Composing, the graded pseudocomposition algebra attached to $(\herm_{0}(4, \fie),\diamond,e)$ is isomorphic to that attached to $(\balg, \adjm, I)$.
\end{proof}

\subsection{Spectral extensions}

Section \ref{sec:extension} describes a process of extending a metrized commutative algebra to a metrized commutative algebra of one dimension more by adjoining to it an idempotent such that multiplication by the idempotent is multiplication by a scalar $\la$ on the original algebra. Precisely, the \emph{$\lambda$-spectral extension} of the metrized commutative $\fie$-algebra $(\balg, h)$ is the metrized commutative $\fie$-algebra $(\lalg(\balg, h, \la), \lb \dum, \dum \ra)$ with underlying vector space $\lalg = \fie \oplus \balg$ equipped the multiplication and metric defined by
\begin{align}\label{spectralext}
\begin{aligned}
&(r, x)(s, y) = (rs - h(x, y), xy + \la(ry +sx)),\\
& \lb (r, x), (s, y)\ra = rs -\la^{-1} h(x, y).
\end{aligned}
\end{align}
The main results of Section \ref{sec:extension} show that any radial $\infty$-Hsiang algebra having Peirce complexity $2$ is obtained via $\la$-spectral extension for $\la = -1$ or $\la = -1/2$ and some very simple choices of $\balg$. Precisely:
\begin{enumerate}
\item Lemma \ref{nohalveslemma} shows that the $(-1)$-spectral extension of a metrized algebra with trivial multiplication yields a radial pseudocomposition algebra which is a radial $\infty$-Hsiang algebra containing an idempotent having nonzero Peirce number $n_{-1}(e)$ equal to the dimension of the original algebra.
\item Lemma \ref{pcacmlemma} shows that the $(-1/2)$-spectral extension of a radial pseudocomposition algebra yields an admissible cubic metrized algebra containing an idempotent having nonzero Peirce number $n_{-1/2}(e)$ equal to the dimension of the original algebra.
\end{enumerate}
In both cases the extended algebra can contain other idempotents whose Peirce numbers differ from those of the distinguished idempotent.

\subsection{Retractions of Jordan algebras}\label{retractionsection}
Let $(\jalg, \jmlt, \lb \dum, \dum)$ be a metrized commutative algebra and let $\balg \subset \jalg$ be a subalgebra that is metrically nondegenerate, so that $\jalg = \balg \oplus \balg^{\perp}$ where $\balg^{\perp}$ is the orthocomplement of $\balg$. On $\alg = \balg^{\perp}$ define a commutative product by $xy = (x\jmlt y)^{\perp}$ for $x, y \in \alg$, where for $x \in \jalg$, $x = x^{\top} + x^{\perp}$ with $x^{\top} \in \balg$ and $x^{\perp} \in \alg$. The product $xy$ on $\alg$ is nontrivial provided that $\balg \oplus \alg$ is \emph{not} a $\zmodtwo$ algebra grading of $\jalg$. The induced metric on $\alg$, also denoted $\lb \dum, \dum \ra$, is automatically invariant with respect to this projected product. The algebra $(\alg, \lb \dum, \dum \ra)$ is called the \emph{retraction} of $(\jalg, \jmlt, \lb \dum, \dum \ra)$ along $\balg$. In the special case that $\balg$ is the span of a unit $e$ in $\jalg$, it is called the \emph{deunitalization}.

Let $(\jalg, \jmlt)$ be a unital Jordan $\fie$-algebra with unit $e$ and having generic degree $3$, so that for all $x \in \jalg$ there holds
\begin{align}\label{cubicjordan}
0 = x\jmlt(x\jmlt x) - \si_{1}(x)x\jmlt x + \si_{2}(x) x - \si_{3}(x)e
\end{align}
where the homogeneity $i$ forms $\si_{i}$ are the coefficients of the general minimum polynomial. In particular, $\si_{1} = t$ is the generic trace and $\si_{3} = n$ is the generic norm and the linearizations $\si_{2}(x, y)$ and $\si_{3}(x, y, z)$ satisfy $2\si_{2}(x, y) = t(x)t(y) - t(x\jmlt y)$ and $3\si_{3}(x) = t(x)\si_{2}(x) - 2\si_{2}(x\jmlt x, x)$. If $\jalg$ is separable, then $\lb x, y \ra = t(x\jmlt y)$ is an invariant metric that satisfies $\lb x, y \ra = \si_{2}(e, x\jmlt y)$. For a Jordan algebra of generic degree at most $2$, the analogous construction yields nothing of interest, because then $x\jmlt x = -n(x)e$ for every $x$ in the kernel of the generic trace, so that the retracted product along a unital subalgebra is trivial.

\begin{lemma}\label{cubicjordanretractionlemma}
Suppose $\chr \fie \notdivides 6$. Let $(\jalg, \jmlt)$ be a unital Jordan $\fie$-algebra with unit $e$ and having generic degree $3$. The retraction $(\alg, \lb\dum, \dum \ra)$ of $(\jalg, \jmlt, \lb \dum, \dum \ra)$ along a metrically nondegenerate unital subalgebra $\balg$ of $\jalg$, metrized by the restriction of the trace form $t(x\jmlt y)$ (assumed nondegenerate), is a radial $\infty$-Hsiang algebra with constant $\tfrac{1}{6}$, provided the retracted multiplication is not trivial.
\end{lemma}
\begin{proof}
Suppose $\balg \subset \jalg$ is a unital subalgebra that is metrically nondegenerate with respect to $\lb \dum, \dum \ra$ and so is transverse to its orthocomplement $\alg = \balg^{\perp}$, and let $(\alg, \lb\dum, \dum \ra)$ be the retraction of $(\jalg, \jmlt, \lb \dum, \dum \ra)$ along $\balg$. Because $e \in \balg$, $\alg \subset \ker t$.
Suppose $\chr \fie \notdivides 6$. It is claimed that $(\alg, \lb\dum, \dum \ra)$ is a radial $\infty$-Hsiang algebra with constant $\tfrac{1}{6}$.
Because $e \in \balg$ and $t(x) = \lb e, x\ra$, $t$ vanishes on $\alg$, so $x \in \alg$ satisfies $\si_{2}(x) = -\tfrac{1}{2}t(x\jmlt x) = -\tfrac{1}{2}\lb x, x\ra$ and $\si_{3}(x) = -\tfrac{2}{3}\si_{2}(x\jmlt x, x) = \tfrac{1}{3}\lb x, x\jmlt x\ra = \tfrac{1}{3}\lb x, x^{2}\ra$ and so \eqref{cubicjordan} yields $x\jmlt (x\jmlt x) = \tfrac{1}{2}\lb x, x\ra x + \tfrac{1}{3}\lb x, x^{2}\ra e$. Because $\alg\jmlt \balg \subset \alg$, there holds
\begin{align}\label{eq:u16}
\begin{aligned}
\lb (x^{2})^{2}, x \ra& = \lb x^{2} \jmlt x^{2}, x\ra = \lb x^{2}, x \jmlt x^{2}\ra = \lb x\jmlt x - (x\jmlt x)^{\top}, x\jmlt (x\jmlt x - (x\jmlt x)^{\top})\ra\\
& = \lb x\jmlt x  - 2(x\jmlt x)^{\top}, x\jmlt (x\jmlt x)\ra+ \lb (x\jmlt x)^{\top}\jmlt (x\jmlt x)^{\top}, x\ra\\
& = \lb x^{2} - (x\jmlt x)^{\top}, x\jmlt (x\jmlt x)\ra = \lb x^{2} - (x\jmlt x)^{\top},  \tfrac{1}{2}\lb x, x\ra x + \tfrac{1}{3}\lb x, x^{2}\ra e\ra\\
& = \tfrac{1}{2}\lb x, x\ra\lb x^{2}, x\ra - \tfrac{1}{3}\lb x, x^{2}\ra\lb x\jmlt x, e\ra = \tfrac{1}{6}\lb x, x\ra\lb x^{2}, x\ra,
\end{aligned}
\end{align}
which shows that $(\alg, \lb \dum, \dum \ra)$ is a radial $\infty$-Hsiang algebra with constant $\tfrac{1}{6}$, provided the induced product is nontrivial.
\end{proof}
Over the real field Lemma \ref{cubicjordanretractionlemma} was proved in \cite[Proposition $6.4.4$]{Nadirashvili-Tkachev-Vladuts}, and the general case is essentially the same.

\begin{lemma}\label{quarticjordanretractionlemma}
Suppose $\chr \fie \notdivides 6$. Let $(\jalg, \jmlt)$ be a unital Jordan $\fie$-algebra having generic degree $4$, metrized by $\lb x, y\ra = t(x\jmlt y)$, where $t$ is the generic trace, and suppose this form is nondegenerate. The deunitalization $(\alg, \lb\dum, \dum \ra)$ of $(\jalg, \jmlt, \lb \dum, \dum \ra)$ is a radial admissible cubic algebra, hence a radial $\infty$-Hsiang algebra, with constant $\tfrac{1}{3}$, provided the retracted multiplication is not trivial.
\end{lemma}
\begin{proof}
Because $(\jalg, \jmlt)$ has generic degree $4$, for all $x \in \jalg$ there holds
\begin{align}\label{quarticjordan}
0 = x\jmlt(x\jmlt(x\jmlt x)) - \si_{1}(x)x\jmlt(x\jmlt x) + \si_{2}(x) x\jmlt x - \si_{3}(x)x + \si_{4}(x)e.
\end{align}
where the homogeneity $i$ forms $\si_{i}$ are the coefficients of the generic minimum polynomial. In particular, $\si_{1} = t$. If $x \in \alg$, then $x^{2} = x\jmlt x - (x\jmlt x)^{\top} = x\jmlt x - \tfrac{1}{4}\lb x, x \ra e$. Because $\lb e, e \ra = t(e) = 4$, this implies $\lb x\jmlt x, x\jmlt x\ra = \lb x^{2}, x^{2}\ra + \tfrac{1}{4}\lb x, x\ra^{2}$.

If $x \in \alg$, then $t(x) = \lb e, x \ra = 0$, and $\si_{2}(x) = -\tfrac{1}{2}t(x\jmlt x) = -\tfrac{1}{2}\lb x, x \ra$, $\si_{3}(x) = \tfrac{1}{3}t(x\jmlt (x\jmlt x))= \tfrac{1}{3}\lb x, x \jmlt x\ra = \tfrac{1}{3}\lb x, x^{2}\ra$ and $\si_{4}(x) = -\tfrac{1}{4}t(x\jmlt (x\jmlt (x\jmlt x)) + \tfrac{1}{8}t(x\jmlt x)^{2} = -\tfrac{1}{4}t((x\jmlt x)\jmlt (x\jmlt x)) + \tfrac{1}{8}\lb x,x\ra^{2} = -\tfrac{1}{4}\lb x\jmlt x, x\jmlt x\ra + \tfrac{1}{8}\lb x,x\ra^{2}= -\tfrac{1}{4}\lb x^{2}, x^{2}\ra + \tfrac{1}{16}\lb x, x\ra^{2}$, so by \eqref{quarticjordan} and power associativity of Jordan algebras,
\begin{align}\label{qj2}
\begin{aligned}
(x\jmlt x) \jmlt (x\jmlt x) & = x\jmlt(x\jmlt(x\jmlt x)) = \tfrac{1}{2}\lb x, x \ra x\jmlt x +\tfrac{1}{3}\lb x, x^{2}\ra x + (\tfrac{1}{4}\lb x^{2}, x^{2}\ra - \tfrac{1}{16}\lb x, x\ra^{2}) e.
\end{aligned}
\end{align}
By \eqref{qj2} and the definition of the projected product,
\begin{align}\label{qj3}
\begin{aligned}
(x^{2})^{2}& = x^{2} \jmlt x^{2} - \tfrac{1}{4}\lb x^{2},  x^{2} \ra e\\
&= (x\jmlt x) \jmlt (x\jmlt x) - \tfrac{1}{2}\lb x, x\ra x\jmlt x + \tfrac{1}{16}\lb x, x\ra^{2}e - \tfrac{1}{4}\lb x^{2},  x^{2} \ra e\\
&= \tfrac{1}{3}\lb x, x^{2}\ra x
\end{aligned}
\end{align}
The identity \eqref{qj3} means that $(\alg, \lb \dum, \dum \ra)$ is a radial admissible cubic algebra with constant $\tfrac{1}{3}$ in the sense of Definition \ref{acmetrizeddefinition}, so that $(\alg, \lb \dum, \dum \ra)$ is a radial $\infty$-Hsiang algebra with constant $\tfrac{1}{3}$, provided the product on $\alg$ is nontrivial. As in the proof of Corollary \ref{exactaccorollary}, $\alg$ is exact if and only if $\tr L_{\jmlt}$ is a multiple of $t$; by Lemma \ref{simplejordantracelemma} this holds when $\jalg\tensor_{\fie}\bar{\fie} \cong \herm(4, \hur)$ and $t$ is the generic trace.
\end{proof}

Lemma \ref{quarticjordanretractionlemma} yields examples in dimension $3 + 6d$ for $d \in \{0, 1, 2, 4\}$, supposing $\chr \fie \notdivides 6$:
\begin{itemize}
\item For $d \in \{1, 2, 4\}$, let $\hur$ be a $d$-dimensional Hurwitz algebra over $\fie$, and let $\herm(4, \hur)$ be the Jordan algebra of $4 \times 4$ Hermitian matrices with entries in $\hur$. Its deunitalization is an exact Hsiang $\fie$-algebra of dimension $3 + 6d$ that can be viewed as a trace-free Hermitian matrices with the trace-free Jordan product.
\item For $d = 0$, the deunitalization of the fourfold product $\fie \times \fie \times \fie \times \fie$ with the metric such that the vectors $e_{i}$ spanning the $i$th factor constitute an orthonormal basis summing to the unit $e$ yields a $3$-dimensional exact Hsiang algebra spanned by idempotents $f_{i} = 2e_{i} - \tfrac{1}{2}e$ satisfying $f_{i}f_{j} = -\tfrac{1}{2}(f_{i} + f_{j})$.
\end{itemize}

The main results of this paper show that all radial $\infty$-Hsiang algebras of submaximal Peirce complexity arise as retractions of Jordan algebras of degree at most $4$.

\begin{table}[htbp]
\centering\footnotesize
\setlength{\tabcolsep}{4pt}
\renewcommand{\arraystretch}{1.3}
\begin{tabularx}{\textwidth}{|>{\raggedright\arraybackslash}p{3.1cm}|>{\raggedright\arraybackslash}p{2.3cm}|>{\raggedright\arraybackslash}X|>{\raggedright\arraybackslash}p{3.9cm}|>{\raggedright\arraybackslash}p{2.3cm}|}
\hline
\textbf{Example} & \textbf{Dimension} & \textbf{Type, grading} & \textbf{Peirce numbers; exactness} & \textbf{Reference}\\
\hline
\multicolumn{5}{|l|}{\textit{Polar algebras}, $\theta=\tfrac43$}\\
\hline
polar algebra & $n\ge 2$ & $\zmodtwo$-graded $\alg_{0}\oplus\alg_{1}$; RAC if $\dim\alg_{0}=1$, never RPC if $\dim\alg_{0}\ge2$ & $n_{-1}=\dim\alg_{0}-1$; exact if $\dim\alg_{0}\ge2$ & Def.~\ref{polaralgebradefined}, \eqref{polarPeirce}, Lem.~\ref{spindoublepolarlemma}\\
spectral extension & $1+n$ & $\dim\alg_{0}=1$ & $(0,1,n-1)$; not exact unless $\chr\fie\divides n$ & \eqref{polarnonexact}\\
Lawson cubic & $4$ & $\dim\alg_{0}=\dim\alg_{1}=2$ & $(1,1,1)^{\ast}$; exact & \eqref{lawsoneigencubic}\\
special & $3$ & $\dim\alg_{0}=1$; RAC & $(0,2,0)^{\ast}$; exact & \eqref{3dpolar1}\\
\hline
\multicolumn{5}{|l|}{\textit{Trace-free $3\times3$ Hermitian matrices over Hurwitz algebras}, $\theta=\tfrac16$}\\
\hline
$\herm_{0}(3,\hur)$, $d=\dim\hur$; $\pq_{\al}(\fie)$ for $d=0$ & $3d+2\in\{2,5,8,14,26\}$ & RPC; deunitalization of $\herm(3,\hur)$; Cartan isoparametric cubics & $(d+1,0,2d)$; exact & Sec.~\ref{isoparametricexample}\\
\hline
\multicolumn{5}{|l|}{\textit{Twisted adjugate algebras}, $\theta=\tfrac13$}\\
\hline
$(\balg,\adjm,\scalh{}{})$ & $9$ & RAC, $N=\det$; $\zmodtwo$-graded & $(0,5,3)^{\ast}$; exact & Sec.~\ref{sec:twisted3}\\
isotope $(\balg,\bar{\adjm},h)$ & $9$ & RAC, $h(x,y)=\tr(xy)$ & $(0,8,0)^{\ast}$; not exact & Sec.~\ref{sec:twisted3}\\
$\balg_{t}$ & $6$ & admissible cubic, not Hsiang & $(0,5,0)^{\ast}$; not exact & \ref{6su6}, Sec.~\ref{sec:twisted3}\\
$\balg_{\rho}$ & $3$ & radial $\infty$-Hsiang, nonradial Hsiang & $(0,1,1)^{\ast}$; not exact & \ref{6su9}, Sec.~\ref{sec:twisted3}\\
\hline
\multicolumn{5}{|l|}{\textit{Doubles of twisted adjugate algebras}, $\theta=\tfrac13$}\\
\hline
$(\mat_{3\times3}(\com),\adjm,J)$ & $18$ over $\rea$ & maximal Peirce complexity & $(1,8,8)$; exact & \cite[Prop.~$6.2$]{Tkachev-classification}, \cite[Ch.~$6$]{Nadirashvili-Tkachev-Vladuts}\\
symmetric part & $12$ & maximal Peirce complexity & $(1,5,5)$; exact & \cite[Prop.~$6.2$]{Tkachev-classification}\\
\hline
\multicolumn{5}{|l|}{\textit{Triples of cross-product algebras}, $\theta=\tfrac43$}\\
\hline
$3$-dim cross product & $9$ & $\integer_{3}$-graded; rescaled $(\balg,\adjm)$ & $(0,5,3)^{\ast}$; exact & \cite[Ex.~$6.1$]{Tkachev-classification}\\
$6$-dim color algebra & $18$ & $\integer_{3}$-graded & $(1,8,8)^{\ast}$; exact & \cite{Fox-Tkachev}\\
$7$-dim Malcev algebra & $21$ & $\integer_{3}$-graded & $(4,5,11)^{\ast}$; exact & \cite{Fox-Tkachev}, \cite[\textsection$6.4$]{Tkachev-classification}\\
\hline
\multicolumn{5}{|l|}{\textit{Spectral extensions} and \textit{Jordan retractions}}\\
\hline
$\lalg(\balg,h,\la)$ & $1+\dim\balg$ & $\la=-1$: RPC over trivial $\balg$;\newline $\la=-\tfrac12$: RAC over RPC $\balg$ & $n_{\la}(e)=\dim\balg$ & \eqref{spectralext}, Sec.~\ref{sec:extension}\\
retraction of a Jordan algebra of degree $\le3$ & $\dim\jalg-\dim\balg$ & radial, $\theta=\tfrac16$ & --- & Lem.~\ref{cubicjordanretractionlemma}\\
deunitalized $\herm(4,\hur)$, $d=\dim\hur$ & $3+6d\in\{9,15,27\}$ & RAC, $\theta=\tfrac13$ & exact & Lem.~\ref{quarticjordanretractionlemma}\\
\hline
\end{tabularx}
\caption{\small The example classes of Section \ref{sec:examples}. Peirce numbers $(n_{-1},n_{-1/2},n_{1/2})$ are those of an arbitrary nonzero idempotent $e$; entries marked $^{\ast}$ follow from \eqref{polarPeirce} or from exactness. RAC and RPC stand for radial admissible cubic and radial pseudocomposition.}
\label{tab:examples}
\end{table}

\section{Pseudocomposition, admissible cubic and projectively Jordan algebras}\label{sec:generalclasses}
This section recalls the two classes of algebras appearing in Theorem \ref{thmA}, shows that they are radial $\infty$-Hsiang and projectively Jordan, and recalls the classifications of Meyberg--Osborn and Elduque--Okubo in the form in which they are used.

Rescaling the product by $\la$ and the metric by $c$ changes $\theta$ to $\la^{2}\theta/c$, so $\theta$ is not an invariant of the algebra; when $\alg$ contains a nonzero idempotent $e$ one has $\theta\lb e, e\ra = 1$, and this fixes the metric once the product is fixed. The values of $\theta$ in Table \ref{tab:examples} refer to the normalizations used in Section \ref{sec:examples}; for instance, the twisted adjugate algebra appears there with $\theta = \tfrac13$ and, as the triple of the $3$-dimensional cross product, with $\theta = \tfrac43$.

Two classes of radial $\infty$-Hsiang algebras were classified long before Hsiang algebras were defined. A metrized commutative algebra is a \emph{radial pseudocomposition algebra} if $x^{3} = \theta\lb x, x\ra x$ for all $x$, and a \emph{radial admissible cubic algebra} if $(x^{2})^{2} = \theta\lb x, x^{2}\ra x$ for all $x$ (see Sections \ref{pseudocompositionsection} and \ref{admissiblecubicsection} for the general, not necessarily radial, notions). By the invariance of the metric, the identity \eqref{radialinftyhsiang} can be rewritten as
\begin{align}\label{radialinftyhsiangrewritten}
0 & = \lb (x^{2})^{2} - \theta \lb x, x^{2}\ra x, x \ra = \lb x^{3} - \theta \lb x, x \ra x, x^{2}\ra,
\end{align}
which shows that a radial pseudocomposition algebra and a radial admissible cubic algebra are radial $\infty$-Hsiang. Pseudocomposition algebras were introduced and classified by Meyberg and Osborn \cite{Meyberg-Osborn} and admissible cubic algebras by Elduque and Okubo \cite{Elduque-Okubo-nx}; in both cases the classification is in terms of Jordan algebras of degree at most three, respectively four, and it is recalled in the form needed here in Section \ref{summaryclassificationsection} (Theorems \ref{thm:MO}, \ref{thm:EOclass}, \ref{thm:EOgraded}). The two classes are disjoint except in dimension one: a pseudocomposition algebra has no anisotropic $2$-nilpotents, while in an admissible cubic algebra the square of a $2$-nilpotent is again a $2$-nilpotent (Theorem \ref{noanisotropicsquarezerotheorem}).

\subsection{Pseudocomposition algebras}\label{pseudocompositionsection}

\begin{definition}\label{pseudocompositiondefined}
A commutative algebra $(\alg, \mlt)$ is \emph{pseudocomposition} if there is a symmetric bilinear form $b \in S^{2}\alg^{\ast}$ such that $x^{3} = b(x, x)x$ for all $x \in \alg$.
\end{definition}
The definition of pseudocomposition algebras, Definition \ref{pseudocompositiondefined}, is due to Meyberg and Osborn \cite{Meyberg-Osborn} although these algebras were first studied by Röhrl and Walcher in \cite{Rohrl-Walcher}. See also \cite[Section $3$]{Walcher-rankthree}.

If $\chr \fie \neq 2$, linearizing the defining identity of the pseudocomposition product yields
\begin{align}\label{linearizedpseudocomposition}
L(x^{2}) + 2L(x)^{2} = b(x, x)\id_{\alg} + 2x\tensor b(x, \dum).
\end{align}
An algebra is Jordan if $[L(x^{2}), L(x)] =0$ for all $x$. By \eqref{linearizedpseudocomposition}, a pseudocomposition algebra satisfies $[L(x^{2}), L(x)]y = 2b(x, xy)x - 2b(y, x)x^{2}$ for all $x$ and $y$. Morally this means that a pseudocomposition algebra is close to being Jordan. The sense in which this is the case is formalized in Section \ref{projectivepowerassociativitysection}.

By a theorem of Elduque and Okubo \cite[Theorem $12$]{Elduque-Okubo-nx}, if $\chr \fie \!\notdivides\! 6$ the bilinear form $b$ in Definition \ref{pseudocompositiondefined} is necessarily invariant. Lemma \ref{pclbsquaredlemma} shows something weaker.

\begin{lemma}[\cite{Rohrl-Walcher}]\label{pclbsquaredlemma}
Suppose $\chr \fie \!\notdivides\! 6$. If $\alg$ is a pseudocomposition algebra satisfying $x^{3} = b(x, x)x$ for $b \in S^{2}\alg^{\ast}$, then $b(x^{2}, x^{2}) = b(x, x)^{2}$ for all $x \in \alg$.
\end{lemma}
\begin{proof}
Although this is proved as equation $(1.11)$ in \cite{Rohrl-Walcher}, the proof given here is slightly simpler.
Polarizing $x^{3} = b(x, x)x$ shows
\begin{align}\label{pci1}
0 & = 2x(xy) + yx^{2} - 2b(x, y)x - b(x,x)y,
\end{align}
for all $x,y \in \alg$. Taking $y = x^{2}$ in \eqref{pci1} and simplifying the result using $x^{3} = b(x, x)x$  yields
\begin{align}\label{pci2}
0 & = (x^{2})^{2} + b(x, x)x^2 - 2b(x, x^{2})x,
\end{align}
for all $x \in \alg$. Interchanging $x$ and $y$ in \eqref{pci1}, replacing $y$ by $x^{2}$, and simplifying the result using $x^{3} = b(x, x)x$ and \eqref{pci2} yields
\begin{align}\label{pci3}
\begin{aligned}
0 & = 2x^{2}x^{3} + x(x^{2})^{2} - 2b(x, x^{2})x^{2}  - b(x^{2}, x^{2})x\\
& = b(x, x) x^{3} - b(x^{2}, x^{2})x = (b(x, x)^{2} - b(x^{2}, x^{2}))x,
\end{aligned}
\end{align}
for all $x \in \alg$. If $x \neq 0$ this shows $b(x^{2}, x^{2}) = b(x, x)^{2}$.
\end{proof}

\begin{definition}\label{radialpseudocompositiondefined}
A metrized commutative $\fie$-algebra $(\alg, \lb \dum, \dum \ra)$ is a \emph{radial pseudocomposition} algebra or an \emph{eikonal} algebra \emph{with constant $\theta \in \fiet$} if $x^{3} = \theta \lb x, x \ra x$ for all $x \in \alg$.
\end{definition}

\begin{remark}
The scalar factor $\theta$ is not meaningful because if $(\alg, \lb \dum, \dum \ra)$ is radial pseudocomposition with constant $\theta$, then $(\alg, \theta\lb \dum, \dum \ra)$ is radial pseudocomposition with constant $1$. The reason for including $\theta$ is for comparison with Hsiang algebras, for which the Hsiang constant can only be scaled modulo squares.
\end{remark}

\begin{lemma}\label{pseudocompositionnm12lemma}
A radial pseudocomposition algebra with constant $\theta \in \fiet$ is a radial $\infty$-Hsiang algebra with Hsiang constant $\theta$ and such that $n_{\shortminus1/2}(e) = 0$ for any nonzero idempotent $e \in \alg$.
\end{lemma}
\begin{proof}
By assumption, $\lb x^{2}, x^{3}\ra = \theta\lb x, x \ra\lb x^{2}, x\ra$ for all $x \in \alg$, so $\alg$ is $\infty$-Hsiang. Let $e \in \idem(\alg)$. By \eqref{linearizedpseudocomposition} there holds
\begin{align}\label{eq:u17}
\begin{aligned}
(2L(e) - \id)(L(e) + \Id)   - 2\theta e\tensor \lb e, \dum \ra &= 2L(e)^{2} + L(e) - \Id - 2\theta e\tensor \lb e, \dum \ra \\
&= 2L(e)^{2} + L(e) - \theta \lb e, e \ra\Id - 2\theta e\tensor \lb e, \dum \ra = 0.
\end{aligned}
\end{align}
It follows that $-1/2$ cannot appear in the Peirce spectrum of $e$.
\end{proof}

\begin{lemma}\label{pseudocompositionsimplelemma}
If $\chr \fie \!\notdivides\! 6$, a radial pseudocomposition $\fie$-algebra is simple.
\end{lemma}
\begin{proof}
This follows from \eqref{pci1} and its linearization; see \cite[Proposition $2.3$]{Meyberg-Osborn} for the proof. When the algebra contains a nonzero idempotent this follows also from Theorem \ref{thm:simple} and Lemma \ref{pseudocompositionnm12lemma}.
\end{proof}

\subsection{Admissible cubic algebras}\label{admissiblecubicsection}
Definition \ref{admissiblecubicdefinition} is due to Elduque and Okubo \cite{Elduque-Okubo-nx}.

\begin{definition}\label{admissiblecubicdefinition}
An \emph{admissible cubic algebra} is a commutative $\fie$-algebra $\alg$ equipped with a cubic form $N$ such that
\begin{align}\label{ac1}
&(x^{2})^{2} = N(x)x, &&\text{for all}\,\,x \in \alg.
\end{align}
\end{definition}
Via a Zariski density argument, taking $x^{2}$ in place of $x$ in \eqref{ac1} shows that $N(x^{2}) = N(x)^{2}$, so that admissible cubic algebras are an analogue of composition algebras, with the quadratic form replaced by a cubic form. It could be said that such an algebra carries a cubic form admitting composition and such a formulation seems to have motivated the terminology \emph{admissible cubic}.

Because the theory utilizes polarization of $N(x)$, it works well only supposing $\chr \fie \notin \{2, 3\}$. In this case, \cite[Theorem $1$]{Elduque-Okubo-nx} shows that there exists an invariant bilinear form $h$ on $\alg$ such that $N(x) = h(x, x^{2})$ and that, moreover, if $N$ is not identically zero then $h$ is uniquely determined. This result motivates the following definition.
\begin{definition}\label{acmetrizeddefinition}
An \emph{admissible cubic metrized} commutative $\fie$-algebra $(\alg,\lb \dum, \dum \ra)$ with constant $\theta \in \fiet$ is a metrized commutative algebra for which
\begin{align}\label{cam1}
&(x^{2})^{2} = \theta \lb x^{2}, x\ra x, &&\text{for all}\,\,x \in \alg.
\end{align}
Its cubic form is $N(x) = \theta \lb x^{2}, x\ra$.
\end{definition}
By the results of Elduque and Okubo, except in characteristic dividing $6$, this definition is redundant in the sense that an admissible cubic algebra with nonvanishing cubic form is a admissible cubic metrized commutative algebra, but the terminology is convenient in the present context.

Corollary $8$ of \cite{Elduque-Okubo-nx} classifies admissible cubic metrized commutative algebras over a field $\fie$ such that $\chr \fie \!\notdivides\! 6$.  For the sake of completeness, we recall this result below. In order to formulate it properly, the following construction is needed.

\begin{lemma}[\cite{Elduque-Okubo-nx}]
Suppose $\chr \fie \!\notdivides\! 6$. An admissible cubic metrized commutative $\fie$-algebra $(\alg, \lb \dum, \dum \ra)$ with constant $\theta \in \fiet$ satisfies
\begin{align}
\label{cam2}
&4x^{2}(xy) =3 \theta \lb x^{2}, y\ra x + \theta \lb x^{2}, x \ra y, \\
\label{cam3}
&\begin{aligned}
8(xy)(xz) &+ 4x^{2}(yz) = 6\theta \lb xy, z\ra x + 3\theta \lb x^{2}, y\ra z  + 3\theta \lb x^{2}, z\ra y,
\end{aligned}
\\
\label{cam3b}&\begin{aligned}
8(xy)^{2} &+ 4x^{2}y^{2} = 6\theta \lb x, y^{2}\ra x + 6\theta \lb x^{2}, y\ra y,
\end{aligned}
\\
\label{cam4}&\begin{aligned}
4 (xy)(zw) & + 4(yz)(xw) + 4(zx)(yw)
= 3\theta \lb xy, z\ra w + 3\theta\lb yz, w\ra x + 3\theta\lb zw, x\ra y + 3\theta\lb wx, y\ra z ,
\end{aligned}
\end{align}
for all $\,\,x, y, z, w \in \alg.$
\end{lemma}
\begin{proof}
These all result from polarizing \eqref{cam1}.
\end{proof}

The identity \eqref{cam3} implies that if $e$ is a nonzero idempotent in an admissible cubic metrized commutative $\fie$-algebra, then the direct sum $\fie\{e\} \oplus \alg_{e}(-\tfrac12)$ is a subalgebra of $(\alg, \mlt)$. By Lemma \ref{cubicadmissiblehsianglemma} this is a consequence of Corollary \ref{specialsubalgebracorollary}, which shows that the same thing occurs in any $\infty$-Hsiang algebra.

\begin{lemma}\label{cubicadmissiblehsianglemma}
An admissible cubic metrized commutative algebra $\alg$ with constant $\theta \in \fiet$ is a radial $\infty$-Hsiang algebra with Hsiang constant $\theta$ and such that $n_{\shortminus1}(e) = 0$ for any nonzero idempotent $e\in \alg$.
\end{lemma}
\begin{proof}
That $\alg$ is radial $\infty$-Hsiang follows from the calculation
\begin{align}\label{eq:u18}
\lb x^{3}, x^{2}\ra = \lb x, (x^{2})^{2}\ra = \theta \lb x^{2}, x\ra \lb x, x\ra.
\end{align}
By \eqref{cam2}, for any $x \in \alg$ there holds
\begin{align}\label{eq:u19}
0& = 4L(x^{2})L(x) - \theta \lb x^{2} ,x \ra \id_{\alg} - 3\theta x\tensor \lb x^{2}, \dum \ra.
\end{align}
Taking $x = e$ to be a nonzero idempotent yields
\begin{align}\label{eq:u20}
0 & = (2L(e) - \id)(2L(e) + \id) - 3\theta e \tensor \lb e, \dum \ra,
\end{align}
so that $-1$ cannot be in the Peirce spectrum of $e$.
\end{proof}

An alternative proof of Lemma \ref{cubicadmissiblehsianglemma} can be based on Lemma \ref{cainvolutionlemma}, of independent interest.

\begin{lemma}\label{cainvolutionlemma}
Suppose $\chr \fie \!\notdivides\! 6$. Let $(\alg, \lb \dum, \dum \ra)$ be an admissible cubic metrized commutative $\fie$-algebra with constant $\theta \in \fiet$ and trilinear form $N(x, y, z) = \theta \lb xy, z \ra$.
If $e \in \idem(\alg)$, then $\si_{e} \in \eno(\alg)$ defined by
\begin{align}\label{acorder2automorphism}
\si_{e}(x) = 3N(x, e, e)e - 2ex = 3\theta \lb e, x\ra e - 2ex
\end{align}
is an isometric automorphism of $\alg$ having order at most $2$ and such that $\si_{e}(\alg_{e}(\al)) \subset \alg_{e}(\tfrac{1}{4\al})$ for $\al \neq 1$. Consequently, $n_{\shortminus1}(e) = 0$, and $\si_{e}$ acts as $-2\al\Id_{\alg_{e}(\al)}$ on $\alg_{e}(\al)$ for $\al \in \{-\tfrac12,\tfrac12\}$, that is, as $\Id$ on $\alg_{e}(-\tfrac12)$ and as $-\Id$ on $\alg_{e}(\tfrac12)$. Moreover, if $\nu \in \eno(\alg)$ is an order $2$ isometric automorphism of $(\alg, \lb \dum, \dum \ra)$ that fixes $e$, then $\nu$ commutes with $\si_{e}$.
\end{lemma}

\begin{proof}
Taking $x = e$ in \eqref{cam2} yields
\begin{align}\label{cam2e}
4e(ey) = 3\theta \lb e, y \ra e + y.
\end{align}
By \eqref{cam2e} there holds
\begin{align}\label{eq:u21}
\begin{aligned}
\lb \si_{e}(x), \si_{e}(y)\ra & = -3\theta \lb e, x \ra \lb e, y \ra  + 4\lb x, L(e)^{2}y\ra = \lb x, 4L(e)^{2}y - 3\theta\lb e, y \ra e\ra = \lb x, y \ra,
\end{aligned}
\end{align}
which shows that $\si_{e}$ is isometric.
Again by \eqref{cam2e} and \eqref{acorder2automorphism},
\begin{align}\label{eq:u22}
\begin{aligned}
\si_{e}^{2}(y)
& = 9\theta^{2}\lb e, y \ra \lb e, e \ra e - 6\theta \lb ey, e\ra e - 6\theta \lb e, ey \ra e + 4e(ey)  = -3\theta \lb e, y\ra e + 3\theta \lb e, y\ra e + y = y,
\end{aligned}
\end{align}
which shows that $\si_{e}^{2} = \id_{\alg}$. Similarly, using \eqref{cam2e} and \eqref{cam3} with $x = e$ and $y$ and $z$ relabeled as $x$ and $y$,
\begin{align}\label{eq:u23}
\begin{aligned}
\si_{e}(x) \si_{e}(y) &= (3\theta \lb e, x \ra e - 2e x)(3\theta \lb e, y\ra e - 2ey)\\
&= 9\theta^{2}\lb e, x \ra \lb e, y\ra e - 6\theta \lb e, x\ra e(ey) - 6\theta \lb e, y\ra e(ex)  + 4(ex)(ey)\\
&= - 2e(xy) + 3\theta \lb e, xy \ra e = \si_{e}(xy),
\end{aligned}
\end{align}
which shows that $\si_{e}$ is an automorphism of $(\alg, \mlt)$.
By \eqref{cam2e},
\begin{align}\label{esipex}
e\si_{e}(x) = 3\theta \lb e, x \ra e - 2e(ex) = \tfrac{3}{2} \theta \lb e, x \ra e - \tfrac{1}{2}x.
\end{align}
Suppose $x \in \alg_{e}(\al)$. Then $\si_{e}(x) = -2\al x$ and, by \eqref{esipex}, $4\al^{2} x = 4\al ex = -2 e\si_{e}(x) = x$. Hence $\al \in \{-\tfrac12,\tfrac12\}$ and $\si_{e}$ acts as $-2\al\Id_{\alg_{e}(\al)}$ on $\alg_{e}(\al)$ for $\al \in \{-\tfrac12,\tfrac12\}$. Finally, this yields an alternative proof of Lemma \ref{cubicadmissiblehsianglemma} as it shows that $n_{\shortminus1}(e) = 0$.
If $\nu \in \eno(\alg)$ is an order $2$ isometric automorphism of $(\alg, \lb \dum, \dum \ra)$ that fixes $e$, then, writing $x^{\nu} = \nu(x)$, by \eqref{acorder2automorphism} and because $e^{\nu} = e$,
\begin{align}\label{eq:u24}
\si_{e}(x^{\nu}) = 3\theta \lb e, x^{\nu}\ra e - 2ex^{\nu} = 3\theta \lb e^{\nu}, x \ra e^{\nu} - 2(e^{\nu}x)^{\nu} = \si_{e}(x)^{\nu},
\end{align}
which shows that $\nu$ and $\si_{e}$ commute.
\end{proof}

\begin{lemma}\label{acordertwolemma}
Let $(\alg, h)$ be an admissible cubic metrized $\fie$-algebra with constant $\theta \in \fiet$ and suppose $\si \in \eno(\alg)$ is an order $2$ isometric automorphism of $(\alg, h)$. Define an isotopic multiplication $x\star y = x^{\si}y^{\si} = (xy)^{\si}$ and twisted metric $h^{\si}(x, y) = h(x^{\si},y) = h(x, y^{\si})$. Then $(\alg, \star, h^{\si})$ is an admissible cubic metrized $\fie$-algebra with constant $\theta \in \fiet$ that has the same cubic form as $(\alg, h)$.
If, moreover, there is a nonzero idempotent $e \in \idem(\alg)$ fixed by $\si$, then, for $\al \in \{-\tfrac12,\tfrac12\}$, $\ker(L_{\star}(e) - \al \id_{\alg}) = \{x \in \alg_{e}(\al): x^{\si} = x\} \oplus \{x \in \alg_{e}(-\al): x^{\si} =-x\}$.
\end{lemma}

\begin{proof}
The hypotheses imply that $h^{\si}(x\star y, z) = h(xy, z)$, which implies that $h^{\si}$ is $\star$-invariant. There holds
\begin{align}\label{eq:u25}
(x\star x)\star (x\star x) = (x^{\si})^{2}\star (x^{\si})^{2} = (x^{2})^{2} = \theta h(x^{2}, x)x = \theta h^{\si}(x\star x, x)x,
\end{align}
which completes the proof of the claims about $(\alg, \star, h^{\si})$.
Suppose $e \in \idem(\alg)$ is fixed by $\si$. Suppose $x \in \alg_{e}(\al)$. Then $e\star x = ex^{\si} = (ex)^{\si} = \al x^{\si}$ so $x^{\si} \in \alg_{e}(\al)$ and $e\star (x \pm x^{\si}) = \pm \al (x \pm x^{\si})$. This suffices to show $\ker(L_{\star}(e) - \al \id_{\alg}) = \{x \in \alg_{e}(\al): x^{\si} = x\} \oplus \{x \in \alg_{e}(-\al): x^{\si} =-x\}$.
\end{proof}

\begin{corollary}\label{admissiblecubictwistingcorollary}
Suppose $\chr \fie \!\notdivides\! 6$. Let $(\alg, h)$ be an admissible cubic metrized $\fie$-algebra with constant $\theta \in \fiet$ and suppose the automorphism $\si$ associated with $e\in \idem(\alg)$ as in \eqref{acorder2automorphism} is not the identity. Define an isotopic multiplication $x\star y = x^{\si}y^{\si} = (xy)^{\si}$ and twisted metric $h^{\si}(x, y) = h(x^{\si},y) = h(x, y^{\si})$. Then $(\alg, \star, h^{\si})$ is a radial $\infty$-Hsiang algebra with constant $\theta \in \fiet$ and having the same cubic form as $(\alg, h)$ that is not exact when $\chr\fie\notdivides \dim\alg - 3$, and in which $e$ has Peirce complexity $2$ with $n_{\shortminus1/2}(e) = \dim \alg - 1$ and $n_{\shortminus1}(e) = n_{1/2}(e) = 0$.
\end{corollary}

\begin{proof}
By Lemma \ref{acordertwolemma}, $(\alg, \star, h^{\si})$ is an admissible cubic metrized $\fie$-algebra with constant $\theta \in \fiet$ that has the same cubic form as $(\alg, h)$, so, by Lemma \ref{cubicadmissiblehsianglemma}, $(\alg, \star, h^{\si})$ is a radial $\infty$-Hsiang algebra with constant $\theta \in \fiet$. As $e^{\si} = e$ there holds $e\star e = e^{2} = e$, so $e$ is an idempotent for $\star$. If $x \in \alg_{e}(\al)$ for $\al \neq 1$, then, by Lemma \ref{cainvolutionlemma}, $\al \in \{-\tfrac12,\tfrac12\}$ and $e\star x = ex^{\si} = -2\al ex = -2\al^{2}x = -\tfrac12x$. It follows that the Peirce numbers of $e$ in $(\alg, \star, h^{\si})$ are $n_{\shortminus1/2}(e) = \dim \alg - 1$ and $n_{1/2}(e) = 0 = n_{\shortminus1}(e)$. As this implies $\tr L_{\star}(e) = 1 - \tfrac12(\dim \alg - 1) = \tfrac12(3 - \dim\alg)$, which is nonzero when $\chr\fie\notdivides\dim\alg - 3$, $\star$ is not exact.
\end{proof}

\subsection{Projectively power associative and projectively Jordan algebras}\label{projectivepowerassociativitysection}

There are many ways to extend a commutative algebra by a unit.
If $\alg$ is a $\fie$-algebra and $c \in S^{2}\alg^{\ast}$ is a symmetric bilinear form on $\alg$, the \emph{$c$-unitalization} of $\alg$ is $\halg = \alg \oplus \fie$ equipped with the commutative product
\begin{align}\label{cunitalizationdefined}
(x, r)(y, s) = (xy + ry  + sx, rs + c(x, y)).
\end{align}
Whatever is $c$, the element $(0, 1) \in \halg$ is a unit by construction.
Requiring that the $c$-unitalization have some specific property imposes conditions on $\alg$ (in terms of $c$) and conditions on $c$.

\begin{definition}\label{projectivelypowerassociativedefined}
A $\fie$-algebra $\alg$ is
\begin{itemize}
\item \emph{projectively Jordan} if it is commutative and there is $c\in S^{2}\alg^{\ast}$ such that the $c$-unitalization of $\alg$ is Jordan;
\item \emph{projectively power associative} if there is $c \in S^{2}\alg^{\ast}$ such that the $c$-unitalization of $\alg$ is power associative.
\end{itemize}
\end{definition}
These notions were introduced in \cite{Fox-simplicial} as relaxations of the notion of projective associativity also introduced in \cite{Fox-simplicial} (defined by requiring some $c$-unitalization to be associative).

Because over any field a Jordan algebra is power associative \cite[Theorem I.$8$]{Jacobson-jordan}, a projectively Jordan algebra is projectively power associative.

A Jordan algebra is projectively Jordan  with associated $c$ equal to the zero tensor. In \cite{Fox-simplicial} it is proved that, conversely, a unital projectively Jordan algebra is Jordan, provided $\chr \fie \notdivides 6$. Parallel statements are true with power associativity in place of Jordan.

Lemma \ref{ppacharacterizationlemma} gives criteria for a commutative algebra to be projectively power associative or projectively Jordan that are stated directly in terms of the algebra and the auxiliary form $c$ and which are checkable in practice. This is used to prove Lemmas \ref{pseudopjlemma} and \ref{acpjlemma} that show that radial pseudocomposition and radial admissible cubic algebras are projectively Jordan.

Recall that the associator is the multilinear map $\alg\times \alg\times \alg\to \alg$ given by

\begin{align}\label{eq:u26}
[x,y,z]=(xy)z-x(yz).
\end{align}

For example, a commutative algebra $\alg$ is Jordan if and only if $[x^2,y, x]=0$ holds for all $x,y\in \alg$.

\begin{lemma}[\cite{Fox-simplicial}]\label{ppacharacterizationlemma}
Let $\alg$ be a commutative $\fie$-algebra. In \ref{ppa2} suppose moreover $\chr\fie\notdivides 30$.
\begin{enumerate}[label=$(\arabic*)$, ref=(\arabic*)]
\item $\alg$ is projectively Jordan if and only if there is $c \in S^{2}\alg^{\ast}$ such that there holds \eqref{projjordan0}.
\begin{align}\label{projjordan0}
&[x^{2}, y, x] = c(x, y)x^{2} - c(x^{2}, y)x & &\text{and}& & c(x^{2}y, x) = c(x^{2}, xy), &&\text{for all}\,\, x,y \in \alg.
\end{align}
\item\label{ppa2} $\alg$ is projectively power associative if and only if there is $c \in S^{2}\alg^{\ast}$ such that there holds \eqref{npa0}.
\begin{align}\label{npa0}
&[x^{2}, x, x] = c(x, x)x^{2} - c(x^{2}, x)x,  & &\text{and}& & c(x^{3}, x) = c(x^{2}, x^{2}), && \text{for all}\,\, x \in \alg.
\end{align}
\end{enumerate}
In each of \eqref{projjordan0} and \eqref{npa0} the condition on $c$ is automatic if $c$ is invariant.
\end{lemma}

\begin{proof}
By the definition \eqref{cunitalizationdefined} of the $c$-unitalization,
\begin{align}\label{unitaljordan}
\begin{aligned}
[(x, r)&(x,r), (y, s), (x, r)] = [(x^{2} + 2r x, r^{2} + c(x, x)), (y, s), (x, r)]\\
&= ([x^{2}, y, x] + 2r[x, y, x] + c(x^{2}, y)x - c(x, y)x^{2}, c(x^{2}y, x) - c(x^{2}, yx))\\
&= ([x^{2}, y, x] + c(x^{2}, y)x - c(x, y)x^{2}, c(x^{2}y, x) - c(x^{2}, xy)),
\end{aligned}
\end{align}
the second equality because $[x, y, x] = 0$ in any commutative algebra. From \eqref{unitaljordan} it follows that $\alg$ is projectively Jordan if and only if for some $c \in S^{2}\alg^{\ast}$ there holds \eqref{projjordan0}.

If $\chr \fie \notdivides 30$ a commutative $\fie$-algebra is power associative if and only if $[x^{2}, x, x] = 0$ for all $x$ \cite[Section $1$, Lemma $4$]{Albert-powerassociative} (see also \cite{Gainov}).
Hence from \eqref{unitaljordan} with $y = x$ it follows that $\alg$ is projectively power associative if and only if for some $c \in S^{2}\alg^{\ast}$ there holds \eqref{npa0}.
\end{proof}

\begin{lemma}\label{pseudopjlemma}
A radial pseudocomposition algebra $(\alg, \lb\dum, \dum \ra)$ with parameter $\theta$ is projectively Jordan with associated bilinear form $c = 2\theta\scalh{\dum}{\dum}$.
\end{lemma}

\begin{proof}
Let $(\alg, \lb \dum, \dum \ra)$ be a radial pseudocomposition algebra with constant $\theta \in \fiet$. Polarizing $x^{3} = \theta \lb x, x \ra x$ yields
\begin{align}\label{pseudocpolar1}
0 & = x^{2}y + 2x(xy) - 2\theta \lb x, y\ra x - \theta \lb x, x \ra y.
\end{align}
Multiplying \eqref{pseudocpolar1} by $x$ yields
\begin{align}\label{pseudocpolar2}
0 & =  (x^{2}y)x + 2x(x(xy)) - 2\theta \lb x, y\ra x^{2} - \theta \lb x, x \ra xy.
\end{align}
Replacing $y$ by $xy$ in \eqref{pseudocpolar1} yields
\begin{align}\label{pseudocpolar3}
0 & = x^{2}(xy) + 2x(x(xy)) - 2\theta \lb x^{2}, y\ra x - \theta \lb x, x \ra xy.
\end{align}
Subtracting \eqref{pseudocpolar3} from \eqref{pseudocpolar2} yields
\begin{align}\label{eq:u27}
\begin{aligned}
[x^{2}, y, x] = (x^{2}y)x - x^{2}(xy)  = 2\theta \lb x, y\ra x^{2}- 2\theta \lb x^{2}, y\ra x,
\end{aligned}
\end{align}
which shows that $\alg$ satisfies \eqref{projjordan0} with $c(x, y) =  2\theta \lb x, y\ra$. By Lemma \ref{ppacharacterizationlemma}, $\alg$ is projectively Jordan with associated bilinear form $c = 2\theta\scalh{\dum}{\dum}$.
\end{proof}

\begin{lemma}\label{pseudounitalizationlemma}
Suppose $\chr \fie \notdivides 6$.
Let $(\alg, \lb \dum, \dum \ra)$ be a radial pseudocomposition $\fie$-algebra with constant $\theta \in \fiet$. Then the $2\theta \lb \dum, \dum \ra$-unitalization of $\alg$ is a semisimple Jordan algebra of degree at most $3$.
\end{lemma}

\begin{proof}
By Lemma \ref{pseudopjlemma}, the $2\theta \lb \dum, \dum \ra$-unitalization $\halg$ of $\alg$ is a Jordan algebra with unit $e = (0, 1)$. A straightforward calculation using the pseudocomposition identity shows that for $(x, r) \in \halg$ there holds
\begin{align}\label{eq:u28}
0 = (x, r)^{3} - \si_{1}(x, r)(x, r)^{2} + \si_{2}(x, r)(x, r) - \si_{3}(x, r)e
\end{align}
where $\si_{1}(x, r) = 3r$, $\si_{2}(x, r) = 3(r^{2}- \theta \lb x, x \ra)$, and $\si_{3}(x, r)  = r^{3} - 3r\theta \lb x, x\ra + 2\theta \lb x^{2}, x \ra$, so that the unitalization is a Jordan algebra of degree at most $3$. Moreover, $(\alg, \theta\lb\dum,\dum\ra)$ is a nondegenerate pseudocomposition algebra and $\halg$ is the Jordan algebra $\mathbb{J}(\alg)$ of Section \ref{summaryclassificationsection}. If $\dim\alg\geq2$, then $\halg$ has generic degree $3$ and generic trace $\si_{1}$, and its trace form $\si_{1}((x, r)(y, s)) = 3(rs + 2\theta \lb x, y \ra)$ is nondegenerate, so $\halg$ is separable, in particular semisimple, by \cite[Theorems $16$ and $17$]{mccrimmon1967generically}. If $\dim\alg = 1$, then $\alg = \fie\{e\}$ with $e$ idempotent, and $(e, 0)^{2} = (e, 0) + 2(0, 1)$, so $\halg\cong\fie[t]/((t-2)(t+1))\cong\fie\times\fie$ because $\chr\fie\neq3$.
\end{proof}

\begin{lemma}\label{acpjlemma}
Suppose $\chr \fie \notdivides 6$. An admissible cubic metrized commutative algebra $(\alg, \lb\dum, \dum \ra)$ with parameter $\theta$ is projectively Jordan with associated bilinear form $c = \tfrac{3}{4}\theta\scalh{\dum}{\dum}$.
\end{lemma}

\begin{proof}
The key step of the argument that follows is due to \cite{Elduque-Okubo-nx}.
Let $\alg$ be an admissible cubic metrized commutative algebra with constant $\theta$ so that there holds
\begin{align}\label{acmca0}
(x^{2})^{2} = \theta \lb x^{2}, x \ra x.
\end{align}
Polarizing \eqref{acmca0} yields
\begin{align}\label{acmca1}
4x^{2}(xy) = 3\theta \lb x^{2}, y \ra x + \theta \lb x^{2}, x\ra y.
\end{align}
Substituting $x^{2}$ for $x$ in \eqref{acmca1} and simplifying the result using \eqref{acmca0} yields
\begin{align}\label{acmca2}
0 & = \theta \lb x^{2}, x \ra\left(4(x^{2}y) x-  3\theta \lb x, y\ra x^{2} - \theta \lb x, x^{2}\ra y\right).
\end{align}
Were $\fie$ infinite, because the polynomial $\lb x, x^{2}\ra$ is not identically zero, it follows from \eqref{acmca2} that
\begin{align}\label{acmca3}
4(x^{2}y) x & =   3\theta \lb x, y\ra x^{2} + \theta \lb x, x^{2}\ra y.
\end{align}
Because an algebraic closure of $\fie$ is infinite and the identity \eqref{acmca0} and those obtained from it via polarization remain valid under extension of scalars, this suffices to show \eqref{acmca3} in general. Subtracting  \eqref{acmca1} from \eqref{acmca3} yields
\begin{align}\label{eq:u29}
\begin{aligned}
4[x^{2}, y, x] = 4(x^{2}y)x - 4x^{2}(xy)  = 3\theta \lb x, y\ra x^{2}- 3\theta \lb x^{2}, y\ra x,
\end{aligned}
\end{align}
which shows that $\alg$ satisfies \eqref{projjordan0} with $c(x, y) =  \tfrac{3}{4}\theta \lb x, y\ra$, provided $\chr \fie \neq 2$. Because $\lb \dum, \dum \ra$ is assumed invariant, by Lemma \ref{ppacharacterizationlemma}, $\alg$ is projectively Jordan with associated bilinear form $c = \tfrac{3}{4}\theta\scalh{\dum}{\dum}$.
\end{proof}

\begin{lemma}\label{acunitalizationlemma}
Suppose $\chr \fie \notdivides 6$.
Let $(\alg, \lb \dum, \dum \ra)$ be a radial admissible cubic $\fie$-algebra with constant $\theta \in \fiet$. Then the $\tfrac{3}{4}\theta \lb \dum, \dum \ra$-unitalization of $\alg$ is a semisimple Jordan algebra of degree at most $4$.
\end{lemma}

\begin{proof}
By Lemma \ref{acpjlemma}, the $\tfrac{3}{4}\theta \lb \dum, \dum \ra$-unitalization $\halg$ of $\alg$ is a Jordan algebra with unit $e = (0, 1)$. A straightforward calculation using the admissible cubic identity and $((x, r)^{2})^{2} = (x, r)^{4}$ shows that for $(x, r) \in \halg$ there holds
\begin{align}\label{eq:u30}
0 = (x, r)^{4} - \si_{1}(x, r)(x, r)^{3} + \si_{2}(x, r)(x, r)^{2} - \si_{3}(x, r)(x, r) + \si_{4}(x, r)e
\end{align}
where $\si_{1}(x, r) = 4r$ and the explicit forms of the homogeneous forms $\si_{i}(x, r)$, $i \in \{2, 3, 4\}$ are omitted, so that the unitalization is a Jordan algebra of degree at most $4$. Moreover, the trace form of $\alg$ is $\theta\lb\dum,\dum\ra$, and $\halg$ is the Jordan algebra $\jalg_{\alg}$ with quartic trace $\si_{1}(x, r) = 4r$ attached to $\alg$ in Section \ref{summaryclassificationsection}. The bilinear form $\si_{1}((x, r)(y, s)) = 4rs + 3\theta \lb x, y \ra$ is nondegenerate, so by \cite[Theorems $5$ and $7$]{Elduque-Okubo-nx} and \cite[Theorems $16$ and $17$]{mccrimmon1967generically}, $\halg$ is a direct sum of simple ideals, as described after Theorem \ref{thm:EOclass}; in particular it is semisimple.
\end{proof}

\subsection{Summary of classifications of radial pseudocomposition and radial admissible cubic algebras}\label{summaryclassificationsection}
\begin{changed}
This section recalls the classifications of pseudocomposition algebras due to Meyberg--Osborn and of admissible cubic algebras due to Elduque--Okubo in the form in which they are used in the sequel, and relates them to the algebras considered in this paper. It begins with a subclass of admissible cubic algebras considered by Elduque and Okubo, which is shown to comprise the polar algebras having the property $\dim \alg_0=1$.
\end{changed}

\begin{example}[\textbf{Double spin factor}]\label{ex:doublespin}
Given a metrized commutative $\fie$-algebra $(\balg, h)$ with trivial multiplication, let
$\jalg(\balg,h):=(\lalg(\balg, h, 1), \lb \dum, \dum \ra)$ denote the \emph{$1$-spectral extension} of  $(\balg, h)$  with underlying vector space $\lalg = \fie \oplus \balg$ equipped the multiplication and metric defined by \eqref{idempotentadjoined} with $\lambda=1$. Then $\jalg(\balg,h)$ is a Jordan algebra (spin factor associated with $-h$) with unit $e=(1,0)$  (see \ref{remlam1} in  Remark~\ref{rem:lambda} below). The direct sum $\jalg(\balg_1,h_1)\oplus \jalg(\balg_2,h_2)$ is again a (quartic) Jordan algebra with the unit $e=(e_1,e_2)$. Denote by  $\mathcal{H}=\mathcal{H}((\balg_1,h_1),(\balg_2,h_2))$  the retraction of $\jalg(\balg_1,h_1)\oplus \jalg(\balg_2,h_2)$ along $e$ on $e^\perp\cong \mathcal{H}=\fie\oplus\balg_1\oplus \balg_2$, according to Definition~\ref{def:retract}.
Precisely, an element of $\mathcal{H}$ has the form $(r,x_1,x_2)$,  $x_i\in \balg_i$, and the product and metric are given by
\begin{align}
\label{spindouble}
\begin{aligned}
(r,x_1,x_2)\ast (s,y_1,y_2)&=
\bigl(\tfrac12h(x_2,y_2)-\tfrac12h(x_1,y_1),ry_1+sx_1,  -(ry_2+sx_2)\bigr),\\
\scalh{(r,x_1,x_2)}{ (s,y_1,y_2)}&=rs-\tfrac12h(x_1,y_1)-\tfrac12h(x_2,y_2).
\end{aligned}
\end{align}
The algebra $(\mathcal{H}, \ast, \scalh{}{})$ defined by \eqref{spindouble} is a radial admissible cubic algebra so is a radial $\infty$-Hsiang algebra.
Straightforward computations show that the set of nonzero idempotents in $\mathcal{H}$ is a disjoint union $\idem(\mathcal{H})=S_1\sqcup S_2$ of the sets
\begin{align}\label{spindoubleidemp}
&S_1=\{(\tfrac12,x_1,0): \, h(x_1,x_1)=-1\},&&
S_2=\{(-\tfrac12,0,x_2): \, h(x_2,x_2)=-1\}.
\end{align}
For an idempotent $c=(\tfrac12,u,0)\in S_1$, where $h(u,u)=-1$, the Peirce decomposition and Peirce dimensions are given by
\begin{align}\label{spindouble1peirce}
\begin{aligned}
&\mathcal{H}_c(-1)=0, &&n_{\shortminus1}(c)=0, \\
&\mathcal{H}_c(-\tfrac12)=\fie(1,-u,0)\oplus(0,0,\balg_2), &&n_{\shortminus1/2}(c)=\dim \balg_2+1,\\
&\mathcal{H}_c(\tfrac12)=(0,\balg_1\cap u^\perp,0), &&n_{1/2}(c)=\dim \balg_1-1.
\end{aligned}
\end{align}
For an idempotent in $S_{2}$ there hold the corresponding relations obtained from \eqref{spindouble1peirce} by interchanging the roles of $\balg_{1}$ and $\balg_{2}$ in an evident manner. Note also that
 \begin{align}
\label{tracedouble2}
\tr L((r,x_1,x_2)))=(\dim \balg_1-\dim \balg_2)r,
 \end{align}
 so that $\mathcal{H}$ is exact if and only if $(\dim \balg_1-\dim \balg_2)\cdot1_{\fie} = 0$.
\end{example}

\begin{changed}
\begin{lemma}\label{spindoublepolarlemma}
Suppose $\chr \fie \!\notdivides\! 6$.
\begin{enumerate}[label=$(\arabic*)$, ref=(\arabic*)]
\item\label{sdp1} The algebra $\mathcal{H}=\mathcal{H}((\balg_1,h_1),(\balg_2,h_2))$ of Example \ref{ex:doublespin} is a polar algebra $\alg_0\oplus \alg_1$ with $\alg_0=\fie\{a\}$, $a=(1,0,0)$, $\alg_1=\balg_1\oplus \balg_2$, $\lb a, a\ra = 1$, and $L(a)|_{\alg_{1}} = \id_{\balg_{1}}\oplus(-\id_{\balg_{2}})$.
\item\label{sdp2} Conversely, let $(\alg_0\oplus \alg_1, \scalh{\dum}{\dum})$ be a polar algebra with $\alg_{0} = \fie\{a_{0}\}$ and let $\delta = \lb a_{0}, a_{0}\ra$. If $\delta = \mu^{2}$ for some $\mu \in \fiet$, then $\alg$ is isomorphic with $\mathcal{H}((\balg_1,h_1),(\balg_2,h_2))$, where $\balg_{1}$ and $\balg_{2}$ are the $(+1)$- and $(-1)$-eigenspaces of $\mu^{-1}L(a_{0})$ on $\alg_{1}$ and $h_{i} = -2\lb\dum,\dum\ra|_{\balg_{i}}$.
\item\label{sdp3} If $\delta \notin \fiet^{2}$, let $\fiel = \fie(s)$, $s^{2} = \delta$, and let $\alg_{1}$ be regarded as a $\fiel$-vector space by $s\cdot x = L(a_{0})x$. Then $q(x, y) = \lb x, y \ra + s^{-1}\lb x, L(a_{0})y\ra$ is a nondegenerate $\fiel$-bilinear symmetric form on $\alg_{1}$, and the map $\al a_{0} + x \mapsto \al s + x$ is an isomorphism of $\alg$ onto the algebra $\mathcal{A}_{\fiel}(\alg_{1}, q)$ of \ref{EO4} in Theorem \ref{thm:EOclass} below.
\end{enumerate}
In particular, $\mathcal{H}$ is exact if and only if $\tr L(a) = 0$, if and only if $(\dim\balg_{1} - \dim \balg_{2})\cdot1_{\fie} = 0$.
\end{lemma}

\begin{proof}
\ref{sdp1}: By \eqref{spindouble}, $a a = 0$, $a(0, x_{1}, x_{2}) = (0, x_{1}, -x_{2})$, and $(0, x_{1}, x_{2})(0, y_{1}, y_{2}) = (\tfrac12 h_{2}(x_{2}, y_{2}) - \tfrac12 h_{1}(x_{1}, y_{1}))a$, so $\alg_{0}\alg_{0} = \{0\}$, $\alg_{0}\alg_{1}\subset\alg_{1}$, $\alg_{1}\alg_{1}\subset\alg_{0}$, and $L(a)^{2}|_{\alg_{1}} = \id_{\alg_{1}} = \lb a, a\ra\id_{\alg_{1}}$; thus \ref{polaralgebra1}--\ref{polaralgebra3} of Definition~\ref{polaralgebradefined} hold.

\ref{sdp2}: Because $\alg_{0}\perp\alg_{1}$ and the metric is nondegenerate, $\delta \neq 0$, and by \ref{polaralgebra3} of Definition~\ref{polaralgebradefined}, $L(a_{0})^{2} = \delta\,\id$ on $\alg_{1}$. Let $a = \mu^{-1}a_{0}$, so that $L(a)^{2} = \id$ on $\alg_{1}$ and $\lb a, a \ra = 1$. Since $L(a)$ is self-adjoint and $\chr\fie \neq 2$, $\alg_{1} = \balg_{1}\oplus\balg_{2}$ is the orthogonal sum of the $(\pm1)$-eigenspaces of $L(a)|_{\alg_{1}}$, and both are metrically nondegenerate. For $x, y \in \alg_{1}$, $xy \in \alg_{0}$, so $xy = \lb xy, a\ra a = \lb x, ay\ra a$. Hence $x_{1}y_{1} = \lb x_{1}, y_{1}\ra a$, $x_{2}y_{2} = -\lb x_{2}, y_{2}\ra a$, and $x_{1}y_{2} = -\lb x_{1}, y_{2}\ra a = 0$ for $x_{i}, y_{i} \in \balg_{i}$. With $h_{i} = -2\lb \dum, \dum\ra|_{\balg_{i}}$, these relations, together with $a^{2} = 0$ and $a x_{i} = \pm x_{i}$, are exactly the multiplication rules \eqref{spindouble}, and the metric of $\alg$ is $\lb ra + x_{1} + x_{2}, sa + y_{1} + y_{2}\ra = rs - \tfrac12 h_{1}(x_{1}, y_{1}) - \tfrac12 h_{2}(x_{2}, y_{2})$, which is the metric in \eqref{spindouble}. Hence $ra + x_{1} + x_{2} \mapsto (r, x_{1}, x_{2})$ is an isometric isomorphism.

\ref{sdp3}: Because $L(a_{0})^{2} = \delta\,\id$ on $\alg_{1}$, $s \cdot x = L(a_{0})x$ makes $\alg_{1}$ a $\fiel$-vector space. As $L(a_{0})$ is self-adjoint, $q$ is symmetric, and $q(s\cdot x, y) = \lb L(a_{0})x, y\ra + s^{-1}\lb L(a_{0})x, L(a_{0})y\ra = \lb x, L(a_{0})y\ra + s\lb x, y\ra = s\,q(x, y)$, so $q$ is $\fiel$-bilinear. If $q(x, \alg_{1}) = 0$, then the $\fie$-component $\lb x, \dum\ra$ of $q(x, \dum)$ vanishes on $\alg_{1}$, so $x = 0$; hence $q$ is nondegenerate. For $x \in \alg_{1}$, $x^{2} = \delta^{-1}\lb x^{2}, a_{0}\ra a_{0} = \delta^{-1}\lb x, L(a_{0})x\ra a_{0}$, which under $a_{0}\mapsto s$ corresponds to $s^{-1}\lb x, L(a_{0})x\ra = \tfrac12\bigl(q(x, x) - \overline{q(x, x)}\bigr) \in \fiel_{0}$, where $\bar{\ }$ is the nontrivial automorphism of $\fiel/\fie$ and $\fiel_{0} = \fie s$. Also $a_{0}^{2} = 0$ and $a_{0}x = s\cdot x$. Comparing with the square of $\al s + x$ in $\mathcal{A}_{\fiel}(\alg_{1}, q)$, which is $\tfrac12(q(x, x) - \overline{q(x,x)}) + 2\al s\cdot x$, and polarizing, shows that the map is an isomorphism of algebras.

The final claim follows from \eqref{tracedouble2}, since $\tr L(a) = \dim \balg_{1} - \dim \balg_{2}$, while $\tr L(x) = 0$ for $x \in \alg_{1}$ because $L(x)$ interchanges $\alg_{0}$ and $\alg_{1}$.
\end{proof}

\subsubsection*{Pseudocomposition algebras}
Throughout the rest of this section $\chr \fie \notin\{2, 3\}$. A pseudocomposition algebra $(\valg, \ast, (\dum\mid\dum))$ in the sense of \cite{Meyberg-Osborn} is a commutative algebra with a symmetric bilinear form satisfying $(x\ast x)\ast x = (x\mid x)x$; it is \emph{nondegenerate} if its form is. The form of a pseudocomposition algebra is always associative \cite[Theorem $12$]{Elduque-Okubo-nx}. Given a pseudocomposition algebra $\valg$, $\mathbb{J}(\valg) = \fie 1\oplus\valg$ with $1$ a unit and $x\cdot y = x\ast y + 2(x\mid y)1$ for $x, y \in \valg$ is a unital Jordan algebra of generic degree at most $3$ \cite[Remark $3$ after Theorem $5$]{Elduque-Okubo-nx}, in which $X = \al 1 + x$ satisfies
\begin{align}\label{EOcubicsummary}
X^{\cdot 3} - 3\al X^{\cdot 2} + 3\bigl(\al^{2} - (x\mid x)\bigr)X - \bigl(\al^{3} - 3\al(x\mid x) + 2(x\mid x\ast x)\bigr)1 = 0 .
\end{align}
When its generic degree is $3$ its generic trace is $t(\al 1 + x) = 3\al$, so $\valg = \mathbb{J}(\valg)^{0}$ is the subspace of trace zero elements, with
\begin{align}\label{MOinverse}
x \ast y = x\cdot y - \tfrac13 t(x\cdot y)1, \qquad (x\mid y) = \tfrac16 t(x\cdot y),
\end{align}
and the trace form of $\mathbb{J}(\valg)$ is $t((\al1+x)\cdot(\be1+y)) = 3\al\be + 6(x\mid y)$; it is nondegenerate if and only if $(\dum\mid\dum)$ is, and in this case $\mathbb{J}(\valg)$ is separable \cite[Theorems $16$ and $17$]{mccrimmon1967generically}. If the generic degree of $\mathbb{J}(\valg)$ is at most $2$, then nondegeneracy of $(\dum\mid\dum)$ forces $\dim \valg = 1$. Conversely, for any unital Jordan algebra $\jalg$ of generic degree $3$ with generic trace $t$, the trace zero subspace $\jalg^{0}$ with \eqref{MOinverse} is a pseudocomposition algebra.

The \emph{pseudocomposition algebra of a nondegenerate symmetric bilinear form} $b$ on $V \neq 0$ is $\fie e\oplus V$ with $ee = e$, $ex = -x$, $xy = -b(x, y)e$, $(e\mid e) = 1$, $(e\mid V) = 0$, $(x\mid y) = b(x, y)$ for $x, y \in V$. For it $\mathbb{J}(\fie e \oplus V) = \fie f\oplus\mathcal{Q}$ with $f = \tfrac13(1 + e)$ a central idempotent and $\mathcal{Q} = \fie(1-f)\oplus V$ the Jordan algebra of the quadratic form $3b$; these are the algebras of \emph{quadratic type} in \cite{Meyberg-Osborn}. In the notation of this paper, $\fie e\oplus V$ is the $(-1)$-spectral extension $\lalg(V, b, -1)$ of the trivial algebra $(V, b)$, cf.\ Section \ref{sec:extension}.

\begin{theorem}[{\cite{Meyberg-Osborn}; \cite[Theorem $5$]{Elduque-Okubo-nx}; \cite[Theorems $16$, $17$]{mccrimmon1967generically}}]\label{thm:MO}
A pseudocomposition algebra over $\fie$ with nondegenerate form is isomorphic to exactly one of:
\begin{enumerate}[label=\textnormal{(MO\arabic*)}, ref=(MO\arabic*)]
\item\label{MO1} the ground field $\fie$ with $(1\mid 1) = 1$;
\item\label{MO2} the pseudocomposition algebra of a nondegenerate symmetric bilinear form $b$ on a nonzero space $V$; two such are isomorphic if and only if the spaces $(V, b)$ are isometric;
\item\label{MO3} $\jalg^{0}$ with \eqref{MOinverse}, for $\jalg$ a separable cubic field extension of $\fie$ ($\dim\jalg^{0} = 2$) or a central simple Jordan algebra of degree $3$ ($\dim\jalg^{0} \in\{5, 8, 14, 26\}$); two such are isomorphic if and only if the Jordan algebras are.
\end{enumerate}
\end{theorem}
The argument is as follows. If the generic degree of $\mathbb{J}(\valg)$ is at most $2$, nondegeneracy forces $\valg \cong \fie$. Otherwise $\mathbb{J}(\valg)$ is a Jordan algebra of generic degree $3$ with nondegenerate trace form, so by \cite[Theorems $16$ and $17$]{mccrimmon1967generically} it is a direct sum of simple ideals; as the generic degree is additive on direct sums, $\mathbb{J}(\valg)$ is $\fie\times\mathcal{Q}$ with $\mathcal{Q}$ the Jordan algebra of a nondegenerate quadratic form of dimension at least $2$ (item \ref{MO2}), a cubic field extension of $\fie$, or a central simple Jordan algebra of degree $3$ (item \ref{MO3}). Isomorphisms of pseudocomposition algebras preserve the forms, so extend to isomorphisms of the Jordan algebras $\mathbb{J}(\valg)$, and conversely isomorphisms of Jordan algebras preserve generic traces. Over an algebraically closed field the central simple Jordan algebras of degree $3$ are the algebras $\herm(3, \hur)$ of Hermitian $3\times 3$ matrices over a Hurwitz algebra $\hur$ of dimension $1$, $2$, $4$, or $8$.

A metrized commutative algebra $(\alg, \lb\dum,\dum\ra)$ is a radial pseudocomposition algebra with constant $\theta$ if and only if $(\alg, \theta\lb\dum,\dum\ra)$ is a nondegenerate pseudocomposition algebra. By Theorem \ref{thm:MO}, every radial pseudocomposition algebra is therefore, after rescaling its metric, one of \ref{MO1}--\ref{MO3}. The algebras \ref{MO2} are the $(-1)$-spectral extensions of trivial algebras appearing in Theorem \ref{thm:A}\ref{smp2a}, and the algebras \ref{MO3} are the deunitalizations of Jordan algebras of degree $3$ of Lemma \ref{cubicjordanretractionlemma}, for example $\herm_{0}(3, \hur)$ (Section \ref{isoparametricexample}).

\subsubsection*{Admissible cubic algebras}
Let $(\jalg, \cdot)$ be a unital Jordan algebra with a \emph{quartic} trace $t$, that is, a linear form with $t(1) = 4$ such that every $x$ satisfies a monic quartic equation whose coefficients are given by the Newton formulas in $t(x), t(x^{\cdot 2}), t(x^{\cdot 3}), t(x^{\cdot 4})$ (see \cite[Section $3$]{Elduque-Okubo-nx}), and let $\jalg^{0} = \ker t$ with
\begin{align}\label{Cfunctor}
xy = x\cdot y - \tfrac14t(x\cdot y)1, \qquad \lb x\mid y\ra = \tfrac13t(x\cdot y).
\end{align}
Conversely an admissible cubic algebra $\alg$ with nonzero norm has a unique trace form $\lb\dum\mid\dum\ra$ satisfying $N(x) = \lb x\mid x^{2}\ra$ \cite[Theorem $1$]{Elduque-Okubo-nx}, and $\jalg_{\alg} = \fie 1\oplus\alg$ with $x\cdot y = xy + \tfrac34\lb x\mid y\ra 1$ and $t(\al 1 + x) = 4\al$ is a quartic Jordan algebra. By \cite[Theorems $5$, $7$]{Elduque-Okubo-nx} these assignments are inverse equivalences between admissible cubic algebras with nondegenerate trace form and quartic Jordan algebras with nondegenerate trace form. A Jordan algebra $H$ of generic degree $3$ admits a quartic trace if and only if there is a unital homomorphism $\phi: H \to \fie$, and then $t = \phi + \tau$ with $\tau$ the generic trace of $H$ \cite[Proposition $3$]{Elduque-Okubo-nx}.

\begin{theorem}[{\cite[Corollary $8$]{Elduque-Okubo-nx}}]\label{thm:EOclass}
Any admissible cubic algebra over $\fie$ with nondegenerate trace form is isomorphic to exactly one of the following:
\begin{enumerate}[label=\textnormal{(EO\arabic*)}, ref=(EO\arabic*)]
\item\label{EO1} the field $\fie$, with $\lb 1\mid 1\ra = 1$;
\item\label{EO2} a trivial algebra with a nondegenerate symmetric bilinear form;
\item\label{EO3} an algebra $\mathcal{A}((V_{1}, q_{1}), (V_{2}, q_{2}))$, $0 \neq \dim V_{1}\geq\dim V_{2}$, $q_{1}$ (and $q_{2}$ if $V_{2}\neq0$) nondegenerate: this is $\fie a\oplus V_{1}\oplus V_{2}$ with
\begin{align}\label{EO3square}
(\al a + v_{1} + v_{2})^{2} = \tfrac12(q_{1}(v_{1}) - q_{2}(v_{2}))a + 2\al(v_{1} - v_{2}),
\end{align}
and trace form $\tfrac23(2\al^{2} + q_{1}(v_{1}) + q_{2}(v_{2}))$; it is $\jalg^{0}$ for $\jalg = \jalg_{1}\times\jalg_{2}$ the product of the Jordan algebras $\jalg_{i} = \fie e_{i}\oplus V_{i}$ of $q_{1}, q_{2}$, with $a = e_{1} - e_{2}$ and $t(e_{i}) = 2$; up to normalization it is the algebra $\mathcal{H}$ of Example \ref{ex:doublespin}, and so a polar algebra with $\dim\alg_{0} = 1$ (Lemma \ref{spindoublepolarlemma});
\item\label{EO4} an algebra $\mathcal{A}_{\fiel}(V, q)$ with $\fiel/\fie$ a quadratic field extension with nontrivial automorphism $k \mapsto \bar{k}$ and $V\neq0$ a $\fiel$-vector space with a nondegenerate quadratic form $q$: this is $\fiel_{0}\oplus V$, $\fiel_{0} = \{k \in \fiel: \bar{k} = -k\}$, with
\begin{align}\label{EO4square}
(k + v)^{2} = \tfrac12(q(v) - \overline{q(v)}) + 2kv,
\end{align}
and trace form $\tfrac23(2k^{2} + q(v) + \overline{q(v)})$; it is $\jalg^{0}$ for $\jalg = \fiel1\oplus V$ the Jordan algebra of $q$ over $\fiel$ viewed over $\fie$, with $t(k1 + v) = 2(k + \bar k)$; it is a polar algebra with $\dim\alg_{0} = 1$ and $\lb a_{0}, a_{0}\ra \notin \fiet^{2}$ (Lemma \ref{spindoublepolarlemma});
\item\label{EO5} a simple Jordan algebra $H$ of generic degree $3$ (a cubic field extension or a central simple Jordan algebra of degree $3$) with generic trace $\tau$, with the product $x^{2} = x^{\#} = x^{\cdot 2} - \tau(x)x + \tfrac12(\tau(x)^{2} - \tau(x^{\cdot2}))1$ given by the adjugate, and trace form $\tfrac13\tau(x\cdot y)$; here $\jalg = \fie\times H$ with $t(\al, x) = \al + \tau(x)$;
\item\label{EO6} the trace-zero part $\jalg^{0}$, with \eqref{Cfunctor}, of a simple Jordan algebra $\jalg$ of generic degree $4$ whose center is not a quadratic field extension of $\fie$ (a quartic field extension or a central simple Jordan algebra of degree $4$), $t$ its generic trace.
\end{enumerate}
Algebras in different items are not isomorphic. Within an item, algebras are isomorphic if and only if the corresponding quadratic spaces are isometric (\ref{EO2}--\ref{EO4}; in \ref{EO3} up to interchanging $(V_{1}, q_{1})$ and $(V_{2}, q_{2})$ when $\dim V_{1} = \dim V_{2}$), respectively the corresponding Jordan algebras are isomorphic (\ref{EO5}, \ref{EO6}).
\end{theorem}
The list is obtained by describing the quartic Jordan algebras with nondegenerate trace form, which, by \cite[Theorems $16$ and $17$]{mccrimmon1967generically}, are direct sums of simple ideals: item \ref{EO1} corresponds to $\jalg = \fie\times\fie$ with $t(e_1)=1$, $t(e_2)=3$; item \ref{EO2} to Jordan algebras of quadratic forms with $t$ twice the generic trace; item \ref{EO3} to $\jalg_1\times\jalg_2$; item \ref{EO4} to Jordan algebras of quadratic forms over a quadratic extension; item \ref{EO5} to $\fie\times H$; item \ref{EO6} to the remaining simple algebras of generic degree $4$.

\begin{remark}\label{rem:EOvvi}
Items \ref{EO5} and \ref{EO6} are not distinguished by dimension: over an algebraic closure the algebras in \ref{EO5} have dimensions $6, 9, 15, 27$ and those in \ref{EO6} have dimensions $9, 15, 27$. They are distinguished by the intrinsic property that an algebra in \ref{EO5} contains a nonzero idempotent $e$ with $ex = -\tfrac12x$ for all $x\perp e$ (the unit of $H$), that is, an idempotent with $n_{1/2}(e) = 0$, whereas in \ref{EO6} every nonzero idempotent has $n_{1/2}(e) \neq 0$. Indeed, by \cite[Lemma $9$]{Elduque-Okubo-nx} the nonzero idempotents of $\jalg^{0}$ are the elements $e = 2f - \tfrac12 1$ with $f$ an idempotent of $\jalg$ satisfying $t(f) = 1$, and, as in \cite[Section $6$, Remark $2$]{Elduque-Okubo-nx}, for $x \in e^{\perp}$ one has $f\cdot x = ix$ if and only if $-2ex = (1-4i)x$. The Peirce space $\jalg_{1/2}(f)$ is contained in $e^{\perp}$, because the trace form of $\jalg$ is associative, and $e$ acts on it as $\tfrac12\id$. Therefore $n_{1/2}(e) = \dim\jalg_{1/2}(f)$, which vanishes only if $\jalg = \jalg_{1}(f)\oplus\jalg_{0}(f)$ is a direct sum of ideals, that is, only if $f$ is central. In \ref{EO5}, $f = (1, 0)\in\fie\times H$ is central and the corresponding idempotent of $\alg$ is $1_{H}$; in \ref{EO6}, $\jalg$ is simple, so no idempotent $f \neq 0, 1$ is central.

For example, for the twisted adjugate algebra $(\balg, \adjm)$ of Section \ref{sec:twisted3}, $x\adjm y = \adj(x, y)^{t}$, the identity matrix $I$ has Peirce numbers $(0, 5, 3)$, while for its isotope $(\balg, \bar\adjm)$, $x\bar\adjm y = \adj(x, y)$, the identity matrix has Peirce numbers $(0, 8, 0)$. Hence $(\balg, \bar\adjm)$ lies in \ref{EO5}, with $H = \mat_{3\times 3}(\fie)^{+}$. Both have the same pseudocomposition algebra attached to $I$ by Theorem \ref{thm:EOgraded} below, namely the trace-free matrices with $x \ast y = x\jprod y - \tfrac13\tr(x\jprod y)I$, the algebra \ref{MO3} for $\jalg = \mat_{3\times 3}(\fie)^{+}$; they differ in the grading, which is trivial for $\bar\adjm$ and is given by the transpose for $\adjm$. Lemma \ref{twistedadjugateh4lemma} shows that $(\balg, \adjm)$ lies in \ref{EO6}, with $\jalg = \herm(4, \fie)$.
\end{remark}

\begin{theorem}[{\cite[Proposition $11$, Theorem $14$]{Elduque-Okubo-nx}}]\label{thm:EOgraded}
Let $\alg$ be an admissible cubic algebra with a nonzero idempotent $e$, so that $N(e) = \lb e\mid e\ra = 1$, and let $V = \fie\{e\}^{\perp}$ with respect to the trace form. Then $\varphi(x) = -2ex$ satisfies $\varphi^{2} = \id_{V}$, and
\begin{align}\label{EOstarsummary}
x \ast y = -2\,e(xy) + 2\lb e \mid xy\ra e, \qquad (x\mid y) = -\lb e \mid xy\ra ,
\end{align}
make $V$ a pseudocomposition algebra for which $\varphi$ is an automorphism; thus $V = V_{\bar0}\oplus V_{\bar1}$ is $\zmodtwo$-graded by the eigenspaces of $\varphi$ (a graded pseudocomposition algebra in the ordinary sense; it is not a superalgebra). Conversely, given a $\zmodtwo$-graded pseudocomposition algebra $(V, \ast)$ with grading automorphism $\varphi$, the space $\fie e\oplus V$ with
\begin{align}\label{EOinverse}
&e^{2} = e, & &ex = -\tfrac12\varphi(x),& & x^{2} = \varphi(x\ast x) - (x\mid x)e, & &\lb \al e + x\mid\be e + y\ra = \al\be + 2(\varphi(x)\mid y),
\end{align}
is an admissible cubic algebra with norm $N(\al e + x) = \al^{3} - 3\al(x\mid x) + 2(x\mid x\ast x)$, and these assignments are inverse equivalences between admissible cubic algebras with a distinguished nonzero idempotent and $\zmodtwo$-graded pseudocomposition algebras. In particular, by Theorem \ref{thm:MO}, admissible cubic algebras with a nonzero idempotent and nondegenerate trace form correspond to pairs $(\jalg, \varphi)$ with $\jalg$ a unital Jordan algebra of degree at most $3$ with nondegenerate trace form and $\varphi\in\Aut(\jalg)$ satisfying $\varphi^{2} = \id$; $V_{\bar0} = (\jalg^{\varphi})^{0}$ and $V_{\bar1}$ is the $(-1)$-eigenspace of $\varphi$. The trivial grading corresponds to the admissible cubic forms with basepoint of McCrimmon \cite[Section $6$, Remark $1$]{Elduque-Okubo-nx}.
\end{theorem}

In the setting of this paper, for an idempotent $e$ of a radial admissible cubic algebra $\alg$ with constant $\theta$, the trace form is $\theta\lb\dum,\dum\ra$, $V_{\bar0} = \alg_{e}(-\tfrac12)$, $V_{\bar1} = \alg_{e}(\tfrac12)$, and $\varphi = \si_{e}$ is the involution of Lemma \ref{cainvolutionlemma}; see Theorem \ref{prop:EOhidden} below for the identification of $\mathbb{J}(V_{\bar0})$ with the hidden Jordan algebra. As $n_{\shortminus1}(e) = 0$, $\tr L(e) = 1 - \tfrac12\dim V_{\bar 0} + \tfrac12 \dim V_{\bar 1}$, so a necessary condition for $\alg$ to be exact is $(\dim V_{\bar1} - \dim V_{\bar0} + 2)\cdot1_{\fie} = 0$. Over an algebraically closed field the exact radial admissible cubic algebras are described by the following corollary.

\begin{lemma}\label{simplejordantracelemma}
Let $\jalg = \herm(n, \hur)$ be the Jordan algebra of Hermitian $n\times n$ matrices over a Hurwitz algebra $\hur$ of dimension $d$, where $n \geq 2$, and $\hur$ is associative if $n \geq 4$, and let $T$ be its generic trace (the matrix trace). Then $\tr L_{\jalg}(x) = \bigl(1 + \tfrac12(n-1)d\bigr) T(x)$ for all $x \in \jalg$.
\end{lemma}
\begin{proof}
Both sides are linear in $x$. Consider the basis of $\jalg$ formed by the diagonal matrix units $E_{ii}$ and the elements $c E_{ij} + \bar{c}E_{ji}$, $i < j$, where $c$ runs over a basis of $\hur$. For $x = E_{kk}$ the claim reads $\tr L_{\jalg}(E_{kk}) = 1 + \tfrac12(n-1)d$; this holds because $L_{\jalg}(E_{kk})$ is diagonal in the given basis, with eigenvalue $1$ on $E_{kk}$, eigenvalue $\tfrac12$ on the $(n-1)d$ elements $cE_{ij} + \bar{c}E_{ji}$ with $k \in \{i, j\}$, and eigenvalue $0$ on the remaining basis elements. For $x = aE_{kl} + \bar{a}E_{lk}$, $k < l$, $T(x) = 0$, and $L_{\jalg}(x)$ maps each basis element into the span of basis elements different from it: it maps $E_{ii}$ into the span of off-diagonal elements, and it maps $cE_{ij} + \bar{c}E_{ji}$ into the span of diagonal elements if $\{i, j\} = \{k, l\}$ and into the span of off-diagonal elements supported in positions different from $\{i, j\}$ otherwise. Hence $\tr L_{\jalg}(x) = 0 = T(x)$.
\end{proof}

\begin{corollary}\label{exactaccorollary}
Suppose $\chr\fie\notdivides 30$ and that $\fie$ is algebraically closed. A radial admissible cubic $\fie$-algebra $(\alg, \lb\dum,\dum\ra)$ is exact if and only if $(\alg, \theta\lb\dum,\dum\ra)$ is isomorphic to one of:
\begin{enumerate}[label=$(\arabic*)$, ref=(\arabic*)]
\item\label{exac1} an algebra $\mathcal{A}((V_{1}, q_{1}), (V_{2}, q_{2}))$ of \ref{EO3} with $(\dim V_{1} - \dim V_{2})\cdot1_{\fie} = 0$; equivalently, by Lemma \ref{spindoublepolarlemma}, a polar algebra with $\dim \alg_{0} = 1$ that is exact;
\item\label{exac2} the algebra $\jalg^{0}$ with \eqref{Cfunctor} for $\jalg = \herm(4, \hur)$, $\dim \hur \in \{1, 2, 4\}$, of dimension $9$, $15$, or $27$ (over an algebraically closed field $\herm(4, \hur)$ is $\herm(4, \fie)$, $\mat_{4\times 4}(\fie)^{+}$, or the Jordan algebra of $8\times 8$ matrices symmetric with respect to a symplectic involution).
\end{enumerate}
\end{corollary}
\begin{proof}
The trace form of $\alg$ is $\theta\lb\dum,\dum\ra$, which is nondegenerate, and the norm $N(x) = \theta\lb x, x^{2}\ra$ is not identically zero because the multiplication of $\alg$ is nontrivial. By Theorem \ref{thm:EOclass}, $\alg \cong \jalg^{0}$ with \eqref{Cfunctor} for a quartic Jordan algebra $(\jalg, t)$ as in one of \ref{EO1}, \ref{EO3}, \ref{EO5}, \ref{EO6}; \ref{EO2} is excluded because the multiplication is nontrivial, and \ref{EO4} because $\fie$ is algebraically closed. For $x \in \jalg^{0}$, $L_{\alg}(x) = \pi\circ L_{\jalg}(x)|_{\jalg^{0}}$, where $\pi(z) = z - \tfrac14t(z)1$ is the projection onto $\jalg^{0}$ along $\fie 1$. Hence $\tr L_{\alg}(x) = \tr L_{\jalg}(x)\pi = \tr L_{\jalg}(x) - \tfrac14t(x) = \tr L_{\jalg}(x)$. Thus $\alg$ is exact if and only if the linear form $\tr L_{\jalg}$ vanishes on $\ker t$, that is, if and only if $\tr L_{\jalg}$ is a multiple of $t$.

In \ref{EO1}, $\jalg = \fie\times\fie$, $\tr L_{\jalg}(\al_{1}, \al_{2}) = \al_{1} + \al_{2}$ and $t(\al_{1}, \al_{2}) = \al_{1} + 3\al_{2}$, which are not proportional. In \ref{EO3}, if $n_{i} = \dim V_{i}$, then $\tr L_{\jalg_{i}}(\al e_{i} + v_{i}) = (n_{i} + 1)\al$, because $L_{\jalg_{i}}(v_{i})$ maps $e_{i}$ to $v_{i}$ and $V_{i}$ to $\fie e_{i}$; as $t(\al_{1}e_{1} + \al_{2}e_{2} + v_{1} + v_{2}) = 2\al_{1} + 2\al_{2}$, proportionality holds if and only if $(n_{1} - n_{2})\cdot1_{\fie} = 0$. In \ref{EO5}, $H = \herm(3, \hur)$ with $d = \dim\hur \in \{1, 2, 4, 8\}$, and by Lemma \ref{simplejordantracelemma}, $\tr L_{\jalg}(\al, x) = \al + (d+1)\tau(x)$, which is not proportional to $t(\al, x) = \al + \tau(x)$. In \ref{EO6}, $\jalg$ is a central simple Jordan algebra of degree $4$, so $\jalg \cong \herm(4, \hur)$ with $\hur$ associative \cite[Chapter V]{Jacobson-jordan}, and, by Lemma \ref{simplejordantracelemma}, $\tr L_{\jalg} = (1 + \tfrac32d)t$, $d = \dim\hur$. The equivalence in \ref{exac1} is Lemma \ref{spindoublepolarlemma}.
\end{proof}
By Lemma \ref{twistedadjugateh4lemma}, the case $\hur = \fie$ of \ref{exac2} is the twisted adjugate algebra $(\balg, \adjm)$, and by Lemma \ref{quarticjordanretractionlemma} the algebras \ref{exac2} are the deunitalizations of $\herm(4, \hur)$ appearing in Table \ref{tab:examples}.
\end{changed}

\begin{remark}\label{rem:EOmisprint}
In \cite[Proposition $6$(iii),(iv)]{Elduque-Okubo-nx} the squares in \eqref{EO3square} and \eqref{EO4square} are printed as $\tfrac12(q_1(v_1)+q_2(v_2))a+\dots$ and $\tfrac12(q(v)+\overline{q(v)})+\dots$. The signs in \eqref{EO3square} and \eqref{EO4square} are those forced by \eqref{Cfunctor}: with $t(e_2)=2$ and $1=e_1+e_2$, the projection of $v_2\cdot v_2=q_2(v_2)e_2$ onto $\jalg^{0}$ is $q_2(v_2)(e_2-\tfrac12 1)=-\tfrac12q_2(v_2)a$; and with $t(k1)=2(k+\bar k)$, the projection of $q(v)1$ onto $\jalg^{0}$ is $\tfrac12(q(v)-\overline{q(v)})\in \fiel_0$. With the printed signs the identity $(x^{2})^{2} = N(x)x$ fails for $x=a+v_2$ when $q_2(v_2)\neq0$.
\end{remark}

\section{Peirce decomposition and fusion rules}\label{sec:fusion}
In this section $\alg$ is a radial $\infty$-Hsiang algebra over a field satisfying $\chr \fie \notdivides 30$. The Peirce decomposition associated with a nonzero idempotent is described and its fusion rules are established, together with their first consequences.

 \subsection{Peirce numbers and Peirce complexity}
 \label{sec:Peirce}

For $e \in \alg$ and $\al \in \fie$, let $\alg_{e}(\al) = \ker (L(e) - \al \id_{\alg})$.

An idempotent $e$ in a commutative $\fie$-algebra $\alg$ is \emph{diagonalizable} if $L(e)$ is diagonalizable over $\fie$.

\begin{definition}
Let $e$ be a diagonalizable nonzero idempotent in the commutative $\fie$-algebra $\alg$.
\begin{enumerate}
\item The \emph{Peirce numbers} of $e$ are the dimensions $n_{\al}(e) = \dim \alg_{e}(\al)$.
\item The \emph{Peirce complexity} of $e$ is the number of nonzero Peirce numbers associated with $e$.
\end{enumerate}
\end{definition}

\begin{example}
A nonzero idempotent is a unit if and only if it is diagonalizable with Peirce complexity $1$.
\end{example}

By Corollary \ref{inftyhidemcorollary}, a nonzero idempotent $e$ in a radial $\infty$-Hsiang algebra $\alg$ determines an orthogonal decomposition
\begin{align}\label{peircedecomposition}
&\alg = \fie\{e\} \oplus \alg_{e}(\tfrac12) \oplus \alg_{e}(-\tfrac12) \oplus \alg_{e}(-1),
\end{align}
in which one or more of the last three summands can be $\{0\}$. The decomposition \eqref{peircedecomposition} is called the \emph{Peirce decomposition} associated with $e$. By Corollary \ref{inftyhidemcorollary} and \eqref{peircedecomposition}, the Peirce numbers satisfy $n_{1}(e) = 1$ and
\begin{align}
\label{inftyhsiangnum1}n-1 & = \dim \alg - 1  = n_{\shortminus1}(e) + n_{\shortminus1/2}(e) + n_{1/2}(e),
\end{align}
and $e$ has Peirce complexity at most $4$.

\begin{lemma}\label{hsiangnumlemma}
Let $\alg$ be an exact radial Hsiang algebra over a field satisfying $\chr \fie \notdivides 30$ and having dimension $n$.
For $e \in \idem(\alg)$,
\begin{align}
\label{hsiangnum1}n-1 & = n_{\shortminus1}(e) + n_{\shortminus1/2}(e) + n_{1/2}(e),\\
\label{hsiangnum2} 2\cdot1_{\fie} & = \bigl(2n_{\shortminus1}(e) + n_{\shortminus1/2}(e) - n_{1/2}(e)\bigr)\cdot1_{\fie}.
\end{align}
The first identity is an identity of integers; the second is an identity in $\fie$, so it is a congruence modulo $\chr\fie$ when $\chr\fie > 0$.
\end{lemma}
\begin{proof}
The equality \eqref{hsiangnum1} is immediate. For a nonzero idempotent $e$, \eqref{hsiangnum2} follows from $0  = 2\tr L(e) = 2 - 2n_{\shortminus1}(e) - n_{\shortminus1/2}(e) + n_{1/2}(e)$.
\end{proof}

\begin{definition}
Let $\alg$ be a radial $\infty$-Hsiang algebra and let $e \in \idem(\alg)$.
The idempotent $e$ has \emph{submaximal Peirce complexity} if its Peirce complexity is less than $4$.
\end{definition}
\subsection{General fusion rules}

\begin{table}[htbp]
\centering\small
\renewcommand*{\arraystretch}{1.6}
\begin{tabular}{c||c|c|c|c}
& $1$ & $-1$ & $-\tfrac{1}{2}$ & $\tfrac{1}{2}$\\
\hline\hline
$1$ & $1$& $-1$& $-\tfrac{1}{2}$& $\tfrac{1}{2}$\\
\hline
$-1$ & $-1$& $1$ & $\tfrac{1}{2}$& $-\tfrac{1}{2},\tfrac{1}{2}$\\
\hline
$-\tfrac{1}{2}$ & $-\tfrac{1}{2}$& $\tfrac{1}{2}$& $1, -\tfrac{1}{2}$& $-1,\tfrac{1}{2}$\\
\hline
$\tfrac{1}{2}$ & $\tfrac{1}{2}$& $-\tfrac{1}{2}, \tfrac{1}{2}$& $-1,\tfrac{1}{2}$& $1, -1, -\tfrac{1}{2}$ \\
\end{tabular}
\caption{\small Fusion laws for a nonzero idempotent $e$ in a radial $\infty$-Hsiang algebra (Lemma \ref{lem:fusion}). The entry in row $\al$ and column $\be$ lists the $\ga$ such that $\alg_{e}(\al)\alg_{e}(\be)\subset\bigoplus_{\ga}\alg_{e}(\ga)$.}\label{fusiontable}
\end{table}

\begin{lemma}\label{lem:fusion}
Suppose $\chr \fie \notdivides 30$. Let $\alg$ be a radial $\infty$-Hsiang $\fie$-algebra with Hsiang constant $\theta \in \fiet$. The eigenspaces $\alg_{e}(\al)$ satisfy the fusion rules recorded in Table \ref{fusiontable}.
\end{lemma}
\begin{proof}
By Corollary \ref{inftyhidemcorollary}, taking $x = e$ to be idempotent in \eqref{erh4}  yields
\begin{align}\label{erh4idem}
\begin{aligned}
0 & = 2e(yz) + 4(ey)(ez)
+ 2(ez)y + 2z(ey) \\
&\quad + 4((ez)e)y + 4((ez)y)e
+ 4e(e(yz)) + 4e(z(ey)) + 4z(e(ey))\\
&\quad - 6\theta \lb ez, y\ra e - 3\theta \lb e, y\ra z
- 3\theta \lb z, e\ra y
\\&\quad - 3\theta \lb y,z \ra e - 6\theta \lb e, y \ra ez
-6\theta \lb e, z \ra ey - 3yz.
\end{aligned}
\end{align}
By Corollary \ref{inftyhidemcorollary}, $\alg_{e}(\al)= \ker(L(e) - \al \id_{\alg})$ is contained in $\eperp$ for $\al \neq 1$. If $\al, \be \in \{\tfrac12, -\tfrac12, -1\}$ and $y \in \alg_{e}(\al)$ and $z \in \alg_{e}(\be)$, then \eqref{erh4idem} becomes
\begin{align}\label{erh4idemb}
\begin{aligned}
0  & = \bigl(2L(e)^{2} + (1 + 2\al + 2\be)L(e)  + (\al  + \be + 2\al\be + 2\al^{2} + 2\be^{2} -\tfrac{3}{2})\id_{\alg}\bigr)(yz)\\
&\quad - \tfrac{3}{2}\theta (2\be + 1) \lb y, z\ra e .
\end{aligned}
\end{align}
Because $\al, \be \in \{\tfrac12, -\tfrac12, -1\}$, there are six special cases of \eqref{erh4idemb}, corresponding to the possible values of $(\al, \be)$:
\begin{align}
\label{prefusionaa}(\tfrac12, \tfrac12):&&0  & =(2L(e) + \id_{\alg})(L(e)   +\id_{\alg})(yz)- 3\theta\lb y, z\ra e,\\
\label{prefusionbb}(-\tfrac12, -\tfrac12):&&0  & =  (2L(e) + \id_{\alg})(L(e)   -\id_{\alg})(yz),\\
\label{prefusionab}(\tfrac12, -\tfrac12):&&0  &  =  (2L(e) - \id_{\alg})(L(e) + \id_{\alg})(yz),\\
\label{prefusioncc}(-1, -1):&&0  & = \left(2L(e)^{2} -3L(e)  + \tfrac{5}{2}\id_{\alg}\right)(yz) + \tfrac{3}{2}\theta \lb y, z\ra e, \\
\label{prefusionac}(\tfrac12, -1):&&0  & = (2L(e) - \id_{\alg})(2L(e) + \id_{\alg})(yz) ,\\
\label{prefusionbc}(-\tfrac12, -1):&&0  & = (2L(e) - \id_{\alg})^{2}(yz) .
\end{align}
From \eqref{prefusionaa}-\eqref{prefusionbc} there follow the fusion rules recorded in Table \ref{fusiontable}.

\end{proof}

\begin{corollary}\label{specialsubalgebracorollary}
Suppose $\chr \fie \notdivides 30$. If $e$ is a nonzero idempotent in a radial $\infty$-Hsiang $\fie$-algebra $\alg$ with Hsiang constant $\theta \in \fiet$, then $\fie\{e\}\oplus \alg_{e}(-\tfrac12)$ and $\fie\{e\}\oplus \alg_{e}(-1)$ are subalgebras.
\end{corollary}

The fusion rules imply that the subalgebras $\fie\{e\}\oplus \alg_{e}(-\tfrac12)$ and $\fie\{e\}\oplus \alg_{e}(-1)$ have particular structures that impose constraints on $\alg$. For example, in Section \ref{hiddenjordansection} it will be shown that the induced product on $\fie\{e\}\oplus \alg_{e}(-\tfrac12)$ can be deformed in a canonical way to a Jordan product.

\subsection{The Peirce subspace \texorpdfstring{$\alg_e(-1)$}{ }}

\begin{lemma}\label{minusonepeircelemma}
Let $\chr \fie \notdivides 30$. Let $\alg$ be a radial $\infty$-Hsiang algebra and let $e \in \idem(\alg)$.
If $x, y \in \alg_{e}(-1)$ then
\begin{align}\label{minusonepeircerelation}
xy &= -\theta\scalh{x}{y} e,\\
\label{minusonecommutatorrelation}
0 & =-\theta \lb x, x \ra [L(x)^{2}, L(e)].
\end{align}
Consequently:
\begin{enumerate}[label=$(\arabic*)$]
\item\label{mpl1} $(\fie\{e\}\oplus \alg_{e}(-1), \theta \lb\dum, \dum \ra)$ is a subalgebra isomorphic with the
$(-1)$-spectral extension of $\alg_{e}(-1)$ viewed as a metrized algebra with trivial product (see
Lemma $\ref{nohalveslemma}$). In particular, $(\fie\{e\}\oplus \alg_{e}(-1))$ is a radial pseudocomposition algebra with constant $\theta$.
\item\label{mpl2} If $x \in \alg_{e}(-1)$ satisfies $\theta \lb x, x \ra =\tfrac34$ then $f = -\tfrac12 e + x$ is an idempotent in $\alg$ such that $n_{1/2}(f) \geq n_{\shortminus1}(e) - 1$ and $n_{\shortminus1}(f) \geq 1$.
\item\label{mpl3} If $x\in \alg_{e}(-1)$ is anisotropic, then $L(x)^{2}$ preserves the Peirce subspaces of $e$.
\end{enumerate}
\end{lemma}

\begin{proof}
By \eqref{prefusioncc}, $\left(2L(e)^{2} -3L(e)  + \tfrac{5}{2}\id_{\alg}\right)(xy) + \tfrac{3}{2}\theta \lb x, y\ra e=0$, and on the other hand the operator $2L(e)^{2} -3L(e)  + \tfrac{5}{2}\id_{\alg}$ is invertible, so $xy$ must be a multiple $re$ of $e$. This yields $r + \scalh{x}{y} = 0$ and the identity \eqref{minusonepeircerelation}. Combining \eqref{hsiangcommutatoridentity} and \eqref{minusonepeircerelation} yields \eqref{minusonecommutatorrelation}. By Corollary \ref{specialsubalgebracorollary}, $(\fie\{e\}\oplus \alg_{e}(-1), \theta \lb\dum, \dum \ra)$ is a subalgebra. That it is isomorphic with the
$(-1)$-spectral extension of $\alg_{e}(-1)$ follows from direct verification. The remainder of claims \ref{mpl1} and \ref{mpl2} follow from Lemma \ref{nohalveslemma}. Claim \ref{mpl3} follows from \eqref{minusonecommutatorrelation}.
\end{proof}

Lemma \ref{minusonepeircelemma} indicates a qualitative difference between the cases $n_{\shortminus1}(e) = 1$ and $n_{\shortminus1}(e) \geq 2$: in the first case the equation $\theta \lb x, x \ra = 3/4$ has at most two solutions, while in the second case its set of solutions can be infinite (provided $\fie$ is infinite).

\begin{corollary}
Suppose $\chr \fie \notdivides 30$.
If an $(n+1)$-dimensional radial $\infty$-Hsiang algebra (with Hsiang constant $\theta \in \fiet$) contains a nonzero idempotent $e$ with Peirce numbers satisfying $n_{\shortminus1/2}(e) = 0 = n_{1/2}(e)$ then it is isomorphic to the $(-1)$-spectral extension of $\alg_{e}(-1)$ viewed as a metrized vector space with trivial multiplication (see
Lemma $\ref{nohalveslemma}$).
\end{corollary}

\begin{proof}
By Lemma \ref{minusonepeircelemma}, if $x, y \in \alg_{e}(-1)$, then $(re + x)(se + y) = (rs - \theta \lb x, y \ra)e - ry - sx$, so the map sending $re + x \to (r, x)$ gives the desired isomorphism.
\end{proof}

Lemma \ref{preidempotentlemma} shows that the equation \eqref{minusonepeircerelation} characterizes the anisotropic elements of $\alg_{e}(-1)$. It also shows that the zero set of the cubic form $\lb x^{2}, x \ra$ contains the linear subspace $\alg_{e}(-1)$.

Lemma \ref{prenilpotentpreidempotentlemma} records some general facts used in the proof of Lemma \ref{preidempotentlemma}.

\begin{lemma}\label{prenilpotentpreidempotentlemma}
Suppose $\chr \fie \notdivides 30$. Let $\alg$ be a radial $\infty$-Hsiang algebra with Hsiang constant $\theta \in \fiet$. Suppose $f \in \alg$ satisfies $(f^{2})^{2} = \om f^{2}$ for $\om \in \fie$ and $f^{2}$ is linearly independent of $f$. Then there hold
\begin{align}
\label{pnpi0} 0 & = (\theta \lb f, f \ra - \om)\lb f, f^{2}\ra,\\
\label{pnpi1}f^{4} & = \tfrac{1}{2}\theta \lb f, f^{2}\ra f + (\tfrac{3}{4}\theta \lb f, f \ra - \tfrac{1}{4}\om)f^{2},\\
\label{pnpi2}f^{2}f^{3} & = \tfrac{3}{4}\theta \lb f^{2}, f^{2}\ra f + \tfrac{1}{2}\theta \lb f, f^{2}\ra f^{2} - \tfrac{1}{4}\om f^{3},\\
\label{pnpi3}(f^{3})^{2} & = \tfrac{5}{4}\om \theta \lb f, f^{2}\ra f + (\tfrac{3}{4}\theta \lb f^{2}, f^{2}\ra - \tfrac{9}{8}\om \theta \lb f, f \ra - \tfrac{7}{8}\om^{2})f^{2} + \theta \lb f, f^{2}\ra f^{3},
\end{align}
and the span $\fie\{f, f^{2}, f^{3}\}$ is a subalgebra of $\alg$ having dimension $2$ or $3$. The identity \eqref{pnpi2} admits the alternative form
\begin{align}
\label{pnpi2b}
0 & = \left(L(f^{2})^{2} + \tfrac{1}{4}\om L(f^{2}) - \tfrac{3}{4}\theta \lb f^{2}, f^{2}\ra\id_{\alg}\right)f - \tfrac{\theta}{2}\lb f, f^{2}\ra f^{2}.
\end{align}
\end{lemma}
\begin{proof}
By \eqref{radialinftyhsiang}, $\theta \lb f, f \ra \lb f, f^{2}\ra = \lb f^{2}, f^{3}\ra = \lb (f^{2})^{2}, f \ra = \om \lb f, f^{2}\ra$, which shows \eqref{pnpi0}. Taking $x = f$ in \eqref{erh2} yields \eqref{pnpi1}. Taking $x = f$ and $y = f^{2}$ in \eqref{erh3} and simplifying the result using \eqref{pnpi1} yields \eqref{pnpi2}. Taking $x = f$ and $y = f^{2}$ in \eqref{erh5contracted} and simplifying the result using \eqref{pnpi1} and \eqref{pnpi2} yields \eqref{pnpi3}. The identities \eqref{pnpi1}--\eqref{pnpi3} show that $\fie\{f, f^{2}, f^{3}\}$ is a subalgebra of $\alg$. Because $f$ and $f^{2}$ are supposed linearly independent, its dimension is at least $2$. Rewriting \eqref{pnpi2} yields \eqref{pnpi2b}.
\end{proof}
Remark \ref{salgprenilpotentremark} shows that the $2$-dimensional case with $\om = 0$ in Lemma \ref{prenilpotentpreidempotentlemma} does occur, for the algebra $\salg_{\shortminus1/2}$ is a $2$-dimensional radial $\infty$-Hsiang algebra containing an anisotropic element $f$ such that $f^{2} \neq 0$ and $f^{2}$ is $2$-nilpotent (i.e. $(f^2)^2=0$)

\begin{lemma}\label{preidempotentlemma}
Suppose $\chr \fie \notdivides 30$. Let $\alg$ be a radial $\infty$-Hsiang algebra with Hsiang constant $\theta \in \fiet$ and let $e \in \idem(\alg)$. For $f \in \alg$ linearly independent of $e$, the following are equivalent:
\begin{enumerate}[label=$(\arabic*)$, ref=(\arabic*)]
\item\label{preidem1} $f \in \alg_{e}(-1)$ and $\lb f, f\ra \neq 0$.
\item\label{preidem2} There holds $f^{2} = -\theta \lb f, f \ra e$ and $\lb f, f\ra \neq 0$.
\item\label{preidem3} There is $\om \in \fiet$ such that $f^{2} = \om e$.
\end{enumerate}
If there hold \ref{preidem1}-\ref{preidem3}, then $\lb f, f^{2}\ra = 0$, $\theta \lb f^{2}, f^{2}\ra = \theta^{2}\lb f, f \ra^{2}$, and $\fie\{e, f\}$ is a subalgebra isomorphic with the para-quadratic algebra $\pq_{-\theta \lb f, f \ra}(\fie)$ in Definition~$\ref{def:paraq}$.
\end{lemma}

\begin{proof}
Lemma \ref{minusonepeircelemma} shows that \ref{preidem1} implies \ref{preidem2}, while that \ref{preidem2} implies \ref{preidem3} is immediate, so there needs to be shown that \ref{preidem3} implies \ref{preidem1}. To this end, suppose there are $f \in \alg$ linearly independent of $e$ and $\om \in \fiet$ such that $f^{2} = \om e$. Then $(f^{2})^{2} = \om^{2}e = \om f^{2}$, so there can be applied Lemma \ref{prenilpotentpreidempotentlemma}. By Lemma \ref{inftyhidemcorollary}, $1 = \theta \lb e, e \ra = \om^{-2}\theta \lb f^{2}, f^{2}\ra$, so that $\om^{2} = \theta \lb f^{2}, f^{2}\ra$. Specializing \eqref{pnpi2b} yields
\begin{align}\label{preid5}
\begin{aligned}
0 &=  \om^{2}(4L(e) - 3\id_{\alg})(L(e) + \id_{\alg})f - 2\om\theta \lb f, f^{2}\ra e.
\end{aligned}
\end{align}
Write $f = ae + z$ with $a \in \fie$ and $z \in \fie\{e\}^{\perp}$, and let $z = z_{-1} + z_{-1/2} + z_{1/2}$ be the decomposition of $z$ into Peirce components. Since $(4L(e) - 3\id_{\alg})(L(e) + \id_{\alg})$ preserves $\fie\{e\}$ and $\fie\{e\}^{\perp}$, projecting \eqref{preid5} onto $\fie\{e\}^{\perp}$ yields $\om^{2}\bigl(-\tfrac52 z_{-1/2} - \tfrac32 z_{1/2}\bigr) = 0$, so $z_{-1/2} = 0 = z_{1/2}$, because $\chr\fie\notdivides 30$. Hence $z \in \alg_{e}(-1)$, and $z \neq 0$ because $f$ is linearly independent of $e$. By \eqref{minusonepeircerelation}, $z^{2} = -\theta\lb z, z\ra e$, so
\begin{align}\label{preid6}
f^{2} = a^{2}e + 2aez + z^{2} = (a^{2} - \theta\lb z, z\ra)e - 2az.
\end{align}
Since $f^{2} = \om e$, it follows that $a = 0$, so $f = z \in \alg_{e}(-1)$, and $\om = -\theta\lb f, f\ra$, so that $\lb f, f\ra \neq 0$. This shows \ref{preidem1}, and also $\lb f, f^{2}\ra = \om\lb f, e\ra = 0$. A posteriori this shows that $f^{3} = \om ef = -\om f$, so that the linear span $\fie\{f, f^{2}, f^{3}\}$ is a $2$-dimensional subalgebra. From the equivalence of \ref{preidem2} and \ref{preidem3} it follows that $\om = -\theta \lb f, f \ra$, so $\theta\lb f^{2}, f^{2}\ra = \om^{2} = \theta^{2}\lb f, f \ra^{2}$. The subalgebra generated by $e$ and $f$ satisfies the relations \eqref{paraquadraticrelations} with $\al = -\theta \lb f, f \ra$, so is isomorphic with $\pq_{-\theta \lb f, f \ra}(\fie)$.
\end{proof}

\begin{corollary}
Suppose $\chr \fie \notdivides 30$. Let $\alg$ be a radial $\infty$-Hsiang algebra with Hsiang constant $\theta \in \fiet$ and let $e \in \idem(\alg)$. If there is an isotropic element $x \in \alg_{e}(-1)$, then $x^{2} = 0$.
\end{corollary}
\begin{proof}
Immediate from  \eqref{minusonepeircerelation}.
\end{proof}

\begin{lemma}\label{hhhlemma}
Let $\chr \fie \notdivides 30$, $\alg$ be a radial $\infty$-Hsiang algebra,  $e \in \idem(\alg)$ and $x, y, z \in \alg_{e}(\tfrac12)$. Then
\begin{align}\label{eq:u31}
\scalh{xy}{z}  = 0,
\end{align}
and $\tr L(x) = 0$ for any $x \in \alg_{e}(\tfrac12)$
\end{lemma}
\begin{proof}
The fusion rules show that $xy \in \fie\{e\}\oplus \alg_{e}(-\tfrac12)\oplus\alg_{e}(-1)$ which is orthogonal to $\alg_{e}(\tfrac12)$. This shows $\lb xy, z \ra  = 0$. It follows that $2\lb (xy)z, e \ra = 2\lb xy, ez\ra = \lb xy, z\ra = 0$.
More generally the fusion rules show that for any $\al \in \{1, -1, -\tfrac12, \tfrac12\}$, $L(x)$ sends $\alg_{e}(\al)$ into $\bigoplus_{\be \neq \al}\alg_{e}(\be)$, which is contained in the orthocomplement of $\alg_{e}(\al)$, so $\tr L(x) = 0$.
\end{proof}

Taking $w = e$ and $x \in \alg_{e}(\al)$, $y \in \alg_{e}(\be)$, and $z \in \alg_{e}(\ga)$, where $\al, \be, \ga \neq 1$ (so that $x, y, z \in \fie\{e\}^{\perp}$), in \eqref{erh5} yields
\begin{align}\label{erh5idem}
\begin{aligned}
0 & = (L(e) + (\al + \be + \ga)\id_{\alg})((xy)z + (yz)x + (zx)y) + x(e(yz)) + y(e(zx)) + z(e(xy)) \\
&\quad - \tfrac{3}{2}\theta \left((\al + \be)\lb y, z\ra x + (\be + \ga)\lb z, x \ra y + (\ga + \al)\lb x, y\ra z + \lb xy, z\ra e\right).
\end{aligned}
\end{align}

\begin{lemma}\label{precliffordlemma}
Let $\chr \fie \notdivides 30$, let $\alg$ be a radial $\infty$-Hsiang algebra, and let $e \in \idem(\alg)$.
If $x, y \in \alg_{e}(-1)$ and $u, v \in \alg_{e}(-\tfrac12)$, then
\begin{align}
\label{preclifford}
x(yu) + y(xu) &= \tfrac{1}{2}\theta \lb x, y \ra u,
\end{align}
and
\begin{align}\label{xyuvskew}
\lb xu, yv\ra + \lb xv, yu\ra = \tfrac{1}{2}\theta \lb x, y \ra \lb u, v \ra.
\end{align}
\end{lemma}

\begin{proof}
In this case $\lb x, v \ra = 0 = \lb y, v\ra$ and $xv, yv \in \alg_e(\tfrac12)$, so \eqref{erh5idem} becomes
\begin{align}\label{1112}
0 = (L(e) - 2\id_{\alg})(x(yv) + y(xv)) + \tfrac{5}{4}\theta\lb x, y\ra v.
\end{align}
Because $xv, yv \in \alg_e(\tfrac12)$, $x(yv) + y(xv) \in \alg_e(-\tfrac12)\oplus \alg_e(\tfrac12)$. Because $L(e) - 2\id_{\alg}$ is invertible and preserves the Peirce decomposition associated with $e$, it follows from \eqref{1112} that $x(yv) + y(xv) \in \alg_e(-\tfrac12)$, and \eqref{1112} becomes
\begin{align}\label{1112b}
0 = -\tfrac{5}{2}(x(yv) + y(xv)) + \tfrac{5}{4}\theta\lb x, y\ra v,
\end{align}
from which \eqref{preclifford} follows. By \eqref{preclifford},
\begin{align}\label{eq:u32}
\begin{aligned}
\lb xu, yv\ra & = \lb y(xu), v\ra = -\lb x(yu), v\ra + \tfrac{1}{2}\theta\lb x, y \ra \lb u, v\ra = -\lb yu, xv\ra + \tfrac{1}{2}\theta\lb x, y \ra \lb u, v\ra,
\end{aligned}
\end{align}
which shows \eqref{xyuvskew}.
\end{proof}
\begin{lemma}\label{prelawsonlemma}
Suppose $\chr \fie \notdivides 30$. Let $\alg$ be a radial $\infty$-Hsiang algebra and let $e \in \idem(\alg)$.
If $x, y \in \alg_{e}(-\tfrac12)$ and $z, w \in \alg_{e}(-1)$, then
\begin{align}
\label{prelawson1b}
x(xz) + z(x^{2}) &= \tfrac{3}{4}\theta \scalh{x}{x} z,\\
\label{prelawson1}
x(yz) + y(xz) + 2z(xy) &= \tfrac{3}{2}\theta \lb x, y \ra z,\\
\label{prelawson2}
(xz)^{2} &= -\tfrac{1}{4}\theta \scalh{z}{z} x^{2},\\
\label{prelawson3}
(xz)(yw) + (xw)(yz) &= -\tfrac{1}{2}\theta \lb z, w \ra xy,\\
\label{prelawson3b}
(xz)(yz) &= -\tfrac{1}{4}\theta \lb z, z \ra xy,\\
\label{prelawson4}
(x^{2})(xz) & = \tfrac{1}{4}\theta \lb x, x^{2}\ra z - \tfrac{3}{4}\theta \lb x, x \ra xz,\\
\label{prelawson5}x(x^{2}z) & = \tfrac{1}{4}\theta \lb x, x^{2}\ra z,\\
\label{prelawson6} [L(x), L(x^{2})]z &= \tfrac{3}{4}\theta \lb x, x \ra xz.
\end{align}
\end{lemma}

\begin{proof}
By the fusion rules: $xy \in \fie\{e\}\oplus \alg_{e}(-\tfrac12)$ and $xz, yz \in \alg_{e}(\tfrac12)$, so
$x(yz), y(xz),z(xy)$ lie in $\alg_{e}(\tfrac12)\oplus \alg_{e}(-1).$
Because $xy + \tfrac{1}{2}\theta\lb x, y\ra e$ is orthogonal to $e$ and contained in $\fie\{e\}\oplus \alg_{e}(-\tfrac12)$, it must be that
\begin{align}\label{ppl0b}
xy + \tfrac{1}{2}\theta\lb x, y\ra e \in \alg_{e}(-\tfrac12).
\end{align}
Combining \eqref{ppl0b} with \eqref{mohez1} yields
\begin{align}\label{pll0}
e(xy) = -\tfrac{1}{2}xy - \tfrac{3}{4}\theta\lb x, y \ra e.
\end{align}
As $\lb x, z \ra = 0 = \lb y, z\ra$, using \eqref{pll0} in \eqref{erh5idem} yields
\begin{align}\label{pll1}
\begin{aligned}
0 &= (L(e) - 2\id_{\alg})(x(yz) + y(xz) + z(xy)) +\tfrac{1}{2}(x(yz) + y(xz)) + z(-\tfrac{1}{2}xy - \tfrac{3}{4}\theta\lb x, y \ra e) + \tfrac{9}{4}\theta\lb x, y\ra z\\
& = (L(e) - \tfrac{3}{2}\id_{\alg})(x(yz) + y(xz)) + (L(e) - \tfrac{5}{2}\id_{\alg}) (z(xy)) + 3\theta\lb x, y\ra z.
\end{aligned}
\end{align}
Because $xy + \tfrac{1}{2}\theta\lb x, y\ra e \in \alg_{e}(-\tfrac12)$ the fusion rules imply
\begin{align}\label{pll2}
z(xy) - \tfrac{1}{2}\theta \lb x, y \ra z = z(xy + \tfrac{1}{2}\theta\lb x, y\ra e) \in \alg_{e}(\tfrac12).
\end{align}
Rewriting \eqref{pll1} using \eqref{pll2} yields
\begin{align}\label{pll3}
\begin{aligned}
0 & = (L(e) - \tfrac{3}{2}\id_{\alg})(x(yz) + y(xz)) + (L(e) - \tfrac{5}{2}\id_{\alg}) (z(xy)- \tfrac{1}{2}\theta \lb x, y \ra z) + \tfrac{5}{4}\theta\lb x, y\ra z\\
& = (L(e) - \tfrac{3}{2}\id_{\alg})(x(yz) + y(xz)) -2 (z(xy)- \tfrac{1}{2}\theta \lb x, y \ra z) + \tfrac{5}{4}\theta\lb x, y\ra z.
\end{aligned}
\end{align}
Because $L(e) - \tfrac{3}{2}\id_{\alg}$ is invertible and acts on $\alg_{e}(\tfrac12)$ by multiplication by $-1$ and on $\alg_{e}(-1)$ by multiplication by $-5/2$, applying $(L(e) - \tfrac{3}{2}\id_{\alg})^{-1}$ to \eqref{pll3} yields
\begin{align}\label{pll4}
\begin{aligned}
0 & = x(yz) + y(xz) +2(z(xy)- \tfrac{1}{2}\theta \lb x, y \ra z) -\tfrac{2}{5} \tfrac{5}{4}\theta\lb x, y\ra z\\
& = x(yz) + y(xz) + 2z(xy) -\tfrac{3}{2}\theta\lb x, y\ra z,
\end{aligned}
\end{align}
which is \eqref{prelawson1}. Taking $y = x$ in \eqref{prelawson1} yields \eqref{prelawson1b}.
In order to prove \eqref{prelawson2} some preliminary calculations are made. By \eqref{ppl0b} with $y = x$, $x^{2} + \tfrac{1}{2}\theta \lb x, x \ra e \in \alg_{e}(-\tfrac12)$, while by Lemma \ref{minusonepeircelemma}, $z^{2} = -\theta \lb z, z \ra e$, so that
\begin{align}\label{ppl5}
\begin{aligned}
x^{2}z^{2} &= (x^{2} + \tfrac{1}{2}\theta \lb x, x \ra e)z^{2} - \tfrac{1}{2}\theta \lb x, x\ra z^{2}
 = \tfrac{1}{2}\theta \lb z, z \ra (x^{2} + \tfrac{1}{2}\theta \lb x, x \ra e) - \tfrac{1}{2}\theta \lb x, x\ra z^{2}\\
& = \tfrac{1}{2}\theta \lb z, z\ra x^{2} - \tfrac{1}{2}\theta \lb x, x\ra z^{2} + \tfrac{1}{4}\theta^{2}\lb x, x\ra \lb z, z\ra e.
\end{aligned}
\end{align}
By \eqref{preclifford}, $z(zx) = \tfrac{1}{4}\theta \lb z, z\ra x$, so
\begin{align}\label{ppl6}
x(z(xz)) &= \tfrac{1}{4} \theta \lb z, z\ra x^{2}.
\end{align}
By \eqref{prelawson1},
$
x(xz) + z(x^{2}) = \tfrac{3}{4}\theta \lb x, x\ra z,
$
so
\begin{align}\label{ppl7}
z(x(xz)) + z(zx^{2}) = \tfrac{3}{4}\theta \lb x, x\ra z^{2},
\end{align}
By \eqref{ppl0b}, $x^{2} + \tfrac{1}{2}\theta\lb x, x \ra e \in \alg_{e}(-\tfrac12)$, so, by \eqref{preclifford},
\begin{align}\label{ppl8}
\begin{aligned}
z(zx^{2}) & = z(z(x^{2} + \tfrac{1}{2}\theta\lb x, x \ra e)) - \tfrac{1}{2}\theta\lb x, x \ra z(ze)
 =\tfrac{1}{4}\theta \lb z, z \ra (x^{2} + \tfrac{1}{2}\theta\lb x, x \ra e)) + \tfrac{1}{2}\theta\lb x, x \ra z^{2}\\
& = \tfrac{1}{2}\theta\lb x, x \ra z^{2} + \tfrac{1}{4}\theta \lb z, z \ra x^{2} + \tfrac{1}{8}\theta^{2}\lb x, x \ra \lb z, z \ra e.
\end{aligned}
\end{align}
Taking $y$ to be $z$ in \eqref{erh5contracted} and simplifying the result using \eqref{ppl5}, \eqref{ppl6}, \eqref{ppl7}, and \eqref{ppl8} yields
\begin{align}\label{ppl9}
\begin{aligned}
0 & =  2(xz)^{2}
+ (x^{2})(z^{2})
+ 4(x(z(xz))
+ 2z(z(x^{2})) + 4z(x(zx))
+ 2x(xz^{2})
-\tfrac{3}{2}\theta\left(\lb x, x \ra z^{2} + \lb z, z\ra x^{2}\right)\\
& =  2(xz)^{2}
+ \tfrac{1}{2}\theta \lb z, z\ra x^{2} - \tfrac{1}{2}\theta \lb x, x\ra z^{2} + \tfrac{1}{4}\theta^{2}\lb x, x\ra \lb z, z\ra e + \theta \lb z, z \ra x^{2} \\
&\quad
+ 3\theta \lb x, x \ra z^{2} - 2z(z(x^{2}))
 - 2\theta \lb z, z\ra (x(xe))
+\tfrac{3}{2}\theta^{2}\lb x, x \ra \lb z, z \ra e  -\tfrac{3}{2}\theta\lb z, z\ra x^{2}\\
& = 2(xz)^{2} + \tfrac{1}{2}\theta \lb z, z \ra x^{2},
\end{aligned}
\end{align}
which yields \eqref{prelawson2}. Polarizing \eqref{prelawson2} yields \eqref{prelawson3}. Taking $w = z$ in \eqref{prelawson3} yields \eqref{prelawson3b}.
Simplifying \eqref{erh3} using \eqref{mohcube} yields
\begin{align}\label{ppl20}
\begin{aligned}
0 & = 2(x^{2})(xz) + 2(x^{3})z + 2x(x^{2}z) + 4x(x(xz)) - \theta \lb x, x^{2}\ra z  - 3\theta \lb x, x \ra xz\\
& = 4x(x(xz)) + 2(x^{2})(xz) + 2x(x^{2}z)  - \tfrac{3}{2}\theta \lb x, x \ra xz.
\end{aligned}
\end{align}
Taking $y$ in \eqref{prelawson1} to be $x^{2} + \tfrac{1}{2}\theta \lb x, x \ra e \in \alg_{e}(-\tfrac12)$ and simplifying the result using \eqref{mohcube} yields
\begin{align}\label{ppl21}
\begin{aligned}
0 & = x(x^{2}z)+ (x^{2})(xz) + 2z(x^{3}) - \tfrac{3}{4}\theta \lb x, x\ra xz - \tfrac{3}{2}\theta \lb x, x^{2}\ra z\\
& = x(x^{2}z)+ (x^{2})(xz)  + \tfrac{3}{4}\theta \lb x, x\ra xz - \tfrac{1}{2}\theta \lb x, x^{2}\ra z.
\end{aligned}
\end{align}
Multiplying \eqref{prelawson1b} by $x$ yields
\begin{align}\label{ppl22}
\begin{aligned}
0 & = x(x^{2}z) + x(x(xz))  - \tfrac{3}{4}\theta \lb x, x \ra xz.
\end{aligned}
\end{align}
Substituting \eqref{ppl21} in \eqref{ppl20} yields \eqref{prelawson4}. Substituting \eqref{ppl22} in \eqref{ppl20} yields \eqref{prelawson6}. Rewriting \eqref{ppl21} using \eqref{prelawson6} yields \eqref{prelawson5}.
\end{proof}

\begin{lemma}\label{lem:cyclicidentity}
Suppose $\chr \fie \notdivides 30$ and let $(\alg, \lb \dum, \dum \ra)$ be a radial $\infty$-Hsiang $\fie$-algebra. Let $e \in \idem(\alg)$ satisfy $n_{-1}(e) \geq 2$. For orthogonal $x, y\in\alg_{e}(-1)$ and any $u, v, w\in\alg_{e}(-\tfrac12)$ there hold
\begin{align}
\label{precyclicidentity}
&\lb xu, y(vw)\ra = - \lb yu, x(vw)\ra,&\\
\label{cyclicidentity}
&\lb xu, y(vw)\ra + \lb xv, y(wu)\ra + \lb xw, y(uv)\ra = 0.&
\end{align}
\end{lemma}

\begin{proof}
Let $x, y\in\alg_{e}(-1)$ and $u\in\alg_{e}(-\tfrac12)$. By \eqref{prelawson1},
\begin{align}\label{cprelawson1}
u(uy) = -yu^{2} + \tfrac{3}{4}\theta \lb u, u \ra y.
\end{align}
By the fusion rules, $xu \in \alg_{e}(\tfrac12)$, so $\lb xu, y \ra =0$.
Hence, by \eqref{cprelawson1},
\begin{align}\label{xyuvw1}
\begin{aligned}
\lb xu, yu^{2}\ra & =  - \lb xu, u(uy) \ra = -\lb u(ux), uy\ra = \lb xu^{2}, yu\ra.
\end{aligned}
\end{align}
By the fusion rules $vw + \tfrac{1}{2}\theta \lb v, w \ra e \in \alg_{e}(-\tfrac12)$, so, by \eqref{xyuvskew} and the orthogonality of $x$ and $y$,
\begin{align}\label{xyuvw2}
\begin{aligned}
\lb xu, y(vw)\ra & =  \lb xu, y(vw)\ra - \tfrac{1}{2}\theta \lb v, w \ra \lb xu, y\ra \\
&=  \lb xu, y(vw + \tfrac{1}{2}\theta \lb v, w \ra e)\ra = -\lb yu, x(vw + \tfrac{1}{2}\theta \lb v, w \ra e)\ra \\
& = -\lb yu, x(vw)\ra -\tfrac{1}{2}\theta \lb v, w \ra \lb yu,x\ra = -\lb yu, x(vw)\ra,
\end{aligned}
\end{align}
which shows \eqref{precyclicidentity}.
Together, \eqref{xyuvw1} and \eqref{xyuvw2} imply $\lb xu, yu^{2}\ra = 0$. Polarizing this in $u$ yields \eqref{cyclicidentity}.
\end{proof}

\subsection{\texorpdfstring{$2$}{2}-nilpotents in radial \texorpdfstring{$\infty$}{infinity}-Hsiang algebras}\label{sec:nilpotent}
In this section $\alg$ is a radial $\infty$-Hsiang $\fie$-algebra. An element $x \in \alg$ is a $2$-nilpotent if $x^{2} = 0$. The set of nonzero $2$-nilpotents in $\alg$ is denoted $\szero(\alg)$. The goal of this section is to establish the fusion rules for the eigenspace decomposition associated with multiplication by an anisotropic $2$-nilpotent.

\begin{lemma}\label{szerolemma}
Suppose $\chr \fie \!\notdivides\! 6$ and let $(\alg, \lb \dum, \dum \ra)$ be a radial $\infty$-Hsiang $\fie$-algebra. For $x\in \szero(\alg)$ and $y, z, w \in \ker L(x)$:
\begin{align}
\label{enrhszeroyz}0 & = (4L(x)^{2}  -3\theta\lb x, x \ra\Id_{\alg})L(y) + \left(4L(y)L(x) + 4L(x)L(y)- 6\theta \lb x, y\ra\right) L(x),\\
\label{enrhszero}0 & = (4L(x)^{2}  -3\theta\lb x, x \ra\Id_{\alg})L(x),\\
\label{szeroyzw} 0 & = \lb x, x \ra\lb yz, w \ra.
\end{align}
In particular, $\ker L(x) \ker L(x) \subset \ker (L(x)^{2}  -\tfrac{3}{4}\theta\lb x, x \ra\Id_{\alg})$.
\end{lemma}
\begin{proof}
Specializing \eqref{erh4b} shows that for any $u \in \alg$ there holds
\begin{align}\label{enrhprior}
\begin{aligned}
0 & = (4L(x)^{2}  -3\theta\lb x, x \ra\Id_{\alg})L(u) + \left(4L(u)L(x) + 4L(x)L(u)- 6\theta \lb x, u\ra\right) L(x)\\
& \quad + 4(L(x(xu)) + L(xu)L(x) + L(x)L(xu)) - 6\theta (xu \tensor \lb x, \dum \ra + x\tensor \lb xu, \dum \ra).
\end{aligned}
\end{align}
Specializing \eqref{enrhprior} yields \eqref{enrhszeroyz} and \eqref{enrhszero}.
Applying \eqref{enrhszeroyz} to $z$ yields $4x(x(yz)) = 3\theta \lb x, x \ra yz$ and pairing this with $w$ yields \eqref{szeroyzw}. That $\ker L(x) \ker L(x) \subset \ker (4L(x)^{2}  -3\theta\lb x, x \ra\Id_{\alg})$ follows upon applying \eqref{enrhszeroyz} to $z$.
\end{proof}

\begin{lemma}\label{szero2lemma}
Suppose $\chr \fie \!\notdivides\! 6$ and let $(\alg, \lb \dum, \dum \ra)$ be a radial $\infty$-Hsiang $\fie$-algebra. If $x \in \alg$ is an anisotropic $2$-nilpotent:
\begin{enumerate}[label=$(\arabic*)$, ref=(\arabic*)]
\item There is an orthogonal direct sum decomposition $\alg = \ker L(x) \oplus \im L(x)$;
\item $\ker L(x) = \ker L(x)^{2}$ and $\im L(x) = \im L(x)^{2}$;
\item The restriction of $\lb \dum, \dum \ra$ to either $\ker L(x)$ or $\im L(x)$ is nondegenerate.
\item $\ker L(x) \ker L(x) \subset \im L(x)$.
\end{enumerate}
\end{lemma}

\begin{proof}
By Lemma \ref{szerolemma}, $L(x)^{3} = \tfrac{3}{4}\theta \lb x, x\ra L(x)$.
If $L(x)^{2}u = 0$ then $0 = L(x)^{3}u = \tfrac{3}{4}\theta \lb x, x\ra L(x)u$ and because $\lb x, x \ra \neq 0$, this implies $L(x) u =0$. This shows $\ker L(x) = \ker L(x)^{2}$. Similarly, if $y  = xu$ then $L(x)^{2}y = L(x)^{3}u = \tfrac{3}{4}\theta \lb x, x\ra L(x)u = \tfrac{3}{4}\theta \lb x, x\ra y$, and because $\lb x, x \ra \neq 0$, this shows $y \in \im L(x)^{2}$. This shows $\im L(x) = \im L(x)^{2}$. If $y \in \ker L(x) \cap \im L(x)$ then there is $u \in \alg$ such that $y = L(x)u$ and so $0 = L(x)^{2}y = L(x)^{3}u = \tfrac{3}{4}\theta \lb x, x\ra L(x)u = \tfrac{3}{4}\theta \lb x, x\ra y$, so $y = 0$. This shows that $\ker L(x) \cap \im L(x) = \{0\}$. By invariance and nondegeneracy of the metric, $\ker L(x)$ equals the orthocomplement of $\im L(x)$, and because $\ker L(x) \cap \im L(x) = \{0\}$ this implies the restriction of $\lb \dum, \dum \ra$ to either $\ker L(x)$ or $\im L(x)$ is nondegenerate.
Because $x$ is anisotropic $\ker (L(x)^{2}  -\tfrac{3}{4}\theta\lb x, x \ra\Id_{\alg}) = \im L(x)^{2} = \im L(x)$, so, by Lemma \ref{szerolemma}, $\ker L(x) \ker L(x) \subset \ker (L(x)^{2}  -\tfrac{3}{4}\theta\lb x, x \ra\Id_{\alg}) = \im L(x)$.
\end{proof}

\begin{lemma}\label{szero2isotropiclemma}
Suppose $\chr \fie \!\notdivides\! 6$ and let $\alg$ be a radial $\infty$-Hsiang $\fie$-algebra. If $x \in \alg$ is an isotropic $2$-nilpotent, then $\ker L(x)$ is a proper subspace of $\ker L(x)^{2}$ (in particular, $\ker L(x)$ is a proper subspace of $\alg$) and $\ker L(x)\ker L(x) \subset \ker L(x)^{2}$.
\end{lemma}

\begin{proof}
By Lemma \ref{szerolemma}, $L(x)^{3} = 0$. Were $\ker L(x) = \ker L(x)^{2}$, then $L(x)$ would be identically zero, but by Lemma \ref{Linjectivelemma} this is impossible. The rest of the claim follows from Lemma \ref{szerolemma}.
\end{proof}

\begin{lemma}\label{lem:nilpotents}
Suppose $\chr \fie \!\notdivides\! 6$ and let $\alg$ be a radial $\infty$-Hsiang $\fie$-algebra having Hsiang constant $\theta \in \fiet$. Suppose $x \in \alg$ is an anisotropic $2$-nilpotent and suppose that there is $\al \in \fiet$ such that $\al^{2} = \tfrac{3}{4}\theta\lb x, x \ra$. Then:
\begin{enumerate}[label=$(\arabic*)$, ref=(\arabic*)]
\item There holds
\begin{align}\label{2nilpotentminimalpolynomial}
0 = (L(x) - \al \id_{\alg})(L(x) + \al\id_{\alg})L(x).
\end{align}
\item There is an orthogonal direct sum decomposition $\alg = \alg_{x}(0) \oplus \alg_{x}(\al) \oplus \alg_{x}(-\al)$.
\item $\ker L(x) = \alg_{x}(0) = (L(x)^{2} - \al^{2}\id_{\alg})\alg$ and $\alg_{x}(\pm \al)= (L(x)\pm \al\id_{\alg})L(x)\alg$.
\end{enumerate}
\end{lemma}

\begin{proof}
By Lemma \ref{szerolemma}, there holds
\begin{align}\label{eq:u33}
0 = (L(x)^{2} - \tfrac{3}{4}\theta \lb x, x \ra\id_{\alg})L(x) = (L(x)^{2} - \al^{2}\id_{\alg})L(x) = (L(x) - \al \id_{\alg})(L(x) + \al\id_{\alg})L(x),
\end{align}
which shows \eqref{2nilpotentminimalpolynomial}. The remaining claims all follow from \eqref{2nilpotentminimalpolynomial} and general theory, but the details are given for convenience.
There holds
\begin{align}\label{2nmpa}
\begin{aligned}
y
&= \tfrac{1}{2}\al^{-2}(L(x) - \al \id_{\alg})L(x)y +  \tfrac{1}{2}\al^{-2}(L(x) + \al \id_{\alg})L(x)y -\al^{-2} (L(x)^{2} - \al^{2}\id_{\alg})y.
\end{aligned}
\end{align}
and by \eqref{2nilpotentminimalpolynomial} this shows that $\alg = (L(x) - \al \id_{\alg})L(x)\alg + (L(x) + \al \id_{\alg})L(x)\alg + (L(x)^{2} - \al^{2}\id_{\alg})\alg$.
By \eqref{2nilpotentminimalpolynomial} and the invariance of the metric, the subspaces $(L(x) + \al \id_{\alg}) L(x)\alg$, $(L(x) - \al \id_{\alg})L(x)\alg$ and $(L(x)^{2} - \al^{2}\id_{\alg})\alg$ are pairwise orthogonal, so \eqref{2nmpa} shows there is an orthogonal decomposition
\begin{align}\label{eq:u34}
\alg = (L(x) - \al \id_{\alg})L(x)\alg \oplus (L(x) + \al \id_{\alg})L(x)\alg \oplus (L(x)^{2} - \al^{2}\id_{\alg})\alg.
\end{align}
It follows from \eqref{2nilpotentminimalpolynomial} that for $\be \in \{\al, -\al\}$, $L(x)$ preserves $(L(x) -\be  \id_{\alg})L(x)\alg$ and acts on it by multiplication by $-\be$, so that $\alg_{x}(\be) = (L(x) +\be  \id_{\alg})L(x)\alg$ for $\be \in \{\al, -\al\}$.
\end{proof}

\begin{lemma}
Suppose $\chr \fie \notdivides 30$ and let $\alg$ be a radial $\infty$-Hsiang $\fie$-algebra having Hsiang constant $\theta \in \fiet$. Suppose $x \in \alg$ is an anisotropic $2$-nilpotent and suppose that there is $\al \in \fiet$ such that $\al^{2} = \tfrac{3}{4}\theta\lb x, x \ra$. Then there hold the fusion rules of Table~\ref{nilpotentfusiontable} and the identities:
\begin{align}
\label{2nmalal}
&\begin{aligned}
&yz  = \al \lb x, x \ra^{-1}\lb y, z \ra x,& & y, z \in \alg_{x}(\al),
\end{aligned}\\
\label{2nmmalmal}
&\begin{aligned}
&yz  = -\al \lb x, x \ra^{-1}\lb y, z \ra x,& & y, z \in \alg_{x}(-\al),
\end{aligned}\\
\label{2nmzz}
&\begin{aligned}
&yz  = \al^{-2}L(x)^{2}(yz),& & y, z \in \ker L(x).
\end{aligned}
\end{align}
\end{lemma}
\begin{proof}
Specializing \eqref{erh4} for $\be, \ga \in \{0, \al, -\al\}$ and $y \in \alg_{x}(\be)$ and $z \in \alg_{x}(\ga)$ yields \eqref{2nmpida}.
\begin{align}\label{2nmpida}
\begin{aligned}
0 & = (L(x)^{2} + (\be + \ga)L(x) + (\be^{2} + \ga^{2} + \be \ga - \al^{2})\id_{\alg})yz - \tfrac{3}{2}\theta\left(\ga \lb y, z \ra x + \ga\lb x, y\ra z + \be \lb x, z \ra y\right).
\end{aligned}
\end{align}
Taking $\be = \al$ and $\ga  = -\al$ in \eqref{2nmpida} shows that for $y \in \alg_{x}(\al)$ and $z \in \alg_{x}(-\al)$ there holds
\begin{align}\label{2nmpidalmal}
\begin{aligned}
0 & = L(x)^{2}(yz).
\end{aligned}
\end{align}
By \eqref{2nilpotentminimalpolynomial} and \eqref{2nmpidalmal}, $0 = L(x)^{3}(yz) = \al^{2}L(x)(yz)$, so $yz \in \ker L(x)$. As $\lb x, yz\ra = \lb xy, z\ra = \al \lb y, z\ra = 0$, $yz \in \ker L(x) \cap \fie\{x\}^{\perp}$. This shows $\alg_{x}(\al)\alg_{x}(-\al) \subset \ker L(x) \cap \fie\{x\}^{\perp}$ and \eqref{2nmalal}.
Let $\ep = \pm 1$.
Taking $\be = \ga = \ep \al$ in \eqref{2nmpida} shows that for $y, z \in \alg_{x}(\ep\al)$ there holds
\begin{align}\label{2nmpidalal}
\begin{aligned}
0 & = (L(x)^{2} + 2\ep \al L(x) + 2 \al^{2}\id_{\alg})yz - \tfrac{3}{2}\ep\theta \al \lb y, z \ra x .
\end{aligned}
\end{align}
Composing \eqref{2nmpidalal} with $L(x)$ yields
\begin{align}\label{eq:u35}
0 = L(x)^{3}(yz) + 2\ep \al L(x)^{2}(yz) + \al^{2}L(x) yz)  = \al (3\al \id_{\alg} + 2\ep L(x))L(x)(yz).
\end{align}
Because $3\al \id_{\alg} + 2\ep L(x)$ is invertible (its eigenvalues are $3\al$, $5\al$, $\al$, nonzero as $\chr\fie \notdivides 30$) this implies $L(x)(yz) = 0$, so $yz \in \ker L(x)$. In \eqref{2nmpidalal} this yields $4\al yz = 3\ep \theta \lb y, z \ra x$, so that $\alg_{x}(\ep\al) \alg_{x}(\ep\al) \subset \fie\{x\}$ and there hold \eqref{2nmalal} and \eqref{2nmmalmal}.
Taking $\be = \ga = 0$ in \eqref{2nmpida} shows that for $y, z \in \ker L(x)$, $\al^{2}yz = L(x)^{2}(yz)$, which implies $yz \in \alg_{x}(\al) \oplus \alg_{x}(-\al)$ and shows \eqref{2nmzz}.
Let $\ep = \pm 1$. Taking $\be = 0 $ and $\ga = \ep \al$ in \eqref{2nmpida} shows that for $y \in \ker L(x)$ and $z \in \alg_{x}(\ep\al)$ there holds
\begin{align}\label{2nmpidzepal}
\begin{aligned}
0 & = (L(x) + \ep \al \id_{\alg})L(x)yz - \tfrac{3}{2}\ep\theta \al \lb x, y \ra z.
\end{aligned}
\end{align}
In particular if $y \in \ker L(x)\cap \fie\{x\}^{\perp}$ then \eqref{2nmpidzepal} shows $L(x)(yz) \in \alg_{x}(-\ep\al)$. Consequently, because $\lb yz, x\ra = \lb xy, z\ra = 0$, $yz \in \alg_{x}(-\ep\al) \oplus (\ker L(x) \cap \fie\{x\}^{\perp})$.
\end{proof}

\begin{table}
\renewcommand*{\arraystretch}{2}
\begin{tabular}{c||c|c|c}
& $\alg_{x}^{\prime}(0)$ & $\alg_{x}(\al)$ & $\alg_{x}(-\al)$\\
\hline\hline
$\alg_{x}^{\prime}(0)$  &  $\alg_{x}(\al)\oplus \alg_{x}(-\al)$ & $\alg_{x}^{\prime}(0)\oplus \alg_{x}(-\al)$ & $\alg_{x}^{\prime}(0)\oplus \alg_{x}(\al)$ \\
\hline
$\alg_{x}(\al)$  & $\alg_{x}^{\prime}(0)\oplus \alg_{x}(-\al)$ & $\fie\{x\}$ & $\alg_{x}^{\prime}(0)$  \\
\hline
$\alg_{x}(-\al)$ &$\alg_{x}^{\prime}(0)\oplus \alg_{x}(\al)$ &$\alg_{x}^{\prime}(0)$& $\fie\{x\}$\\
\end{tabular}
\caption{Fusion laws for anisotropic $2$-nilpotents in radial $\infty$-Hsiang algebras; $\alg_{x}^{\prime}(0)= \ker L(x) \cap \fie\{x\}^{\perp}$}\label{nilpotentfusiontable}
\end{table}

\section{Idempotents of Peirce complexity at most two}\label{sec:extension}
This section describes the radial $\infty$-Hsiang algebras containing an idempotent of Peirce complexity at most two. Such an idempotent satisfies $n_{1/2}(e) = 0$, and the algebra is a $\la$-spectral extension with $\la = -1$ or $\la = -\tfrac12$ (Theorem \ref{peircecomplexity2theorem}). The two-dimensional algebras are classified along the way, and the last subsection shows that $n_{1/2}(e) = 0$ occurs only for idempotents of Peirce complexity at most two (Theorem \ref{n12ptheorem}).

\subsection{\texorpdfstring{$\lambda$}{lambda}-spectral extensions}\label{sec:extension1}
Lemma \ref{radialpeircecomplexityonelemma} shows that a radial $\infty$-Hsiang algebra containing an idempotent having Peirce complexity $1$ is $1$-dimensional and isomorphic with the base field $\fie$ metrized by $\theta x^{2}$ for $\theta \in \fiet$. This is a complicated way of saying that a unital radial $\infty$-Hsiang $\fie$-algebra is the base field $\fie$ endowed with a metric.

This section describes the next simplest situation - radial $\infty$-Hsiang algebras containing an anisotropic idempotent having Peirce complexity $2$. In order to state the results it is convenient to introduce some terminology.

\begin{definition}\label{spectralextensiondefinition}
Let $(\balg, h)$ be an $n$-dimensional metrized commutative $\fie$-algebra and let $\la \in \fiet$. The \emph{$\lambda$-spectral extension} of the metrized commutative $\fie$-algebra $(\balg, h)$ is the metrized commutative $\fie$-algebra $(\lalg(\balg, h, \la), \lb \dum, \dum \ra)$ with underlying vector space $\lalg = \fie \oplus \balg$ equipped the multiplication and metric defined by
\begin{align}\label{idempotentadjoined}
&(r, x)(s, y) = (rs - h(x, y), xy + \la(ry +sx)),& & \lb (r, x), (s, y)\ra = rs -\la^{-1} h(x, y),
\end{align}
for $(r, x), (s, y) \in \lalg$.
\end{definition}

For Definition \ref{spectralextensiondefinition} to be well made it is necessary to justify that the metric defined in \eqref{idempotentadjoined} is indeed invariant with respect to the product defined in \eqref{idempotentadjoined}. This is shown in claim \ref{pconea} of Lemma \ref{pconelemma}.

Lemma \ref{pconelemma} establishes that a metrized commutative algebra containing an anisotropic idempotent $e$ such that $L(e)$ acts on $\fie\{e\}^{\perp}$ as a nonzero multiple of the identity is a $\la$-spectral extension. Subsequently, in Lemma \ref{hsiangspectralextensionlemma}, this is applied to radial $\infty$-Hsiang algebras containing a nonzero idempotent. For the statement of Lemma \ref{pconelemma} it is convenient to have the following terminology.
\begin{definition}\label{def:retract}
The \emph{retraction} of a metrized commutative algebra $(\alg, \lb \dum, \dum \ra)$ along an anisotropic idempotent $e$ is the subspace $\balg = \fie\{e\}^{\perp}$ endowed with the commutative multiplication $x\star y = \pi(xy)$, where $\pi \in \eno(\alg)$ is the orthogonal projection onto $\balg$, and the invariant metric equal to the restriction to $\balg$ of $g = \lb e, e \ra^{-1}\lb\dum, \dum \ra$.
\end{definition}
\begin{example}
It is apparent from \eqref{idempotentadjoined} that the retraction of $\lalg(\balg, h, \la)$ along the distinguished idempotent $e = (1, 0)$ is $(\balg, -\la^{-1}h)$. Equivalently, if $(\balg, g)$ is the retraction, then $h = -\la g$. In particular, the retraction is $(\balg, h)$ when $\la = -1$.
\end{example}

\begin{lemma}\label{pconelemma}
In the above notation, the following holds.
\begin{enumerate}[label=$(\arabic*)$, ref=(\arabic*)]
\item\label{pconea} For $\la \in \fiet$ the $\lambda$-spectral extension $(\lalg(\balg, h, \la), \lb \dum, \dum \ra)$ of the metrized commutative $\fie$-algebra $(\balg, h)$ is a metrized commutative algebra in which $e = (1, 0)$ is an idempotent having Peirce complexity less than or equal to $2$ and for which the orthocomplement $\fie\{e\}^{\perp} = \{0\} \oplus \balg$ is contained in the $\la$-eigenspace $\lalg_{e}(\la)$ (with equality if $\la \neq 1$).
\item\label{pconeb} If a metrized commutative $\fie$-algebra $(\alg, \lb \dum, \dum \ra)$ contains an anisotropic idempotent $e$ such that $L(e)$ acts on $\fie\{e\}^{\perp}$ as $\la\Id$ for some $\la \in \fiet$, then $(\alg, \lb e, e \ra^{-1}\lb \dum, \dum \ra)$ is isomorphic as a metrized commutative algebra to the $\lambda$-spectral extension $(\lalg(\balg, -\la g, \la), \lb \dum, \dum \ra)$, where $(\balg, g)$ is the retraction of $(\alg, \lb\dum, \dum \ra)$ along $e$.
\end{enumerate}
\end{lemma}

\begin{proof}
To show \ref{pconea}, the only thing that needs to be checked is the invariance of $\lb \dum, \dum \ra$ which is true because
\begin{align}\label{eq:u36}
\lb (r, x)(s, y), (t, z)\ra = rst - th(x, y) - rh(y, z) - sh(x, z)  - \la^{-1}h(xy, z)
\end{align}
is completely symmetric (because $h$ is supposed invariant).

Now suppose $(\alg, \lb \dum, \dum \ra)$ is as in \ref{pconeb}, let $\balg = \fie\{e\}^{\perp}$ be the orthocomplement of the span of $e$, which is transverse to $e$ because $e$ is anisotropic, and let $(\balg, g)$ be the retraction along $e$. There are a symmetric bilinear form $h \in S^{2}\balg^{\ast}$ and a commutative multiplication $\star$ on $\balg$ such that for $x, y \in \balg$ there holds $xy = -h(x, y)e + x\star y$. By the invariance of $\lb \dum, \dum \ra$, for $x, y, z \in \balg$ there holds $0=\lb xy, z\ra - \lb x, yz\ra = \lb x\star y, z \ra - \lb x, y \star z\ra$, so $g$ is invariant with respect to $\star$, and
\begin{align}\label{pconeinv}
0 = \lb ex, y\ra - \lb e, xy\ra = \la \lb x, y\ra + \lb e, e \ra h(x, y),
\end{align}
so that $h = -\la g$. From
\begin{align}\label{pconeprod}
(re + x)(se + y) = (rs - h(x, y))e +  x\star y + \la(ry + sx),
\end{align}
and $\lb e, e\ra^{-1}\lb re + x, se + y\ra = rs + g(x, y) = rs - \la^{-1}h(x, y)$, it is evident that $(\alg, \lb e, e \ra^{-1}\lb \dum, \dum \ra)$ is isomorphic with $(\lalg(\balg, h, \la), \lb \dum, \dum \ra)$.
\end{proof}

\begin{remark}\label{rem:lambda}
The following three special cases of \eqref{idempotentadjoined} are of particular interest:
\begin{enumerate}[label=$\mathrm{(\roman*)}$,itemsep=0.5ex]
\item\label{remlam1} When $\la = 1$ and $(\balg, h)$ is a metrized trivial algebra, then $(\lalg(\balg, h, 1), \lb \dum, \dum \ra)$ is the degree $2$ unital Jordan algebra usually called the \emph{spin factor associated with} $-h$.
\item\label{remlam2}
When $\la = -1$ and $(\balg, h)$ is a metrized trivial algebra, Lemma \ref{nohalveslemma} shows that $(\lalg(\balg, h, -1), \lb \dum, \dum \ra)$ is a \emph{radial pseudocomposition algebra} for which $e = (1, 0)$ satisfies $n_{\shortminus1/2}(e) = 0 = n_{1/2}(e)$, $n_{\shortminus1}(e) = \dim \balg$, and $\alg_{e}(-1) = \balg$.
\item\label{remlam3}
When $\la = -1/2$ and $(\balg, h)$ is a radial pseudocomposition algebra, Lemma \ref{pcacmlemma}, shows that $(\lalg(\balg, h, -1/2), \lb \dum, \dum \ra)$ is an \emph{admissible cubic metrized algebra}.
\end{enumerate}
\end{remark}

\begin{lemma}\label{hsiangspectralextensionlemma}
Let $(\lalg(\balg, h, \la), \lb \dum, \dum \ra)$ be the $\lambda$-spectral extension of the metrized commutative $\fie$-algebra $(\balg, h)$ with $\dim\balg\geq1$. If $\chr \fie \notdivides 30$, then $(\lalg(\balg, h, \la), \lb\dum, \dum \ra)$ is radial $\infty$-Hsiang if and only if either:
\begin{enumerate}[label=$(\arabic*)$, ref=(\arabic*)]
\item $(\balg, h)$ is a radial pseudocomposition algebra with constant $1$, and $\la = -1/2$.
\item $(\balg, h)$ is a trivial algebra and $\la = -1$.
\end{enumerate}
In either case, the Hsiang constant $\theta$ of $(\lalg(\balg, h, \la), \lb\dum, \dum \ra)$ necessarily equals $1$.
\end{lemma}

\begin{proof}
Straightforward computations show:
\begin{align}
\label{pcrx2}&(r, x)^{2}  = (r^{2} - h(x, x), x^{2} + 2\la r x),\\
\label{pcrx3}&(r, x)^{3}  = (r^{3} - (1 + 2\la)rh(x, x) - h(x, x^{2}), x^{3} + 3\la r x^{2} + \la((1+ 2\la)r^{2} - h(x, x))x),\\
\label{pcrx4}&\begin{aligned}
(r, x)^{4}  & = \left(r^{4} - (1+\la)(1 + 2\la)r^{2}h(x, x) - (1 + 3\la) r h(x, x^{2}) + \la h(x, x)^{2} - h(x^{2}, x^{2}),\right.\\
&\quad \left.x^{4} + 4\la r x^{3} + \la\left((1+5\la)r^{2} -  h(x, x)\right)x^{2}  \right.\\
&\quad \left. + \la\left((1 + \la + 2\la^{2})r^{3}  - (1+ 3\la)rh(x, x) - h(x, x^{2})\right)x\right),
\end{aligned}\\
\label{pcrx22}&\begin{aligned}
((r, x)^{2})^{2} & = \left(r^{4} - 2(1 + 2\la^{2})r^{2}h(x, x) - 4\la r h(x, x^{2}) + h(x, x)^{2} - h(x^{2}, x^{2}),\right.\\
&\quad \left. (x^{2})^{2} + 4\la r x^{3} + 2\la((1+2\la)r^{2} - h(x, x))x^{2} + 4\la^{2}r(r^{2} - h(x, x))x\right).
\end{aligned}
\end{align}
Now suppose $\chr \fie \notdivides 30$. Then differentiation in $r$ can be applied to show that equality of polynomials in $r$ of degree at most $5$ follows from equality of the coefficients of like powers of $r$.
From this observation and \eqref{pcrx2}-\eqref{pcrx4} it follows that if $(\lalg(\balg, h, \la), \lb\dum, \dum \ra)$ is $\infty$-Hsiang, the constant must be $1$.
Straightforward although tedious computations using \eqref{pcrx2} and \eqref{pcrx4} yield
\begin{align}\label{pchsiang1}
\begin{aligned}
\la \lb& (r, x)^{4}, (r, x)\ra - \la \lb (r, x)^{2}, (r, x)\ra \lb (r, x), (r, x)\ra \\
&= (1-2\la)(1+2\la)(1 + \la)r^{3}h(x, x) + (1-4\la)(1 + 2\la)r^{2}h( x, x^{2}) \\
&\quad + (1 + \la)(4\la - 3)rh(x, x)^{2} - 5\la rh(x^{2}, x^{2}) - h(x^{3}, x^{2}) + (2\la - \la^{-1})h(x, x)h(x, x^{2}).
\end{aligned}
\end{align}
By the nondegeneracy of $h$, the vanishing of the coefficient of $r^{3}$ implies $(1-2\la)(1+2\la)(1+\la) = 0$, so $\la \in \{-1,-\tfrac12, \tfrac12\}$. If the multiplication on $\balg$ is nontrivial, then by the nondegeneracy of $h$, the vanishing of the coefficient of $r^{2}$ implies $\la \in \{\tfrac14, -\tfrac12\}$. It follows that if the multiplication of $\balg$ is nontrivial, then $\la =-1/2$. In this case \eqref{pchsiang1} becomes
\begin{align}\label{pchsianghalf}
\begin{aligned}
 \lb& (r, x)^{4}, (r, x)\ra -  \lb (r, x)^{2}, (r, x)\ra \lb (r, x), (r, x)\ra \\
 &= 5r\left(h(x, x)^{2} - h(x^{2}, x^{2})\right) + 2h(x^{3}, x^{2}) - 2h(x, x)h(x, x^{2}).
\end{aligned}
\end{align}
If $\balg$ is radial pseudocomposition with constant $1$ then \eqref{pchsianghalf} vanishes. If \eqref{pchsianghalf} vanishes, then, because $\chr \fie \neq 5$, there holds $h(x, x)^{2} = h(x^{2}, x^{2})$. Linearizing $h(x, x)^{2} = h(x^{2}, x^{2})$ shows that $4h(x, x)h(x, y) = 4h(x^{2}, xy) = 4h(x^{3}, y)$ for all $x, y \in \balg$, which by the nondegeneracy of $h$ shows that $(\balg, h)$ is radial pseudocomposition with constant $1$, provided $\chr \fie \neq 2$.

Now consider the case in which the multiplication on $\balg$ is trivial. If $z=(r,x)$ then \eqref{pchsiang1} becomes
\begin{align}\label{pchsiangtrivial}
\begin{aligned}
\la \lb& z^{4}, z\ra - \la \lb z^{2}, z\ra \lb z, z\ra
= (1+\la)\bigl((1-2\la)(1+2\la)r^{2}  + (4\la - 3)h(x, x)\bigr)rh(x, x).
\end{aligned}
\end{align}
This vanishes identically if and only if $\la = -1$.
\end{proof}

\subsection{\texorpdfstring{$(-1)$}{(-1)} and \texorpdfstring{$(-\tfrac12)$}{(-1/2)}-spectral extensions}
Lemmas \ref{nohalveslemma} and \ref{pcacmlemma} give more detailed information about the algebras appearing in Lemma \ref{hsiangspectralextensionlemma}.

\begin{lemma}\label{nohalveslemma}
Let $(\alg,\lb\dum,\dum\ra)$ be the $(-1)$-spectral
extension $\lalg(\balg,h,-1)$ of the $n$-dimensional
metrized vector space $(\balg,h)$ viewed as a metrized
commutative algebra with trivial multiplication.
Then:
\begin{enumerate}[label=$(\arabic*)$, ref=(\arabic*)]
\item\label{nohalves1} $(\alg, \lb \dum, \dum \ra)$ is a radial $\infty$-Hsiang algebra with Hsiang constant $1$.
\item\label{nohalves2} $(\alg, \lb \dum, \dum \ra)$ is a radial pseudocomposition algebra with constant $1$.
\item\label{nohalves3} $(\alg, \lb \dum, \dum \ra)$ is an exact radial Hsiang algebra if and only if $n = 1$ or $\chr \fie \divides n-1$.
\item\label{nohalves4} The idempotent $e = (1, 0)$ satisfies $n_{\shortminus1/2}(e) = 0 = n_{1/2}(e)$, $n_{\shortminus1}(e) = n$, and $\alg_{e}(-1) = \balg$.
\item\label{nohalves5} Any nonzero idempotent in $\alg$ distinct from $e = (1, 0)$ has the form $f = (-1/2, x)$ where $4\lb x, x \ra = 3$ and satisfies $n_{1/2}(f) = n-1$, $n_{\shortminus1/2}(f) = 0$, and $n_{\shortminus1}(f) = 1$, with $\alg_{f}(-1) = \fie\{(\tfrac32, x)\}$ and $\alg_{f}(1/2) = \{(0, y) \in \alg: h(x, y) = 0\}$.
\item\label{pc2nil} A nonzero $2$-nilpotent in $\alg$ is isotropic, is contained in $\alg_{e}(-1)$, and has the form $(0, x)$ with $x \in \balg$ isotropic, $h(x, x) = 0$.
\end{enumerate}
\end{lemma}

\begin{proof}
Claim \ref{nohalves1}, that $(\alg, \lb \dum, \dum \ra)$ is radial $\infty$-Hsiang algebra with Hsiang constant $1$, follows from Lemma \ref{hsiangspectralextensionlemma}.
Taking $\la = -1$ in \eqref{pcrx3} yields
\begin{align}\label{nohalvescubed}
(r, x)^{3} = (r^{3} + rh(x, x), (r^{2} + h(x, x))x) = \lb (r, x), (r, x)\ra (r, x),
\end{align}
which shows Claim \ref{nohalves2}, that $(\alg, \lb \dum, \dum \ra)$ is a radial pseudocomposition algebra with constant $1$.
The left multiplication operator has the block form
\begin{align}\label{Lrx}
L(r, x) = \begin{pmatrix} r & - h(x, \dum) \\ -x & -r\id_{\balg}\end{pmatrix}
\end{align}
with respect to the decomposition $\alg = \fie \oplus \balg$, so $\tr L(r, x) = (1-n)r$. Consequently, $\alg$ is exact if and only if $n = 1$ or $\chr \fie \divides n-1$. By construction the idempotent $e = (1, 0)$ acts on $\fie\{e\}^{\perp} = \{0\}\oplus\balg$ as multiplication by $-1$, which shows the claim about the Peirce numbers.

The element $(r, x)$ is idempotent if and only if $r^{2} - r =  h(x, x)$ and $-2rx = x$. If $x = 0$, then $r \in \{0, 1\}$ which yields the idempotent $(1, 0)$ already considered. Otherwise, $r = -\tfrac12$ and $h(x, x) = \tfrac34$. If $h(x, y)= 0$ then $(-\tfrac12, x)(0, y) = (0, \tfrac12y)$, while $(-\tfrac12, x)(\tfrac32, x) = (-\tfrac32, -x)$, which shows that $n_{1/2}(f) = n-1$, $n_{\shortminus1/2}(f) = 0$, and $n_{\shortminus1}(f) = 1$ for $f = (-\tfrac12, x)$. That $\alg_{f}(-1) = \fie\{(\tfrac32, x)\}$ and $\alg_{f}(\tfrac12) = \{(0, y) \in \alg: h(x, y) = 0\}$ follow.
The element $(r, x) \in \alg$ is $2$-nilpotent if and only if $2rx =0$ and $r^{2} = h(x, x)$. The only nontrivial solutions are when $r = 0$ and $x \in \balg$ is isotropic, $h(x, x) = 0$. In this case $(0, x) \in \alg$ is isotropic and is contained in $\alg_{e}(-1)$.
\end{proof}

\begin{remark}
Claim \ref{pc2nil} of Lemma \ref{nohalveslemma} shows
that a radial pseudocomposition algebra can contain
nonzero $2$-nilpotents. In the spectral extension
considered there, every such element is isotropic and
belongs to $\alg_e(-1)$. 
More generally, Theorem
\ref{noanisotropicsquarezerotheorem} characterizes
radial pseudocomposition algebras among radial
$\infty$-Hsiang algebras containing a nonzero idempotent
as those for which no scalar extension contains an
\emph{anisotropic} $2$-nilpotent.
\end{remark}

\begin{example}[\textbf{Extended spin factor}]
\label{projectivespinfactorexample}
This example shows that a particular unitalization of the algebra of Lemma \ref{nohalveslemma} is isomorphic with the direct sum of the base field and a spin factor Jordan algebra. This is illustrative of the result proved later, Lemma \ref{pseudopjlemma}, that shows that an appropriate unitalization of a radial pseudocomposition algebra is Jordan.
Suppose $\chr \fie \!\notdivides\! 6$. Let $(\alg, \lb \dum, \dum \ra) = \lalg(\balg, h, -1), \lb \dum, \dum \ra)$ be the $(-1)$-spectral extension of the $n$-dimensional metrized vector space $(\balg, h)$ viewed as a metrized commutative algebra with trivial multiplication. For $c = 2\lb \dum, \dum \ra$, the $c$-unitalization of $\alg$ is $\halg = \alg \oplus \fie$ with the product

\begin{align}\label{eq:u37}
\begin{aligned}
(r_{1}, x_{1}, s_{1})(r_{2}, x_{2}, s_{2}) = \bigl(&r_{1}r_{2} + r_{1}s_{2} + r_{2}s_{1} - \theta \lb x_{1}, x_{2}\ra, (s_{2} - r_{2})x_{1} + (s_{1} - r_{1})x_{2},\\
& 2r_{1}r_{2} + s_{1}s_{2} + 2\theta \lb x_{1}, x_{2}\ra\bigr)
\end{aligned}
\end{align}
and invariant metric
\begin{align}\label{eq:u38}
\lb (r_{1}, x_{1}, s_{1}), (r_{2}, x_{2}, s_{2})\ra = 2r_{1}r_{2} + s_{1}s_{2} + 2\theta \lb x_{1}, x_{2}\ra.
\vphantom{\int_2^2}
\end{align}
Equip $\jalg = \fie \oplus \balg$ with the product $(q_{1}, x_{1})(q_{2}, x_{2}) = (q_{1}q_{2} + 3\theta \lb x_{1}, x_{2}\ra, q_{2}x_{1} + q_{1}x_{2})$ and the invariant metric $\lb (q_{1}, x_{1}), (q_{2}, x_{2})\ra = q_{1}q_{2} + 3\theta \lb x_{1}, x_{2}\ra$. This is a degree $2$ Jordan algebra known as a \emph{spin factor}. Endow $\fie \oplus \jalg$ with the direct sum product $(p_{1}, q_{1}, x_{1})(p_{2}, q_{2}, x_{2}) = (p_{1}p_{2},q_{1}q_{2} + 3\theta \lb x_{1}, x_{2}\ra, q_{2}x_{1} + q_{1}x_{2})$ and the invariant metric $\lb(p_{1}, q_{1}, x_{1}), (p_{2}, q_{2}, x_{2})\ra =  \tfrac{1}{3}p_{1}p_{2} + \tfrac{2}{3}q_{1}q_{2} + 2\theta \lb x_{1}, x_{2}\ra$.
It is straightforward to check that the linear isomorphism defined by

\begin{align}\label{eq:u39}
\phi(r, x, s) = (2r + s, s-r, x):
 \halg \to \fie\oplus \jalg
\end{align}
is an isomorphism of metrized commutative algebras.

The algebra $\alg$ can be recovered from $\fie \oplus \jalg$ by retraction along the unit. Precisely, this means that $\alg$ is identified with the subspace of $\fie \oplus \jalg$ orthogonal to its unit equipped with the product obtained by projecting the product in $\fie \oplus \jalg$ orthogonally onto this subspace. Here it matters that orthogonality is with respect to the given metric on $\fie \oplus \jalg$. In this regard note that this metric is not uniquely determined by being invariant, for it can be rescaled on each of the factors of the direct sum $\fie \oplus \jalg$ to yield another invariant metric.
\end{example}

\begin{lemma}\label{pcacmlemma}
Suppose $\chr \fie \!\notdivides\! 6$. Let $(\alg, \lb \dum, \dum \ra) = \lalg(\balg, h, -1/2), \lb \dum, \dum \ra)$ be the $(-\tfrac12)$-spectral extension of the radial pseudocomposition algebra $(\balg, h)$ having constant $1$.
Then:
\begin{enumerate}[label=$(\arabic*)$, ref=(\arabic*)]
\item\label{pcacm1} $(\alg, \lb \dum, \dum \ra)$ is a radial $\infty$-Hsiang algebra with constant $1$.
\item\label{pcacm2} $(\alg, \lb \dum, \dum \ra)$ is an admissible cubic metrized algebra with constant $1$.
\item\label{pcacm3} The possible nonzero idempotents in $\alg$ are:
\begin{enumerate}[label=$(\mathrm{\roman*)}$]
\item $e = (1, 0)$, with Peirce eigenspace $\alg_{e}(-\tfrac12) = \{0\}\oplus \balg$.
\item $f = (-\tfrac{1}{3}, \tfrac{2}{3}x)$, where $x \in \idem(\balg)$, with Peirce numbers $n_{1/2}(f) = n_{1/2}(x)$, $n_{\shortminus1/2}(f) = n_{\shortminus1}(x) + 1$, and $n_{\shortminus1}(f) = 0$.
\end{enumerate}
\end{enumerate}
\end{lemma}

\begin{proof}
Claim \ref{pcacm1}, that $(\alg, \lb \dum, \dum \ra)$ is radial $\infty$-Hsiang algebra with Hsiang constant $1$, follows from Lemma \ref{hsiangspectralextensionlemma}.
Taking $\la = -1/2$ in \eqref{pcrx2} and \eqref{pcrx3} yields
\begin{align}\label{pclift2}
\begin{aligned}
&(r, x)^{2}  = (r^{2} -  h(x, x), x^{2} - rx),&&
(r, x)^{3} = (r^{3} -  h(x, x^{2}), \tfrac{3}{2}(h(x, x) x - rx^{2})),
\end{aligned}
\end{align}
By the invariance of $h$,
\begin{align}\label{pclift1}
h(x^{2}, x^{2}) = h(x^{3}, x) = h(x, x)^{2}.
\end{align}
By \eqref{pclift2} and \eqref{pclift1},
\begin{align}\label{eq:u40}
\begin{aligned}
&\lb (r, x), (r, x)^{2}\ra  = r^{3} - 3r h(x, x) + 2 h(x, x^{2}),&&
((r,x)^{2})^{2}   = \lb (r, x), (r, x)^{2}\ra(r, x),
\end{aligned}
\end{align}
so that $(\alg, \lb \dum, \dum \ra)$ is an admissible cubic metrized algebra with constant $1$.
If $(r, y)$ is a nonzero idempotent in $\alg$, then \eqref{pclift2} yields $r^{2} - r = h(y, y)$ and $y^{2} = (r + 1)y$. If $r = -1$, then $y^{2} = 0$, so $h(y, y)y = y^{3} = 0$, while $h(y, y) = r^{2} - r = 2$; hence $y = 0$, which contradicts $r^{2} - r = h(y, y)$. Consequently $r \neq -1$. Either $y = 0$ and $r = 1$, or $x = \tfrac{1}{r+1}y$ is an idempotent of $\balg$, in which case $h(x, x) = 1$ (because $x = x^{3} = h(x, x)x$), so that $r^{2} - r = (r+1)^{2}$, that is, $r = -\tfrac13$ and $y = \tfrac23 x$. This shows that the nonzero idempotents in $\alg$ have the forms stated in Claim \ref{pcacm3}.

Because $e(r, x) = (r, -\tfrac{1}{2}x)$, there holds $\alg_{e}(-\tfrac12) = \{0\}\oplus \balg$.
Let $f = (-\tfrac13, \tfrac23x)$ where $x \in \idem(\balg)$. If $y \in \balg_{x}(\al)$ with $\al \neq 1$, then $h(x, y) = 0$, and $f(0, y) = \tfrac{4\al + 1}{6}(0, y)$.
In particular, if $y \in \balg_{x}(1/2)$, then $f(0, y) = \tfrac{1}{2}(0, y)$ and if $z \in \balg_{x}(-1)$ then $f(4s, sx + z) = -\tfrac{1}{2}(4s, sx + z)$ for any $s \in \fie$. There follow $n_{1/2}(f) = n_{1/2}(x)$, $n_{\shortminus1/2}(f) = n_{\shortminus1}(x) + 1$, and $n_{\shortminus1}(f) = 0$.
\end{proof}

\begin{theorem}\label{peircecomplexity2theorem}
Suppose $\chr \fie \notdivides 30$. A radial $\infty$-Hsiang $\fie$-algebra $(\alg, \lb \dum, \dum \ra)$ contains an idempotent $e$ having Peirce complexity $2$ if and only if $(\alg, \theta\lb \dum, \dum \ra)$  is isomorphic as a metrized commutative $\fie$-algebra to one of the following algebras:
\begin{enumerate}[label=$(\arabic*)$, ref=$(\arabic*)$]
\item\label{pc2A} The $(-1)$-spectral extension of a metrized trivial $\fie$-algebra of positive dimension. In this case, $(\alg, \theta \lb \dum, \dum \ra)$ is a radial pseudocomposition algebra with constant $1$.
\item\label{pc2B} The $(-\tfrac12)$-spectral extension $\lalg(\balg, h, -\tfrac12)$ of a radial pseudocomposition $\fie$-algebra $(\balg, h)$ with constant $1$. In this case, $(\alg, \theta \lb \dum, \dum \ra)$ is a radial admissible cubic metrized algebra with constant $1$.
\end{enumerate}
In particular, in this case $n_{1/2}(e) = 0$.
\end{theorem}
\begin{proof}
By Corollary \ref{inftyhidemcorollary}, an idempotent $e$ in a radial $\infty$-Hsiang algebra is necessarily anisotropic with Hsiang constant $\theta = \lb e, e \ra^{-1}$ and $L(e)$ invertible and diagonalizable with eigenvalues in $\{-1, -1/2, 1/2, 1\}$ and $1$ having multiplicity $1$. By the assumption that $e$ has Peirce complexity $2$, $L(e)$ has a single eigenvalue $\la$ distinct from $1$ and contained in $\{-1, -1/2, 1/2\}$. Since $\alg_{e}(1) = \fie\{e\}$, $L(e)$ acts on $\fie\{e\}^{\perp}$ as $\la\Id$, so, by \ref{pconeb} of Lemma \ref{pconelemma}, $(\alg, \lb e, e\ra^{-1}\lb\dum,\dum\ra)$ is isomorphic as a metrized commutative algebra to the $\la$-spectral extension $\lalg(\balg, -\la g, \la)$, where $(\balg, g)$ is its retraction along $e$, and by Lemma \ref{hsiangspectralextensionlemma}, $\la$ must be either $-1$ or $-1/2$, in which cases there hold \ref{pc2A} and \ref{pc2B}, respectively.
\end{proof}

Theorem \ref{n12ptheorem} characterizes the radial $\infty$-Hsiang algebras appearing in Theorem \ref{peircecomplexity2theorem} as those containing a nonzero idempotent $e$ such that $n_{1/2}(e) = 0$. Note that, as is detailed in Corollaries \ref{peircecomplexity2spectral1corollary} and \ref{peircecomplexity2spectral12corollary}, these algebras can contain an idempotent $f$ distinct from $e$ that satisfies $n_{1/2}(f) \neq 0$.

\begin{corollary}\label{peircecomplexity2spectral1corollary}
Suppose $\chr \fie \notdivides 30$. Let $(\alg, \lb \dum, \dum \ra)$ be an $(n+1)$-dimensional radial $\infty$-Hsiang $\fie$-algebra that contains an idempotent $e$ having Peirce complexity $2$. When $(\alg, \lb \dum, \dum \ra)$ is the $(-1)$-spectral extension of a metrized trivial $\fie$-algebra:
\begin{enumerate}[label=$(\alph*)$]
\item The idempotent $e$ satisfies $n_{\shortminus1/2}(e) = 0 = n_{1/2}(e)$ and $n_{\shortminus1}(e) = n$ with Peirce eigenspace $\alg_{e}(-1) = \fie\{e\}^{\perp}$.
\item Any nonzero idempotent in $\alg$ distinct from $e$ has the form $f = -(1/2)e + x$ for $x \in \fie\{e\}^{\perp}$ such that $4\lb x, x \ra = 3$ and satisfies $n_{1/2}(f) = n-1$, $n_{\shortminus1/2}(f) = 0$, and $n_{\shortminus1}(f) = 1$, with $\alg_{f}(-1) = \fie\{(\tfrac32)e +  x\}$ and $\alg_{f}(1/2) = \{y \in \fie\{e\}^{\perp}: \lb x, y \ra = 0\}$.
\item A nonzero $2$-nilpotent in $\alg$ is isotropic and is contained in $\alg_{e}(-1)$.
\end{enumerate}
\end{corollary}

\begin{proof}
This follows from Lemma \ref{nohalveslemma}.
\end{proof}

\begin{corollary}\label{peircecomplexity2spectral12corollary}
Suppose $\chr \fie \notdivides 30$. Let $(\alg, \lb \dum, \dum \ra)$ be an $(n+1)$-dimensional radial $\infty$-Hsiang $\fie$-algebra that contains an idempotent $e$ having Peirce complexity $2$. When $(\alg, \lb \dum, \dum \ra)$ is the $(-\tfrac12)$-spectral extension of a radial pseudocomposition $\fie$-algebra:
\begin{enumerate}[label=$(\alph*)$]
\item The idempotent $e$ satisfies $n_{\shortminus1}(e) = 0 = n_{1/2}(e)$, $n_{\shortminus1/2}(e) = n$ with Peirce eigenspace $\alg_{e}(-\tfrac12) = \fie\{e\}^{\perp}$.
\item Any nonzero idempotent in $\alg$ distinct from $e$ has the form $f = -\tfrac{1}{3}e + \tfrac{2}{3}x$, where $x \in \fie\{e\}^{\perp}$ is an idempotent with respect to the multiplication given by retraction along $e$, and has Peirce numbers $n_{1/2}(f) = n_{1/2}(x)$, $n_{\shortminus1/2}(f) = n_{\shortminus1}(x) + 1$, and $n_{\shortminus1}(f) = 0$.
\end{enumerate}
\end{corollary}

\begin{proof}
This follows from Lemma \ref{pcacmlemma}.
\end{proof}

\begin{lemma}\label{isomorphismliftlemma}
If $\la \in\fie\setminus\{0, 1\}$ then an isomorphism of the $\la$-spectral extensions of two metrized commutative $\fie$-algebras that preserves their distinguished idempotents is the lift of an isomorphism of the metrized commutative $\fie$-algebras.
\end{lemma}
\begin{proof}
For $i \in \{1, 2\}$ let $e_{i} = (1, 0)$ be the distinguished idempotent of $\lalg(\balg_{i}, h_{i}, \la)$. Suppose the isomorphism $\Phi:\lalg(\balg_{1}, h_{1}, \la ) \to \lalg(\balg_{2}, h_{2}, \la)$ satisfies $\Phi(e_{1}) = e_{2}$. Consequently there are $\be \in \balg_{1}^{\ast}$ and a linear isomorphism $\phi:\balg_{1} \to \balg_{2}$ such that $\Phi(r, x) = (r + \be(x), \phi(x))$. Because $\la \neq 1$, from $(r + \la\be(x), \la\phi(x)) = \Phi(r, \la x) = \Phi(e_{1}(r, x)) = e_{1}\Phi(r, x) = (r + \be(x),\la\phi(x))$ it follows that $\be = 0$. From $(-h_{1}(x, y), \phi(xy)) = \Phi((0, x)(0, y)) = \Phi(0, x)\Phi(0, y) = (-h_{2}(\phi(x), \phi(y)), \phi(x)\phi(y))$ it follows that $\phi: (\balg_{1}, h_{1}) \to (\balg_{2}, h_{2})$ is an isomorphism of metrized commutative algebras.
\end{proof}

\begin{definition}
The \emph{$\infty$-Hsiang algebra of a metrized vector space} $(\balg, h)$ is the algebra $\lalg(\balg, h, -1)$ (where $\balg$ is viewed as a trivial algebra).
\end{definition}
\begin{corollary}
Suppose $\chr \fie \notdivides 30$. The $\infty$-Hsiang algebras of two metrized vector spaces each of dimension at least $2$ are isomorphic if and only if the metrized vector spaces are isometric.
\end{corollary}

\begin{proof}
For $i \in \{1, 2\}$ let $e_{i} = (1, 0)$ be the distinguished idempotent of $\lalg(\balg_{i}, h_{i}, -1)$ and let $n = \dim\balg_{i}\geq 2$. By Corollary \ref{peircecomplexity2spectral1corollary}, $e_{i}$ has Peirce numbers $(n, 0, 0)$, while any other idempotent of $\lalg(\balg_{i}, h_{i}, -1)$ has Peirce numbers $(1, 0, n-1)$ (this fails if $n = 1$), so an isomorphism $\Phi:\lalg(\balg_{1}, h_{1}, -1) \to \lalg(\balg_{2}, h_{2}, -1)$ must satisfy $\Phi(e_{1}) = e_{2}$. By Lemma \ref{isomorphismliftlemma}, $\Phi$ is the lift of an isomorphism $\phi: (\balg_{1}, h_{1}) \to (\balg_{2}, h_{2})$ of metrized commutative algebras.
\end{proof}

The same argument fails for the $(-\tfrac12)$-spectral extensions of radial pseudocomposition algebras. The issue is that, by Corollary \ref{peircecomplexity2spectral12corollary}, there can be a second idempotent having the same Peirce numbers as the distinguished idempotent.

\subsection{Para-quadratic algebras and classification of \texorpdfstring{$2$}{2}-dimensional radial \texorpdfstring{$\infty$}{infinity}-Hsiang algebras}
\label{sec:classification}

This section applies the results of Section \ref{sec:extension1} to prove Theorem \ref{2dinftyhsiangclassificationtheorem}, which classifies $2$-dimensional radial $\infty$-Hsiang algebras that contain a nonzero idempotent. In particular, it is shown that a $2$-dimensional exact radial Hsiang algebra containing a nonzero idempotent is a para-quadratic algebra.

Consider the quadratic étale (associative) algebra $(\fie[t]/(t^{2} - \al), \mlt)$; here $\mlt$ is the usual product of polynomials. Write $e_{1}$ and $e_{2}$ for the images of $1$ and $t$ in $\fie[t]/(t^{2} - \al)$. For $x = x_{1}e_{1} + x_{2}e_{2} \in \pq_{\al}(\fie)$, define $\bar{x} = x_{1}e_{1} - x_{2}e_{2}$. The basis $e_{1}$ and $e_{2}$ satisfies
\begin{align}\label{paraquadraticrelations}
&e_{1}^{2} = e_{1}, & & e_{1}e_{2} = -e_{2}, && e_{2}^{2} = \al e_{1}.
\end{align}

\begin{definition}\label{def:paraq}
The \emph{para-quadratic} algebra $\pq_{\al}(\fie)$ with parameter $\al \in \fie$ is by definition $\fie[t]/(t^{2} - \al)$ equipped with the isotopic multiplication $xy =\bar{x}\mlt\bar{y}$.
\end{definition}

The algebra $\pq_{\al}(\fie)$ is exact with invariant Killing form $\tau(x, y) = 2(x_{1}y_{1} - \al x_{2}y_{2})$, which is nondegenerate provided $\al \neq 0$ and $\chr \fie \neq 2$. In what follows $\pq_{\al}(\fie)$ is considered only when $\al\in\fiet$ and $\chr \fie \!\notdivides\! 6$, in which case it is considered metrized by $\lb \dum, \dum \ra = \tfrac{1}{2}\tau$.

If $\al \neq 0$ is a square, $\al = \la^{2}$, then the quadratic \'etale algebra $\fie[t]/(t^{2} - \al)$ splits as $\fie\times\fie$, and the involution $x \to \bar{x}$ interchanges the two factors. In split coordinates the para-quadratic product is $(a, b)(c, d) = (bd, ac)$, so the two factors are not ideals of $\pq_{\al}(\fie)$; for example, $(1, 0)(1, 0) = (0, 1)$.

\begin{lemma}\label{pqpclemma}
Suppose $\chr \fie \notdivides 6$. For $\al \in \fiet$ the para-quadratic algebra $\pq_{\al}(\fie)$ metrized by $\tfrac{1}{2}\tau$ is isomorphic with the $\infty$-Hsiang algebra $\lalg(\fie, -\al x^{2}, -1)$ of the metrized vector space $(\fie, -\al x^{2})$, so is a radial pseudocomposition algebra and an exact radial Hsiang algebra with Hsiang constant $\theta = 1$, such that any nonzero idempotent $e \in \pq_{\al}(\fie)$ has Peirce numbers $n_{\shortminus1}(e) = 1$, $n_{\shortminus1/2}(e) = 0 = n_{1/2}(e)$.
\end{lemma}

\begin{proof}
In $\lalg = \lalg(\fie, -\al x^{2}, -1)$ let $e_{1} = (1, 0)$ and $e_{2} = (0, 1)$. From \eqref{idempotentadjoined} it follows that these satisfy the relations \eqref{paraquadraticrelations} and that for $(x_1,x_2),(y_1,y_2)\in\lalg$ there holds $\lb (x_{1}, x_{2}), (y_{1}, y_{2})\ra = x_{1}y_{1} - \al x_{2}y_{2}$. 
Direct computation gives
$x^3=\lb x,x\ra x$ and $\tr L(x)=0$ for every $x$.
Thus the algebra is a radial pseudocomposition algebra
and an exact radial Hsiang algebra with Hsiang constant
$1$. If $e$ is a nonzero idempotent, then $L(e)$ has
eigenvalue $1$ and trace zero. Consequently, its other
eigenvalue is $-1$, which proves the assertions concerning
the Peirce numbers.
\end{proof}

For $\al \in \fiet$, define a $2$-dimensional $\fie$-algebra $\salg_{\al}(\fie)$ as the commutative $\fie$-algebra spanned by idempotents $e_{1}$ and $e_{2}$ satisfying
\begin{align}\label{salgrelations}
e_{1}e_{2} = \al(e_{1} + e_{2}).
\end{align}
On $\salg_{\al}(\fie)$ the bilinear trace-form form
\begin{align}\label{eq:u41}
\rho(x, y) = \tr L(xy) - \tr L(x)L(y) =  \al(1-\al)(x_{1}y_{1} + x_{2} y_{2}) + \al^{2}(x_{1}y_{2} + x_{2}y_{1}),
\end{align}
is invariant for all $\al \in \fiet$ and is nondegenerate if $\al \neq 1/2$. If $\al \neq - \tfrac12$, then $\salg_{\al}(\fie)$ contains the three idempotents $e_{1}$, $e_{2}$, and $(1+2\al)^{-1}(e_{1} + e_{2})$ and contains no $2$-nilpotents, while $\salg_{\shortminus1/2}(\fie)$ contains the $2$ idempotents $e_{1}$ and $e_{2}$ and the $2$-nilpotent $e_{1} + e_{2}$. The parameters $\al = -\tfrac12$ and $\al = -1$ are distinguished: $\salg_{\shortminus1/2}(\fie)$ is the unique algebra in the family that contains a $2$-nilpotent and $\salg_{\shortminus1}(\fie)$ is the unique algebra in the family that is exact.
When $\al \in \fie \setminus \{0, 1\}$, $\salg_{\al}(\fie)$ is regarded as metrized by $\lb \dum, \dum \ra = \al^{-1}(1-\al)^{-1}\rho(x, y)$ (so that the idempotent $e_{1}$ satisfies $\lb e_{1}, e_{1}\ra = 1$).

By the proof of Lemma \ref{pqpclemma}, when $\chr \fie \!\notdivides\! 6$, the paraquadratic algebra $\pq_{\al}(\fie)$ is isomorphic with $\salg_{\shortminus1}(\fie)$ if and only if $-3\al^{-1} \in \fiet^{2}$.

\begin{lemma}\label{2dacmlemma}
Suppose $\chr \fie \!\notdivides\! 6$. The algebra $(\salg_{\shortminus1/2}(\fie), -\tfrac43\rho)$ is isomorphic with the $-\tfrac12$-spectral extension of the field $\fie$ metrized by $\lb x, x\ra = x^{2}$, $\lalg(\fie, x^{2}, -\tfrac12)$, so is an admissible cubic algebra and a radial $\infty$-Hsiang algebra with Hsiang constant $1$, such that any nonzero idempotent $e \in \salg_{\shortminus1/2}(\fie)$ has Peirce numbers $n_{\shortminus1/2}(e) = 1$, $n_{\shortminus1}(e) = 0 = n_{1/2}(e)$.
\end{lemma}

\begin{proof}
In $\lalg(\fie, x^{2}, -\tfrac12)$ let $e_{1} = (1, 0)$ and $e_{2} = (-\tfrac13, \tfrac23)$. From \eqref{idempotentadjoined} it follows that these satisfy the relations \eqref{salgrelations} and that for $(x_{1}, x_{2}) \in \lalg$ there holds $\lb (x_{1}, x_{2}), (y_{1}, y_{2})\ra = x_{1}y_{1}  + 2x_{2}y_{2} = -\tfrac43\rho(x, y)$. The remaining claims follow from Theorem \ref{peircecomplexity2theorem} and Corollary \ref{peircecomplexity2spectral12corollary}.
\end{proof}

The parameter values $\al = -1/2$ and $\al = -1$ are distinguished in another way:
\begin{itemize}
\item By Theorem \ref{n10theorem}, $(\salg_{\shortminus1/2}(\fie), \lb \dum, \dum \ra)$ is the unique algebra in the family that is admissible cubic.
\item By Theorem \ref{n12pseudotheorem}, $(\salg_{\shortminus1}(\fie), \lb \dum, \dum \ra)$ is the unique algebra in the family that is radial pseudocomposition.
\end{itemize}
The metric $\lb \dum, \dum \ra$ has been normalized so that in both cases the Hsiang constant is $1$.

\begin{theorem}\label{2dinftyhsiangclassificationtheorem}
Suppose $\chr \fie \notdivides 30$. Let $(\alg, \lb \dum, \dum \ra)$ be a $2$-dimensional radial $\infty$-Hsiang $\fie$-algebra with Hsiang constant $\theta \in \fiet$ and containing a nonzero idempotent $e$. It must be that $n_{1/2}(e) = 0$ and there holds one of the following alternatives:
\begin{enumerate}[label=$(\arabic*)$]
\item If $n_{\shortminus1}(e) = 1$, then $(\alg, \lb \dum, \dum \ra)$ is a radial pseudocomposition algebra isomorphic with a paraquadratic algebra $(\pq_{\la}(\fie), (2\theta)^{-1}\tau)$ for $\la \in \fiet$.
\item If $n_{\shortminus1/2}(e) = 1$, then $(\alg, \lb \dum, \dum \ra)$ is an admissible cubic algebra isomorphic with the algebra $\salg_{\shortminus1/2}(\fie)$ equipped with the metric $-(3\theta/4)^{-1}\rho$.
\end{enumerate}
\end{theorem}

\begin{proof}
This follows upon combining Theorem \ref{peircecomplexity2theorem} with Lemmas \ref{pqpclemma} and \ref{2dacmlemma}.
\end{proof}

\begin{corollary}\label{2dexacthsiangcorollary}
Suppose $\chr \fie \notdivides 30$. If a $2$-dimensional exact radial Hsiang $\fie$-algebra $(\alg, \lb \dum, \dum \ra)$ with Hsiang constant $\theta \in \fiet$ contains a nonzero idempotent then it is isomorphic as a metrized commutative algebra with a para-quadratic algebra $(\pq_{\al}(\fie), (2\theta)^{-1}\tau)$ for some $\al \in \fiet$.
\end{corollary}

\begin{proof}
This follows from Theorem \ref{2dinftyhsiangclassificationtheorem} because a para-quadratic algebra is exact while the algebra $\salg_{\shortminus1/2}$ is not exact.
\end{proof}

\subsection{Idempotents with \texorpdfstring{$n_{1/2}(e) = 0$}{n1/2(e)=0}}
\label{sec:radial}

Theorem \ref{n12ptheorem} characterizes the radial $\infty$-Hsiang algebras containing a nonzero idempotent of Peirce complexity at most $2$ as those containing a nonzero idempotent $e$ such that $n_{1/2}(e) = 0$.
When $n_{1/2}(e) = 0$ the fusion rules become as in Table \ref{n12fusiontable}.
\begin{table}
\renewcommand*{\arraystretch}{2}
\begin{tabular}{c||c|c|c}
& $1$ & $-1$ & $-\tfrac{1}{2}$ \\
\hline\hline
$1$ & $1$& $-1$& $-\tfrac{1}{2}$\\
\hline
$-1$ & $-1$& $1$ & $-$\\
\hline
$-\tfrac{1}{2}$ & $-\tfrac{1}{2}$& $-$& $1, -\tfrac{1}{2}$\\
\end{tabular}
\caption{Reduced fusion laws for radial $\infty$-Hsiang algebras with $n_{1/2}(e) = 0$}\label{n12fusiontable}
\end{table}

\begin{theorem}\label{n12ptheorem}
Suppose $\chr \fie \notdivides 30$. A nonzero idempotent $e$ in a radial $\infty$-Hsiang algebra satisfies $n_{1/2}(e) = 0$ if and only if $e$ has Peirce complexity at most $2$. In particular, if a radial $\infty$-Hsiang algebra contains a nonzero idempotent $e$ such that $n_{1/2}(e) = 0$, then $n_{-1}(e)n_{-1/2}(e) = 0$.
\end{theorem}

\begin{proof}
If a radial $\infty$-Hsiang algebra contains a nonzero idempotent $e$ that has Peirce complexity at most $2$, then it has one of the forms described in Theorem \ref{peircecomplexity2theorem}, and in either case $n_{1/2}(e) = 0$.
Now suppose the radial $\infty$-Hsiang algebra $\alg$ with Hsiang constant $\theta$ contains a nonzero idempotent $e$ such that $n_{1/2}(e) = 0$. It is claimed that at least one of $n_{\shortminus1/2}(e)$ and $n_{\shortminus1}(e)$ equals $0$, so that $e$ has Peirce complexity at most $2$. Let $x \in \alg_{e}(-\tfrac12)$ and $z \in \alg_{e}(-1)$. By the reduced fusion rules of Table \ref{n12fusiontable}, $xz = 0$. On the other hand, by Lemma \ref{precliffordlemma}, $z(zx) = \tfrac14\theta \lb z, z \ra x$. Hence $0 = \theta \lb z, z \ra x$. If $n_{\shortminus1/2}(e) \geq 1$ this forces that $\lb z, z \ra = 0$ for all $z \in \alg_{e}(-1)$, which contradicts the nondegeneracy of the metric unless $n_{\shortminus1}(e) = 0$. If $n_{\shortminus1}(e)\geq 1$ then by the nondegeneracy of the metric there is $z \in \alg_{e}(-1)$ such that $\lb z, z \ra \neq 0$, so $0 = \theta \lb z, z \ra x$ implies $x = 0$ and hence that $n_{\shortminus1/2}(e) = 0$.
\end{proof}

\begin{remark}
If instead of metrized algebras one works with algebras endowed with invariant symmetric bilinear forms, sense can be made when of both Claim~\ref{pconeb} of Lemma \ref{pconelemma} and the notion of $\la$-spectral extension when $\la = 0$.
\end{remark}

\begin{remark}\label{salgprenilpotentremark}
An alternative presentation of $\salg_{\shortminus1/2}(\fie)$ exhibits some interesting features. Let $f_{1} = \tfrac{1}{2}(e_{1} - e_{2})$ and $f_{2} = \tfrac{1}{2}(e_{1} + e_{2})$. Then in $\salg_{\shortminus1/2}(\fie)$ there hold
\begin{align}\label{alternativesalgrelations}
&f_{1}^{2} = f_{2}, && f_{1}f_{2} = \tfrac{1}{2}f_{1}, && f_{2}^{2} = 0.
\end{align}
In the metric $\lb x, y \ra = -\tfrac{4}{3}\rho(x, y)$ there hold $\lb f_{1}, f_{1}  \ra = 2/3$, $\lb f_{1}, f_{2}\ra = 0$, and $\lb f_{2}, f_{2}\ra = 1/3$. The interest in this presentation is that it shows that a radial $\infty$-Hsiang algebra can contain an anisotropic element that is not a $2$-nilpotent but whose square is a $2$-nilpotent, as $f_{1}$ is such an element.
\end{remark}

\section{The hidden admissible cubic subalgebra and the hidden Jordan algebra}\label{sec:hiddenjordan}
Corollary \ref{specialsubalgebracorollary} shows that in a radial $\infty$-Hsiang algebra the subspace $\fie\{e\} \oplus \alg_{e}(-\tfrac{1}{2})$ is a subalgebra. In this section it is shown that it is a radial admissible cubic algebra and that it carries a canonical Jordan algebra structure. The section ends with the proof of Theorem \ref{thmB}.

\subsection{The Peirce subspace \texorpdfstring{$\alg_e(-\tfrac12)$}{ }}

\begin{theorem}\label{prejordantheorem}
Suppose $\chr \fie \notdivides 30$. Let $\alg$ be a radial $\infty$-Hsiang $\fie$-algebra with Hsiang constant $\theta$ and let $e \in \idem(\alg)$. The subalgebra $\fie\{ e\} \oplus \alg_{e}(-\tfrac12)$ is a radial admissible cubic algebra with constant $\theta$. In particular, any $x \in \fie\{ e\} \oplus \alg_{e}(-\tfrac12)$ satisfies
\begin{align}\label{mohelduqueokubo}
(x^{2})^{2} = \theta \lb x, x^{2}\ra x.
\end{align}
Moreover, any $y \in\alg_{e}(-\tfrac12)$ satisfies
\begin{align}\label{mohcube}
y^{3} = \tfrac{3}{4}\theta\lb y, y \ra y - \tfrac{1}{2}\theta \lb y, y^{2}\ra e
\end{align}
and
\begin{align}\label{minusonehalfcommutatoridentity}
[L(y)^{2}, L(y^{2})] = \tfrac{1}{2}\theta \lb y, y^{2}\ra \left([L(y), L(e)] + \tfrac{3}{2}\theta \left(y \tensor \lb e, \dum \ra - e \tensor \lb y, \dum\ra \right) \right).
\end{align}
\end{theorem}

\begin{proof}
Suppose $y \in \alg_{e}(-\tfrac12)$. Observe that $\lb y, e \ra = 0$, while for $k \in \{2, 3\}$
\begin{align}\label{yke}
\lb y^{k}, e\ra = -\tfrac{1}{2}\lb y^{k-1}, y\ra.
\end{align}
Taking $x$ in \eqref{erh3b} to be $y$, applying the result to $e$, and simplifying the result using \eqref{yke} yields
\begin{align}\label{mohez0}
\begin{aligned}
0 = -3y^{3} + 2e(y^{3}) + 2y(e(y^{2})) + 3\theta\lb y, y \ra y - \theta \lb y, y^{2}\ra e.
\end{aligned}
\end{align}
(Alternatively, \eqref{mohez0} is the special case of \eqref{erh5idem} with $x = y = z$ and $\al = \be = \ga = -\tfrac{1}{2}$.)
For $z_{0} \in \fie$ and $w \in \alg_{e}(-\tfrac12)$, let $z = z_{0}e + w$. Because $\lb z, e\ra = z_{0}\lb e, e \ra = z_{0}\theta^{-1}$,
\begin{align}\label{mohez1}
\begin{aligned}
ez & = z_{0}e - \tfrac{1}{2}w = z_{0}e - \tfrac{1}{2}(z - z_{0}e) = \tfrac{3}{2}z_{0}e - \tfrac{1}{2}z = \tfrac{3}{2}\theta\lb z, e\ra e - \tfrac{1}{2}z.
\end{aligned}
\end{align}
Because $y^{2}, y^{3} \in \fie\{e\}\oplus\alg_{e}(-\tfrac12)$, by \eqref{mohez1} and \eqref{yke},
\begin{align}\label{mohez2}
\begin{aligned}
ey^{2} &= \tfrac{3}{2}\theta\lb y^{2}, e\ra e  - \tfrac{1}{2}y^{2} = -\tfrac{3}{4}\theta \lb y, y \ra e - \tfrac{1}{2}y^{2},\\
ey^{3} &= \tfrac{3}{2}\theta\lb y^{3}, e\ra e  - \tfrac{1}{2}y^{3} = -\tfrac{3}{4}\theta\lb y^{2}, y \ra e - \tfrac{1}{2}y^{3}.
\end{aligned}
\end{align}
Substituting \eqref{mohez2} in \eqref{mohez0} yields
\begin{align}\label{mohez3}
\begin{aligned}
0 = -5(y^{3} - \tfrac{3}{4}\theta\lb y, y \ra y + \tfrac{1}{2}\theta \lb y, y^{2}\ra e)
\end{aligned}
\end{align}
implying  \eqref{mohcube}. Substituting \eqref{mohcube} in \eqref{hsiangcommutatoridentity} yields \eqref{minusonehalfcommutatoridentity}.
Multiplying \eqref{mohcube} by $y$ yields
\begin{align}\label{mohez5}
y^{4} = \tfrac{3}{4}\theta\lb y, y \ra y^{2} +\tfrac{1}{4}\theta \lb y, y^{2}\ra y.
\end{align}
Taking $x = y$ in \eqref{erh2} and substituting \eqref{mohez5} into the result yields
\begin{align}\label{eq:u42}
(y^{2})^{2} = \theta \lb y, y^{2}\ra y.
\end{align}
This proves the claim \eqref{mohelduqueokubo} when $x \in \alg_{e}(-\tfrac12)$.
Now let $x = x_{0}e + y$ with $x_{0} \in \fie$ and $y \in \alg_{e}(-\tfrac12)$.
Then
\begin{align}\label{mohez6}
x^{2} = x_{0}^{2} e - x_{0}y + y^{2},
\end{align}
so, by \eqref{mohcube} and \eqref{mohez6},
\begin{align}\label{mohez7}
\begin{aligned}
(x^{2})^{2} & = (x_{0}^{2} e - x_{0}y + y^{2})(x_{0}^{2} e - x_{0}y + y^{2})
 = (x_{0}^{4} - \tfrac{3}{2}\theta x_{0}^{2}\lb y, y \ra)e + (x_{0}^{3} + \theta \lb y, y^{2}\ra) y - 2x_{0}y^{3}\\
& = (x_{0}^{4} - \tfrac{3}{2}\theta x_{0}^{2}\lb y, y \ra)e + (x_{0}^{3} + \theta \lb y, y^{2}\ra) y - 2x_{0}(\tfrac{3}{4}\theta\lb y, y \ra y - \tfrac{1}{2}\theta \lb y, y^{2}\ra e)\\
&= (x_{0}^{3} - \tfrac{3}{2}\theta x_{0}\lb y, y \ra + \theta \lb y, y^{2}\ra)(x_{0}e+ y)
 = \theta \lb x_{0}e + y, x_{0}^{2} e - x_{0}y + y^{2}\ra x\\
& = \theta \lb x, x^{2}\ra x,
\end{aligned}
\end{align}
which completes the proof.
\end{proof}

\begin{corollary}\label{cor:beta}
Let $\chr \fie \notdivides 30$, $\alg$ be a radial $\infty$-Hsiang algebra and let $e \in \idem(\alg)$. Let $x\in \alg_e(-\tfrac12)$ be nonzero. Then $\fie\{e, x, x^{2}\}$ is a subalgebra, so the subalgebras generated by $x$ and by $e$ and $x$ have dimension at most $3$. The subalgebra generated by $e$ and $x$ has dimension $2$ if and only if there is $\beta\in \fie$ such that $x^2=\beta x-\beta^2e$; in this case $2\beta^2=\theta\scalh{x}{x}$.
\end{corollary}

\begin{proof}
By the fusion rules, $x^{2} \in \fie\{e\}\oplus\alg_{e}(-\tfrac12)$, so $ex^{2} \in \fie\{e, x^{2}\}$. By \eqref{mohcube}, $xx^{2} \in \fie\{e, x\}$, and, by \eqref{mohez7}, $(x^{2})^{2} \in \fie\{x\}$. This shows that $\fie\{e, x, x^{2}\}$ is a subalgebra. Since $x \neq 0$ and $ex = -\tfrac12 x$, the subalgebra generated by $e$ and $x$ has dimension $2$ if and only if $x^2=\alpha e+\beta x$ for some $\alpha,\beta\in \fie$. In this case, pairing with $e$ yields $\alpha = -\tfrac12\theta\scalh{x}{x}$, and
\begin{align}\label{betacube}
x^3=xx^2=\alpha\beta e+(\beta^2-\tfrac12\alpha)x,
\end{align}
while \eqref{mohcube} yields $x^3=- \tfrac{1}{2}\theta \scalh{x}{ x^{2}} e-\tfrac{3}{2}\alpha x $. Comparing the coefficients of $x$ gives $\alpha=-\beta^2$, so that $x^{2} = \beta x - \beta^{2}e$ and $2\beta^{2} = \theta\scalh{x}{x}$. Conversely, if $x^2=\beta x-\beta^2e$, then $\fie\{e, x\}$ is a $2$-dimensional subalgebra.
\end{proof}

\subsection{Pseudocomposition algebra structure on \texorpdfstring{$\alg_{e}(-\tfrac12)$}{k}}

\begin{lemma}\label{lem:star}
Let $\alg$ be a radial $\infty$-Hsiang algebra with Hsiang constant $\theta \in \fiet$.
Suppose $\chr \fie \notdivides 30$ and let $e \in \idem(\alg)$. For $x, y \in \alg_{e}(-\tfrac12)\oplus \alg_{e}(\tfrac12)$ define
\begin{align}\label{prehpcdefined}
x\star y = \tfrac{1}{2}(xy + e(xy)) - \theta \lb xy, e\ra e
\end{align}
Then:
\begin{enumerate}[label=$(\arabic*)$]
\item $(\alg_{e}(-\tfrac12)\oplus \alg_{e}(\tfrac12), \star)$ is an algebra metrized by $h(x, y) = \lb x, y\ra - \lb x, ey\ra$.
\item $\si = -2L(e)$ is an automorphism of order at most two of $(\alg_{e}(-\tfrac12)\oplus \alg_{e}(\tfrac12), \star)$.
\item $(\alg_{e}(-\tfrac12), \star)$ is a subalgebra on which
\begin{align}\label{eq:u43}
x\star y = \tfrac{1}{4}(xy + \tfrac{1}{2}\theta \lb x, y\ra e).
\end{align}
\end{enumerate}
\end{lemma}

\begin{proof}
For $x \in \alg$ write $x_{\al}$ for the orthogonal projection of $x$ on $\alg_{e}(\al)$. Define $M(x)=\tfrac{1}{2}(x + ex) - \theta \scalh{x}{e}e$, so that $x\star y=M(xy)$. From the definition it follows that $M$ annihilates the subspaces $\fie\{e\}$ and $\alg_{e}(-1)$ and
\begin{align}\label{Moperator}
M(x)=\tfrac14x_{\shortminus1/2}+\tfrac34x_{1/2}.
\end{align}
Because $x\star y=M(xy)$, this implies that $x\star y \in  \alg_{e}(-\tfrac12) \oplus \alg_{e}(\tfrac12)$.
Since $4L(e)^{2}$ restricts to the identity on $\alg_{e}(-\tfrac12)\oplus \alg_{e}(\tfrac12)$, $\si$ has order at most two and, for $z \in \alg_{e}(-\tfrac12)\oplus \alg_{e}(\tfrac12)$,
\begin{align}\label{hstarinv}
2h(x\star y, z)& = \lb xy + e(xy), z \ra - \lb e(xy) + L(e)^{2}(xy), z\ra = \tfrac{3}{4}\lb xy, z \ra,
\end{align}
so the $\star$-invariance of $h$ follows from the invariance of $\lb \dum, \dum \ra$. By the fusion rules,
\begin{align}\label{peircemult1}
\begin{aligned}
&x_{1/2}y_{1/2} \in \fie\{e\}\oplus \alg_{e}(-1)\oplus \alg_{e}(-\tfrac12), &&x_{\shortminus1/2}y_{\shortminus1/2} \in\fie\{e\}\oplus  \alg_{e}(-\tfrac12),\\
&x_{1/2}y_{\shortminus1/2} \in \alg_{e}(-1)\oplus  \alg_{e}(\tfrac12),
\end{aligned}
\end{align}
so, by \eqref{Moperator},
\begin{align}\label{mxy}
x\star y = M(xy)=\tfrac{1}{4}(x_{1/2}y_{1/2} + x_{\shortminus1/2}y_{\shortminus1/2})_{\shortminus1/2} + \tfrac{3}{4}(x_{1/2}y_{\shortminus1/2} + x_{\shortminus1/2}y_{1/2})_{1/2}.
\end{align}
Because $\si(x) = x_{\shortminus1/2}-x_{1/2}$, by \eqref{mxy},
\begin{align}\label{eq:u44}
\begin{aligned}
\si(x\star y) & = \tfrac{1}{4}(x_{1/2}y_{1/2} + x_{\shortminus1/2}y_{\shortminus1/2})_{\shortminus1/2} - \tfrac{3}{4}(x_{1/2}y_{\shortminus1/2} + x_{\shortminus1/2}y_{1/2})_{1/2} = \si(x)\star \si(y).
\end{aligned}
\end{align}
This shows that $\si$ is an algebra automorphism.
\end{proof}

\begin{lemma}
Let $\chr \fie \notdivides 30$, $\alg$ be a radial $\infty$-Hsiang algebra with Hsiang constant $\theta \in \fiet$ and let $e \in \idem(\alg)$.
 For $x, y \in \alg_{e}(-\tfrac12)$ define
\begin{align}\label{hpcdefined}
x\mlt y = xy + \tfrac{1}{2}\theta \lb x, y\ra e
\end{align}
Then, for all $x \in \alg_{e}(-\tfrac12)$,
\begin{align}\label{eq:u45}
x\mlt (x\mlt x) = \tfrac{1}{2}\theta \lb x, x \ra x,
\end{align}
so that $(\alg_{e}(-\tfrac12), \mlt)$ is a radial pseudocomposition algebra with constant $\theta/2$.
\end{lemma}

\begin{proof}
By the fusion rules, $xy \in \fie\{e\} \oplus \alg_{e}(-\tfrac12)$.
By Corollary \ref{inftyhidemcorollary},
$\lb x\mlt y, e\ra = \lb xy, e\ra + \tfrac{1}{2}\theta\lb e, e \ra\lb x, y\ra = \lb ex, y\ra + \tfrac{1}{2}\lb x, y\ra = 0.$
Thus $x\mlt y \in \alg_{e}(-\tfrac12)$. By \eqref{mohcube},
\begin{align}\label{eq:u46}
\begin{aligned}
(x\mlt x)\mlt x &= (x^{2} + \tfrac{1}{2}\theta\lb x, x \ra e)x + \tfrac{1}{2}\theta\lb x^{2} + \tfrac{1}{2}\theta\lb x, x \ra e, x \ra e\\
& = x^{3} -\tfrac{1}{4}\theta \lb x, x \ra x + \tfrac{1}{2}\theta \lb x^{2}, x\ra e\\
& = \tfrac{3}{4}\theta\lb x, x \ra x - \tfrac{1}{2}\theta \lb x, x^{2}\ra e-\tfrac{1}{4}\theta \lb x, x \ra x + \tfrac{1}{2}\theta \lb x^{2}, x\ra e\\
& = \tfrac{1}{2}\theta \lb x, x \ra x,
\end{aligned}
\end{align}
which shows the claim.
\end{proof}

\subsection{The hidden Jordan algebra structure on \texorpdfstring{$\fie\{e\}\oplus \alg_{e}(-\tfrac12)$}{k{e}+ A{e}(-1/2)}}\label{hiddenjordansection}

This section shows that in a radial $\infty$-Hsiang algebra the subalgebra $\fie\{e\}\oplus \alg_{e}(-\tfrac12)$ associated with an idempotent $e$ carries a canonical structure of a Jordan algebra of degree at most three.

\begin{theorem}\label{hiddenjordantheorem}
Let $\alg$ be a radial $\infty$-Hsiang algebra with Hsiang constant $\theta \in \fiet$.
Suppose $\chr \fie \notdivides 30$ and let $e \in \idem(\alg)$. Then $\balg = \fie\{e\} \oplus \alg_{e}(-\tfrac12)$ equipped with the
product $\jmlt$ defined for $u , v \in \balg$ by
\begin{align}\label{hiddenjordandefined}
u \jmlt v = u v + \tfrac{3}{2}\theta \left(\scalh{u}{e} v + \scalh{v}{e} u  - 2 \scalh{uv}{e} e\right)
\end{align}
is a unital Jordan algebra satisfying the cubic identity
\begin{align}\label{pseudocubic1}
0 &= u^{\jmlt3}- 3\theta\scalh{u}{e}u^{\jmlt2} +
\tfrac{3}{2}(3\theta^{2}\scalh{u}{e}^{2}-\theta\scalh{u}{u})u  - \theta \scalh{u}{u ^{2}}e\\
 &=u^{\jmlt3}- \gtr(u)u^{\jmlt2} +
\tfrac{1}{2}(\gtr(u)^2-\gtr(u^{\jmlt2}))u  -
\tfrac16(2\gtr(u^{\jmlt 3})-3\gtr(u^{\jmlt 2})\gtr(u)+\gtr(u)^3)e,\label{pseudocubicM}
\end{align}
where $\gtr(u):=3\theta\scalh{u}{e}$, $u^{\jmlt 2}=u\jmlt u$, and $u^{\jmlt 3}=u\jmlt u^{\jmlt 2}$. The linear form $\gtr$, called the cubic trace of $(\balg, \jmlt)$, satisfies $\gtr(e) = 3$; it coincides with the generic trace of $(\balg, \jmlt)$ when the latter has generic degree $3$, which by Lemma \ref{jordandegree3lemma} below is the case when $n_{\shortminus1/2}(e) \geq 2$.
\end{theorem}

\begin{proof}
Let $b(x, x) = \tfrac{1}{2}\theta \lb x, x\ra$ so that $(\alg_{e}(-\tfrac12), \mlt)$ is a pseudocomposition algebra satisfying $x\mlt (x\mlt x) = b(x, x)x$. Although in the current setting the conclusion follows by construction of $b$, by a theorem of Elduque and Okubo \cite[Theorem $12$]{Elduque-Okubo-nx}, if $\chr \fie \!\notdivides\! 6$ the bilinear form $b$ is necessarily invariant.
From the linearized pseudocomposition identity \eqref{linearizedpseudocomposition} there follows
\begin{align}\label{projectivelyjordan}
\begin{aligned}
[L_{\mlt}(x), L_{\mlt}(x\mlt x)] &= 2(x\mlt x) \tensor b(x, \dum) - 2x\tensor b(x, L_{\mlt}(x)(\dum))\\
&= 2(x\mlt x) \tensor b(x, \dum) - 2x \tensor b(x\mlt x, \dum),
\end{aligned}
\end{align}
the last equality by the invariance of $b$. Define the $2b$-unitalization of $(\alg_{e}(-\tfrac12), \mlt)$ to be $\alg_{e}(-\tfrac12) \oplus \fie\{e\}$ with the product $\hmlt$ defined by
\begin{align}\label{eq:u47}
(x, r)\hmlt (y, s) = (x\mlt y + ry + sx, rs + 2b(x, y)) = (x\mlt y + ry + sx, rs + \theta \lb x, y\ra)
\end{align}
for $x,y \in \alg_{e}(-\tfrac12)$ and $r, s \in \fie$. The element $\hat{e} = (0, 1) \in \alg_{e}(-\tfrac12) \oplus \fie\{e\}$ is a unit for $\hmlt$. A straightforward computation using \eqref{projectivelyjordan} (this computation appears on \cite[pp. $290$]{Elduque-Okubo-nx}) shows that $(\alg_{e}(-\tfrac12) \oplus \fie\{e\}, \hmlt)$ is a unital Jordan algebra in which every $\hat{x} = (x, r)$ satisfies
\begin{align}\label{pseudocubic2}
0 = \hat{x}\hmlt(\hat{x}\hmlt \hat{x}) - 3r\hat{x}\hmlt \hat{x} + 3(r^{2} - \tfrac{1}{2}\theta\lb x, x \ra)\hat{x} - (r^{3} - \tfrac{3}{2}\theta r\lb x, x \ra + \theta \lb x\mlt x, x\ra)\hat{e}.
\end{align}
Another straightforward though tedious computation shows that $\Phi:  \alg_{e}(-\tfrac12) \oplus \fie\{e\} \to \fie\{e\}\oplus \alg_{e}(-\tfrac12)$ defined by $\Phi(x, r) = x + re$ is an algebra isomorphism from $(\alg_{e}(-\tfrac12) \oplus \fie\{e\}, \hmlt)$ to $(\fie\{e\}\oplus \alg_{e}(-\tfrac12), \jmlt)$. Rewriting the identity \eqref{pseudocubic2} using this isomorphism yields \eqref{pseudocubic1}.
In order to get \eqref{pseudocubicM} we notice that
\begin{align}\label{ujmlt}
\gtr(u^{\jmlt 2})=\gtr(u\jmlt u)=3\theta\scalh{u^2+3\theta \scalh{u}{e}u-3\theta \scalh{u^2}{e}e}{e}=9\theta^2\scalh{u}{e}^2-6\theta\scalh{u^2}{e}.
\end{align}
By \eqref{mohez1} we have $\scalh{u^2}{e}=\scalh{ue}{u}=\tfrac32\theta\scalh{u}{e}^2-\tfrac12\scalh{u}{u}$, hence \eqref{ujmlt} yields
\begin{align}\label{eq:u48}
\gtr(u)^2-\gtr(u^{\jmlt2})&=6\theta\scalh{u^2}{e}=
3\theta(3\theta\scalh{u}{e}^2-\scalh{u}{u}),
\end{align}
therefore \eqref{pseudocubic1} can be presented as
\begin{align}\label{pseudocubic10}
0 = u^{\jmlt3}- \gtr(u)u^{\jmlt2} +
\tfrac{1}{2}(\gtr(u)^2-\gtr(u^{\jmlt2}))u  - \theta \scalh{u}{u ^{2}}e.
\end{align}
It follows from \eqref{pseudocubic10} that
\begin{align}\label{pseudocubic20}
3\theta \scalh{u}{u^2}= \gtr(u^{\jmlt 3})-\tfrac32\gtr(u^{\jmlt 2})\gtr(u)+\tfrac12 \gtr(u)^3,
\end{align}
therefore \eqref{pseudocubic10} yields \eqref{pseudocubicM}.
\end{proof}

\begin{changed}
\subsubsection*{The hidden Jordan algebra in the framework of Elduque--Okubo}

The pseudocomposition algebra $(\alg_{e}(-\tfrac12), \mlt)$ of \eqref{hpcdefined}, the hidden Jordan algebra $(\balg, \jmlt)$ of Theorem \ref{hiddenjordantheorem}, and the $\zmodtwo$-graded algebra $(\alg_{e}(-\tfrac12)\oplus\alg_{e}(\tfrac12), \star, h)$ of Lemma \ref{lem:star} are instances of constructions in \cite{Elduque-Okubo-nx}. Making this explicit yields an alternative proof of Theorem \ref{hiddenjordantheorem}, valid over any field of characteristic different from $2$ and $3$ in which the hypotheses of Theorem \ref{prejordantheorem} are met, and it shows that the hidden Jordan algebra is separable.

Recall the relevant facts from \cite{Elduque-Okubo-nx}, for an admissible cubic algebra $(\alg, \cdot)$ with norm $N \neq 0$ over a field $\fie$ with $\chr \fie \notin \{2,3\}$:
\begin{enumerate}[label=\textnormal{(EO-\alph*)}, ref=(EO-\alph*), leftmargin=*]
\item\label{EOa} (\cite[Theorem $1$]{Elduque-Okubo-nx}) There is a unique symmetric bilinear form $\lb \dum \mid \dum \ra$ on $\alg$, the \emph{trace form}, such that $N(x) = \lb x \mid x\cdot x\ra$ for all $x$; it is associative.
\item\label{EOb} (\cite[Proposition $11$]{Elduque-Okubo-nx}) If $0 \neq c \in \alg$ is an idempotent, then $\lb c \mid c \ra = 1$, and on $V = \fie\{c\}^{\perp}$ (orthocomplement with respect to the trace form) the formulas
\begin{align}\label{EOstar}
x \ast y = -2\,c\cdot(x\cdot y) + 2\lb c \mid x\cdot y\ra c, \qquad (x\mid y) = -\lb c \mid x \cdot y\ra ,
\end{align}
define a pseudocomposition algebra, $(x\ast x)\ast x = (x\mid x)x$, for which $\varphi = -2L(c)|_{V}$ is an automorphism with $\varphi^{2} = \id$; so $V = V_{\bar 0}\oplus V_{\bar 1}$ is $\zmodtwo$-graded by the eigenspaces of $\varphi$. By \cite[Theorem $14$]{Elduque-Okubo-nx} the assignment $(\alg, c) \mapsto (V_{\bar0}\oplus V_{\bar1}, \ast)$ is an equivalence between admissible cubic algebras with a distinguished nonzero idempotent and $\zmodtwo$-graded pseudocomposition algebras.
\item\label{EOc} (\cite[Theorem $12$ and Remark $3$ after Theorem $5$]{Elduque-Okubo-nx}) The form of any pseudocomposition algebra $(V, \ast, (\dum\mid\dum))$ is associative, and $\mathbb{J}(V) = \fie 1 \oplus V$ with the product
\begin{align}\label{EOJ}
1\cdot 1 = 1, \qquad 1 \cdot x = x, \qquad x \cdot y = x \ast y + 2(x\mid y)1 ,
\end{align}
is a unital Jordan algebra of generic degree at most $3$ in which $X = \al 1 + x$ satisfies
\begin{align}\label{EOcubic}
X^{\cdot 3} - 3\al X^{\cdot 2} + 3\bigl(\al^{2} - (x\mid x)\bigr)X - \bigl(\al^{3} - 3\al(x\mid x) + 2(x\mid x\ast x)\bigr)1 = 0 .
\end{align}
Its cubic trace form is $t(\al 1 + x, \be 1 + y) = 3\al\be + 6(x\mid y)$, which is the generic trace form when $\dim V \geq 2$; it is nondegenerate if and only if $(\dum\mid\dum)$ is, in which case $\mathbb{J}(V)$ is separable \cite[Theorems $16$ and $17$]{mccrimmon1967generically}.
\end{enumerate}

\begin{theorem}\label{prop:EOhidden}
Suppose $\chr\fie \notdivides 30$. Let $\alg$ be a radial $\infty$-Hsiang algebra with Hsiang constant $\theta$, let $e \in \idem(\alg)$, and let $\balg = \fie\{e\}\oplus\alg_{e}(-\tfrac12)$, which by Theorem \ref{prejordantheorem} is a radial admissible cubic algebra with constant $\theta$, so with norm $N(x) = \theta\lb x, x^{2}\ra$.
\begin{enumerate}[label=$(\arabic*)$, ref=(\arabic*)]
\item\label{EOhidden1} The trace form of $(\balg, N)$ in the sense of \ref{EOa} is $\theta\lb\dum,\dum\ra|_{\balg}$.
\item\label{EOhidden2} Applied to the pair $(\balg, e)$, \ref{EOb} gives $V = \alg_{e}(-\tfrac12)$ with the trivial grading ($\varphi = \id$), and
\begin{align}\label{EOhiddenstar}
x\ast y = x\mlt y = xy + \tfrac12\theta\lb x, y\ra e, \qquad (x\mid y) = \tfrac12\theta\lb x, y \ra, \qquad x, y \in \alg_{e}(-\tfrac12);
\end{align}
that is, the lemma containing \eqref{hpcdefined} is \cite[Proposition $11$]{Elduque-Okubo-nx} for $(\balg, e)$.
\item\label{EOhidden3} The Jordan algebra $\mathbb{J}(\alg_{e}(-\tfrac12))$ of \ref{EOc}, with $1 = e$, is the hidden Jordan algebra $(\balg, \jmlt)$ of Theorem \ref{hiddenjordantheorem}: for $u, v \in \balg$,
\begin{align}\label{EOhiddenJ}
u \cdot v = u\jmlt v = uv + \tfrac32\theta\bigl(\lb u, e\ra v + \lb v, e\ra u - 2\lb uv, e\ra e\bigr),
\end{align}
and \eqref{EOcubic} is the identity \eqref{pseudocubic1}. In particular $(\balg, \jmlt)$ is a unital Jordan algebra of generic degree at most $3$ whose cubic trace form is $3\theta\lb\dum,\dum\ra|_{\balg}$, and $(\balg, \jmlt)$ is separable.
\end{enumerate}
\end{theorem}

\begin{proof}
\ref{EOhidden1}: $\theta\lb\dum,\dum\ra|_{\balg}$ is symmetric, nondegenerate (as $\balg$ is an orthogonal sum of Peirce subspaces), and $\theta\lb x, x^{2}\ra = N(x)$ for $x \in \balg$; since $N(e) = \theta\lb e, e\ra = 1 \neq 0$, the uniqueness in \ref{EOa} applies.

\ref{EOhidden2}: The trace-form orthocomplement of $\fie\{e\}$ in $\balg$ is $\alg_{e}(-\tfrac12)$, on which $\varphi = -2L(e) = \id$. For $x, y \in \alg_{e}(-\tfrac12)$, Table \ref{fusiontable} gives $xy \in \fie\{e\}\oplus\alg_{e}(-\tfrac12)$, with $\fie\{e\}$-component $\theta\lb xy, e\ra e = -\tfrac12\theta\lb x, y\ra e$ because $\lb xy, e\ra = \lb x, ey\ra = -\tfrac12\lb x, y\ra$. Hence $e(xy) = -\tfrac12\bigl(xy + \tfrac12\theta\lb x, y\ra e\bigr) - \tfrac12\theta\lb x,y\ra e$ and, by \eqref{EOstar},
\begin{align}\label{astmlt}
\begin{aligned}
x\ast y &= -2e(xy) + 2\theta\lb e, xy\ra e = \bigl(xy + \tfrac12\theta\lb x,y\ra e\bigr) + \theta\lb x,y\ra e - \theta\lb x, y\ra e = x\mlt y, \\
(x\mid y) &= -\theta\lb e, xy\ra = \tfrac12\theta\lb x, y\ra .
\end{aligned}
\end{align}

\ref{EOhidden3}: By \eqref{EOJ} and \eqref{EOhiddenstar}, for $x, y \in \alg_{e}(-\tfrac12)$, $x\cdot y = x\mlt y + \theta\lb x, y\ra e = xy + \tfrac32\theta\lb x, y\ra e$, while \eqref{hiddenjordandefined} gives $x\jmlt y = xy - 3\theta\lb xy, e\ra e = xy + \tfrac32\theta\lb x, y\ra e$; and $e\jmlt x = ex + \tfrac32\theta\lb e, e\ra x - 3\theta\lb ex, e\ra e = -\tfrac12 x + \tfrac32 x = x = e\cdot x$, $e\jmlt e = e$. This proves \eqref{EOhiddenJ}. For $u = \al e + x$ one has $\theta\lb u, e\ra = \al$, $\theta\lb u, u\ra = \al^{2} + \theta\lb x, x\ra$, and $\theta\lb u, u^{2}\ra = \al^{3} - \tfrac32\al\theta\lb x, x\ra + \theta\lb x, x^{2}\ra$ (using $\lb x^{2}, e\ra = -\tfrac12\lb x, x\ra$ and $\lb x, xe\ra = -\tfrac12\lb x,x\ra$); with $(x\mid x) = \tfrac12\theta\lb x,x\ra$ and $2(x\mid x\ast x) = \theta\lb x, x\mlt x\ra = \theta\lb x, x^{2}\ra$, the coefficients of \eqref{EOcubic} are those of \eqref{pseudocubic1}. The trace form of $\mathbb{J}(V)$ in \ref{EOc} is $3\al\be + 6(x\mid y) = 3\theta\lb \al e + x, \be e + y\ra$, which is nondegenerate, so $(\balg, \jmlt)$ is separable by \ref{EOc}.
\end{proof}

\end{changed}
The cubic identity \eqref{pseudocubicM}, with $\gtr$ the generic trace, holds for any Jordan algebra of generic degree $3$, see \cite{mccrimmon1967generically},  \cite{Petersson-Racine-classification}, \cite{Petersson-Racine-degree3}.

\begin{lemma}
Let $\alg$ be a radial $\infty$-Hsiang algebra with Hsiang constant $\theta \in \fiet$.
Suppose $\chr \fie \notdivides 30$ and let $e \in \idem(\alg)$. If $D$ is a derivation of $\alg$ such that $De = 0$ then $D$ restricts to a derivation of $(\alg_e(-\tfrac12), \mlt)$ and to a derivation of $(\fie\{e\}\oplus \alg_{e}(-\tfrac12), \jmlt)$.
\end{lemma}
\begin{proof}
First it is claimed that $D$ preserves the Peirce decomposition associated with $e$. Suppose $ex = \al x$. Then $\al Dx = D(ex) = (De)x + e(Dx) = e(Dx)$. This proves the claim. Straightforward computations using \eqref{hpcdefined} and \eqref{hiddenjordandefined} show that $D$ is a derivation of $\mlt$ and of $\jmlt$.
\end{proof}

\begin{lemma}\label{jordandegree3lemma}
Suppose $\chr \fie \notdivides 30$. If the radial $\infty$-Hsiang algebra $\alg$ with Hsiang constant $\theta \in \fiet$ contains a nonzero idempotent $e$ satisfying $n_{\shortminus1/2}(e) \geq 2$, then the Jordan algebra $(\fie\{e\} \oplus \alg_{e}(-\tfrac12), \jmlt)$ has degree $3$.
\end{lemma}

\begin{proof}
Theorem \ref{hiddenjordantheorem} shows that $(\fie\{e\} \oplus \alg_{e}(-\tfrac12), \jmlt)$ has degree at most $3$. A unital Jordan algebra of generic degree $1$ is one-dimensional, whereas $\dim(\fie\{e\} \oplus \alg_{e}(-\tfrac12)) = 1 + n_{\shortminus1/2}(e) \geq 3$, so the degree is $2$ or $3$. Suppose that $(\fie\{e\} \oplus \alg_{e}(-\tfrac12), \jmlt)$ has degree $2$. Then there are a linear form $\al$ and a quadratic form $\be$ on $\fie\{e\} \oplus \alg_{e}(-\tfrac12)$ such that $0 = x\jmlt x - \al(x)x + \be(x)e$ for all $x \in \fie\{e\} \oplus \alg_{e}(-\tfrac12)$.
Suppose $x \in \alg_{e}(-\tfrac12)$. Since $x\jmlt x = x^{2} + \tfrac{3}{2}\theta \lb x, x \ra e$ and $x^{2} + \tfrac{1}{2}\theta \lb x, x \ra e  \in \alg_{e}(-\tfrac12)$,
\begin{align}\label{eq:u49}
0 = x\jmlt x - \al(x)x + \be(x)e = (x^{2} + \tfrac{1}{2}\theta \lb x, x \ra e) - \al(x) x + (\be(x) + \theta \lb x, x\ra)e,
\end{align}
so
\begin{align}\label{hjmra}
x^{2} = \al(x)x  - \tfrac{1}{2}\theta \lb x, x \ra e.
\end{align}
Multiplying \eqref{hjmra} by $x$ yields
\begin{align}\label{hjmrb}
x^{3} = \al(x)x^{2} + \tfrac{1}{4}\theta \lb x, x \ra x = \left(\al(x)^{2} + \tfrac{1}{4}\theta \lb x, x \ra\right)x - \tfrac{1}{2}\al(x)\theta \lb x, x\ra e.
\end{align}
On the other hand, substituting \eqref{hjmra} in \eqref{mohcube} yields
\begin{align}\label{hjmrc}
x^{3} = \tfrac{3}{4}\theta \lb x, x\ra x- \tfrac{1}{2}\theta \lb x, x^{2} \ra e = \tfrac{3}{4}\theta \lb x, x\ra x- \tfrac{1}{2}\al(x)\theta \lb x, x\ra e.
\end{align}
Subtracting \eqref{hjmrc} from \eqref{hjmrb} yields $\al(x)^{2}x = \tfrac{1}{2}\theta \lb x, x \ra x$ for all $x \in\alg_{e}(-\tfrac12)$. Hence $\al(x)^{2} = \tfrac12\theta\lb x, x\ra$ for every nonzero $x$, and so for every $x \in \alg_{e}(-\tfrac12)$, and polarizing yields
\begin{align}\label{hjmre}
\al(x)\al(y) = \tfrac{1}{2}\theta \lb x, y \ra \qquad\text{for all}\,\, x, y \in \alg_{e}(-\tfrac12).
\end{align}
The left side of \eqref{hjmre} is a bilinear form of rank at most one, whereas the right side is nondegenerate on $\alg_{e}(-\tfrac12)$, because distinct Peirce subspaces are orthogonal. Hence $n_{\shortminus1/2}(e) \leq 1$, contradicting the hypothesis.
\end{proof}

\subsection{\texorpdfstring{$\infty$}{infinity}-Hsiang algebras from Jordan algebras of generic degree \texorpdfstring{$3$}{3}}

It is natural to ask if a given Jordan algebra $\jalg$ of generic degree $3$, which satisfies \eqref{pseudocubicM} with its generic trace, can be realized as the hidden Jordan algebra of a radial $\infty$-Hsiang algebra $\alg$. Theorem~\ref{th:Jordan} shows that this is so. The product \eqref{newmult} is the polarization of the adjugate map $x \mapsto x^{\#}$ of $\jalg$, so that, for $\jalg$ simple, $(\jalg, \star)$ is the admissible cubic algebra \ref{EO5} of Theorem \ref{thm:EOclass} \cite[Corollary $8$]{Elduque-Okubo-nx}. What Theorem \ref{th:Jordan} adds is that $(\jalg, \star)$ is radial $\infty$-Hsiang, the description of its idempotents and the identification of $(\jalg, \jmlt)$ with its hidden Jordan algebra.

The symmetric bilinear form $\scalh{x}{y}:=\gtr(x\jmlt y)$ determined by the generic trace form $\gtr:\jalg\to \fie$ of a Jordan algebra is invariant, meaning $\scalh{x\jmlt y}{z}=\scalh{x}{y\jmlt z}$ holds for all $x,y,z\in \jalg$. By the invariance of $\scalh{}{}$, the radical $\jalg^\perp:=\{x\in \jalg:\gtr(x\jmlt y)=0 \text{ for all }y\in \jalg\}$ of $\scalh{\dum}{\dum}$ is an ideal of $(\jalg,\jmlt)$.

\begin{theorem}\label{th:Jordan}
Suppose $\chr \fie \notdivides 6$.
Let $(\jalg,\jmlt)$ be a unital Jordan $\fie$-algebra of generic degree $3$ with unit $e$ and generic trace $\gtr$, so that the cubic identity \eqref{pseudocubicM} holds. Define a multiplication $\star$ on $\jalg$ by
\begin{align}\label{newmult}
x\star y=x\jmlt y-\tfrac12\gtr(x) y-\tfrac12\gtr(y) x+\tfrac12(\gtr(x)\gtr(y)-\gtr(x\jmlt y))e.
\end{align}
Then $\jalg^\perp$ is an ideal of $(\jalg,\star)$ and the factor algebra $(\jalg/\jalg^\perp, \ast,\scalh{\dum}{\dum})$ is a radial $\infty$-Hsiang algebra with Hsiang constant $\theta=\tfrac13 = \gtr(e)^{-1}$, where $\gtr$ and $\scalh{\dum}{\dum}$ also denote the induced trace and bilinear form on the quotient.

If, moreover, $\jalg^\perp=0$, then:
\begin{enumerate}[label=$(\arabic*)$, ref=(\arabic*)]
\item \label{item:idem}
Any idempotent $c$ in $(\jalg, \ast,\scalh{\dum}{\dum})$ is either the unit $e$ of $(\jalg,\jmlt)$, or has the form $c=2v-e$, where $v$ is a nonunital idempotent in  $(\jalg,\jmlt)$ such that $\gtr(v)=1$.
\item \label{item:Peirce}
The Peirce subspaces $\jalg_e(-1)$ and $\jalg_e(\tfrac12)$ of $(\jalg, \ast,\scalh{\dum}{\dum})$ are trivial and $\jalg_e(-\tfrac12)$ is the orthocomplement $e^\perp$. The hidden Jordan algebra on $\fie \{e\}\oplus e^\perp$ is isomorphic to $(\jalg,\jmlt)$.
\item \label{item:admiss}
$(\jalg, \ast,\scalh{\dum}{\dum})$ is an admissible cubic algebra.
\end{enumerate}
\end{theorem}

\begin{proof}
Since $\scalh{x\star y}{z}=\gtr((x\star y)\jmlt z)$, by \eqref{newmult},
\begin{align}\label{generictr1}
\begin{aligned}
\scalh{x\star y}{z}&=
\gtr((x\jmlt y)\jmlt z)
-\tfrac12 \bigl(\gtr(x)\gtr(y\jmlt z)
+ \gtr(y)\gtr(x\jmlt z)\\
&\quad +\gtr(x\jmlt y)\gtr(z)
-\gtr(x)\gtr(y)\gtr(z)\bigr)=\scalh{x}{y \star z},
\end{aligned}
\end{align}
which shows the invariance of $\scalh{}{}$ with respect to $\star$.
For $x \in \jalg^{\perp}$, $\gtr(x) = \gtr(x\bullet e) = 0$, so, for $y \in \jalg$, $x\star y=x\jmlt y-\tfrac12\gtr(y)x$ and hence $\gtr(x\star y) = \gtr(x\jmlt y) = 0$, the last equality because $x \in \jalg^{\perp}$. This shows $\jalg^\perp$ is an ideal of $(\jalg,\star)$. It follows that $\scalh{\dum}{\dum}$ to a nondegenerate invariant bilinear form $\jalg/\jalg^\perp$ invariant with respect to the product induced by $\star$, also denoted by $\star$.

Next it is shown that the factor algebra $(\jalg/\jalg^\perp, \ast,\scalh{\dum}{\dum})$ is a radial $\infty$-Hsiang algebra with Hsiang constant $\theta=\tfrac13 = \gtr(e)^{-1}$.
By factoring out $\jalg^\perp$, we can assume without loss of generality below that $\jalg^\perp=0$. We have
\begin{align}\label{newmultx2}
x_2:=x\star x=x^{\jmlt2}-tx+se,
\end{align}
where $t=\gtr(x)$, $r=\gtr(x^{\jmlt2})=\scalh{x}{x}$ and $s=\tfrac12(t^2-r)$. We have from \eqref{newmultx2} and \eqref{pseudocubicM}
\begin{align}\label{norm}
\begin{aligned}
&\gtr(x_2)=r-t^2+3s=s,\\
&\scalh{x\star x}{x}=\gtr(x\jmlt x_2)=\gtr(x^{\jmlt3}-tx^{\jmlt2}+sx)=\gtr(ne)=3n,
\end{aligned}
\end{align}
where
\begin{align}\label{nndef}
n=n(x)=\tfrac16(\gtr(x)^3-3\gtr(x^{\jmlt 2})\gtr(x)+2\gtr(x^{\jmlt 3}))
\end{align}
is the generic norm in $\jalg$. For the further convenience we rewrite \eqref{pseudocubicM} as
\begin{align}\label{Hamilt}
x^{\jmlt3}-tx^{\jmlt2}+sx-ne=0.
\end{align}
Using  \eqref{newmult} and \eqref{Hamilt}, we obtain
\begin{align}
\begin{aligned}
\label{newmult1}
x^{\star3}&=x\jmlt x_2-\tfrac12(\gtr(x) x_2+\gtr(x_2) x)+\tfrac12(\gtr(x)\gtr(x_2)-\gtr(x\jmlt x_2))e\\
&=x^{\jmlt3}-tx^{\jmlt2}+sx-\tfrac12 t(x^{\jmlt2}-tx+se)-\tfrac12 sx+\tfrac12(ts-3n)e\\
&=ne-\tfrac12 t(x^{\jmlt2}-tx+se)-\tfrac12 sx+\tfrac12(ts-3n)e\\
&=-\tfrac12 (t x^{\jmlt2}-(r+s)x+ne)\\
&=-\tfrac12 (x^{\jmlt3}-rx)=-\tfrac12 (x^{\jmlt2}-re)\jmlt x,
\end{aligned}
\end{align}
Pairing the latter with \eqref{newmultx2} yields by virtue of \eqref{Hamilt} and the second relation in \eqref{norm}
\begin{align}
\begin{aligned}
\label{newmult2}
\scalh{x^{\star3}}{x^{\star2}}&=
-\tfrac12 \scalh{(x^{\jmlt2}-re)\jmlt x}{x^{\jmlt2}-tx+se}
=-\tfrac12 \scalh{x^{\jmlt2}-re}{(x^{\jmlt2}-tx+se)\jmlt x}\\
&=-\tfrac12 \scalh{x^{\jmlt2}-re}{ne}=rn=\tfrac13 \scalh{x\star x}{x}\scalh{x}{x}.
\end{aligned}
\end{align}
The latter implies that $(\jalg,\star)$ is a radial $\infty$-Hsiang algebra with $\theta=\tfrac13$.

Suppose $c\in \idem(\jalg,\star)$. Then
$\scalh{c}{c}=\gtr(c\jmlt c)=1/\theta=3$. Also by \eqref{newmultx2}:
\begin{align}\label{cidemp}
c\jmlt c-\gtr(c)c+se=c,
\end{align}
where $s=\tfrac12(\gtr(c)^2-\gtr(c\jmlt c))=
\tfrac12(\gtr(c)^2-3)$. Tracing \eqref{cidemp} yields $3-\gtr(c)^2+3s=\gtr(c)$, implying $\gtr(c)\in\{-1,3\}$.
If $\gtr(c)=3$ then $s=3$, hence \eqref{cidemp} yields $c^{\jmlt2}=4c-3e$. Hence  $\gtr(c^{\jmlt3})=\gtr(4c^{\jmlt2}-3c)=3$ and therefore from \eqref{nndef}: $n(c)=1$, and  \eqref{Hamilt} yields $c^{\jmlt3}=3c^{\jmlt2}-3c+e=9c-8e$. On the other hand, $c^{\jmlt3}=4c^{\jmlt2}-3c=13c-12e$. Equating the obtained identities yields $c=e$. In the second case, $\gtr(c)=-1$ we have $s=-1$, thus \eqref{cidemp}  becomes $c^{\jmlt2}=e$, hence $(e+c)^{\jmlt2}=2(e+c)$, therefore $v:=\tfrac12(e+c)$ is an idempotent in $(\jalg,\jmlt)$ with $\gtr(v)=1$. In the converse direction, if $v$ is an idempotent in $(\jalg,\jmlt)$ with $\gtr(v)=1$ then $c=2v-e$ satisfies \eqref{cidemp} and $\gtr(c)=-1$, thus implying Claim \ref{item:idem}.

Consider the first case in more detail. We have $e^\perp=\{x\in \jalg: \gtr(x)=0\}$. We obtain from \eqref{newmult} for any $x\in e^\perp$ that $e\star x=-\tfrac12x$, thus $e^\perp=\jalg_e(-\tfrac12)$. Then the vector space of the hidden Jordan algebra $\fie \{e\}\oplus e^\perp$ coincides with $\jalg$. Define by $\hat{\jmlt}$ the multiplication in \eqref{hiddenjordandefined}. With $\theta=\tfrac13$ we have for any $x,y\in\jalg$:
\begin{align}\label{eq:u50}
\begin{aligned}
x\hat{\jmlt} y&=x\star y+\tfrac12\scalh{x}{e}y+\tfrac12\scalh{y}{e}x-\scalh{x\star y}{e}e=x\jmlt y+\tfrac12(\gtr(x)\gtr(y)-\gtr(x\jmlt y)-2\scalh{x\star y}{e})e\\
&=x\jmlt y.
\end{aligned}
\end{align}
This implies Claim \ref{item:Peirce}. Since $\jalg=\fie \oplus \jalg_e(-\tfrac12)$, applying Theorem~\ref{prejordantheorem} and \eqref{mohelduqueokubo} we conclude that $(x\star x)\star (x\star x)=\tfrac13\scalh{x}{x\star x}x=n(x)x$ holds for any $x\in \jalg$, hence Claim~\ref{item:admiss} follows.
\end{proof}

\subsection{Idempotents in
\texorpdfstring{$(\alg_{e}(-\tfrac12), \mlt)$}{1} and
\texorpdfstring{
$(\fie\{e\}\oplus \alg_{e}(-\tfrac12),\jmlt)$}{1}}

\begin{lemma}\label{mhszlemma}
Suppose $\chr \fie \notdivides 30$. Let $\alg$ be a radial $\infty$-Hsiang $\fie$-algebra with Hsiang constant $\theta$. Let $e \in \idem(\alg)$. For nonzero $x \in \alg_{e}(-\tfrac12)$ the following are equivalent:
\begin{enumerate}[label=$(\mathrm{N}\arabic*)$]
\item \label{Nil-1}
$\tfrac{1}{3}(2x-e)$ is idempotent in $\alg$.
\item \label{Nil-2}
$x + e$ is $2$-nilpotent in $\alg$.
\item \label{Nil-3}
$x$ is an idempotent for the pseudocomposition product $\mlt$ of \eqref{hpcdefined}.
\item\label{Nil-4}
$\tfrac13(x+e)$ is an idempotent for the Jordan product $\jmlt$ of \eqref{hiddenjordandefined}.
\end{enumerate}
In this case, $\theta \lb x, x \ra = 2$ and $\theta \lb x + e , x + e\ra = 3$. In particular, the $2$-nilpotent $x + e$ is anisotropic and the span of $e$ and $x$ is a subalgebra isomorphic with the algebra $\salg_{\shortminus1/2}(\fie)$ of Lemma \ref{2dacmlemma}.
\end{lemma}

\begin{proof}
Suppose $x \in \alg_{e}(-\tfrac{1}{2})$. Then
\begin{align}\label{eq:u51}
(-\tfrac{1}{3}e + \tfrac{2}{3}x)^{2} - (-\tfrac{1}{3}e + \tfrac{2}{3}x) = \tfrac{4}{9}(x^{2} - x + e) = \tfrac{4}{9}(x + e)^{2}
\end{align}
which shows the equivalence of \ref{Nil-1} and \ref{Nil-2}. If there holds \ref{Nil-1}, then, by Corollary \ref{anisotropicelementcorollary},
\begin{align}\label{eq:u52}
\tfrac{8}{9} = \theta \lb -\tfrac{1}{3}e + \tfrac{2}{3}x, -\tfrac{1}{3}e + \tfrac{2}{3}x \ra - \tfrac{1}{9}\theta\lb e, e \ra = \tfrac{4}{9}\theta \lb x, x\ra,
\end{align}
so $\theta \lb x, x \ra = 2$ and $x\mlt x = x + (\tfrac{1}{2}\theta \lb x, x \ra - 1)e = x$. This shows that \ref{Nil-2} implies \ref{Nil-3}.
By \eqref{mohelduqueokubo}, if $(x + e)^{2} = \om e$ for some $\om \in \fie$ then
\begin{align}\label{xeome}
\begin{aligned}
0 & = (\om e)^{2} - ((x+e)^{2})^{2} = \om^{2} e - \theta \lb x+e, \om e\ra (x +e) = \om x + \om(1-\om)e,
\end{aligned}
\end{align}
which implies $\om = 0$, because $x \neq 0$.
If $x \in \alg_{e}(-\tfrac12)$ satisfies $x\mlt x = x$ then $x = x^{2} + \tfrac{1}{2}\theta \lb x, x \ra e$ so $(x+e)^{2} = x^{2} + 2ex + e = (1 - \tfrac{1}{2}\theta \lb x, x \ra )e$ and by \eqref{xeome} this implies $\theta \lb x, x \ra = 2$ and consequently $(x+e)^{2} = 0$. This shows that \ref{Nil-3} implies \ref{Nil-2}. The preceding shows that when there hold \ref{Nil-1}-\ref{Nil-3} then $\theta \lb x, x \ra = 2$ and $\theta \lb x + e , x + e\ra = 3$. Taking $u = x + e = v$ in \eqref{hiddenjordandefined} yields
\begin{align}\label{xejmlt}
(x+e)\jmlt (x+e) - 3(x+e) = (x+e)^{2} + \tfrac{3}{2}(\theta \lb x, x \ra -2)e.
\end{align}
From \eqref{xejmlt} it is immediate that \ref{Nil-2} implies \ref{Nil-4}. If there holds \ref{Nil-4}, then by \eqref{xejmlt}, $(x+e)^{2} = \tfrac{3}{2}(2 - \theta \lb x, x \ra)e$, so by \eqref{xeome}, $\theta \lb x, x \ra = 2$ and consequently $(x+e)^{2} = 0$. This shows that \ref{Nil-4} implies \ref{Nil-2}.
The idempotents $e_{1} = e$ and $e_{2} = -\tfrac{1}{3}e + \tfrac{2}{3}x$ in $\alg$ satisfy $e_{1}e_{2} = -\tfrac{1}{3}(e + x) = - \tfrac{1}{2}(e_{1} + e_{2})$ so generate a subalgebra isomorphic with the algebra $\salg_{\shortminus1/2}(\fie)$ of Lemma \ref{2dacmlemma}.
\end{proof}

\begin{corollary}\label{nilpotentjordanidempotentcorollary}
Suppose $\chr \fie \notdivides 30$. If the radial $\infty$-Hsiang $\fie$-algebra $\alg$ contains $e \in \idem(\alg)$, then there is an anisotropic $2$-nilpotent in $\fie\{e\}\oplus \alg_{e}(-\tfrac{1}{2})$ if and only if there is an idempotent distinct from $0$ and $e$ in the Jordan algebra $( \fie\{e\}\oplus \alg_{e}(-\tfrac{1}{2}), \jmlt)$.
\end{corollary}
\begin{proof}
Suppose $w = ae + x$, with $a \in \fie$ and $x \in \alg_{e}(-\tfrac12)$, is an anisotropic $2$-nilpotent. Then $x \neq 0$, because a nonzero multiple of $e$ is not $2$-nilpotent. If $a = 0$, then $x^{2} = 0$, so $0 = \lb x^{2}, e\ra = \lb x, ex\ra = -\tfrac12\lb x, x\ra$, contradicting the anisotropy of $w = x$. Hence $a \neq 0$, and $e + a^{-1}x$ is a $2$-nilpotent. By Lemma \ref{mhszlemma}, $\tfrac13(e + a^{-1}x)$ is an idempotent for $\jmlt$, and it is distinct from $0$ and $e$ because $x \neq 0$. Conversely, let $c$ be an idempotent of $( \fie\{e\}\oplus \alg_{e}(-\tfrac{1}{2}), \jmlt)$ distinct from $0$ and $e$. Then $n_{\shortminus1/2}(e) \geq 1$, and, by Lemma \ref{lem:absolut}, one of $c$ and $e - c$, call it $d$, satisfies $d^{2} = 0$ and $3\theta\lb d, e\ra = 1$. Hence $3d = e + y$ for some $y \in \alg_{e}(-\tfrac12)$, and $y \neq 0$ because $e$ is not $2$-nilpotent. By Lemma \ref{mhszlemma}, $e + y$ is an anisotropic $2$-nilpotent.
\end{proof}

\begin{corollary}\label{nm12anisotropicsquarezerolemma}
Suppose $\chr \fie \notdivides 30$. If a radial $\infty$-Hsiang $\fie$-algebra $\alg$ contains a nonzero idempotent $e$ with $n_{\shortminus1/2}(e) \geq 1$ then there is a finite field extension $\fiel$ of $\fie$ such that in the scalar extension $\bar{\alg} = \alg\tensor_{\fie}\fiel$ there is an anisotropic $2$-nilpotent contained in $\fiel\{e\}\oplus \bar{\alg}_{e}(-\tfrac{1}{2})$.
\end{corollary}

\begin{proof}
By \cite[Lemma $(1.14)$]{Rohrl-Walcher}, if $\chr \fie \!\notdivides\! 6$, given a pseudocomposition $\fie$-algebra there is a finite field extension $\fiel$ of $\fie$ such that the scalar extension of the algebra over $\fiel$ contains a nonzero idempotent. Because $(\alg_{e}(-\tfrac12), \mlt)$ is pseudocomposition, there is a finite field extension $\fiel/\fie$ such that $\alg_{e}(-\tfrac12)\tensor_{\fie}\fiel$ contains a nonzero element $\bar{x}$ satisfying $\bar{x}\mlt \bar{x} = \bar{x}$ for the extension over $\fiel$ of $\mlt$ (which is also denoted $\mlt$).
On the other hand, $e$ is an idempotent of the extended $\infty$-Hsiang algebra $\bar{\alg} = \alg\tensor_{\fie}\fiel$ and $\bar{x} \in \alg_{e}(-\tfrac12)\tensor_{\fie}\fiel\subset\bar{\alg}_{e}(-\tfrac{1}{2})$. By Lemma \ref{mhszlemma}, $\bar{w} = \bar{x} + e$ satisfies $\bar{w}^{2} = 0$ and $\theta\lb \bar{w}, \bar{w} \ra = 3$. Consequently any nonzero element of $\fiel\{\bar{w}\}$ is an anisotropic $2$-nilpotent in $\bar{\alg}$.
\end{proof}

\begin{lemma}
Suppose $\chr \fie \notdivides 30$ and $\fie$ is quadratically closed. If a radial $\infty$-Hsiang algebra $\alg$ contains a nonzero idempotent and an anisotropic $2$-nilpotent $w$,
then it contains a nonzero idempotent $e$ such that $n_{\shortminus1/2}(e) \geq 1$.
\end{lemma}

\begin{proof}
By Lemma \ref{szerolemma} and the fact that $\fie$ is quadratically closed there is $\al \in \fiet$ such that $L(w)^{3} - \al^{2}L(w) = 0$ where $\al^{2} = \tfrac{3}{4}\theta \lb w, w \ra$. Were $L(w)$ identically zero, then for any nonzero idempotent $c$, $cw =0$, contradicting that, by the Peirce decomposition, $\ker L(c) = \{0\}$. Since $L(w)^{3} = \al^{2}L(w)$ and $\al \neq 0$, the operator $L(w)$ is diagonalizable with eigenvalues in $\{0, \al, -\al\}$, and, replacing $\al$ by $-\al$ if necessary, it may be assumed that $\alg_{w}(\al) \neq \{0\}$. By the invariance of the metric, distinct eigenspaces of $L(w)$ are orthogonal, so the metric is nondegenerate on $\alg_{w}(\al)$ and there is an anisotropic $x \in \alg_{w}(\al)$. By \eqref{2nmalal}, $\lb w, w \ra x^{2} = \al \lb x, x \ra w$ so, for $e = \tfrac{1}{2\al}w + px$ there holds $e^{2}- e = \left(\tfrac{\al p^{2}\lb x, x\ra}{\lb w, w \ra} - \tfrac{1}{2\al}\right)w$. Choosing $p$ such that
$
p^{2} = \frac{\lb w, w \ra}{2\al^{2} \lb x, x\ra} = \frac{2}{3\theta \lb x,x \ra}
$
yields a nonzero idempotent $e$. It is straightforward to check that in this case $\tfrac{1}{\al}w - px \in \alg_{e}(-\tfrac12)$.
\end{proof}

\begin{lemma}\label{lem:beta}
Suppose $\chr \fie \notdivides 30$. Let $\alg$ be a radial $\infty$-Hsiang algebra and let $e\in\idem(\alg)$ satisfy $n_{\shortminus1/2}(e) \ge 1$. If a nonzero $u\in \alg_e(-\tfrac12)$ satisfies $u^2=\alpha e+\beta u$, then $-\alpha=\beta^2=\tfrac12\theta\scalh{u}{u}$. In this case $\be e+ u$ is a $2$-nilpotent and, if $u^{2} \neq 0$, then $-\tfrac{1}{3}e + \tfrac{2}{3\be}u$ is an idempotent.
\end{lemma}

\begin{proof}
Because $\lb u, e\ra = 0$, there holds $\al =\al\theta \lb e, e\ra = \theta \lb e, u^{2}\ra = -\tfrac12\theta\lb u, u\ra$, so $u^{2} = -\tfrac12\theta\lb u, u \ra e + \be u$. By \eqref{mohcube} of Theorem \ref{prejordantheorem},
\begin{align}\label{eq:u53}
\begin{aligned}
-\tfrac{1}{2}\be \theta \lb u, u \ra e &+ \tfrac{3}{4}\theta \lb u, u \ra u = -\tfrac{1}{2}\theta \lb u, u^{2}\ra e + \tfrac{3}{4}\theta \lb u, u \ra u = u^{3} = u(-\tfrac12\theta\lb u, u \ra e + \be u)\\
&  = \tfrac{1}{4}\theta \lb u, u \ra u + \be(-\tfrac12\theta\lb u, u \ra e + \be u) = - \tfrac{1}{2}\be \theta \lb u, u \ra e + \left(\be^{2} + \tfrac{1}{4}\theta \lb u, u \ra\right)u,
\end{aligned}
\end{align}
from which there follows $\be^{2} =\tfrac{1}{2}\theta \lb u, u\ra$. The final claims follow straightforwardly.
\end{proof}

\begin{lemma}\label{2dnotsimplelemma}
Suppose $\chr \fie \notdivides 30$. If a radial $\infty$-Hsiang algebra $\alg$ with Hsiang constant $\theta \in \fiet$ contains a nonzero idempotent $e$ satisfying $n_{\shortminus1/2}(e) = 1$, then the $2$-dimensional Jordan algebra $(\fie\{e\} \oplus \alg_{e}(-\tfrac12), \jmlt)$ is isomorphic with the direct product $\fie\times \fie$ of two copies of the field $\fie$; in particular, it is not simple.
\end{lemma}

\begin{proof}
Let $u$ span $\alg_{e}(-\tfrac12)$. By Corollary \ref{inftyhidemcorollary}, $u$ is anisotropic. By the fusion rules, $u^{2} \in \fie\{e\}\oplus \alg_{e}(-\tfrac12)$, so $u \in \fie\{e, u\}$. By Lemma \ref{lem:beta}, $u^2=\alpha e+\beta u$ with $-\alpha=\beta^2=\tfrac12\theta\scalh{u}{u} \neq 0$. By construction $e$ is a unit for $\jmlt$ and by \eqref{hiddenjordandefined},
\begin{align}\label{eq:u54}
u\jmlt u & = u^{2} - 3\theta \lb u^{2}, e \ra e = \theta\lb u, u \ra e + \be u = 2\be^{2}e + \be u,
\end{align}
from which it follows that $\tfrac{1}{3} e + \tfrac{1}{3\be}u$ and $\tfrac{2}{3}e - \tfrac{1}{3\be}u$ are orthogonal $\jmlt$-idempotents summing to the $\jmlt$-unit $e$, which suffices to prove the claim.
\end{proof}

\begin{lemma}\label{lem:absprim}
Suppose $\chr \fie \notdivides 30$. Let $\alg$ be a radial $\infty$-Hsiang algebra and let $e\in\idem(\alg)$ satisfy $n_{\shortminus1/2}(e) \ge 1$. Suppose $u\in \alg_e(-\tfrac12)$ satisfies $u^2=\beta u-\beta^2 e$, where necessarily $\beta^2=\tfrac12\theta\scalh{u}{u}$. If $\beta\ne0$ then $c:=\tfrac13(e+\tfrac{1}{\beta}u)$ is an absolutely primitive idempotent in the hidden Jordan algebra $\balg:=(\fie\{e\} \oplus \alg_{e}(-\tfrac12), \jmlt)$, i.e. $\dim\balg_c(1)=1$.
\end{lemma}

\begin{proof}
By the made assumptions,
$c^2=\tfrac19(e+\tfrac{2}{\beta}eu+\tfrac{1}{\beta^{2}}u^{2})=\tfrac19(e-\tfrac1\beta u+\tfrac1\beta u-e)=0$ and $\scalh{c}{e}=\tfrac1{3\theta}$, hence \eqref{hiddenjordandefined} yields $c\jmlt c=c$, therefore $c$ is an idempotent in $\balg$. Since $c\jmlt e=c$, the linear span $\fie\{e,c\}$ is an $L_{\jmlt}(c)$-invariant subspace of $\balg$ with simple eigenvalues 0 and 1. Therefore its orthocomplement
\begin{align}\label{valgdef}
\valg(u):=(\fie\{e,c\})^\perp\cap \balg =\fie\{u\}^\perp\cap \alg_e(-\tfrac12)
\end{align}
is an $L_{\jmlt}(c)$-invariant, and therefore also an $L(u)$-invariant, subspace. Substituting $x=u$ in \eqref{erh3}, readily yields on $\valg(u)$:
\begin{align}\label{valgident1}
4L(u)^3+4\beta L(u)^2-3\beta^2 L(u)-2\beta^2(L(u)L(e)+L(e)L(u))-2\beta^3\id_{\valg(u)}-2\beta^3L(e)=0,
\end{align}
and since $L(e)=-\tfrac12\id_{\valg(u)}$ on $\valg(u)\subset \alg_e(-\tfrac12)$ we obtain
\begin{align}\label{valgident2}
4L(u)^3+4\beta L(u)^2-\beta^2 L(u)-\beta^3\id_{\valg(u)}
=0 \qquad \text{on $\valg(u)$.}
\end{align}
Since $4t^{3} + 4t^{2} - t - 1 = (4t^{2} - 1)(t + 1)$, this shows that the possible eigenvalues of $\beta^{-1} L(u)$ on $\valg(u)$ are $-1$, $-\tfrac12$ and $\tfrac12$. Now assume that $\lambda$ is an eigenvalue of $L_{\jmlt}(c)$ on $\valg(u)$. Then there exists a nonzero $x\in \valg(u)\subset\alg_e(-\tfrac12)$ such that $\lambda x=c\jmlt x$. Since $\theta\lb c, e\ra = \tfrac13$, $\lb x, e\ra = 0$ and $\lb cx, e\ra = \lb x, ce\ra = 0$, by virtue of \eqref{hiddenjordandefined}
\begin{align}\label{eq626}
\lambda x&=
cx + \tfrac{1}{2} x=\tfrac{1}{3\beta} ux-\tfrac16 x + \tfrac{1}{2} x,\quad\text{so that}\quad
\beta^{-1} L(u)x=(3\lambda-1)x.
\end{align}
It follows from the above observations and from the fact that the only eigenvalues of an idempotent in a Jordan algebra are $0,\tfrac12$ and $1$, that it must be $3\lambda-1\in \{-1, \tfrac12,2\}\cap \{-1, -\tfrac12,\tfrac12\}=\{-1, \tfrac12\}$. This implies, in particular, that the eigenvalue $\lambda=1$ of $L_{\jmlt}(c)$ cannot occur on $\valg(u)$, hence $\dim\balg_c(1)=1$ and the claim of the lemma follows.
\end{proof}

\begin{lemma}\label{lem:absolut}
Suppose $\chr \fie \notdivides 30$. Let $\alg$ be a radial $\infty$-Hsiang algebra and let $e\in\idem(\alg)$ satisfy $n_{\shortminus1/2}(e) \ge 1$. For any nonunital idempotent $c$ (i.e. $c\ne0$ and $c\ne e$) of the hidden Jordan algebra $\balg:=(\fie\{e\} \oplus \alg_{e}(-\tfrac12), \jmlt)$ either $c$ or $e-c$ is a $2$-nilpotent in $\alg$. In particular, $3\theta\scalh{c}{e}\in \{1,2\}$ and $3\theta\scalh{c}{e}=1$ if and only if $c^2=0$.
\end{lemma}

\begin{proof}
We have from \eqref{hiddenjordandefined} $c=c\jmlt c=c^2+3\theta \scalh{c}{e}c-3\theta\scalh{c^2}{e}e$, hence
\begin{align}\label{ccee}
c^2=(1-3p)c+qe,\qquad \text{ where $p=\theta \scalh{c}{e}$ and $q=3\theta \scalh{c^2}{e}$}
\end{align}
We have
\begin{align}\label{ccee1}
c=\theta\scalh{c}{e}e+x=pe+x, \qquad \text{where $x\in \alg_e(-\tfrac12)$,}
\end{align}
hence \eqref{ccee} yields $x^2=(1-2p)x-(4p^2-p-q)e$. Then by Lemma~\ref{lem:beta}, $4p^2-p-q=(1-2p)^2$ implying $1-3p=-q$.
By \eqref{mohez1} $ce=\tfrac32\theta\scalh{c}{e}e-\tfrac12c=\tfrac32pe-\tfrac12c$, hence \eqref{ccee} yields $q=3\theta \scalh{c^2}{e}=3\theta(1-3p)\scalh{c}{e}+3\theta q\scalh{e}{e}=3p(1-3p)+3q$, thus $3p(1-3p)=-2q=2(1-3p)$, implying $(3p-1)(3p-2)=0$. If $3p=1$ then $q=0$ and \eqref{ccee} yields $c^2=0$. Suppose that $3p=2$. Since $e$ is the unit in $\balg$, $\bar c:=e-c$ is also an idempotent in $\balg$ and the corresponding parameters $3\bar p=3\theta\scalh{\bar c}{e}=3-3p=1$, hence by the above $\bar c^2=0$, this proves the lemma.
\end{proof}

Lemma~\ref{2dnotsimplelemma} asserts that if a radial $\infty$-Hsiang algebra $\alg$ contains a nonzero idempotent $e$ satisfying $n_{\shortminus1/2}(e) = 1$, then the $2$-dimensional hidden Jordan algebra  is not simple. Lemma~\ref{lem:Jordan-reducible} below extends this result on the general case $n_{\shortminus1/2}(e) \ge 2$.

\begin{lemma}[Reducibility criterion]
\label{lem:Jordan-reducible}
Suppose $\chr \fie \notdivides 30$. Let $\alg$ be a radial $\infty$-Hsiang algebra and let $e\in\idem(\alg)$ satisfy $n_{\shortminus1/2}(e) \ge 2$. The hidden Jordan algebra $\balg:=(\fie\{e\} \oplus \alg_{e}(-\tfrac12), \jmlt)$ is reducible if and only if there exists $u\in \alg_e(-\tfrac12)$ such that $u^2=u-e$, $\theta\scalh{u}{u}=2$ and $ux=-x$ for any $x\in \alg_{e}(-\tfrac12)$ with $\scalh{x}{u}=0$. Equivalently,  $\balg$ is simple if and only if for any $u\in \alg_e(-\tfrac12)$ such that $u^2=u-e$ there exists $0\ne x\in \alg_{e}(-\tfrac12)$ and $\scalh{x}{u}=0$ such that $ux=\tfrac12 x$.
\end{lemma}

\begin{proof}
Recall that the reducibility of a Jordan algebra $A$ is equivalent to the existence of a nontrivial (distinct from zero and the unit) idempotent $c$ having the property that the Peirce subspace  $A_e(\tfrac12)=0$. Suppose that $\balg:=(\fie\{e\} \oplus \alg_{e}(-\tfrac12), \jmlt)$ is reducible, then there exists a nonunital idempotent $c\in \idem(\balg)$ such that the eigen subspace $\balg_c(\tfrac12)$ is trivial. Since the same property holds for $\bar c=e-c$ (because $\balg_c(\tfrac12)=\balg_{\bar c}(\tfrac12)$), therefore by Lemma~\ref{lem:absolut} we can assume without loss of generality that $c^2=0$. In that case, $3\theta\scalh{c}{e}=1$ and \eqref{ccee1} yields $c=\tfrac13(e+u)$, where $u\in \alg_e(-\tfrac12)$. Then $c^2=0$ implies that $u^2=u-e$, and by Lemma~\ref{lem:absprim}, $c$ is an absolutely primitive idempotent. It follows that $\balg_c(1)=\fie\{c\}$, $\balg_c(\tfrac12)=0$ and therefore $\balg_c(0)=\fie\{u\}^\perp\cap \alg_e(-\tfrac12)=\valg(u)$ as in \eqref{valgdef}. In the notation of Lemma~\ref{lem:absprim}, $\beta=1$ so that \eqref{valgident1} and \eqref{eq626} imply that $L(u)=-\id_{\valg(u)}$ on $\valg_c(0)$. This easily implies the desired claims.
\end{proof}

Suppose that $\alg$ be a radial $\infty$-Hsiang algebra and $u\in \alg_e(-\tfrac12)$ such that $u^2=u-e$. Suppose that the corresponding  hidden Jordan algebra $\balg$ is reducible. Denote by $c=\tfrac13(e+u)$ and $\bar c=e-c$ the mutually orthogonal idempotents in $\balg$. It follows that
\begin{align}\label{cbarc}
\begin{aligned}
c^2&=0, && \bar c^2=c, &&c\bar{c}=\tfrac12 \bar{c},\\
cx&=-\tfrac12 x, &&\bar{c}x=0, && xy=-\tfrac32\theta \scalh{x}{y}c,
\end{aligned}
\end{align}
for any $x,y\in \valg$. This yields the  multiplication rules in Table~\ref{tab:valg}.

\begin{table}
\renewcommand*{\arraystretch}{2}
\begin{tabular}{c||c|c|c}
& $\fie\{c\}$ & $\fie\{\bar c\}$ & $\valg$\\
\hline\hline
$\fie\{c\}$  &  $0$ & $\fie\{\bar c\}$ & $\valg$ \\
\hline
$\fie\{\bar c\}$  &$\fie\{\bar c\}$ & $\fie\{c\}$ & $0$  \\
\hline
$\valg$ &$\valg$ &$0$& $\fie\{c\}$\\
\end{tabular}
\caption{The multiplication rules in a reducible hidden Jordan algebra}\label{tab:valg}
\end{table}

\subsection{Proof of Theorem \ref{thmB}}
\begin{theorem}\label{thm:D}
Suppose $\chr\fie\notdivides 30$. Let $\alg$ be a radial $\infty$-Hsiang $\fie$-algebra with Hsiang constant $\theta$ and let $e$ be a nonzero idempotent. On $\balg = \fie\{e\}\oplus\alg_{e}(-\tfrac12)$ the product
\begin{align}\label{eq:hiddenjordanbody}
u\jmlt v = uv + \tfrac32\theta\bigl(\lb u, e\ra v + \lb v, e\ra u - 2\lb uv, e\ra e\bigr)
\end{align}
makes $(\balg, \jmlt)$ a unital Jordan algebra with unit $e$, separable, of generic degree at most $3$, with trace form $3\theta\lb\dum,\dum\ra$. Its generic degree is $1$, $2$, or $3$ according as $n_{\shortminus1/2}(e) = 0$, $n_{\shortminus1/2}(e) = 1$, or $n_{\shortminus1/2}(e) \geq 2$. Equivalently, $(\alg_{e}(-\tfrac12), \mlt)$ with $x\mlt y = xy + \tfrac12\theta\lb x, y\ra e$ and $(x\mid y) = \tfrac12\theta\lb x, y\ra$ is a nondegenerate pseudocomposition algebra, and $(\balg, \jmlt) = \mathbb{J}(\alg_{e}(-\tfrac12))$ in the sense of Section \ref{summaryclassificationsection}.
\end{theorem}
\begin{proof}
By Theorem \ref{prejordantheorem}, $\balg$ is a radial admissible cubic algebra with constant $\theta$. The remaining assertions are Theorems \ref{hiddenjordantheorem} and \ref{prop:EOhidden}, and the statement about the generic degree follows from Lemmas \ref{2dnotsimplelemma} and \ref{jordandegree3lemma} (when $n_{\shortminus1/2}(e) = 0$, $\balg = \fie\{e\}$).
\end{proof}

\begin{remark}
The converse construction of radial admissible cubic algebras from Jordan algebras of generic degree $3$ is Theorem \ref{th:Jordan}. Every idempotent of every radial $\infty$-Hsiang algebra sees a Jordan algebra $\jalg_{e}$ of degree at most three. By Theorem \ref{thm:MO} and Lemma \ref{jordandegree3lemma}, $\jalg_{e}$ is $\fie\{e\}$ ($n_{-1/2}(e) = 0$), $\fie\times\fie$ ($n_{-1/2}(e) = 1$), or of generic degree exactly $3$ ($n_{-1/2}(e)\geq2$), in which case it is either reducible, $\fie\times\mathcal{Q}$ with $\mathcal{Q}$ the Jordan algebra of a quadratic form, or simple: a separable cubic field extension or central simple of degree $3$. When $\jalg_{e}$ is reducible, $\fie\{e\}\oplus\alg_{e}(-\tfrac12)$ is a polar algebra with one-dimensional $\alg_{0}$ (Lemma \ref{lem:Jordan-reducible}), and the hidden Jordan algebras of polar algebras are reducible. Over $\rea$, Hsiang algebras that are not polar are called \emph{exceptional} \cite{Nadirashvili-Tkachev-Vladuts}; this suggests calling an idempotent $e$ of $\alg\tensor_{\fie}\sfie$ \emph{of Clifford type} if $\jalg_{e}\tensor\sfie$ is reducible and \emph{exceptional} if $\jalg_{e}$ is central simple of degree $3$.
\end{remark}

\begin{remark}\label{rem:EOproof}
Theorem \ref{prop:EOhidden} gives a second proof of Theorem \ref{hiddenjordantheorem}: given Theorem \ref{prejordantheorem} and the identification \eqref{EOhiddenstar}, the Jordan identity for $\jmlt$ and the cubic identity \eqref{pseudocubic1} follow from \ref{EOc} without further computation. It also yields the separability of $(\balg, \jmlt)$, which is used (via semisimplicity) when the alternative ``simple or reducible'' is invoked for the hidden Jordan algebra. Conversely, Theorem \ref{hiddenjordantheorem} and Theorem \ref{th:Jordan} together recover, for radial admissible cubic algebras with an idempotent and trivial grading, the equivalence \ref{EOb}.
\end{remark}

\begin{remark}\label{rem:EOtwist}
When $n_{-1}(e) = 0$, the algebra $\alg$ itself is radial admissible cubic (Theorem \ref{n10theorem}) and \ref{EOb} applies to $(\alg, e)$ with
\begin{align}\label{eq:u55}
V = \fie\{e\}^{\perp} = \alg_{e}(-\tfrac12)\oplus\alg_{e}(\tfrac12), \qquad V_{\bar0} = \alg_{e}(-\tfrac12), \qquad V_{\bar1} = \alg_{e}(\tfrac12), \qquad \varphi = -2L(e)|_{V} = \si_{e}|_{V},
\end{align}
where $\si_{e}$ is the involution of Lemma \ref{cainvolutionlemma}. Writing $z = \theta\lb z, e\ra e + z_{-1/2} + z_{1/2}$ for the Peirce components of $z = xy$, $x, y \in V$, the product \eqref{EOstar} and the product $\star$ of Lemma \ref{lem:star} are
\begin{align}\label{EOtwist}
\begin{aligned}
&x\ast y = (xy)_{-1/2} - (xy)_{1/2}, \qquad x\star y = \tfrac14(xy)_{-1/2} + \tfrac34(xy)_{1/2},\\
&\text{so that}\qquad x\star y = \bigl(\tfrac12\si_{e} - \tfrac14\id\bigr)(x\ast y),
\end{aligned}
\end{align}
and the forms are related by $(x\mid y) = \tfrac12\theta\lb \si_{e}x, y\ra$ and $h(x, y) = \lb x, y - ey\ra = \theta^{-1}\bigl((2\si_{e} + \id)x \mid y\bigr)$. Thus $(\alg_{e}(-\tfrac12)\oplus\alg_{e}(\tfrac12), \star, h)$ is the twist of the $\zmodtwo$-graded pseudocomposition algebra $(V, \ast, (\dum\mid\dum))$ of \cite[Theorem $14$]{Elduque-Okubo-nx} by the grading operator $\tfrac12\si_{e} - \tfrac14\id$ (multiplication of products by $\tfrac14$ on the even part and by $-\tfrac34$ on the odd part), and its even subalgebra is $\tfrac14$ times the pseudocomposition algebra \eqref{hpcdefined}, in accordance with Lemma \ref{lem:star}(3). The hidden Jordan algebra is $\mathbb{J}(V_{\bar0})$, built from the even part alone; the odd part $V_{\bar1} = \alg_{e}(\tfrac12)$ is not seen by the hidden Jordan algebra and enters only through $V_{\bar0}\ast V_{\bar1} \subset V_{\bar1}$ and $V_{\bar1}\ast V_{\bar1}\subset V_{\bar0}$, which is the content of Theorem \ref{n10theorem} combined with \cite[Theorem $14$]{Elduque-Okubo-nx}. When $n_{-1}(e) \geq 1$, Theorem \ref{prop:EOhidden} still applies to $(\balg, e)$, but $\alg$ is not admissible cubic and $(\alg_{e}(-\tfrac12)\oplus\alg_{e}(\tfrac12), \ast)$ with $\ast$ as in \eqref{EOstar} need not be a pseudocomposition algebra; the relation \eqref{EOtwist} between $\ast$ and $\star$ persists as a definition, and whether $(\alg_{e}(-\tfrac12)\oplus\alg_{e}(\tfrac12), \star)$ carries a comparable structure in this case is not addressed here.
\end{remark}

\begin{remark}
Notice that the second type of idempotents in $(\jalg,\star)$ considered in \ref{item:idem} of Theorem~\ref{th:Jordan} admit a nice interpretation. Namely,  the generic trace $\gtr(w)$, where $w$ is an idempotent of a  generic degree 3 Jordan algebra, can take only values $\{0,1,2,3\}$. In our case, $\gtr(v)=1$ that corresponds to absolutely primitive (indecomposable) idempotents in the Jordan algebra $(\jalg,\jmlt)$. Thus, the second type idempotents in $(\jalg,\star)$ is a parallel translation and homothety  of the set $\mathfrak{M}$ of constituted by absolutely primitive (indecomposable) idempotents in the Jordan algebra $(\jalg,\jmlt)$. When $(\jalg,\jmlt)$ is a simple Euclidean Jordan algebra, the set $\mathfrak{M}$ is a rank-one symmetric space \cite{hirzebruch1965jordan}.
\end{remark}

\begin{remark}
The statement of the lemma is weaker than what is proved. For example the claim goes through if $\fie$ is the real field and the metric is positive definite.
\end{remark}

\section{Submaximal Peirce complexity and projective Jordanness}\label{sec:submaximalproofs}
This section proves Theorem \ref{thmA}. The first two subsections treat an idempotent with $n_{\shortminus1/2}(e) = 0$ and with $n_{\shortminus1}(e) = 0$, respectively. In both cases the fusion rules are $\zmodtwo$-graded, and the identities \eqref{erh2}--\eqref{erh5} split accordingly. The remaining subsections give the characterizations of the two classes without reference to idempotents and assemble the proof.

\subsection{Radial \texorpdfstring{$\infty$}{infinity}-Hsiang algebras with \texorpdfstring{$n_{\shortminus1/2}(e) =0$}{n{-1/2}(e) = 0} are radial pseudocomposition algebras}\label{sec:pseudocomposition}

The goal of this section is to prove Theorem \ref{n12pseudotheorem}.
\begin{theorem}\label{n12pseudotheorem}
Suppose $\chr \fie \notdivides 30$. Let $\alg$ be a radial $\infty$-Hsiang algebra with Hsiang constant $\theta$. If $\alg$ contains a nonzero idempotent $e$ such that $n_{-1/2}(e) = 0$, then there holds
\begin{align}\label{n12pseudo}
x^{3} = \theta \lb x, x \ra x
\end{align}
for all $x \in \alg$, so that $\alg$ is a radial pseudocomposition algebra with constant $\theta$.
\end{theorem}

When $n_{\shortminus1/2}(e) = 0$ the fusion rules are as in Table \ref{nm12fusiontable}.
\begin{table}
\renewcommand*{\arraystretch}{2}
\begin{tabular}{c||c|c|c}
& $1$ & $-1$ &  $\tfrac{1}{2}$\\
\hline\hline
$1$ & $1$& $-1$& $\tfrac{1}{2}$\\
\hline
$-1$ & $-1$& $1$ & $\tfrac{1}{2}$\\
\hline
$\tfrac{1}{2}$ & $\tfrac{1}{2}$& $\tfrac{1}{2}$&  $1, -1$ \\
\end{tabular}
\caption{Reduced fusion laws for radial $\infty$-Hsiang algebras with $n_{\shortminus1/2}(e) = 0$}\label{nm12fusiontable}
\end{table}

\begin{lemma}\label{nm12lemma}
Suppose $\chr \fie \notdivides 30$. Let $\alg$ be a radial $\infty$-Hsiang algebra with Hsiang constant $\theta$. If $\alg$ contains a nonzero idempotent, $e$, such that $n_{-1/2}(e) = 0$, then $\alg = \alg_{+} \oplus \alg_{-}$ with $\alg_{+} = \fie\{e\}\oplus \alg_{e}(-1)$ and $\alg_{-} = \alg_{e}(1/2)$ is a $\zmodtwo$-grading of $\alg$. Moreover, the endomorphism $\si = \tfrac{8}{3}L(e)^{2} - \tfrac{5}{3}\id_{\alg}$ is the automorphism of order at most two of $\alg$ fixing $\alg_{+}$ and acting as minus the identity on $\alg_{-}$.
\end{lemma}

\begin{proof}
That $\alg_{\pm}$ constitutes a $\zmodtwo$-grading is immediate from the reduced fusion rules of Table \ref{nm12fusiontable}.
To check the claim regarding $\si$, it suffices to check that $\si(\alg_{\pm}) = \pm \alg_{\pm}$, which is straightforward. That $\si^{2} = \id_{\alg}$ also follows from \eqref{inftyhidem}.
\end{proof}

\begin{lemma}
Suppose $\chr \fie \notdivides 30$. Let $\alg$ be a radial $\infty$-Hsiang algebra with Hsiang constant $\theta$. Suppose $\alg$ contains a nonzero idempotent $e$ such that $n_{-1/2}(e) = 0$. For $y \in \alg_{e}(1/2)$ and $z \in \alg_{e}(-1)$ there hold:
\begin{align}
\label{nm12zpowers}
&\begin{aligned}
z^{3} = \theta \lb z, z \ra z,
\end{aligned}\\
\label{nm12ycube}
&\begin{aligned}
y^{3} & = \theta \lb y, y \ra y,
\end{aligned}\\
\label{nm12yz2}
&\begin{aligned}
yz^{2} = -\tfrac{1}{2}\theta \lb z, z \ra y,
\end{aligned}\\
\label{nm12zy2}
&\begin{aligned}
zy^{2} & =  - \tfrac{1}{2}\theta\lb y, y \ra z - \theta\lb z, y^{2} \ra e.
\end{aligned}\\
\label{nm12zzy}
&\begin{aligned}
z(zy) & =  \tfrac{3}{4}\theta\lb z, z \ra y.
\end{aligned}\\
\label{nm12yyz}
&\begin{aligned}
y(yz) & =  \tfrac{3}{4}\theta\lb y, y \ra z + \tfrac{1}{2}\theta \lb y^{2}, z \ra e.
\end{aligned}
\end{align}
\end{lemma}

\begin{proof}
The fusion rules and the assumption $\alg_{e}(-\tfrac12) = \{0\}$ imply that $\alg_{+} = \fie\{e\}\oplus \alg_{e}(-1)$ and $\alg_{-} = \alg_{e}(\tfrac12)$ constitute a $\zmodtwo$-grading of $\alg$. It follows that
\begin{align}\label{nm12zpowery}
&L(z)^{k}y \in \alg_{e}(\tfrac12), && \text{for all}\,\, k \geq 1.
\end{align}
By Lemma \ref{minusonepeircelemma}, $z^{2} = -\theta \lb z, z \ra e$, from which there follow \eqref{nm12yz2} and \eqref{nm12zpowers}.
For $w = re + z \in \fie\{e\}\oplus \alg_{e}(-1)$,
\begin{align}\label{nm12ew}
ew & = re - z = 2re - w = 2\theta \lb e, w \ra e - w.
\end{align}
By \eqref{nm12ew},
\begin{align}\label{nm12ey2}
ey^{2} = \theta \lb y, y \ra e - y^{2}.
\end{align}
By the fusion rules, $y(yz) \in \fie\{e\}\oplus \alg_{e}(-1)$, so by \eqref{nm12ew},
\begin{align}\label{nm12eyyz}
e(y(yz)) = 2\theta\lb y(yz), e\ra e - y(yz) = \theta\lb y^{2}, z\ra e - y(yz).
\end{align}
By \eqref{nm12ew} or because $y^{2} - \tfrac{1}{2}\theta\lb y, y \ra e$ is orthogonal to $e$, $y^{2} - \tfrac{1}{2}\theta\lb y, y \ra e$ is contained in $\alg_{e}(-1)$, so by Lemma \ref{minusonepeircelemma},
\begin{align}\label{eq:u56}
zy^{2} + \tfrac{1}{2}\theta\lb y, y \ra z = z(y^{2} - \tfrac{1}{2}\theta\lb y, y \ra e) = -\theta\lb z, y^{2} - \tfrac{1}{2}\theta\lb y, y \ra e\ra e= -\theta\lb z, y^{2} \ra e,
\end{align}
which yields \eqref{nm12zy2}.
Because $y^{2} \in \fie\{e\}\oplus \alg_{e}(-1)$ and $y^{3} \in \alg_{e}(\tfrac12)$, $\lb y, y^{2} \ra = 0$, and in \eqref{erh3b}, together with \eqref{nm12ey2}, this yields
\begin{align}\label{eq:u57}
\begin{aligned}
0 & = 4y(y(ye)) + 2y(ey^{2}) + 2y^{2}(ey) + 2ey^{3} - 3\theta \lb y, y \ra ye - \theta \lb y, y^{2}\ra e - 3\theta\lb y^{2}, e\ra y - 3\theta \lb y, e \ra y^{2}\\
&  = 2y^{3} + 2y(\theta \lb y, y \ra e - y^{2}) + y^{3} + y^{3} - \tfrac{3}{2}\theta \lb y, y \ra y - \tfrac{3}{2}\theta\lb y, y \ra y\\
& = 2y^{3} - 2\theta \lb y, y \ra y,
\end{aligned}
\end{align}
which shows \eqref{nm12ycube}.
Let $Z = z(zy)$, which lies in $\alg_{e}(\tfrac12)$ by \eqref{nm12zpowery}. By \eqref{nm12yz2}, $z^{2}y = -\tfrac12\theta\lb z, z\ra y \in \alg_{e}(\tfrac12)$. Taking $x = z$, $y = z$ and $z = y$ in \eqref{erh5idem}, so that $(\al, \be, \ga) = (-1, -1, \tfrac12)$, and using $\lb z, y \ra = 0 = \lb z^{2}, y\ra$ and $e(zy) = \tfrac12 zy$, yields
\begin{align}\label{nm12zzyproof}
\begin{aligned}
0 & = (L(e) - \tfrac32\id_{\alg})(z^{2}y + 2Z) + z(e(zy)) + z(e(yz)) + y(ez^{2}) + \tfrac34\theta\lb z, z\ra y\\
& = -z^{2}y - 2Z + Z + z^{2}y + \tfrac34\theta\lb z, z\ra y = -Z + \tfrac34\theta\lb z, z\ra y,
\end{aligned}
\end{align}
which shows \eqref{nm12zzy}.
By \eqref{erh5idem} with $\al = \be= 1/2$ and $\ga = -1$, together with \eqref{nm12ey2} and \eqref{nm12eyyz},
\begin{align}\label{nm12yyzpre}
\begin{aligned}
0 & = L(e)\left((y^{2})z + 2y(yz) \right) + 2y(e(yz)) + z(e(y^{2})) - \tfrac{3}{2}\theta(-\tfrac{1}{2}\lb y, y \ra z + \lb y^{2}, z \ra e)\\
& = -2\theta \lb y^{2}, z \ra e - z(y^{2}) + 2(\theta \lb y^{2}, z \ra e - y(yz)) + y(yz) + z(\theta \lb y, y \ra e - y^{2}) + \tfrac{3}{4}\theta \lb y, y \ra z - \tfrac{3}{2}\theta \lb y^{2}, z \ra e\\
& = -2zy^{2}- y(yz) - \tfrac{1}{4}\theta \lb y, y \ra z - \tfrac{3}{2}\theta \lb y^{2}, z \ra e.
\end{aligned}
\end{align}
Substituting \eqref{nm12zy2} in \eqref{nm12yyzpre} shows \eqref{nm12yyz}.
\end{proof}

\begin{proof}[Proof of Theorem \ref{n12pseudotheorem}]
Suppose $\chr \fie \notdivides 30$. Let $\alg$ be a radial $\infty$-Hsiang algebra with Hsiang constant $\theta$ that contains a nonzero idempotent $e$ such that $\alg_{e}(-\tfrac12) = \{0\}$.
Let $x = re + y + z$ with $r \in \fie$, $y \in \alg_{e}(\tfrac12)$, and $z \in \alg_{e}(-1)$. Then \eqref{n12pseudo} follows by \eqref{nm12ycube}, \eqref{nm12zy2}, \eqref{nm12zzy}, and \eqref{nm12yyz}:
\begin{align}\label{eq:u58}
\begin{aligned}
(re + y + z)^{3} & = (re + y + z)(r^{2}e^{2} + y^{2} + z^{2} + 2rey + 2rez + 2yz)\\
& = (re + y  + z)((r^{2} + \tfrac{1}{2}\theta \lb y, y \ra - \theta \lb z, z \ra)e + ry  + 2yz + y^{2} - \tfrac{1}{2}\theta \lb y, y \ra e - 2rz )\\
& = (r^{2} + \tfrac{1}{2}\theta \lb y, y \ra - \theta \lb z, z \ra)re + \tfrac{1}{2}r^{2}y + ryz - ry^{2} + \tfrac{1}{2}r\theta \lb y, y \ra e + 2r^{2}z\\
& \quad + \tfrac{1}{2}(r^{2} + \tfrac{1}{2}\theta \lb y, y \ra - \theta \lb z, z \ra)y + ry^{2}  + 2y(yz) + \theta \lb y, y \ra y - \tfrac{1}{4}\theta \lb y, y \ra y - 2ryz \\
& \quad - (r^{2} + \tfrac{1}{2}\theta \lb y, y \ra - \theta \lb z, z \ra)z + ryz  + 2z(yz) + z(y^{2}) + \tfrac{1}{2}\theta \lb y, y \ra z + 2r\theta \lb z, z \ra e \\
& = (r^{2} + \theta \lb y, y \ra + \theta \lb z, z \ra)re + (r^{2} + \theta \lb y, y \ra - \tfrac{1}{2}\theta \lb z, z \ra)y   + (r^{2} + \theta \lb z, z \ra)z  \\
&\quad + 2y(yz) + 2z(yz) + z(y^{2}) \\
& = (r^{2} + \theta \lb y, y \ra + \theta \lb z, z \ra)re + (r^{2} + \theta \lb y, y \ra - \tfrac{1}{2}\theta \lb z, z \ra)y   + (r^{2} + \theta \lb z, z \ra)z  \\
&\quad + \tfrac{3}{2}\theta \lb y, y \ra z + \theta \lb y^{2},z \ra e + \tfrac{3}{2}\theta \lb z, z \ra y - \tfrac{1}{2}\theta\lb y, y \ra z - \theta\lb z, y^{2} \ra e\\
& = (r^{2} + \theta \lb y, y \ra + \theta \lb z, z \ra)(re + y + z) \\
& = \theta \lb re + y + z, re + y + z\ra (re + y + z).
\end{aligned}
\end{align}
\end{proof}

A conceptually important consequence of Theorem \ref{n12pseudotheorem} is the following characterization of radial pseudocomposition algebras among radial $\infty$-Hsiang algebras in terms of $2$-nilpotents. For exact radial Hsiang algebras over the real field and having a Euclidean metric, Theorem \ref{n12pseudotheorem} recovers \cite[Theorem $6.11.1$]{Nadirashvili-Tkachev-Vladuts}, but the proof over general fields requires different arguments.

\begin{theorem}\label{noanisotropicsquarezerotheorem}
Suppose $\chr \fie \notdivides 30$. For a radial $\infty$-Hsiang algebra $\alg$ that contains a nonzero idempotent the following are equivalent:
\begin{enumerate}[label=$(\arabic*)$, ref=(\arabic*)]
\item\label{pcc1} $\alg$ is a radial pseudocomposition algebra.
\item\label{pcc3} Every nonzero idempotent $e$ in $\alg$ satisfies $n_{\shortminus1/2}(e) = 0$.
\item\label{pcc4} Some nonzero idempotent $e$ in $\alg$ satisfies $n_{\shortminus1/2}(e) = 0$.
\item\label{pcc2} For no field extension $\fiel$ of $\fie$ does the extended algebra $\alg\tensor_{\fie}\fiel$ contain an anisotropic $2$-nilpotent.
\end{enumerate}
\end{theorem}

\begin{proof}
By Lemma \ref{pseudocompositionnm12lemma}, \ref{pcc1} implies \ref{pcc3}. That \ref{pcc3} implies \ref{pcc4} is apparent. By Theorem \ref{n12pseudotheorem}, if some nonzero idempotent $e$ in $\alg$ satisfies $n_{\shortminus1/2}(e) = 0$, then $\alg$ is a radial pseudocomposition algebra. This shows \ref{pcc4} implies \ref{pcc1}.

Let $\fiel$ be a field extension of $\fie$. If $\alg$ is a radial pseudocomposition $\fie$-algebra, then its scalar extension $\bar{\alg} = \alg\tensor_{\fie}\fiel$ over $\fiel$ is also a radial pseudocomposition algebra. If $z$ is a $2$-nilpotent in $\alg$ then it is also a $2$-nilpotent in any extension $\bar{\alg}$, and $0 = z^{3} = \theta \lb z, z \ra z$ so either $z = 0$ or $z$ is isotropic. Hence no extension of a radial pseudocomposition algebra contains an anisotropic $2$-nilpotent. This shows that \ref{pcc1} implies \ref{pcc2}.

By Corollary \ref{nm12anisotropicsquarezerolemma}, for a radial $\infty$-Hsiang algebra that contains a nonzero idempotent $e$ such that $n_{\shortminus1/2}(e) \geq 1$ there is a finite field extension $\fiel$ of $\fie$ such that scalar extension $\bar{\alg} = \alg\tensor_{\fie}\fiel$ over $\fiel$ contains an anisotropic $2$-nilpotent. Hence a radial $\infty$-Hsiang algebra that contains a nonzero idempotent but for which no scalar extension contains an anisotropic $2$-nilpotent must contain no nonzero idempotent $e$ such that $n_{\shortminus1/2}(e) \geq 1$. This shows that \ref{pcc2} implies \ref{pcc3}.
\end{proof}

Theorem \ref{noanisotropicsquarezerotheorem} implies the following dichotomy: if a radial $\infty$-Hsiang algebra contains a nonzero idempotent then either $n_{\shortminus1/2}(e) \geq 1$ for all nonzero idempotents $e$ or $n_{\shortminus1/2}(e) = 0$ for all nonzero idempotents $e$.

Although Theorem \ref{noanisotropicsquarezerotheorem} shows that if one idempotent $e$ in a radial $\infty$-Hsiang algebra satisfies $n_{\shortminus1/2}(e) \geq 1$, then all nonzero idempotents satisfy this same condition, it need not be the case that all nonzero idempotents have the same Peirce numbers, as is illustrated by Lemma \ref{nohalveslemma}.

\subsection{Radial \texorpdfstring{$\infty$}{infinity}-Hsiang algebras with \texorpdfstring{$n_{\shortminus1}(e) =0$}{n{-1}(e)=0} are admissible cubic algebras}\label{sec:admissible}

The goal of this section is to prove Theorem \ref{n10theorem}.
\begin{theorem}\label{n10theorem}
Suppose $\chr \fie \notdivides 30$. Let $\alg$ be a radial $\infty$-Hsiang algebra with Hsiang constant $\theta$. If there is $e \in \idem(\alg)$ such that $n_{\shortminus1}(e) = 0$, then there holds
\begin{align}\label{n10z2z2}
(z^{2})^{2} = \theta \lb z, z^{2}\ra z
\end{align}
for all $z \in \alg$, so that $\alg$ is a radial admissible cubic algebra with constant $\theta$.
\end{theorem}

\begin{example}
If $\chr \fie \notdivides 30$, in a polar algebra $(\alg, \lb \dum, \dum \ra)$ such that $\dim \alg_{0} = 1$ any nonzero idempotent $e$ satisfies $n_{\shortminus1}(e) = 0$, so, by Theorem \ref{n10theorem}, such a polar algebra is a radial admissible cubic algebra.
\end{example}

For the proof of Theorem \ref{n10theorem}, some preliminary results are needed.

When $n_{\shortminus1}(e) = 0$ the fusion rules are as in Table \ref{n10fusiontable}.
\begin{table}
\renewcommand*{\arraystretch}{1.7}
\begin{tabular}{c||c|c|c}
& $1$ &  $-\tfrac{1}{2}$ & $\tfrac{1}{2}$\\
\hline\hline
$1$ &  $1$& $-\tfrac{1}{2}$& $\tfrac{1}{2}$\\
\hline
$-\tfrac{1}{2}$ & $-\tfrac{1}{2}$& $1, -\tfrac{1}{2}$& $\tfrac{1}{2}$\\
\hline
$\tfrac{1}{2}$ &  $\tfrac{1}{2}$& $\tfrac{1}{2}$& $1, -\tfrac{1}{2}$ \\
\end{tabular}
\caption{Reduced fusion laws for radial $\infty$-Hsiang algebras with $n_{\shortminus1}(e) = 0$}\label{n10fusiontable}
\end{table}

\begin{lemma}
Suppose $\chr \fie \notdivides 30$. If a radial $\infty$-Hsiang algebra $\alg$ contains a nonzero idempotent, $e$, such that $\alg_{e}(-1) = \{0\}$, then $\alg = \alg_{+} \oplus \alg_{-}$ with $\alg_{+} = \fie\{e\}\oplus \alg_{e}(-\tfrac12)$ and $\alg_{-} = \alg_{e}(\tfrac12)$ is a $\zmodtwo$-grading of $\alg$.
Moreover, the endomorphism $\si = 4L(e)^{2} - 2L(e) - \id_{\alg}$ is the automorphism of order at most two of $\alg$ fixing $\alg_{+}$ and acting as minus the identity on $\alg_{-}$.
\end{lemma}

\begin{proof}
That $\alg_{\pm}$ constitute a $\zmodtwo$-grading is immediate from the reduced fusion rules of Table \ref{n10fusiontable}. To check the claim regarding $\si$, it suffices to check that $\si(\alg_{\pm}) = \pm \alg_{\pm}$, which is straightforward. That $\si^{2} = \id_{\alg}$ also follows from \eqref{inftyhidem}.
\end{proof}

\begin{lemma}\label{hhsquaredlemma}
Suppose $\chr \fie \notdivides 30$. Let $\alg$ be a radial $\infty$-Hsiang algebra and let $e \in \idem(\alg)$. If $x \in \alg_{e}(\tfrac12)$ then $(L(x)L(e) + L(e)L(x))\alg_{e}(-\tfrac12) \subset \alg_{e}(-1)$ and
\begin{align}\label{hhsquared}
(x^{2})^{2} = \tfrac{8}{3}L(x)(L(x)L(e) + L(e)L(x))(x^{2} - \tfrac{1}{2}\theta \lb x, x \ra e).
\end{align}
If, moreover, $n_{\shortminus1}(e) = 0$, then $(x^{2})^{2} = 0$.
\end{lemma}

\begin{proof}
If $w \in \alg_{e}(-\tfrac12)$ then by the fusion rules $xw = a_{1/2} + a_{\shortminus1}$ with $a_{\al} \in \alg_{e}(\al)$.
\begin{align}\label{eq:u59}
(L(x)L(e) + L(e)L(x))w = e(xw) - \tfrac{1}{2}xw = \frac{1}{2}a_{1/2} - a_{\shortminus1} - \tfrac{1}{2}a_{1/2} - \tfrac{1}{2}a_{\shortminus1} = -\tfrac{3}{2}a_{\shortminus1} \in \alg_{e}(-1).
\end{align}
This shows that $(L(x)L(e) + L(e)L(x))\alg_{e}(-\tfrac12) \subset \alg_{e}(-1)$.
By Lemma \ref{hhhlemma}, $\lb x, x^{2} \ra = 0$, so by \eqref{erh2},
\begin{align}\label{hhha}
0 = (x^{2})^{2} + 4x^{4} - 3\theta \lb x, x \ra x^{2}.
\end{align}
Applying \eqref{erh3b} to $e$ and using $\lb x, x^{2} \ra = 0$ yields
\begin{align}\label{hhhb}
0 = 3x^{3} + 2(L(x)L(e) + L(e)L(x))x^{2} - 3\theta \lb x, x \ra x.
\end{align}
Multiplying \eqref{hhhb} by $x$ yields
\begin{align}\label{hhhc}
0 = 3x^{4} + 2L(x)(L(x)L(e) + L(e)L(x))x^{2} - 3\theta \lb x, x \ra x^{2}.
\end{align}
Substituting \eqref{hhhc} in \eqref{hhha} yields
\begin{align}\label{hhhd}
\begin{aligned}
(x^{2})^{2} & = \tfrac{8}{3}L(x)(L(x)L(e) + L(e)L(x))x^{2} -\theta \lb x, x \ra x^{2}\\
&= \tfrac{8}{3}L(x)(L(x)L(e) + L(e)L(x))(x^{2} - \tfrac{1}{2}\theta \lb x, x \ra e),
\end{aligned}
\end{align}
which shows \eqref{hhsquared}.
Because $x^{2} - \tfrac{1}{2}\theta \lb x, x \ra e$ is orthogonal to $e$, by the fusion rules $x^{2} - \tfrac{1}{2}\theta \lb x, x \ra e \in \alg_{e}(-\tfrac12) \oplus \alg_{e}(-1)$. If $n_{\shortminus1}(e) = 0$, then $x^{2} - \tfrac{1}{2}\theta \lb x, x \ra e \in \alg_{e}(-\tfrac12)$, so $(L(x)L(e) + L(e)L(x))(x^{2} - \tfrac{1}{2}\theta \lb x, x \ra e) \in \alg_{e}(-1) = \{0\}$ and it follows from \eqref{hhhd} that in this case $(x^{2})^{2} = 0$.
\end{proof}

\begin{lemma}\label{nm1identitieslemma}
Suppose $\chr \fie \notdivides 30$. Suppose $e \in \idem(\alg)$ is such that $n_{\shortminus1}(e) = 0$.
For $x \in \alg_{e}(-\tfrac12)$ and $y \in \alg_{e}(\tfrac12)$ there hold
\begin{align}\label{n1cubicxxy}
&\begin{aligned}
2x(xy) - x^{2}y &= \tfrac{3}{4}\theta \lb x, x \ra y,
\end{aligned}\\
\label{n1cubicxyy}
&\begin{aligned}
 2(xy)y - xy^{2} &= \tfrac{3}{4}\theta\lb y, y \ra x + \tfrac{3}{2}\theta \lb y^{2}, x \ra e,
\end{aligned}\\
\label{n10half}
&\begin{aligned}
&\lb y, y^{2}\ra = 0, & &y^{3} = \tfrac{3}{4}\theta\lb y, y \ra y, && (y^{2})^{2} = 0,
\end{aligned}\\
\label{n10xxxy}
&x(yx^{2}) = \tfrac{1}{4}\theta \lb x, x^{2} \ra y = (x^{2})(xy),\\
\label{n10yyyx}
&\begin{aligned}
& y(xy^{2}) = 0, && y^{2}(xy)  = \tfrac{3}{4}\theta \lb x, y^{2}\ra y,
\end{aligned}\\
\label{n10xyxy}
&\begin{aligned}
&   x^{2}y^{2} + 2(xy)^{2}  = \tfrac{3}{2}\theta\lb x, y^{2}\ra x,
\end{aligned}\\
\label{n10xxyyyx}
&\begin{aligned}
 &2x(xy^{2}) + 2y(yx^{2}) = \tfrac{3}{2}\theta\lb x, y^{2}\ra x.
\end{aligned}
\end{align}
\end{lemma}

\begin{proof}[Proof of Lemma \ref{nm1identitieslemma}]
The fusion rules and the assumption $\alg_{e}(-1) = \{0\}$ imply that $\alg_{+} = \fie\{e\}\oplus \alg_{e}(-\tfrac12)$ and $\alg_{-} =\alg_{e}(\tfrac12)$ constitute a $\zmodtwo$-grading of $\alg$, so that, if $y \in \alg_{e}(\tfrac12)$, then $y^{2} \in \fie\{e\}\oplus \alg_{e}(-\tfrac12)$ and $y^{3} \in \alg_{e}(\tfrac12)$. It follows that $\lb y, y^{2}\ra = 0$. Taking $x = y$ in \eqref{erh3b}, applying the result to $e$, and simplifying using \eqref{mohez1} yields
\begin{align}\label{n10yyy}
\begin{aligned}
0 & = 3y^{3} + 2ey^{3} + 2y(ey^{2}) - 3\theta\lb y, y \ra y\\
& = 4y^{3} + 2y(\tfrac{3}{4}\theta\lb y, y \ra e - \tfrac{1}{2}y^{2}) -  3\theta\lb y, y \ra y\\
& = 3y^{3} - \tfrac{9}{4}\theta \lb y, y \ra y.
\end{aligned}
\end{align}
Because $\chr \fie \neq 3$ this proves the second equality in \eqref{n10half}. Substituting this in \eqref{erh2} yields
\begin{align}\label{eq:u60}
(y^{2})^{2} & = -4y^{4} + 3\theta \lb y, y \ra y^{2} = -4y(\tfrac{3}{4}\theta\lb y, y \ra y)+ 3\theta \lb y, y \ra y^{2} = 0,
\end{align}
which completes the proof of \eqref{n10half}. Alternatively, this was already shown in Lemma \ref{hhsquaredlemma}.
Observe that $L(x)^{k}y, (x^{k})y \in \alg_{e}(\tfrac12)$ for all $k \geq 1$. Consequently, $\lb x^{2}, y \ra = \lb x, xy\ra = 0$.
By \eqref{erh3} and \eqref{mohcube}
\begin{align}\label{n1zC}
\begin{aligned}0 & = 2x^{2}(xy) + 2(\tfrac{3}{4}\theta\lb x, x \ra x - \tfrac{1}{2}\theta \lb x, x^{2}\ra e)y + 2x(x^{2}y) + 4x(x(xy)) - \theta \lb x, x^{2}\ra y  - 3\theta \lb x, x \ra xy\\
& = 2x^{2}(xy) + 2x(x^{2}y) + 4x(x(xy)) - \tfrac{3}{2}\theta \lb x, x^{2}\ra y  - \tfrac{3}{2}\theta \lb x, x \ra xy.
\end{aligned}
\end{align}
By \eqref{erh4} with $z = e$ and \eqref{mohez1},
\begin{align}\label{n1zA}
\begin{aligned}
0 & = 2x^{2}(ye) + 4(xy)(xe) + 2(x^{2}e)y + 2e(x^{2}y)\\
&\quad + 4((xe)x)y + 4((xe)y)x
+ 4x(x(ye)) + 4x(e(xy)) + 4e(x(xy))\\
&\quad - 6\theta \lb ex, y\ra x - 3\theta \lb x^{2}, y\ra e  - 3\theta \lb e, x^{2}\ra y
\\&\quad
- 3\theta \lb y,e \ra x^{2} - 6\theta \lb x, y\ra ex -6\theta \lb x, e \ra xy - 3\theta \lb x, x \ra ey\\
& = x^{2}y -2 (xy)x  + 2(-\tfrac{3}{4}\theta\lb x, x \ra e - \tfrac{1}{2}x^{2})y + x^{2}y -2x^{2}y -2 (xy)x\\
&\quad + 2x(xy) + 2x(xy) + 2x(xy)+\tfrac{3}{2}\theta\lb x, x \ra y -3\theta \lb x, x \ra ey\\
& = 2x(xy) - x^{2}y - \tfrac{3}{4}\theta \lb x, x \ra y.
\end{aligned}
\end{align}
This shows \eqref{n1cubicxxy}.
Multiplying \eqref{n1cubicxxy} by $x$ yields
\begin{align}\label{n1zAx}
\begin{aligned}
0 & =  2x(x(xy)) - x(x^{2}y) - \tfrac{3}{4}\theta \lb x, x \ra xy.
\end{aligned}
\end{align}
An appropriate linear combination of \eqref{n1zC} and \eqref{n1zAx} yields
\begin{align}\label{n1zCA}
0 & = x^{2}(xy) + 2x(x^{2}y) - \tfrac{3}{4}\theta\lb x, x^{2}\ra y.
\end{align}
Polarizing \eqref{n1cubicxxy} in $x$ shows that for $x, z \in \alg_{e}(-\tfrac12)$ and $y \in \alg_{e}(\tfrac12)$,
\begin{align}\label{n1zApolar}
0 & = x(yz) + z(xy) - y(zx) - \tfrac{3}{4}\theta \lb x, z\ra y.
\end{align}
Taking $z = x^{2} + \tfrac{1}{2}\theta\lb x, x \ra e \in \alg_{e}(-\tfrac12)$ in \eqref{n1zApolar} and simplifying the result using \eqref{mohez1} yields
\begin{align}\label{n1zAA}
\begin{aligned}
0 & = x(y(x^{2} + \tfrac{1}{2}\theta\lb x, x \ra e)) + (x^{2} + \tfrac{1}{2}\theta\lb x, x \ra e)(xy) - y((x^{2} + \tfrac{1}{2}\theta\lb x, x \ra e)x) - \tfrac{3}{4}\theta \lb x, (x^{2} + \tfrac{1}{2}\theta\lb x, x \ra e)\ra y\\
& = x((x^{2})y) + (x^{2})(xy) - y(\tfrac{3}{4}\theta\lb x, x \ra x - \tfrac12\theta \lb x, x^{2}\ra e) + \tfrac{3}{4}\theta\lb x, x \ra xy - \tfrac{3}{4}\theta \lb x, x^{2}\ra y\\
& =  x(x^{2}y) + x^{2}(xy) - \tfrac{1}{2}\theta \lb x, x^{2}\ra y.
\end{aligned}
\end{align}
Subtracting \eqref{n1zAA} from \eqref{n1zCA} and substituting the result in \eqref{n1zAA} yields \eqref{n10xxxy}.

By \eqref{erh3} with the roles of $x$ and $y$ interchanged and \eqref{n10half}
\begin{align}\label{n1zD}
\begin{aligned}
0 & = 2y^{2}(yx) + 2y^{3}x + 2y(y^{2}x) + 4y(y(yx)) \\
&\quad - 3\theta \lb y^{2}, x\ra y - \theta \lb y, y^{2}\ra x - 3\theta \lb y, x\ra y^{2} - 3\theta \lb y, y \ra yx\\
& = 2y^{2}(yx) + 2(\tfrac{3}{4}\theta\lb y, y \ra y)x + 2y(y^{2}x) + 4y(y(yx)) \\
&\quad - 3\theta \lb y^{2}, x\ra y   - 3\theta \lb y, y \ra yx\\
& = 2y^{2}(yx) + 2y(y^{2}x) + 4y(y(yx)) - 3\theta \lb y^{2}, x\ra y   - \tfrac{3}{2}\theta \lb y, y \ra xy.
\end{aligned}
\end{align}

By \eqref{erh4} with $z = e$ and \eqref{mohez1},
\begin{align}\label{n1zB}
\begin{aligned}
0 & = 2y^{2}(xe) + 4(yx)(ye) + 2(y^{2}e)x + 2e(y^{2}x)\\
&\quad + 4((ye)y)x + 4((ye)x)y
+ 4y(y(xe)) + 4y(e(yx)) + 4e(y(yx))\\
&\quad - 6\theta \lb ey, x\ra y - 3\theta \lb y^{2}, x\ra e  - 3\theta \lb e, y^{2}\ra x
\\&\quad
- 3\theta \lb x,e \ra y^{2} - 6\theta \lb y, x\ra ey -6\theta \lb y, e \ra yx - 3\theta \lb y, y \ra ex\\
& = -y^{2}x + 2(yx)y + 2(\tfrac{3}{2}\theta \lb y^{2}, e \ra e - \tfrac{1}{2}y^{2})x + 2(\tfrac{3}{2}\theta\lb (y^{2})x, e\ra e - \tfrac{1}{2}(y^{2})x) \\
&\quad + 2y^{2}x + 2(yx)y
-2y(yx) + 2y(yx) + 4(\tfrac{3}{2}\theta \lb y(yx), e \ra e - \tfrac{1}{2}y(yx))\\
&\quad  - 3\theta \lb y^{2}, x\ra e  - \tfrac{3}{2}\theta\lb y, y \ra x   -3\theta \lb y, y \ra ex\\
& = 2(xy)y - y^{2}x -\tfrac{3}{4}\theta\lb y, y \ra x - \tfrac{3}{2}\theta \lb y^{2}, x \ra e.
\end{aligned}
\end{align}
This shows \eqref{n1cubicxyy}.
Multiplying \eqref{n1cubicxyy} by $y$ yields
\begin{align}\label{n1zBy}
\begin{aligned}
0 & = 2((xy)y)y - y(y^{2}x) -\tfrac{3}{4}\theta\lb y, y \ra xy - \tfrac{3}{4}\theta \lb y^{2}, x \ra y.
\end{aligned}
\end{align}
An appropriate linear combination of \eqref{n1zD} and \eqref{n1zBy} yields
\begin{align}\label{n1zDB}
0 & = y^{2}(yx) + 2y(y^{2}x)- \tfrac{3}{4}\theta \lb y^{2}, x \ra y.
\end{align}
Taking $z = y^{2} - \tfrac{1}{2}\theta\lb y, y \ra e \in \alg_{e}(-\tfrac12)$ in \eqref{n1zApolar} and simplifying the result using \eqref{n10half} yields
\begin{align}\label{n1zAB}
\begin{aligned}
0 & = x(y( y^{2} - \tfrac{1}{2}\theta\lb y, y \ra e)) + ( y^{2} - \tfrac{1}{2}\theta\lb y, y \ra e)(xy) - y(( y^{2} - \tfrac{1}{2}\theta\lb y, y \ra e)x) - \tfrac{3}{4}\theta \lb x, ( y^{2} - \tfrac{1}{2}\theta\lb y, y \ra e)\ra y\\
& = x(y^{3}) - \tfrac{1}{4}\theta \lb y, y \ra xy + (y^{2})(xy) - \tfrac{1}{4}\theta \lb y, y \ra xy - y((y^{2})x) - \tfrac{1}{4}\theta \lb y, y \ra xy - \tfrac{3}{4}\theta \lb x, y^{2}\ra y\\
& = x(\tfrac{3}{4}\theta\lb y, y \ra y) + (y^{2})(xy)  - y((y^{2})x) - \tfrac{3}{4}\theta \lb y, y \ra xy- \tfrac{3}{4}\theta \lb x, y^{2}\ra y\\
& = y^{2}(xy)  - y(y^{2}x) - \tfrac{3}{4}\theta \lb x, y^{2}\ra y.
\end{aligned}
\end{align}
Subtracting \eqref{n1zAB} from \eqref{n1zDB} and substituting the result in \eqref{n1zAB} yields \eqref{n10yyyx}.
By \eqref{erh4} with $z = y$, using $\lb x, y\ra = 0 = \lb x^{2}, y \ra$,
\begin{align}\label{n1zE}
\begin{aligned}
0 & = 2x^{2}(y^{2}) + 4(xy)^{2}   + 4x(x(y^{2})) + 4y(yx^{2}) + 8y(x(xy)) + 8x(y(xy))  \\
&\quad - 6\theta \lb x, y^{2}\ra x   - 3\theta \lb y, y \ra x^{2}  - 3\theta \lb x, x \ra y^{2}.
\end{aligned}
\end{align}
Pairing \eqref{n1zB} with $x$ yields
\begin{align}\label{n10x2y2pair}
2 \lb xy, xy \ra &= \lb x^{2}, y^{2} \ra  +  \tfrac{3}{4}\theta \lb x, x \ra\lb y, y \ra.
\end{align}
Taking $x^{2} + \tfrac{1}{2}\theta\lb x, x \ra e \in \alg_{e}(-\tfrac12)$ in place of $x$ in \eqref{n1zB} and simplifying the result using \eqref{mohez2} and \eqref{n10x2y2pair} yields
\begin{align}\label{n1zBx}
\begin{aligned}
0 & = 2((x^{2} + \tfrac{1}{2}\theta\lb x, x \ra e)y)y - (y^{2})(x^{2} + \tfrac{1}{2}\theta\lb x, x \ra e) \\
&\quad - \tfrac{3}{4}\theta\lb y, y \ra(x^{2} + \tfrac{1}{2}\theta\lb x, x \ra e) - \tfrac{3}{2}\theta \lb y^{2}, x^{2} + \tfrac{1}{2}\theta\lb x, x \ra e \ra e\\
& = 2((x^{2})y)y + \tfrac{1}{2}\theta \lb x, x \ra y^{2} - (y^{2})(x^{2}) - \tfrac{1}{2}\theta\lb x, x \ra(\tfrac{3}{4}\theta\lb y, y \ra e - \tfrac{1}{2}y^{2})\\
&\quad -\tfrac{3}{4}\theta\lb y, y \ra x^{2}- \tfrac{3}{8}\theta^{2}\lb y, y \ra\lb x, x \ra e- \tfrac{3}{2}\theta \lb y^{2}, x^{2} \ra e- \tfrac{3}{8}\theta^{2}\lb x, x \ra \lb y, y \ra e\\
& = - (x^{2})(y^{2}) + 2y(y(x^{2}))  + \tfrac{3}{4}\theta \lb x, x \ra y^{2} - \tfrac{3}{4}\theta \lb y, y \ra x^{2} - \tfrac{3}{2}\theta \left(\lb x^{2}, y^{2} \ra  +\tfrac{3}{4}\theta\lb x, x \ra \lb y, y \ra \right)e\\
& = - x^{2}y^{2} + 2y(yx^{2})  + \tfrac{3}{4}\theta \lb x, x \ra y^{2} - \tfrac{3}{4}\theta \lb y, y \ra x^{2} - 3\theta \lb xy, xy \ra e.
\end{aligned}
\end{align}
Multiplying \eqref{n1cubicxxy} by $y$ yields
\begin{align}\label{n1zAy}
\begin{aligned}
0 & =  2y(x(xy)) - y(x^{2}y) - \tfrac{3}{4}\theta \lb x, x \ra y^{2}.
\end{aligned}
\end{align}
Multiplying \eqref{n1cubicxyy} by $x$ yields
\begin{align}\label{n1zBx2}
\begin{aligned}
0 & = 2((xy)y)x - x(y^{2}x) -\tfrac{3}{4}\theta\lb y, y \ra x^{2} + \tfrac{3}{4}\theta \lb y^{2}, x \ra x.
\end{aligned}
\end{align}
Taking $x$ in place of $y$ in \eqref{mohcube} and polarizing result yields
\begin{align}\label{n1xxxpolar}
0 & = 2x(xz) + zx^{2} - \tfrac{3}{2}\theta \lb x, z\ra x - \tfrac{3}{4}\theta \lb x, x \ra z + \tfrac{3}{2}\theta \lb z, x^{2}\ra e,
\end{align}
for $x, z \in \alg_{e}(-\tfrac12)$. Taking $z = y^{2} - \tfrac{1}{2}\theta\lb y, y \ra e \in \alg_{e}(-\tfrac12)$ in \eqref{n1xxxpolar} and simplifying the result using \eqref{mohez2} and \eqref{n10x2y2pair} yields
\begin{align}\label{n1xxxa}
\begin{aligned}
0 & = 2x(x(y^{2} - \tfrac{1}{2}\theta\lb y, y \ra e)) + (x^{2})(y^{2} - \tfrac{1}{2}\theta\lb y, y \ra e) \\
&\quad - \tfrac{3}{2}\theta \lb x, y^{2} - \tfrac{1}{2}\theta\lb y, y \ra e\ra x - \tfrac{3}{4}\theta \lb x, x \ra (y^{2} - \tfrac{1}{2}\theta\lb y, y \ra e) + \tfrac{3}{2}\theta \lb x^{2}, y^{2} - \tfrac{1}{2}\theta\lb y, y \ra e\ra e\\
& = 2x(x(y^{2})) - \theta\lb y, y \ra x(ex) + (x^{2})(y^{2}) - \tfrac{1}{2}\theta\lb y, y \ra e(x^{2})\\
&\quad - \tfrac{3}{2}\theta \lb x, y^{2}\ra x - \tfrac{3}{4}\theta \lb x, x \ra y^{2} + \tfrac{3}{8}\theta^{2}\lb x, x \ra\lb y, y \ra e + \tfrac{3}{2}\theta \lb x^{2}, y^{2}\ra e - \tfrac{3}{4}\theta^{2}\lb y, y \ra\lb x^{2}, e\ra e\\
& = (x^{2})(y^{2}) + 2x(x(y^{2})) +\tfrac{1}{2} \theta\lb y, y \ra x^{2} - \tfrac{1}{2}\theta\lb y, y \ra(-\tfrac{3}{4}\theta \lb x, x \ra e - \tfrac{1}{2}x^{2}) \\
&\quad- \tfrac{3}{2}\theta \lb x, y^{2}\ra x - \tfrac{3}{4}\theta \lb x, x \ra y^{2} + \tfrac{3}{8}\theta^{2}\lb x, x \ra\lb y, y \ra e + \tfrac{3}{2}\theta \lb x^{2}, y^{2}\ra e + \tfrac{3}{8}\theta^{2}\lb x, x \ra\lb y, y \ra e\\
& = (x^{2})(y^{2}) + 2x(x(y^{2})) +\tfrac{3}{4} \theta\lb y, y \ra x^{2}   - \tfrac{3}{4}\theta \lb x, x \ra y^{2}  - \tfrac{3}{2}\theta \lb x, y^{2}\ra x + \tfrac{9}{8}\theta^{2}\lb x, x \ra\lb y, y \ra e + \tfrac{3}{2}\theta \lb x^{2}, y^{2}\ra e \\
& =  x^{2}y^{2} + 2x(xy^{2}) +\tfrac{3}{4} \theta\lb y, y \ra x^{2}   - \tfrac{3}{4}\theta \lb x, x \ra y^{2}  - \tfrac{3}{2}\theta \lb x, y^{2}\ra x + 3\theta \lb xy, xy \ra e .
\end{aligned}
\end{align}
Summing \eqref{n1zBx} and \eqref{n1xxxa} yields \eqref{n10xxyyyx}.

It remains to show \eqref{n10xyxy}. Write
\begin{align}\label{n1UVPQ}
&U = x(xy^{2}),& &V = y(yx^{2}),& &P = y(x(xy)),& &Q = x(y(xy)),&
\end{align}
and $K = \theta\lb x, y^{2}\ra x$, $M = \theta\bigl(\lb x, x\ra y^{2} + \lb y, y \ra x^{2}\bigr)$. By \eqref{n10xxyyyx}, $U + V = \tfrac34K$. Since $ex = -\tfrac12x$, the sum of \eqref{n1zAy} and \eqref{n1zBx2} reads $2P + 2Q = U + V + \tfrac34M - \tfrac34K$, while half of \eqref{n1zE} reads
\begin{align}\label{n1zEhalf}
0 = x^{2}y^{2} + 2(xy)^{2} + 2U + 2V + 4P + 4Q - 3K - \tfrac32M.
\end{align}
Substituting the expression for $2P+2Q$ in \eqref{n1zEhalf} gives
\begin{align}\label{n1final}
\begin{aligned}
0 & = x^{2}y^{2} + 2(xy)^{2} + 4(U + V) - \tfrac92K\\
& = x^{2}y^{2} + 2(xy)^{2} - \tfrac32\theta\lb x, y^{2}\ra x,
\end{aligned}
\end{align}
which is \eqref{n10xyxy}.
\end{proof}

\begin{proof}[Proof of Theorem \ref{n10theorem}]
Suppose $\chr \fie \notdivides 30$. Let $\alg$ be a radial $\infty$-Hsiang algebra with Hsiang constant $\theta$ and suppose $\alg$ contains a nonzero idempotent $e$ such that $\alg_{e}(-1) = \{0\}$.
Write $z = re + x + y$ with $x \in \alg_{e}(-\tfrac12)$ and $y \in \alg_{e}(\tfrac12)$. By \eqref{n10half}, \eqref{n10xxxy}, \eqref{n10yyyx}, and \eqref{n10xyxy}
\begin{align}\label{n10quartica}
\begin{aligned}(x+ y)^{2}(x+y)^{2} & = (x^{2} + y^{2} + 2xy)^2 \\
&= (x^{2})^{2} + (y^{2})^{2} + 4(xy)^{2} + 2(x^{2})(y^{2}) + 4(x^{2})(xy)+ 4(y^{2})(xy) \\
& = \theta \lb x, x^{2} + 3y^{2}\ra (x + y).
\end{aligned}
\end{align}
By \eqref{mohez1},
\begin{align}\label{n10quarticb}
\begin{aligned}
e(x+y)^{2} &= e(x^{2} + y^{2} + 2xy) \\
&= - \tfrac{3}{4}\theta (\lb x, x \ra - \lb y, y \ra)e - \tfrac{1}{2}(x^{2} + y^{2}) + xy \\
&= -\tfrac{1}{2}(x -y)^{2} - \tfrac{3}{4}\theta (\lb x, x \ra - \lb y, y \ra)e.
\end{aligned}
\end{align}
Consequently, by \eqref{n10quartica}, \eqref{n10quarticb}, \eqref{n1cubicxxy}, and \eqref{n1cubicxyy}
\begin{align}\label{n10quarticc}
\begin{aligned}
(re + x + y)^{2}(re + x + y)^{2}& =(r^{2} e + 2re(x+y) + (x+y)^{2})^{2}\\&= (r^{2} e + r(y-x) + (x+y)^{2})^{2}\\
& = r^{4}e + 2r^{2}e(x+y)^{2}  + r^{2}(x- y)^{2} + (x+y)^{2}(x+y)^{2} \\
&\quad + 2r^{3}e(y-x)  + 2r(y-x)(x+y)^{2}\\
& =  r^{4}e - \tfrac{3}{2}r^{2}\theta (\lb x, x \ra - \lb y, y \ra)e +  \theta \lb x, x^{2} + 3y^{2}\ra (x + y) + r^{3}(x + y) \\
&\quad + 2r((x^{2})y + y^{3} + 2(xy)y - x^{3} - (y^{2})x - 2(xy)x)\\
& = (r^{3} - \tfrac{3}{2}r\theta(\lb x, x \ra - \lb y, y \ra) + \theta \lb x, x^{2} + 3y^{2}\ra)(re + x + y).
\end{aligned}
\end{align}
On the other hand, by \eqref{n10quarticb} and \eqref{n10half},
\begin{align}\label{n10quarticd}
\begin{aligned}
\theta \lb re + x + y, (re + x + y)^{2}\ra & = \theta\lb re + x + y, r^{2} e + 2re(x+y) + (x+y)^{2}\ra\\
& = r^{3} + r\theta\lb e, (x + y)^{2}\ra + r\theta\lb x+y, y - x\ra  + \theta\lb x+y, (x+y)^{2}\ra\\
& = r^{3} + \tfrac{3}{2}r\theta \lb y - x, x + y \ra + \theta\lb x+y, x^{2} + y^{2} + 2xy\ra\\
& = r^{3}  - \tfrac{3}{2}r\theta(\lb x, x \ra - \lb y, y \ra) + \theta\lb x, x^{2} + 3y^{2}\ra.
\end{aligned}
\end{align}
Combining \eqref{n10quarticc} and \eqref{n10quarticd} shows \eqref{n10z2z2}.
\end{proof}

\begin{definition}
Let $(\alg, \lb\dum, \dum \ra)$ be a metrized commutative $\fie$-algebra. An element $f \in \alg$ is a \emph{preidempotent} if $f^{2}$ spans a $1$-dimensional subalgebra isomorphic with $\fie$. A preidempotent is \emph{proper} if it is not a multiple of an idempotent.
\end{definition}

\begin{theorem}\label{raccharacterizationtheorem}
Suppose $\chr \fie \notdivides 30$. For a radial $\infty$-Hsiang algebra $\alg$ that contains a nonzero idempotent the following are equivalent:
\begin{enumerate}[label=$(\arabic*)$, ref=(\arabic*)]
\item\label{racc1} $\alg$ is a radial admissible cubic algebra.
\item\label{racc2} Every nonzero idempotent $e$ in $\alg$ satisfies $n_{\shortminus1}(e) = 0$.
\item\label{racc3} Some nonzero idempotent $e$ in $\alg$ satisfies $n_{\shortminus1}(e) = 0$.
\item\label{racc4} $\alg$ contains no proper preidempotent.
\end{enumerate}
\end{theorem}

\begin{proof}
By Lemma \ref{cubicadmissiblehsianglemma}, every nonzero idempotent $e$ in a radial admissible cubic algebra satisfies $n_{\shortminus1}(e) = 0$. This shows \ref{racc1} implies \ref{racc2}. That \ref{racc2} implies \ref{racc3} is apparent. That \ref{racc3} implies \ref{racc1} is Theorem \ref{n10theorem}.

Finally there is shown the equivalence of \ref{racc4} and \ref{racc2}. If $\alg$ contains a proper preidempotent $f$, then, by supposition, $(f^{2})^{2} = \om f^{2}$ for some $\om \in \fiet$ so $e = \om^{-1}f^{2}$ is an idempotent and $f$ satisfies condition \ref{preidem3} of Lemma \ref{preidempotentlemma}. By Lemma \ref{preidempotentlemma} it follows that $f \in \alg_{e}(-1)$, so $n_{\shortminus1}(e) \geq 1$. This shows that if $\alg$ contains a proper preidempotent then it contains a nonzero idempotent $e$ such that $n_{\shortminus1}(e) \geq 1$. Taking the contrapositive implication, this shows that \ref{racc2} implies \ref{racc4}.

If $\alg$ contains a nonzero idempotent $e$ such that $n_{\shortminus1}(e) \geq 1$, because $\lb \dum, \dum \ra$ is nondegenerate on $\alg_{e}(-1)$, there can be chosen a nonzero $f \in \alg_{e}(-1)$ such that $\lb f, f \ra \neq 0$. By Lemma \ref{preidempotentlemma}, $f^{2} = -\theta \lb f, f \ra e$, so $f$ is a proper preidempotent. This shows that if $\alg$ contains a nonzero idempotent $e$ such that $n_{\shortminus1}(e) \geq 1$ then it contains a proper preidempotent. Taking the contrapositive implication, this shows that \ref{racc4} implies \ref{racc2}.
\end{proof}

\begin{remark}
Although Theorem \ref{raccharacterizationtheorem} shows that if one idempotent $e$ in a radial $\infty$-Hsiang algebra satisfies $n_{\shortminus1}(e) \geq 1$, then all nonzero idempotents satisfy this same condition, it need not be the case that all nonzero idempotents have the same Peirce numbers, as is illustrated by the algebras constructed in Lemma \ref{pcacmlemma}.
\end{remark}

\subsection{Projectively power associative radial \texorpdfstring{$\infty$}{infinity}-Hsiang algebras are those of submaximal Peirce complexity}\label{submaximalprojectivepowerassociativitysection}
The goal of this subsection is to prove Theorem \ref{hsiangppatheorem} and its consequence, Theorem \ref{submaximalequalsppatheorem}.

\begin{theorem}\label{hsiangppatheorem}
Suppose $\chr \fie \notdivides 30$. If a radial $\infty$-Hsiang algebra $\alg$ contains a nonzero idempotent $e$, then it is projectively power associative if and only if at least one of $n_{\shortminus1/2}(e)$ and $n_{\shortminus1}(e)$ is $0$. In this case $\alg$ is projectively Jordan.
\end{theorem}

The following preliminary result is  needed for the proof of Theorem \ref{hsiangppatheorem}.

\begin{lemma}\label{ppaspectrumlemma}
Suppose $\chr \fie \notdivides 30$. Let $\alg$ be a projectively power associative commutative $\fie$-algebra, and let $c$ be as in \eqref{npa0}.
\begin{enumerate}[label=$(\arabic*)$, ref=(\arabic*)]
\item If $e \in \idem(\alg)$, then every eigenvalue $\al\in\fie\setminus\{1, \tfrac12\}$ of $L(e)$ having an eigenvector linearly independent of $e$ satisfies $c(e, e) = \al^{2} - \al$. In particular, there is $\al \in \fie$ such that any eigenvalue of $L(e)$ lying in $\fie$ is contained in $\{1, \tfrac12, \al, 1-\al\}$.
\item If $e \in \szero(\alg)$, then there is $\al \in \fie$ such that any eigenvalue of $L(e)$ lying in $\fie$ is contained in $\{0, \al, -\al\}$.
\end{enumerate}
\end{lemma}

\begin{proof}
By Lemma \ref{ppacharacterizationlemma}, there is $c \in S^{2}\alg^{\ast}$ such that there holds \eqref{npa0}.
Polarizing the first identity of \eqref{npa0} yields
\begin{align}\label{npapolar1}
&\begin{aligned}
0 &  = 2[xy, x, x] + [x^{2}, y, x] + [x^{2}, x, y] \\
&\quad - 2c(x, y)x^{2} - 2c(x, x)xy + 2c(xy, x)x + c(x^{2}, y)x + c(x^{2}, x)y.
\end{aligned}
\end{align}
Suppose $e \in \alg$ satisfies $e^{2} = \ep e$ with $\ep^{2} = \ep$.
Because $[e, y, e] = 0$, taking $x = e$ in \eqref{npapolar1} yields
\begin{align}\label{npapolare1}
\begin{aligned}
0 &  = 2[ey, e, e] + \ep [e, e, y] - \ep c(e, y)e - 2c(e, e)ey + 2c(ey, e)e  + \ep c(e, e)y.
\end{aligned}
\end{align}
Equivalently,
\begin{align}\label{npapolare2}
\begin{aligned}
0 & = (2L(e)^{3} - 3\ep L(e)^{2} + (\ep - 2c(e, e))L(e) + \ep c(e, e)\id_{\alg} - \ep e \tensor c(e, \dum) + 2 e\tensor c(L(e)(\dum), e)\\
& = (2L(e) - \ep \id_{\alg})(L(e)^{2} - \ep L(e) - c(e, e)\id_{\alg}) - \ep e \tensor c(e, \dum) + 2 e\tensor c(L(e)(\dum), e).
\end{aligned}
\end{align}
Since $L(e)e = \ep e$, composing \eqref{npapolare2} on the left with $L(e) - \ep\id_{\alg}$ annihilates the terms with image in $\fie\{e\}$ and yields
\begin{align}\label{npapolare3}
0 & =(L(e) - \ep\id_{\alg})(2L(e) - \ep \id_{\alg})(L(e)^{2} - \ep L(e) - c(e, e)\id_{\alg}).
\end{align}
Suppose $x \in \ker(L(e) - \al \id_{\alg})$ for some $\al \in \fie$. Applying \eqref{npapolare2} to $x$ yields
\begin{align}\label{npapolareig}
0 &= (2\al - \ep)\left((\al^{2} - \ep \al - c(e, e))x + c(e, x)e \right).
\end{align}
If $2\al \neq \ep$ and $x$ is linearly independent of $e$ then \eqref{npapolareig} implies $c(e, x) = 0$ and $c(e, e) = \al^{2} - \ep \al = -\al(\ep - \al)$. In particular, if $\ker(L(e) - \al \id_{\alg})$ and $\ker(L(e) - \be \id_{\alg})$ are nonzero for distinct $\al$ and $\be$ not contained in $\{\ep, \ep/2\}$, then $\be = \ep - \al$. Consequently, there is $\al \in \fie$ such that any eigenvalue of $L(e)$ lying in $\fie$ is contained in $\{\ep, \ep/2, \al, \ep-\al\}$.
\end{proof}

\begin{proof}[Proof of Theorem \ref{hsiangppatheorem}]
Suppose $\alg$ is a projectively power associative radial $\infty$-Hsiang algebra, let $c$ be as in \eqref{npa0}, and let $e \in \alg$ be a nonzero idempotent. By Corollary \ref{inftyhidemcorollary}, $L(e)$ is diagonalizable over $\fie$ with spectrum contained in $\{1, -1,-\tfrac12, \tfrac12\}$, and $\alg_{e}(1) = \fie\{e\}$. If $n_{\shortminus1}(e) \geq 1$ and $n_{\shortminus1/2}(e) \geq 1$, then Lemma \ref{ppaspectrumlemma} yields $c(e, e) = (-1)^{2} - (-1) = 2$ and $c(e, e) = \tfrac14 + \tfrac12 = \tfrac34$, so $\tfrac54 = 0$, which is impossible because $\chr\fie\neq5$. Hence at least one of $n_{\shortminus1/2}(e)$ and $n_{\shortminus1}(e)$ equals $0$.

By Theorem \ref{n12pseudotheorem}, if $n_{\shortminus1/2}(e) = 0$ then $\alg$ is radial pseudocomposition, and by Lemma \ref{pseudopjlemma} a radial pseudocomposition algebra is projectively Jordan. By Theorem \ref{n10theorem}, if $n_{\shortminus1}(e) = 0$ then $\alg$ is admissible cubic, and by Lemma \ref{acpjlemma} an admissible cubic algebra is projectively Jordan.
\end{proof}

Theorem \ref{submaximalequalsppatheorem} is the form of Theorem \ref{thmA} for an algebra that contains a nonzero idempotent over $\fie$.

\begin{theorem}\label{submaximalequalsppatheorem}
Suppose $\chr \fie \notdivides 30$. For a radial $\infty$-Hsiang $\fie$-algebra $\alg$ that contains a nonzero idempotent the following are equivalent:
\begin{enumerate}[label=$(\arabic*)$, ref=(\arabic*)]
\item $\alg$ is projectively power associative.
\item $\alg$ contains a nonzero idempotent having Peirce complexity at most $3$.
\item Every nonzero idempotent in $\alg$ has Peirce complexity at most $3$.
\end{enumerate}
In the case there hold these equivalent conditions, $\alg$ is projectively Jordan.
\end{theorem}

\begin{proof}
This follows from combining Theorems \ref{hsiangppatheorem} and \ref{n12ptheorem}.
\end{proof}

\begin{example}
By Lemma \ref{pseudopjlemma} an appropriate unitalization of a radial pseudocomposition algebra is Jordan. By Lemma \ref{nohalveslemma} the $(-1)$-spectral extension of an $n$-dimensional metrized vector space $(\balg, h)$ viewed as a metrized commutative algebra with trivial multiplication is a radial pseudocomposition algebra, and Example \ref{projectivespinfactorexample} shows that its unitalization is isomorphic with a direct sum of the base field and a spin factor Jordan algebra.
\end{example}

\subsection{From one idempotent to all idempotents: proof of Theorem \ref{thmA}}\label{sec:proofB}
Theorem \ref{thm:A} describes a single idempotent of submaximal Peirce complexity, and Theorem \ref{submaximalpeirceclassificationtheorem} passes from one idempotent to all of them. Theorem \ref{thmA} is deduced from these and from Theorem \ref{hsiangppatheorem} at the end of this subsection.

Theorem \ref{thm:A} describes the possibilities for a single idempotent of submaximal Peirce complexity.

\begin{theorem}\label{thm:A}
Suppose $\chr \fie\notdivides 30$.
Let $\alg$ be a radial $\infty$-Hsiang $\fie$-algebra with Hsiang constant $\theta$ that contains a nonzero idempotent $e$ having submaximal Peirce complexity. Then exactly one of the following possibilities occurs:
\begin{enumerate}[label=$(\arabic*)$, ref=(\arabic*)]
\item\label{smp1} $e$ has Peirce complexity $1$ and $\alg$ is isomorphic with the field $\fie$ metrized by $\lb x, y\ra = \theta^{-1}xy$.
\item\label{smp2} $e$ has Peirce complexity $2$. In this case $n_{1/2}(e) = 0$ and there holds one of the following:
\begin{enumerate}[label=$(\arabic{enumi}{}\alph*)$, ref=(\arabic{enumi}{}\alph*)]
\item\label{smp2a} If $n_{-1/2}(e) = 0$, $(\alg, \theta\lb\dum,\dum\ra)$ is isomorphic with the $(-1)$-spectral extension of a metrized trivial $\fie$-algebra of positive dimension. In this case $(\alg, \theta \lb \dum, \dum\ra)$ is a radial pseudocomposition algebra with constant $1$.
\item\label{smp2b} If $n_{-1}(e) = 0$, $(\alg, \theta\lb\dum,\dum\ra)$ is isomorphic with the $(-\tfrac{1}{2})$-spectral extension of a radial pseudocomposition $\fie$-algebra with constant $1$. In this case $(\alg, \theta \lb \dum, \dum\ra)$ is a radial admissible cubic algebra with constant $1$.
\end{enumerate}
\item\label{smp3} $e$ has Peirce complexity $3$. In this case $n_{1/2}(e) \neq 0$ and there holds one of the following:
\begin{enumerate}[label=$(\arabic{enumi}{}\alph*)$, ref=(\arabic{enumi}{}\alph*)]
\item\label{smp3a} If $n_{-1/2}(e) = 0$, $(\alg, \lb \dum, \dum\ra)$ is a radial pseudocomposition algebra with constant $\theta$.
\item\label{smp3b} If $n_{-1}(e) = 0$, $(\alg, \lb \dum, \dum\ra)$ is a radial admissible cubic algebra with constant $\theta$.
\end{enumerate}
\end{enumerate}
\end{theorem}
\begin{proof}
Lemma \ref{radialpeircecomplexityonelemma} shows that if $e$ has Peirce complexity $1$ then $\alg$ is as in \ref{smp1}.
Theorem \ref{peircecomplexity2theorem} shows \ref{smp2}.
Theorem \ref{n12ptheorem} shows that if $n_{1/2}(e) = 0$ then $n_{-1}(e)n_{-1/2}(e) = 0$, which implies that if $e$ has Peirce complexity $3$ then $n_{1/2}(e) \neq 0$. That in this case $\alg$ is as in \ref{smp3a} or \ref{smp3b} follows from Theorems \ref{noanisotropicsquarezerotheorem} and \ref{raccharacterizationtheorem}.
\end{proof}

Passing to a field extension removes the hypothesis that an idempotent exists over $\fie$, and the conclusion descends to $\fie$.

\begin{theorem}\label{submaximalpeirceclassificationtheorem}
Suppose $\chr\fie\notdivides 30$. Let $\alg$ be a radial $\infty$-Hsiang $\fie$-algebra with Hsiang constant $\theta$. The following are equivalent:
\begin{enumerate}[label=$(\arabic*)$, ref=(\arabic*)]
\item\label{thmB1} for some field extension $\fiel/\fie$, $\alg\tensor_{\fie}\fiel$ contains a nonzero idempotent of submaximal Peirce complexity;
\item\label{thmB2} $(\alg, \lb\dum,\dum\ra)$ is a radial pseudocomposition algebra or a radial admissible cubic algebra with constant $\theta$, and $\alg\tensor_{\fie}\fiel$ contains a nonzero idempotent for some field extension $\fiel/\fie$.
\end{enumerate}
When they hold, for every field extension $\fiel/\fie$ every nonzero idempotent $f$ of $\alg\tensor_{\fie}\fiel$ satisfies $n_{\shortminus1/2}(f) = 0$ if $\alg$ is a radial pseudocomposition algebra and $n_{\shortminus1}(f) = 0$ if $\alg$ is a radial admissible cubic algebra; in particular every such $f$ has submaximal Peirce complexity. The two cases exclude each other unless $\dim\alg = 1$, in which case $\alg$ is isomorphic with $\fie$ metrized by $\lb x, y\ra = \theta^{-1}xy$.
\end{theorem}

\begin{proof}[Proof of Theorem \ref{submaximalpeirceclassificationtheorem}]
\ref{thmB1}$\Rightarrow$\ref{thmB2}. Let $f$ be a nonzero idempotent of $\alg\tensor_{\fie}\fiel$ of submaximal Peirce complexity. By Lemma \ref{basechangelemma}, $\alg\tensor_{\fie}\fiel$ is a radial $\infty$-Hsiang $\fiel$-algebra with Hsiang constant $\theta$, and by Theorem \ref{n12ptheorem}, $n_{\shortminus1}(f) = 0$ or $n_{\shortminus1/2}(f) = 0$. If $n_{\shortminus1/2}(f) = 0$, Theorem \ref{n12pseudotheorem}, applied to $\alg\tensor_{\fie}\fiel$, gives $x^{3} = \theta\lb x, x\ra x$ for all $x\in\alg\tensor_{\fie}\fiel$, in particular for all $x\in\alg$, so $\alg$ is a radial pseudocomposition algebra with constant $\theta$. If $n_{\shortminus1}(f) = 0$, Theorem \ref{n10theorem} gives in the same way $(x^{2})^{2} = \theta\lb x, x^{2}\ra x$ for all $x\in\alg$, so $\alg$ is a radial admissible cubic algebra with constant $\theta$.

The remaining assertions. Let $\fiel/\fie$ be any field extension. The identities $x^{3} = \theta\lb x, x\ra x$ and $(x^{2})^{2} = \theta\lb x, x^{2}\ra x$ are homogeneous of degrees $3$ and $4$, so, as $\chr\fie\notdivides 6$, each is equivalent to the vanishing of its full polarization, which is multilinear; hence each passes from $\alg$ to $\alg\tensor_{\fie}\fiel$. By Lemma \ref{pseudocompositionnm12lemma}, respectively Lemma \ref{cubicadmissiblehsianglemma}, every nonzero idempotent $f$ of $\alg\tensor_{\fie}\fiel$ satisfies $n_{\shortminus1/2}(f) = 0$, respectively $n_{\shortminus1}(f) = 0$. This gives the statement about idempotents and, applied to an extension over which an idempotent exists, \ref{thmB2}$\Rightarrow$\ref{thmB1}.

Suppose $\alg$ is both a radial pseudocomposition algebra and a radial admissible cubic algebra, and let $f$ be a nonzero idempotent of $\alg\tensor_{\fie}\fiel$. Then $n_{\shortminus1}(f) = n_{\shortminus1/2}(f) = 0$. If $n_{1/2}(f)\neq 0$, $f$ would have Peirce complexity $2$ with $n_{1/2}(f)\neq0$, contradicting Theorem \ref{peircecomplexity2theorem}; hence $f$ has Peirce complexity $1$, and by Lemma \ref{radialpeircecomplexityonelemma} $\dim\alg = \dim_{\fiel}(\alg\tensor_{\fie}\fiel) = 1$. Writing $\alg = \fie\{a\}$, $a^{2} = \mu a$ with $\mu\neq0$ because the multiplication of $\alg$ is nontrivial, so $\mu^{-1}a$ is an idempotent of $\alg$, and Lemma \ref{radialpeircecomplexityonelemma} applies over $\fie$.
\end{proof}

The separable closure plays no role in Theorem \ref{submaximalpeirceclassificationtheorem} beyond providing an idempotent: any field extension over which $\alg\tensor_{\fie}\fiel$ has an idempotent of submaximal Peirce complexity can be used, and the conclusion then holds over every field extension.

\begin{proof}[Proof of Theorem \ref{thmA}]
Let $\fiel_{0}/\fie$ be an extension such that $\alg\tensor_{\fie}\fiel_{0}$ contains a nonzero idempotent, which exists by hypothesis.

\ref{thmA1}$\Leftrightarrow$\ref{thmA2}. That \ref{thmA2} implies \ref{thmA1} follows by taking $\fiel = \fiel_{0}$. Conversely, if \ref{thmA1} holds, then by Theorem \ref{submaximalpeirceclassificationtheorem}, $\alg$ is a radial pseudocomposition algebra or a radial admissible cubic algebra, and every nonzero idempotent $f$ of every $\alg\tensor_{\fie}\fiel$ satisfies $n_{\shortminus1/2}(f) = 0$ or $n_{\shortminus1}(f) = 0$, respectively. This gives \ref{thmA2}, and also the dichotomy \ref{thmAa}--\ref{thmAb}, including the statement that the two cases exclude each other unless $\dim\alg = 1$.

\ref{thmA1}$\Rightarrow$\ref{thmA4}. By what was just shown, $\alg$ is a radial pseudocomposition algebra or a radial admissible cubic algebra with constant $\theta$, so it is projectively Jordan by Lemma \ref{pseudopjlemma}, respectively Lemma \ref{acpjlemma}, with $c = 2\theta\lb\dum,\dum\ra$, respectively $c = \tfrac34\theta\lb\dum,\dum\ra$. The last assertion of Theorem \ref{thmA} is Lemma \ref{pseudounitalizationlemma}, respectively Lemma \ref{acunitalizationlemma}.

\ref{thmA4}$\Rightarrow$\ref{thmA3}. A Jordan algebra over a field of characteristic not $2$ is power associative \cite{Jacobson-jordan}, so a projectively Jordan algebra is projectively power associative.

\ref{thmA3}$\Rightarrow$\ref{thmA1}. Let $c \in S^{2}\alg^{\ast}$ be such that \eqref{npa0} holds. Both identities in \eqref{npa0} are homogeneous of degree $4$ in $x$; as $\chr\fie\notdivides 6$, each is equivalent to the vanishing of its full polarization, which is multilinear, so they hold in $\alg\tensor_{\fie}\fiel_{0}$ for the $\fiel_{0}$-bilinear extension of $c$. By Lemma \ref{ppacharacterizationlemma}, $\alg\tensor_{\fie}\fiel_{0}$ is projectively power associative, and by Lemma \ref{basechangelemma} it is a radial $\infty$-Hsiang $\fiel_{0}$-algebra with Hsiang constant $\theta$. By Theorem \ref{hsiangppatheorem}, applied over $\fiel_{0}$, every nonzero idempotent $f$ of $\alg\tensor_{\fie}\fiel_{0}$ satisfies $n_{\shortminus1/2}(f) = 0$ or $n_{\shortminus1}(f) = 0$, so has submaximal Peirce complexity.
\end{proof}

\subsection{The classification}
Combined with the classifications of Meyberg--Osborn and Elduque--Okubo recalled in Section \ref{summaryclassificationsection}, Theorem \ref{thmA} gives a complete description of the radial $\infty$-Hsiang algebras of submaximal Peirce complexity. Over an algebraically closed field it takes the following form.

\begin{corollary}\label{cor:classification}
Suppose $\chr\fie\notdivides 30$ and $\fie$ is algebraically closed. A radial $\infty$-Hsiang $\fie$-algebra $(\alg, \lb\dum,\dum\ra)$ with Hsiang constant $\theta$ contains a nonzero idempotent of submaximal Peirce complexity if and only if $(\alg, \theta\lb\dum,\dum\ra)$ is isomorphic to one of the algebras listed in Table \ref{tab:classification}.
\end{corollary}
\begin{proof}
By Theorem \ref{thmA}, $\alg$ is a radial pseudocomposition algebra or a radial admissible cubic algebra with constant $\theta$, so $(\alg, \theta\lb\dum,\dum\ra)$ is one of \ref{MO1}--\ref{MO3} or one of \ref{EO1}--\ref{EO6}. Here \ref{EO2} is excluded because the multiplication of $\alg$ is nontrivial and \ref{EO4} because $\fie$ is algebraically closed, and \ref{EO1} coincides with \ref{MO1}. Conversely, the algebras of Table \ref{tab:classification} are radial pseudocomposition or radial admissible cubic algebras with constant $1$ that contain nonzero idempotents, so they are radial $\infty$-Hsiang algebras of submaximal Peirce complexity by Lemmas \ref{pseudocompositionnm12lemma} and \ref{cubicadmissiblehsianglemma}. The Peirce numbers and the exactness conditions are computed in the results listed in the last column of the table.
\end{proof}

\begin{table}[htbp]
\centering\footnotesize
\setlength{\tabcolsep}{4pt}
\renewcommand{\arraystretch}{1.25}
\begin{tabular}{@{}>{\raggedright\arraybackslash}p{1.2cm}|>{\raggedright\arraybackslash}p{3.9cm}|>{\raggedright\arraybackslash}p{1.2cm}|>{\raggedright\arraybackslash}p{3.1cm}|>{\raggedright\arraybackslash}p{1.9cm}|>{\raggedright\arraybackslash}p{1.8cm}@{}}
\hline
\textbf{Type} & \textbf{Algebra} & $\dim\alg$ & \textbf{Peirce numbers} & \textbf{Exact} & \textbf{Ref.}\\
\hline
\multicolumn{6}{@{}l}{\textit{Radial pseudocomposition algebras}}\\
\hline
\ref{MO1} & $\fie$ & $1$ & $(0,0,0)$ & no & Lemma \ref{radialpeircecomplexityonelemma}\\
\ref{MO2} & $\lalg(V, b, -1)$, $V$ trivial, $m = \dim V\geq1$ & $m+1$ & $(m,0,0)$;\newline others $(1,0,m-1)$ & iff $(m-1)\cdot1_{\fie} = 0$ & Lemma \ref{nohalveslemma}\\
\ref{MO3} & $\herm_{0}(3,\hur)$, $d = \dim\hur\in\{1,2,4,8\}$ & $3d+2$ & $(d+1,0,2d)$ & yes & Section \ref{isoparametricexample}\\
\hline
\multicolumn{6}{@{}l}{\textit{Radial admissible cubic algebras}}\\
\hline
\ref{EO3} & $\mathcal{A}((V_{1},q_{1}),(V_{2},q_{2}))$, $m_{1}\geq m_{2}\geq 0$, $m_{1}\geq1$ & $1+m_{1}+m_{2}$ & $(0,m_{2}+1,m_{1}-1)$;\newline $(0,m_{1}+1,m_{2}-1)$ if $m_{2}\geq1$ & iff $(m_{1}-m_{2})\cdot1_{\fie} = 0$ & Lemma \ref{spindoublepolarlemma}\\
\ref{EO5} & $\herm(3,\hur)$ with $x\mapsto x^{\#}$, $d\in\{1,2,4,8\}$ & $3d+3$ & $(0,3d+2,0)$;\newline others $(0,d+2,2d)$ & no & Lemma \ref{pcacmlemma}\\
\ref{EO6} & $\herm_{0}(4,\hur)$, $d\in\{1,2,4\}$ & $6d+3$ & $(0,3d+2,3d)$ & yes & Corollary \ref{exactaccorollary}\\
\hline
\end{tabular}
\caption{\small Radial $\infty$-Hsiang algebras of submaximal Peirce complexity over an algebraically closed field $\fie$ with $\chr\fie\notdivides 30$, up to rescaling of the metric. Here $m_{i} = \dim V_{i}$; the Peirce numbers $(n_{\shortminus1}, n_{\shortminus1/2}, n_{1/2})$ are those of a distinguished idempotent, followed by those of the remaining idempotents when they differ. Exactness conditions are identities in $\fie$. The algebra $\fie$ is both \ref{MO1} and \ref{EO1}; there is no other overlap.}\label{tab:classification}
\end{table}

\section{Derivations and idempotents of projectively Jordan radial \texorpdfstring{$\infty$}{infinity}-Hsiang algebras}\label{sec:pj}
This section describes the derivations and the idempotents of the radial $\infty$-Hsiang algebras of submaximal Peirce complexity, which by Theorem \ref{thmA} are the projectively Jordan ones.

\subsection{Derivations of radial \texorpdfstring{$\infty$}{infinity}-Hsiang algebras having submaximal Peirce complexity}

\begin{lemma}\label{dxylemma}
Suppose $\chr \fie \neq 2$. Let $\alg$ be a projectively Jordan commutative $\fie$-algebra with associated symmetric bilinear form $c \in S^{2}\alg^{\ast}$ satisfying \eqref{projjordan0}. For $x, y \in \alg$, the endomorphisms $D_{x, y} \in \eno(\alg)$ defined by
\begin{align}\label{dxydefined}
D_{x, y} = [L(x), L(y)] + x\tensor c(y, \dum) - y \tensor c(x, \dum),
\end{align}
satisfy
\begin{align}\label{dxyidentities}
&D_{y, x} = - D_{x, y}, &D_{x, y}z + D_{y, z}x + D_{z, x}y = 0,
\end{align}
and
\begin{align}\label{njpre3}
\begin{aligned}
0 &= [D_{x, y}, L(z)] - L(D_{x, y}z) + (c(xz, y) - c(x, zy))\Id_{\alg} + z \tensor \left(c(y, L(x)(\dum)) - c(x, L(y)(\dum))\right).
\end{aligned}
\end{align}
for all $x, y, z \in \alg$.
In particular, if $c$ is invariant, then:
\begin{enumerate}[label=$(\arabic*)$, ref=(\arabic*)]
\item\label{dxy1} $D_{x, y}$ is a derivation of $\alg$ for all $x, y \in \alg$.
\item\label{dxy2} $c(D_{x, y}z, w) = - c(z, D_{x, y}w)$ for all $x, y, z, w \in \alg$.
\item\label{dxy3} $[D_{x, y}, D_{z, w}] = D_{D_{x, y}z, w} + D_{z, D_{x, y}w}$ for all $x, y, z, w \in \alg$. Consequently, the span $\fie\{D_{x, y}: x, y \in \alg\}$ is a subalgebra of the Lie algebra of derivations of $\alg$.
\item\label{dxy4} If $D \in \der(\alg)$ satisfies $c(Dx, y) + c(x, Dy) = 0$ for all $x, y \in \alg$, then $[D, D_{x, y}] = D_{Dx, y} + D_{x, Dy}$.
\end{enumerate}
\end{lemma}

\begin{proof}
Because $\chr \fie \neq 2$, polarizing the first identity of \eqref{projjordan0} yields
\begin{align}\label{njpre1}
\begin{aligned}
0 & = [xy, z, w] + [yw, z, x] + [wx, z, y] \\
&\quad - c(x, z)yw - c(z, y)xw - c(z, w)xy + c(xy, z)w +c(yw, z)x + c(xw, z)y\\
& = x(z(yw)) + y(z(xw)) + w(z(xy)) - (xy)(wz) - (yw)(xz) - (wx)(yz) \\
&\quad - c(x, z)yw - c(z, y)wx - c(z, w)xy + c(xy, z)w + c(yw, z)x + c(wx, z)y.
\end{aligned}
\end{align}
Antisymmetrizing \eqref{njpre1} in $x$ and $z$ yields
\begin{align}\label{njpre2}
\begin{aligned}
0 &= x(z(yw)) - z(x(yw)) + y(z(xw)) - y(x(zw))  + w(z(xy))- w(x(zy))  \\
&\quad + c(x, y)wz - c(z, y)wx + c(x, w)zy - c(z, w)xy + c(yw, z)x - c(yw, x)z \\
&\quad + (c(xy, z) - c(zy, x))w + (c(wx, z) - c(wz, x))y.
\end{aligned}
\end{align}
The identities \eqref{dxyidentities} are immediate consequences of the definition \eqref{dxydefined} of $D_{x, y}$.
Rewriting \eqref{njpre2} using \eqref{dxyidentities} yields \eqref{njpre3} after interchanging $y$ and $z$. From \eqref{njpre3} it is immediate that if $c$ is invariant, then $D_{x, y}$ is a derivation. Claims \ref{dxy2}, \ref{dxy3}, and \ref{dxy4} follow from straightforward computations using the invariance of $c$.

An alternative proof that $D_{x, y}$ is a derivation if $c$ is invariant is the following. Since the
$c$-unitalization $J$ of $\alg$ is Jordan, the commutator
$[L_J(x),L_J(y)]$ is a derivation of $J$.
By commutativity it annihilates the unit, and by
invariance of $c$ it preserves $\alg$, since the scalar
component of $[L_J(x),L_J(y)]z$ is
$c(x,yz)-c(y,xz)=0$ for $z\in\alg$.
Its restriction to $\alg$ is therefore a derivation
which has the form \eqref{dxydefined}.
\end{proof}

\begin{corollary}\label{dxyidealcorollary}
Suppose $\chr \fie \notdivides 30$. Let $\alg$ be a radial $\infty$-Hsiang $\fie$-algebra that has submaximal Peirce complexity. For $x, y \in \alg$, let $D_{x, y}$ be defined as in \eqref{dxydefined}. If $\alg$ contains a nonzero idempotent $e$, define a linear map $\delta_{e}:\alg \to \der(\alg)$ by $\delta_{e}(x) = D_{e, x}$. Then:
\begin{enumerate}[label=$(\arabic*)$, ref=(\arabic*)]
\item\label{dxyideal} The span $\fie\{D_{x, y}: x, y \in \alg\}$ is an ideal in the Lie algebra $\der(\alg)$ of derivations of $\alg$.

\item\label{dexkernel} $\ker \delta_{e} = \alg_{e}(1/2)^{\perp}$.
\item\label{n12derbound} $\dim \der(\alg) \geq \dim \delta_{e}(\alg_{e}(1/2)) = n_{1/2}(e)$.
\item\label{dexeycommutators} If $x, y \in \alg_{e}(1/2)$, then $[D_{e, x}, D_{e, y}] = -(\tfrac{1}{4} + c(e, e))D_{x, y}$ where $c$ is the associated symmetric bilinear form $c \in S^{2}\alg^{\ast}$ satisfying \eqref{projjordan0}.
\end{enumerate}
\end{corollary}

\begin{proof}
If $\dim \alg = 1$ there is nothing to prove, so suppose $\dim \alg > 1$. Because $e$ has submaximal Peirce complexity, by Theorems \ref{peircecomplexity2theorem} and \ref{n12ptheorem}, one of $n_{-1/2}(e)$ and $n_{-1}(e)$ must be nonzero and the other must be zero. By Theorem \ref{hsiangppatheorem} and Lemmas \ref{pseudopjlemma} and \ref{acpjlemma}, either $n_{-1/2}(e) = 0$ and $\alg$ is radial pseudocomposition with $c = 2\theta \lb \dum, \dum \ra$ or $n_{-1}(e) = 0$ and $\alg$ is radial admissible cubic with $c = \tfrac{3}{4}\theta \lb \dum, \dum \ra$.

Because $\idem(\alg)$ is nonempty, by Corollary \ref{cor:derivationskew}, any derivation $D \in \der(\alg)$ satisfies $\lb Dx, y \ra = -\lb x, Dy\ra$, so, by the preceding paragraph, $D$ satisfies $c(Dx, y) = - c(x, Dy)$.
By \ref{dxy4} of Lemma \ref{dxylemma}, $[D, D_{x, y}] = D_{Dx, y} +D_{x, Dy}$ for all $x, y \in \alg$, which shows claim \ref{dxyideal}.

Let $\al \notin \{1, 1/2\}$ be such that $n_{\al}(e) \geq 1$. By the proof of Lemma \ref{ppaspectrumlemma}, $c(e, e) = \al^{2} - \al$ and $c(e, x) =0$ for $x \in \alg_{e}(\al)$.
Define a linear map $\phi_{e}:\alg \to \alg$ by $\phi_{e}(x) = \delta_{e}(x)e = D_{e, x}e$.
A computation shows $\phi_{e}(x) = D_{e, x}e = 0$ for $x \in \alg_{e}(\al)$. As also $e \in \ker \phi_{e}$, this shows $\fie\{e\} \oplus \alg_{e}(\al) \subset \ker \phi_{e}$. If $x \in \alg_{e}(1/2)$ is nonzero, then
\begin{align}\label{deltaex}
\phi_{e}(x) = D_{e, x}e = -(\tfrac{1}{4} + c(e, e))x
\end{align}
is nonzero because $c(e, e) = \al^{2} -\al$ does not equal $-\tfrac{1}{4}$ (as $\al \neq \tfrac12$). 
Hence $\phi_e$, and consequently $\delta_e$, is
injective on $\alg_e(1/2)$. It follows that $\dim\der(\alg)
\geq\dim\delta_e(\alg_e(1/2)) =n_{1/2}(e)$, which proves \ref{n12derbound}.

To show \ref{dexkernel}, it suffices to show $D_{e, x} = 0$ for $x \in \alg_{e}(1/2)^{\perp}$. The admissible cubic and pseudocomposition cases are treated separately.

First, suppose $n_{-1}(e) = 0$, so that $\alg$ is radial admissible cubic and $D_{e, x} = [L(e), L(x)] + \tfrac{3}{4}\theta(e \tensor \lb x, \dum \ra- x \tensor \lb e, \dum \ra)$. Suppose that $x \in \alg_{e}(-1/2)$. That $D_{e, x}e = 0$ is immediate. For $y \in \alg_{e}(-1/2)$, $xy \in \fie\{e\} \oplus \alg_{e}(-1/2)$ by the fusion rules, and $e(xy) = -\tfrac{3}{4}\theta \lb x, y \ra e - \tfrac{1}{2}xy$ from which it follows that $D_{e, x}y = 0$. For $z \in \alg_{e}(1/2)$, by the fusion rules $xz \in \alg_{e}(1/2)$, from which it follows that $D_{e, x}z = 0$. This shows $D_{e, x} = 0$ if $x \in \alg_{e}(-1/2)$. As $D_{e, e} = 0$ and $\alg_{e}(1/2)^{\perp} = \fie\{e\}\oplus \alg_{e}(-1/2)$, this shows \ref{dexkernel} in the case $n_{-1}(e) = 0$.

Now suppose $n_{-1/2}(e) = 0$, so that $\alg$ is radial pseudocomposition and $D_{e, x} = [L(e), L(x)] + 2\theta(e \tensor \lb x, \dum \ra- x \tensor \lb e, \dum \ra)$. Suppose that $x \in \alg_{e}(-1)$. That $D_{e, x}e = 0$ is immediate. For $y \in \alg_{e}(-1)$, $xy = -\theta \lb x, y \ra e$ by Lemma \ref{minusonepeircelemma}, from which it follows that $D_{e, x}y = 0$. For $z \in \alg_{e}(1/2)$, by the fusion rules $xz \in \alg_{e}(1/2)$, from which it follows that $D_{e, x}z = 0$. This shows $D_{e, x} = 0$ if $x \in \alg_{e}(-1)$. As $D_{e, e} = 0$ and $\alg_{e}(1/2)^{\perp} = \fie\{e\}\oplus \alg_{e}(-1)$, this shows \ref{dexkernel} in the case $n_{-1/2}(e) = 0$.

In particular, by \ref{dexkernel},
$\im\delta_e=\delta_e(\alg_e(1/2))$.
By the fusion rules, in either case, if $x, y \in \alg_{e}(1/2)$ then $xy \in \alg_{e}(1/2)^{\perp}$. As $L(e)$ preserves $\alg_{e}(1/2)^{\perp}$ it follows that $D_{e, x}y = e(xy) - x(ey) + c(x, y)e \in \alg_{e}(1/2)^{\perp}$ so that $D_{e, D_{e, x}y}= 0$ by \ref{dexkernel}.
By \ref{dxy3} of Lemma \ref{dxylemma} and \eqref{deltaex},
\begin{align}\label{eq:u61}
[D_{e, x}, D_{e, y}] = D_{D_{e, x}e, y} + D_{e, D_{e, x}y} = -(\tfrac{1}{4} + c(e, e))D_{x, y},
\end{align}
which shows \ref{dexeycommutators}.
\end{proof}

\begin{corollary}\label{homogeneousidempotentcorollary}
Let $\alg$ be a real radial $\infty$-Hsiang algebra
of submaximal Peirce complexity. Every connected
component of $\idem(\alg)$ is a smooth submanifold
of $\alg$, of dimension $n_{1/2}(e)$ for any $e$ in
the component, and an orbit of the identity component of
$\Aut(\alg)$.
\end{corollary}

\begin{proof}
Let $e\in\idem(\alg)$ and set $F(x)=x^2-x$.
Since $dF_e=2L(e)-\Id_{\alg}$, there holds
$\ker dF_e=\alg_e(1/2)$. On the other hand,
by the proof of Corollary \ref{dxyidealcorollary},
$D_{e,x}e=-(\tfrac14+c(e,e))x$ with
$\tfrac14+c(e,e)\neq0$ for $x\in\alg_e(1/2)$, so that
\begin{align*}
\alg_e(1/2)\subseteq\der(\alg)e
=T_e(\Aut(\alg)^{\circ}\cdot e)
\subseteq\ker dF_e=\alg_e(1/2).
\end{align*}
Let $\pi$ be a linear projection of $\alg$ onto
$\im dF_e$. By the implicit function theorem, near $e$
the zero locus of $\pi\circ F$ is a smooth submanifold
of dimension $n_{1/2}(e)$ containing $\idem(\alg)$
locally. Since the orbit of $e$ has the same dimension,
it contains a neighborhood of $e$ in this submanifold.
Thus every orbit of $\Aut(\alg)^{\circ}$ is open in
$\idem(\alg)$. Since these orbits are connected and
partition $\idem(\alg)$, they are its connected
components.
\end{proof}

\begin{remark}
Corollary \ref{homogeneousidempotentcorollary} answers
Question~3 of \cite[Section~9]{Fox-Tkachev-flows}
in the case of submaximal Peirce complexity, with the
automorphism group replaced by its identity component.
The same argument, with the holomorphic implicit function
theorem, shows that if $\alg$ is a complex radial
$\infty$-Hsiang algebra of submaximal Peirce complexity,
then every connected component of $\idem(\alg)$ is a
complex submanifold of $\alg$ and an orbit of the identity
component of $\Aut(\alg)$.
\end{remark}

\subsection{Idempotents in a radial \texorpdfstring{$\infty$}{infinity}-Hsiang algebra of submaximal Peirce complexity}
This section studies idempotents in radial $\infty$-Hsiang algebras of submaximal Peirce complexity.

Recall that if $\alg$ is a radial $\infty$-Hsiang algebra of submaximal Peirce complexity and $\dim\alg\ge2$, $e\in \idem(\alg)$, then there is $\lambda\in \{-1,-\tfrac12\}$ such that
\begin{align}\label{submax01}
\alg=\fie\{e\}\oplus \alg_e(\tfrac12)\oplus \alg_e(\lambda).
\end{align}
The eigenvalue $\lambda$ is called the \emph{negative eigenvalue} of $e$.

\begin{lemma}
Suppose $\chr \fie \notdivides 30$. Suppose a radial $\infty$-Hsiang algebra $\alg$ contains a nonzero idempotent $e$ of Peirce complexity at most $3$ and let $\lambda\in \{-1,-\tfrac12\}$ be the negative eigenvalue of $e$. Then for any $x\in \alg_e(\tfrac12)$
\begin{align}
\label{submax02}
ex^2&=\tfrac{1-\lambda}{2}\theta\lb x, x \ra e+\lambda x^2,\\
\label{submax03}
x^3&=\tfrac{1-\lambda}{2}\theta\lb x, x \ra x,\\
\label{submax04}
(x^2)^2&=(1+2\lambda)\theta\lb x, x \ra x^2.
\end{align}
In particular, the subspaces $\fie\{x,x^2\}$ and $\fie\{e,x,x^2\}$ are subalgebras of $\alg$.
\end{lemma}

\begin{proof}
Because $\scalh{x^{2}}{e}=\tfrac12\scalh{x}{x}$ and, by the fusion rules, $x^2\in \alg_e(\tfrac12)^\perp=\fie\{e\}\oplus \alg_e(\lambda)$, there holds $x^2=\tfrac12\theta\lb x, x\ra e+x_\lambda,$
where $x_\lambda\in \alg_e(\lambda)$. Consequently, $ex^2=\tfrac12\theta\lb x, x \ra e+\lambda x_\lambda=\tfrac12(1-\lambda)\theta\lb x, x \ra e+\lambda x^2$, showing \eqref{submax02}.
For $\lambda=-1$, by Theorem \ref{n12pseudotheorem}, $\alg$ is radial pseudocomposition, and \eqref{submax03} follows from the pseudocomposition identity \eqref{n12pseudo}. For $\lambda=-1/2$, \eqref{submax03} follows from \eqref{n10half} of Lemma \ref{nm1identitieslemma}. Finally, \eqref{submax04} follows from substituting \eqref{submax03} in \eqref{erh2} and noting that $\lb x, x^{2} \ra = 0$.
\end{proof}

\begin{lemma}\label{wwwlemma}
Suppose $\chr \fie \notdivides 30$. Suppose a radial $\infty$-Hsiang algebra $\alg$ contains a nonzero idempotent $e$ of Peirce complexity at most $3$ and let $\lambda\in \{-1,-\tfrac12\}$ be the negative eigenvalue of $e$.
For any $x\in \alg_e(\tfrac12)$ there exists $w\in \fie\{e,x^2\}$ such that:
\begin{enumerate}[label=$(\arabic*)$, ref=(\arabic*)]
\item
\label{www1}
$2ew=w-x^2$;
\item
\label{www2}
$wx=0$;
\item
\label{www3}
$w^2=qx^2$, where $q:=\tfrac{1+2\lambda^2}{(1-2\lambda)^2}\theta \lb x, x\ra $.
\end{enumerate}
Suppose additionally that there exists $\rho\in \fie$ such that $q\rho^2-\rho+1=0$. Then $y:=e+x+\rho w\in \idem(\alg)$. Furthermore, $\theta\scalh{y}{y}=1$ and $\scalh{y-e}{x^2}=0$.
\end{lemma}

\begin{proof}
Define $w=\tfrac1{1-2\lambda}(x^2-(1-\lambda)\theta \lb x, x\ra e)$. Then \eqref{submax02} implies \ref{www1} and  \eqref{submax03} implies \ref{www2}.
Squaring $w$ and simplifying the result using \eqref{submax02} and \eqref{submax04} yields
\begin{align}\label{eq:u62}
(1-2\lambda)^2w^2=(x^2)^2-2(1-\lambda)\theta \lb x, x\ra ex^2+(1-\lambda)^2\theta^2\lb x, x\ra ^2e= (1+2\lambda^2)\theta \lb x, x\ra x^2,
\end{align}
which shows \ref{www3}.
Finally, using \eqref{submax02} and \eqref{submax04} yields
\begin{align}\label{eq:u63}
\begin{aligned}
y^2 - y&=e+x^2+\rho^2w^2+2ex+2\rho ew+2\rho xw - e - x - \rho w\\
&= x^2+q\rho ^2x^2 -\rho x^2=(q\rho ^2-\rho +1)x^2
\end{aligned}
\end{align}
while $\scalh{y-e}{x^2}=\scalh{w}{x^2}=0$ follows from \eqref{submax03}. That $\theta \lb y, y \ra = 1$ follows from Corollary \ref{inftyhidemcorollary}. These suffice to prove the final claim. For the final observation, alternatively, direct computation using \eqref{submax03} and $\lb x, x^{2}\ra = 0$ and $\lb x, w\ra = 0$ shows that $\theta \lb y, y \ra = 1 - \tfrac{(1+\la)(1 + 2\la)}{(1-2\la)^{2}}\theta^{2}\lb x, x \ra^{2}$, which equals $1$ because $\la \in \{-1, -\tfrac{1}{2}\}$.
\end{proof}

\begin{remark}\label{rem:wwwchart}
If $\fie=\rea$, then $1-4q>0$ for $x\in\alg_{e}(\tfrac12)$ near $0$, and $\rho(x)=2/(1+\sqrt{1-4q})$ is a smooth solution of $q\rho^{2}-\rho+1=0$. Because $w\in\fie\{e,x^{2}\}\subset\alg_{e}(\tfrac12)^{\perp}$, the map $x\mapsto e+x+\rho(x)w$ is an injective immersion of a neighborhood of $0$ in $\alg_{e}(\tfrac12)$ into $\idem(\alg)$, and by Corollary \ref{homogeneousidempotentcorollary} its image is a neighborhood of $e$ in $\idem(\alg)$, so it is an explicit local chart.
\end{remark}

Combining Lemma~\ref{pseudopjlemma} and Lemma~\ref{acpjlemma} implies

\begin{corollary}\label{cor:2cases}
Suppose $\chr \fie \notdivides 30$. Suppose a radial $\infty$-Hsiang algebra $\alg$ contains a nonzero idempotent $e$ of Peirce complexity at most $3$ and let $\lambda\in \{-1,-\tfrac12\}$ be the negative eigenvalue of $e$. Then $\alg$ is projectively Jordan with associated bilinear form $c = -\tfrac{1+5\lambda}{2}\theta\scalh{\dum}{\dum}$, in other words,
\begin{align}
\label{submax00}
[x^{2}, y, x] =-\tfrac{1+5\lambda}{2}\theta(\scalh{x}{y} x^{2}- \scalh{x^2}{y}x), \qquad \text{for all}\,\, x,y \in \alg.
\end{align}
\end{corollary}

Let $x\in\alg_{e}(\tfrac12)$ be anisotropic and write $g = \lb x, x\ra$. A direct computation using \eqref{submax03} and \eqref{submax04} shows that the nonzero idempotents of the two-dimensional subalgebra $\fie\{x, x^{2}\}$ are as follows. When $\la = -1$, they are $-(\theta g)^{-1}x^{2}$ and, if $\tfrac43\theta g$ is a square in $\fie$, two further idempotents (over $\rea$ with a Euclidean metric the three idempotents are the vertices of an equilateral triangle). When $\la = -\tfrac12$, there are two of them if $\tfrac32\theta g$ is a square in $\fie$, and none otherwise. The idempotents of $\fie\{e,x,x^2\}$ lying in the affine plane through $e$ orthogonal to $x^{2}$ form a conic, as Lemma \ref{conicidempotentlemma} shows.

\begin{lemma}\label{conicidempotentlemma}
Suppose $\chr \fie \notdivides 30$. Suppose a radial $\infty$-Hsiang algebra $\alg$ contains a nonzero idempotent $e$ of Peirce complexity at most $3$ and let $\lambda\in \{-1,-\tfrac12\}$ be the negative eigenvalue of $e$. Let $x\in \alg_e(\tfrac12)$ be anisotropic, let $w = (1-2\la)^{-1}\bigl(x^{2} - (1-\la)\theta\lb x, x\ra e\bigr)$, and let $q$ be as in Lemma \ref{wwwlemma}. Then
\begin{align}\label{submax05}
C(x):=\{y\in\fie\{e,x,x^2\}:\scalh{x^2}{y-e}=0, \,\, \theta\scalh{y}{y}=1\}
\end{align}
equals $\{e + sx + tw: s, t \in \fie, \,\, s^{2} + qt^{2} - t = 0\}$, and it is the set of idempotents of $\alg$ contained in the affine plane $\{y\in\fie\{e,x,x^2\}:\scalh{x^2}{y-e}=0\}$. In particular, $C(x)\subset \idem(\alg)$.
\end{lemma}

\begin{proof}
Write $g = \lb x, x\ra \neq 0$. By the fusion rules $x^{2}\in\fie\{e\}\oplus\alg_{e}(\la)$, so $\lb x, x^{2}\ra = 0$ and $\lb x, w\ra = 0$, while $\lb x^{2}, e\ra = \tfrac12 g$ and, by \eqref{submax03}, $\lb x^{2}, x^{2}\ra = \lb x, x^{3}\ra = \tfrac{1-\la}{2}\theta g^{2}$. From the definition of $w$ it follows that
\begin{align}\label{conicinner}
&\lb x^{2}, w\ra = 0,& &\lb e, w\ra = -\tfrac12 g,& &\lb w, w\ra = \tfrac{1-\la}{2(1-2\la)}\theta g^{2} = qg,&
\end{align}
where the last equality holds because $\la \in \{-1, -\tfrac12\}$. The vectors $e$, $x$, $x^{2}$ are linearly independent. Indeed, $x$ is orthogonal to $e$ and $x^{2}$, and if $x^{2}$ were a multiple of $e$, then $x^{2} = \tfrac12\theta g e$, so $x^{3} = \tfrac14\theta g x$, contradicting \eqref{submax03} because $g \neq 0$. Consequently $\fie\{e, x, x^{2}\} = \fie\{e, x, w\}$, and an element $y = ae + sx + tw$ satisfies $\lb x^{2}, y - e\ra = \tfrac12(a-1)g$, so the affine plane in question consists of the elements $y = e + sx + tw$, $s, t\in \fie$. For such $y$, Lemma \ref{wwwlemma} gives
\begin{align}\label{conicidem}
y^{2} - y = e + s^{2}x^{2} + t^{2}w^{2} + sx + t(w - x^{2}) - e - sx - tw = (s^{2} + qt^{2} - t)x^{2},
\end{align}
while \eqref{conicinner} gives
\begin{align}\label{conicnorm}
\theta\lb y, y\ra - 1 = \theta g(s^{2} + qt^{2} - t).
\end{align}
Since $\theta g \neq 0$ and $x^{2} \neq 0$, the conditions $y^{2} = y$ and $\theta\lb y, y \ra = 1$ are both equivalent to $s^{2} + qt^{2} - t = 0$. As $y \neq 0$ for every $y$ in the affine plane, this proves the claims.
\end{proof}

\begin{remark}
The hypothesis that $x$ be anisotropic is necessary. If $\lb x, x \ra = 0$, then $-e \in C(x)$, because $\lb x^{2}, -2e\ra = -\lb x, x \ra = 0$, but $-e$ is not an idempotent. Over $\rea$ with a Euclidean metric, $C(x)$ is a circle through $e$ lying on the sphere $\{y : \theta \lb y, y\ra = 1\}$, and it can be parametrized as the orbit of $e$ under the one-parameter group of automorphisms $\exp(tD_{e,x})$ generated by the derivation $D_{e,x}$ of \eqref{dxydefined}.
\end{remark}

\section{Non-exact algebras: proof of Theorem \ref{thmC}}\label{sec:nonexact}

By Theorem \ref{submaximalpeirceclassificationtheorem}, a radial $\infty$-Hsiang algebra containing an idempotent of submaximal Peirce complexity is a form of a radial pseudocomposition algebra or of a radial admissible cubic algebra. The examples of Section \ref{sec:examples} having maximal Peirce complexity are all exact. This section shows that this is not accidental. Theorem \ref{maxcomplexityexacttheorem} shows that a radial $\infty$-Hsiang algebra in which every nonzero idempotent has nonzero Peirce numbers $n_{\shortminus1}$ and $n_{\shortminus1/2}$ is exact. In combination with Theorem \ref{submaximalpeirceclassificationtheorem}, this means that maximal Peirce complexity is a phenomenon of exact algebras (Corollary \ref{nonexactsubmaximalcorollary}). Corollary \ref{corD} is the combination of Corollaries \ref{nonexactclassificationcorollary} and \ref{cor:autoexact}.

The tool is the trace vector $\trl$ of \eqref{tracevectordefined}, $\lb\trl, x\ra = \tr L(x)$, so that $\alg$ is exact if and only if $\trl = 0$; by Lemma \ref{tauhalflemma}, $\trl\perp\alg_{e}(\tfrac12)$ for every nonzero idempotent $e$. Throughout this section, $\chr\fie\notdivides 30$ and $\alg$ is a radial $\infty$-Hsiang $\fie$-algebra with Hsiang constant $\theta$.

\begin{lemma}\label{minusoneplanelemma}
Suppose $\chr\fie\notdivides 30$. Let $e \in \idem(\alg)$ and $Q_{e} = \fie\{e\}\oplus \alg_{e}(-1)$.
\begin{enumerate}[label=$(\arabic*)$, ref=(\arabic*)]
\item\label{mop1} $Q_{e}$ is a subalgebra, and the nonzero idempotents contained in $Q_{e}$ are $e$ and the elements $-\tfrac12 e + z$ with $z \in \alg_{e}(-1)$ and $\theta\lb z, z \ra = \tfrac34$. In particular, $\theta\lb g, e\ra = -\tfrac12$ for every idempotent $g \in Q_{e}$ different from $e$.
\item\label{mop2} If $n_{\shortminus1}(e) = 1$, then $Q_{e}$ contains no nonzero $2$-nilpotent.
\item\label{mop3} Let $z \in \alg_{e}(-1)$ satisfy $\theta\lb z, z \ra = \tfrac34$ and let $f = -\tfrac12 e + z$. If $x \in \alg_{e}(-1)$ and $\lb x, z\ra = 0$, then $x \in \alg_{f}(\tfrac12)$. If $y \in \alg_{e}(-\tfrac12)$, then $y + \tfrac43 zy \in \alg_{f}(\tfrac12)$.
\end{enumerate}
\end{lemma}
\begin{proof}
By \eqref{minusonepeircerelation}, for $a \in \fie$ and $z \in \alg_{e}(-1)$ there holds
\begin{align}\label{mop4}
(ae + z)^{2} = (a^{2} - \theta\lb z, z\ra)e - 2az.
\end{align}
In particular $Q_{e}$ is a subalgebra. If $(ae + z)^{2} = ae + z \neq 0$, then \eqref{mop4} yields $-2az = z$, so either $z = 0$ and $a = 1$, or $a = -\tfrac12$ and $\tfrac14 - \theta \lb z, z \ra = -\tfrac12$. Because $z \perp e$, there holds $\theta \lb -\tfrac12 e + z, e\ra = -\tfrac12$. This shows \ref{mop1}. If $(ae + z)^{2} = 0$, then \eqref{mop4} yields $az = 0$ and $a^{2} = \theta\lb z, z \ra$, so that $a = 0$ and $\lb z, z\ra = 0$. If $n_{\shortminus1}(e) = 1$, the nondegeneracy of the metric on $\alg_{e}(-1)$ forces $z = 0$. This shows \ref{mop2}. For \ref{mop3}, by \eqref{minusonepeircerelation}, $fx = \tfrac12 x - \theta\lb z, x \ra e = \tfrac12 x$. By Table \ref{fusiontable}, $zy \in \alg_{e}(\tfrac12)$, and by Lemma \ref{precliffordlemma}, $z(zy) = \tfrac14\theta\lb z, z \ra y = \tfrac{3}{16}y$. Hence $fy = \tfrac14 y + zy$ and $f(zy) = -\tfrac14 zy + \tfrac{3}{16}y$, so that $f(y + \tfrac43 zy) = \tfrac12 y + \tfrac23 zy = \tfrac12(y + \tfrac43 zy)$.
\end{proof}

\begin{lemma}\label{taupeirceproposition}
Suppose $\chr\fie\notdivides 30$ and $\fie$ is quadratically closed. Let $e \in \idem(\alg)$.
\begin{enumerate}[label=$(\arabic*)$, ref=(\arabic*)]
\item\label{tpp1} If $n_{\shortminus1}(e) \geq 1$, then $\trl \in Q_{e} = \fie\{e\}\oplus \alg_{e}(-1)$.
\item\label{tpp2} If $n_{\shortminus1}(e) \geq 2$, then $\trl = \theta\tr L(e)e$.
\end{enumerate}
\end{lemma}
\begin{proof}
By Lemma \ref{tauhalflemma}, $\trl = ae + \xi + \eta$ with $a \in \fie$, $\xi \in \alg_{e}(-1)$, and $\eta \in \alg_{e}(-\tfrac12)$, and pairing with $e$ shows $a = \theta\tr L(e)$. Because $\fie$ is quadratically closed and the metric is nondegenerate on $\alg_{e}(-1)\neq \{0\}$, there is $z \in \alg_{e}(-1)$ with $\theta\lb z, z \ra = \tfrac34$, and $f = -\tfrac12 e + z$ is an idempotent by Lemma \ref{minusoneplanelemma}. By Lemma \ref{tauhalflemma} applied to $f$, $\trl$ is orthogonal to $\alg_{f}(\tfrac12)$.

Let $y \in \alg_{e}(-\tfrac12)$. By \eqref{minusonepeircerelation} and Table \ref{fusiontable}, $z\trl = -az - \theta\lb z, \xi\ra e + z\eta$ with $z\eta \in \alg_{e}(\tfrac12)$, so $\lb \trl, zy\ra = \lb z\trl, y\ra = 0$. By Lemma \ref{minusoneplanelemma}\ref{mop3}, $0 = \lb \trl, y + \tfrac43 zy\ra = \lb \trl, y\ra = \lb \eta, y \ra$. Because the metric is nondegenerate on $\alg_{e}(-\tfrac12)$, $\eta = 0$. This shows \ref{tpp1}.

Suppose $n_{\shortminus1}(e) \geq 2$ and let $x \in \alg_{e}(-1)$ be anisotropic. The orthogonal complement of $\fie\{x\}$ in $\alg_{e}(-1)$ is nonzero and the metric is nondegenerate on it, so, as $\fie$ is quadratically closed, it contains $z$ such that $\theta\lb z, z\ra = \tfrac34$. By Lemma \ref{minusoneplanelemma}\ref{mop3}, $x \in \alg_{f}(\tfrac12)$ for $f = -\tfrac12 e + z$, so $\lb \xi, x\ra = \lb \trl, x \ra = 0$ by Lemma \ref{tauhalflemma}. Because the anisotropic elements span $\alg_{e}(-1)$, $\xi = 0$. This shows \ref{tpp2}.
\end{proof}

\begin{theorem}\label{maxcomplexityexacttheorem}
Suppose $\chr\fie\notdivides 30$ and $\fie$ is algebraically closed. Let $\alg$ be a radial $\infty$-Hsiang $\fie$-algebra containing a nonzero idempotent. If every nonzero idempotent $e \in \alg$ satisfies $n_{\shortminus1}(e) \geq 1$ and $n_{\shortminus1/2}(e) \geq 1$, then $\alg$ is exact.
\end{theorem}
\begin{proof}
Suppose $\trl \neq 0$. By Lemma \ref{taupeirceproposition}\ref{tpp1},
\begin{align}\label{tauinplanes}
\trl \in Q_{e} \quad\text{for every}\,\, e \in \idem(\alg).
\end{align}
Let $e \in \idem(\alg)$. Because $n_{\shortminus1/2}(e) \geq 1$ and $\fie$ is algebraically closed, by Corollary \ref{nm12anisotropicsquarezerolemma} and Lemma \ref{mhszlemma} there is $u \in \alg_{e}(-\tfrac12)$ such that $e^{\ast} = -\tfrac13 e + \tfrac23 u$ is a nonzero idempotent. Because $u \perp e$,
\begin{align}\label{thirdangle}
\theta\lb e, e^{\ast}\ra = -\tfrac13.
\end{align}

It is claimed that there are $k \in \fiet$ and $\ep \in \idem(\alg)$ such that $\trl = k\ep$. If $n_{\shortminus1}(e) \geq 2$ for some $e \in \idem(\alg)$, this is Lemma \ref{taupeirceproposition}\ref{tpp2}. Otherwise $n_{\shortminus1}(e) = 1$ for all $e \in \idem(\alg)$, so that every $Q_{e}$ is $2$-dimensional. Fix $e \in \idem(\alg)$ and let $e^{\ast}$ be as above. Because $u \neq 0$, $e^{\ast} \notin Q_{e}$, so $Q_{e} \neq Q_{e^{\ast}}$, and, by \eqref{tauinplanes}, $Q_{e}\cap Q_{e^{\ast}} = \fie\{\trl\}$. Because $Q_{e}$ and $Q_{e^{\ast}}$ are subalgebras, $\trl^{2} \in Q_{e}\cap Q_{e^{\ast}}$, so there is $k \in \fie$ such that $\trl^{2} = k\trl$. By Lemma \ref{minusoneplanelemma}\ref{mop2}, $\trl^{2} \neq 0$, so $k \neq 0$ and $\ep = k^{-1}\trl$ is a nonzero idempotent. This proves the claim.

Let $g \in \idem(\alg)$ be different from $\ep$. By \eqref{tauinplanes}, $\ep = k^{-1}\trl \in Q_{g}$, so $\theta \lb \ep, g\ra = -\tfrac12$ by Lemma \ref{minusoneplanelemma}\ref{mop1}. On the other hand, $\ep^{\ast}$ is an idempotent different from $\ep$, and $\theta\lb \ep, \ep^{\ast}\ra = -\tfrac13$ by \eqref{thirdangle}. This contradiction shows $\trl = 0$.
\end{proof}

\begin{corollary}\label{nonexactsubmaximalcorollary}
Suppose $\chr\fie\notdivides 30$. Let $\alg$ be a radial $\infty$-Hsiang $\fie$-algebra that is not exact, and let $\bar{\fie}$ be an algebraic closure of $\fie$. If $\bar{\alg} = \alg\tensor_{\fie}\bar{\fie}$ contains a nonzero idempotent, then $\bar{\alg}$ contains a nonzero idempotent $e$ such that $n_{\shortminus1}(e) = 0$ or $n_{\shortminus1/2}(e) = 0$, so that $e$ has submaximal Peirce complexity.
\end{corollary}

\begin{proof}
By Lemma \ref{basechangelemma}, $\bar{\alg}$ is a radial $\infty$-Hsiang $\bar{\fie}$-algebra with nonzero trace vector, and the claim follows from Theorem \ref{maxcomplexityexacttheorem}. \end{proof}

\begin{corollary}\label{nonexactclassificationcorollary}
Suppose $\chr\fie\notdivides 30$. If $\alg$ is a radial $\infty$-Hsiang $\fie$-algebra that is not exact and such that $\alg\tensor_{\fie}\bar{\fie}$ contains a nonzero idempotent, then $\alg$ is a radial pseudocomposition algebra or a radial admissible cubic algebra.
\end{corollary}

\begin{proof}
By Corollary \ref{nonexactsubmaximalcorollary}, $\alg\tensor_{\fie}\bar{\fie}$ contains a nonzero idempotent of submaximal Peirce complexity, and the claim follows from Theorem \ref{submaximalpeirceclassificationtheorem}, applied with $\fiel = \bar{\fie}$.
\end{proof}

\begin{changed}
\begin{corollary}\label{cor:autoexact}
Suppose $\chr\fie\notdivides 30$ and let $\bar{\fie}$ be an algebraic closure of $\fie$. If $\alg\tensor_{\fie}\bar{\fie}$ contains a nonzero idempotent $e$ with $n_{\shortminus1}(e)\geq 1$ and $n_{\shortminus1/2}(e)\geq 1$, then $\alg$ is exact.
\end{corollary}

\begin{proof}
By Theorem \ref{n12ptheorem}, $n_{1/2}(e)\geq1$, so $e$ has maximal Peirce complexity. If some nonzero idempotent of $\bar{\alg} = \alg\tensor_{\fie}\bar{\fie}$ had submaximal Peirce complexity, then, by Theorem \ref{submaximalpeirceclassificationtheorem}, either every nonzero idempotent of $\bar{\alg}$ would satisfy $n_{\shortminus1/2} = 0$ or every one would satisfy $n_{\shortminus1} = 0$, which $e$ does not. Hence every nonzero idempotent of $\bar{\alg}$ has maximal Peirce complexity, and by Theorem \ref{maxcomplexityexacttheorem} $\bar{\alg}$ is exact. By Lemma \ref{basechangelemma} its trace vector is $1\tensor\trl$, so $\trl = 0$.
\end{proof}

Exactness is not automatic when $n_{\shortminus1}(e) = 0$ or $n_{\shortminus1/2}(e) = 0$: the non-exact admissible cubic algebras of Theorem \ref{thm:EOclass} have $n_{\shortminus1} = 0$ at every idempotent, and the $(-1)$-spectral extension of a trivial algebra of dimension $m$ is a pseudocomposition algebra that is non-exact unless $(m-1)\cdot1_{\fie} = 0$.
\end{changed}

\begin{remark}
Corollary \ref{nonexactsubmaximalcorollary} is consistent with all the examples of Section \ref{sec:examples}: the examples having maximal Peirce complexity are exact, while the non-exact examples, such as the spectral extensions, the polar algebras with $\dim \alg_{0} = 1$ whose two eigenspaces of $\phi(a_{0})$ have dimensions with nonzero difference in $\fie$ (the others are exact), the isotope $(\balg, \bar{\adjm}, h)$, and $\balg_{t}$, are radial pseudocomposition or radial admissible cubic. For instance, in the $(-1)$-spectral extension of a metrized trivial algebra of dimension $m \geq 2$, the adjoined idempotent $f$ has Peirce numbers $(m, 0, 0)$, and Lemma \ref{taupeirceproposition}\ref{tpp2} gives $\trl = (1-m)\theta f$, so that this algebra is exact if and only if $(m-1)\cdot1_{\fie} = 0$.

The Peirce number $n_{1/2}$ plays no role in the proof of Theorem \ref{maxcomplexityexacttheorem}. The argument compares two kinds of idempotents attached to an idempotent $e$: those in $Q_{e}$, which by Lemma \ref{minusoneplanelemma} satisfy $\theta\lb e, g\ra = -\tfrac12$, and those coming from the hidden Jordan algebra, which satisfy $\theta\lb e, e^{\ast}\ra = -\tfrac13$. The condition $n_{\shortminus1} \geq 1$ forces $\trl$ into every $Q_{e}$, and the condition $n_{\shortminus1/2} \geq 1$ provides the idempotents $e^{\ast}$.

If $\fie = \rea$ and the metric is positive definite, then no field extension is needed in Lemma \ref{taupeirceproposition}: the equation $\theta\lb z, z\ra = \tfrac34$ is solvable in $\alg_{e}(-1)$ whenever $n_{\shortminus1}(e) \geq 1$.

Lemma \ref{minusoneplanelemma}\ref{mop1} and \ref{mop3} hold without assuming that $\alg$ is exact. Lemma \ref{tauhalflemma} also shows that exactness, a global condition, is detected locally: $\alg$ is exact if and only if $\tr L$ vanishes on $\fie\{e\}\oplus\alg_{e}(-1)\oplus\alg_{e}(-\tfrac12)$ for a single nonzero idempotent $e$.
\end{remark}

\bibliographystyle{amsplain}
\def\polhk#1{\setbox0=\hbox{#1}{\ooalign{\hidewidth
  \lower1.5ex\hbox{`}\hidewidth\crcr\unhbox0}}} \def\cprime{$'$}
  \def\cprime{$'$} \def\cprime{$'$}
  \def\polhk#1{\setbox0=\hbox{#1}{\ooalign{\hidewidth
  \lower1.5ex\hbox{`}\hidewidth\crcr\unhbox0}}} \def\cprime{$'$}
  \def\cprime{$'$} \def\cprime{$'$} \def\cprime{$'$}
  \def\polhk#1{\setbox0=\hbox{#1}{\ooalign{\hidewidth
  \lower1.5ex\hbox{`}\hidewidth\crcr\unhbox0}}} \def\cprime{$'$}
  \def\Dbar{\leavevmode\lower.6ex\hbox to 0pt{\hskip-.23ex \accent"16\hss}D}
  \def\cprime{$'$} \def\cprime{$'$} \def\cprime{$'$} \def\cprime{$'$}
  \def\cprime{$'$} \def\cprime{$'$} \def\cprime{$'$} \def\cprime{$'$}
  \def\cprime{$'$} \def\cprime{$'$} \def\cprime{$'$} \def\dbar{\leavevmode\hbox
  to 0pt{\hskip.2ex \accent"16\hss}d} \def\cprime{$'$} \def\cprime{$'$}
  \def\cprime{$'$} \def\cprime{$'$} \def\cprime{$'$} \def\cprime{$'$}
  \def\cprime{$'$} \def\cprime{$'$} \def\cprime{$'$} \def\cprime{$'$}
  \def\cprime{$'$} \def\cprime{$'$} \def\cprime{$'$} \def\cprime{$'$}
  \def\cprime{$'$} \def\cprime{$'$} \def\cprime{$'$} \def\cprime{$'$}
  \def\cprime{$'$} \def\cprime{$'$} \def\cprime{$'$} \def\cprime{$'$}
  \def\cprime{$'$} \def\cprime{$'$} \def\cprime{$'$} \def\cprime{$'$}
  \def\cprime{$'$} \def\cprime{$'$} \def\cprime{$'$} \def\cprime{$'$}
  \def\cprime{$'$} \def\cprime{$'$}
\providecommand{\bysame}{\leavevmode\hbox to3em{\hrulefill}\thinspace}
\providecommand{\MR}{\relax\ifhmode\unskip\space\fi MR }
\providecommand{\MRhref}[2]{%
  \href{http://www.ams.org/mathscinet-getitem?mr=#1}{#2}
}
\providecommand{\href}[2]{#2}

\end{document}